\documentclass[11pt,twoside]{amsart}
\usepackage{amssymb,amsmath,amsthm, amscd, enumerate, mathrsfs,bbm}
\usepackage{tikz-cd}
\usepackage{graphicx, hhline}
\usepackage[all]{xy}
\usepackage{color}
\usepackage{hyperref}
\usepackage{fancyhdr}
\usepackage{bbm}
\usepackage{comment}
\usepackage[margin=2cm,bottom=1.5cm]{geometry}
\usepackage{graphicx}
\usepackage{enumitem,kantlipsum}

\usepackage{todonotes}
\usepackage{mathrsfs}

\hypersetup{colorlinks=true}

\title{K-moduli for linear systems on Fano varieties}
\author{Hamid Abban and Masafumi Hattori}
\date{}


\address{Hamid Abban \newline Universit\'e de Neuch\^atel, Rue Emile-Argand 11, CH-2000 Neuch\^atel, Switzerland\newline School of 
Mathematical Sciences, University of Nottingham, Nottingham, England}
\email{hamid.abban@gmail.com}

\address{Masafumi Hattori \newline Department of Mathematics, Faculty of Science, Kyoto University, Kyoto, 606-8502, Japan}
\email{hattori.masafumi.8n@kyoto-u.ac.jp}

\newtheorem{thm}{Theorem}[section]

\newtheorem{lem}[thm]{Lemma}

\newtheorem{cor}[thm]{Corollary}
\newtheorem{prop}[thm]{Proposition}

\newtheorem{claim}{Claim}

\newtheorem{thmintro}{Theorem}

\theoremstyle{definition}
\newtheorem{defn}[thm]{Definition}
\newtheorem{ex}[thm]{Example}
\newtheorem{rem}[thm]{Remark}
\newtheorem{stup}[thm]{Setup}

\newtheorem*{sing}{Singularities of pairs}

\newtheorem*{claim*}{Claim}
\newcommand{\hattori}[1]{\textsf{\scriptsize\color{purple} Masafumi: {#1}}}

\let\origmaketitle\maketitle
\def\maketitle{
  \begingroup
  \def\uppercasenonmath##1{} 
  \let\MakeUppercase\relax 
  \origmaketitle
  \endgroup
  \markboth{\shortauthors}{\shorttitle}
}

\begin{document}

\begin{abstract}
This article develops a K-moduli theory for log Fano pairs equipped with weighted linear systems. To do this, we first introduce a mixed $\delta$-invariant which yields a K-stability theory for linear systems. After characterizing K-(semi)stability by basis-type divisors, we construct a projective K-moduli space for log Fano pairs with weighted linear systems.  Finally, we describe the K-moduli wall crossing for this setting. Furthermore, on a fixed K-polystable Fano variety, we show that the K-stability for a sufficiently small positive weight agrees with the GIT stability for the linear systems. 
\end{abstract}

\maketitle

\setcounter{tocdepth}{1}
\tableofcontents


\section{Introduction}

Linear systems give rise to a wealth of varieties and maps in
algebraic geometry. Among the simplest examples are pencils and
nets, which define rational maps to the projective line and plane,
respectively. Some of the most widely studied families of Fano
varieties, Calabi--Yau varieties, and varieties of general type
arise as complete intersections, many of which can be realized
as the base loci of linear systems.
Examples include pencils of quadrics in $\mathbb P^4$ whose
general base loci are del Pezzo surfaces of degree four
\cite{AvritzerMiranda1999},
pencils of plane cubics giving rise to rational elliptic surfaces
after blowing up their base points \cite{miranda1980pencils},
nets of quadrics in $\mathbb P^5$ whose general base loci are
K3 surfaces \cite{LiTian2021},
and webs of quadrics in $\mathbb P^7$ whose general base loci
are Calabi--Yau threefolds.
It is natural to study the moduli of such linear systems, both
in their own right and with a view to understanding the moduli
of the varieties and maps they define. For instance, a smooth
complete intersection of three quadrics in $\mathbb P^5$
determines the net of quadrics containing it, so that studying
the moduli of these nets amounts, on an open subset, to studying
the moduli of polarized K3 surfaces of degree eight.
One can then ask which degenerations of the nets should be
allowed in order to obtain a compact moduli space, and how
these relate to degenerations of the corresponding K3 surfaces.

Geometric invariant theory (GIT, cf.\ \cite{GIT}) provides
a classical approach to the construction of moduli spaces
of linear systems on a fixed projective variety.
The GIT stability of linear systems has been studied in
various settings, including pencils of quadrics
\cite{AvritzerMiranda1999}, pencils of plane curves
\cite{miranda1980pencils,zanardini2022pencils}, and nets of
quadrics \cite{FedorchukSmyth2013,LiTian2021,hpz}.
We also refer to \cite{Wall1983LinearSystems,hz} for more
general studies of the GIT stability of linear systems.
However, such GIT moduli spaces do not account for degenerations of the ambient variety
itself. It is therefore natural to ask whether one can
construct moduli spaces allowing both the ambient variety
and the linear system to degenerate, and how these moduli
spaces are related to the classical GIT quotients.

In recent years, K-stability has provided a powerful approach
to the construction of moduli spaces of Fano varieties and
their pairs. The notion of K-stability was introduced by
Tian \cite{Tia97} and reformulated in algebro-geometric terms
by Donaldson \cite{Dn2} in connection with the existence of
K\"ahler--Einstein metrics and, more generally, constant scalar
curvature K\"ahler metrics, subsequently extended to log pairs (cf.\ \cite{OS}).
The development of K-moduli theory has led to the construction
of projective moduli spaces parametrizing K-polystable log
Fano pairs \cite{ABHLX,BHLLX,LXZ,XZ1} (see also \cite{Xu}).

An important feature of K-moduli theory for log Fano pairs
is that the stability condition depends on the coefficients
of the boundary divisors. Varying these coefficients gives
rise to different moduli spaces related by wall-crossing
morphisms, a phenomenon known as K-moduli wall crossing
\cite{ascher2024wall,Zhou,zhou2024log,zhou2026shape,LZ-wall}.
In particular, this provides a framework for studying
different compactifications of moduli spaces of divisors
on a fixed Fano variety, including their classical
GIT compactifications.

From the viewpoint of linear systems, a log Fano pair
$(X,\Delta+wD)$ can be regarded as a log Fano pair
$(X,\Delta)$ equipped with a one-dimensional space of
sections defining the divisor $D$, together with a weight $w$.
It is thus natural to ask whether the K-stability and
K-moduli theory of log Fano pairs can be extended to
higher dimensional spaces of sections.

The purpose of this paper is to develop such a theory.
Unlike the case of a single divisor, the stability condition
must depend on the entire linear system rather than on
a chosen member or a chosen basis.
Moreover, the linear system must remain part of the moduli
data when the underlying variety degenerates.

We introduce a notion of K-stability for log Fano pairs
equipped with weighted linear systems and construct their
projective K-moduli spaces.
Furthermore, we establish a wall-crossing theory as the
weights of the linear systems vary.
On a fixed K-polystable Fano variety, our stability condition
recovers the classical GIT stability of linear systems for
sufficiently small positive weights.

\subsection*{K-stability of a linear system}

For simplicity we describe the case of one linear system. The body of the paper treats several linear systems with positive weights. Let $(X,\Delta)$ be a log Fano $\mathbb Q$-pair, let $L$ be a $\mathbb Q$-Cartier Weil divisor with
$L\sim_{\mathbb Q}-r(K_X+\Delta)$ for some $r>0$, and let
$V\subset H^0(X,\mathcal O_X(L))$ have dimension $d>0$.
For a basis $s_1,\ldots,s_d$ of $V$, the associated basis-type divisor is
\[
 D=\frac{1}{d}\sum_{i=1}^d\operatorname{div}(s_i)
\]
which depends on the basis, and we consider all such divisors. Furthermore, we choose a real weight $0<w<r^{-1}$ ensuring that $-(K_X+\Delta+wD)$ is ample.

As the $\delta$-invariant of Fujita-Odaka \cite{FO}, we can introduce the invariant defining K-stability combining the information of the linear system with the ordinary anticanonical contribution. For a prime divisor $E$ over $X$, write $S(E;V)$ for the largest value of $\operatorname{ord}_E(D)$ among basis-type divisors of $V$. This maximum is attained by a basis compatible with the order of vanishing along $E$. We define
\[
 \delta^{wV}(X,\Delta)
 :=\inf_E\frac{A_{X,\Delta}(E)}
 {(1-rw)S_{X,\Delta}(E)+wS(E;V)},
\]
where $A_{X,\Delta}$ is the log discrepancy and $S_{X,\Delta}$ is the ordinary expected vanishing order. We call $(X,\Delta,wV)$ K-semistable if this invariant is at least $1$, and K-stable if it is greater than $1$. The definitions and finite-level approximations are given in Subsection~\ref{subsec:mixed-threshold}.
The nature of this choice is apparent after the next fact is established.

\begin{thmintro}[Theorem~\ref{lem:characterization}]
\label{thmintro:char}
The object $(X,\Delta,wV)$ is K-semistable \textup{(}respectively K-stable\textup{)} if and only if $(X,\Delta+wD)$ is a K-semistable \textup{(}respectively K-stable\textup{)} log Fano pair for every basis-type divisor $D$ of~$V$.
\end{thmintro}

Thus stability is independent of the choice of basis, but can be tested using ordinary log Fano pairs. When $d=1$, there is only one basis-type divisor and we recover the usual stability of the pair $(X,\Delta+wD)$. As $w$ tends to zero, the mixed invariant recovers the ordinary stability threshold $\delta(X,\Delta)$.

For example, if $X=\mathbb P^n$ and $L=\mathcal O_{\mathbb P^n}(k)$, an object is a $d$-dimensional linear system of degree-$k$ hypersurfaces, with $0<w<(n+1)/k$. Theorem~\ref{thmintro:char} tests it by the pairs
$\bigl(\mathbb P^n,\frac{w}{d}(H_1+\cdots+H_d)\bigr)$ as the basis of hypersurfaces varies. 

\subsection*{Moduli spaces and degenerations}

We fix the dimension of $X$, the dimension of the linear system, the anticanonical volume, the boundary coefficient, and the rational proportionality class of $L$. More precisely, we take $\Delta=cD'$ with $c\in\mathbb Q_{>0}$ fixed and $D'$ an effective Weil divisor, and use sufficiently divisible integers $r_1,r_2>0$ with $r_1/r_2=r$ to express  $r_2L\sim -r_1(K_X+\Delta)$. The precise family definition and numerical data are given in Subsection~\ref{subsec:mixed-families}. We suppress these indices in the notation below.

\begin{thmintro}[Theorem~\ref{thm:K-moduli-construction}, Theorem~\ref{thm:theta-s-complete}, Corollary~\ref{cor:existence--good--moduli}, and Corollary~\ref{cor:properness--linear-system}]
\label{thmintro:moduli}
For fixed numerical data and $0<w<r^{-1}$, the K-semistable log Fano pairs with a weighted linear system form an Artin stack $\mathcal M^{\mathrm{Kss}}$ of finite type with affine diagonal. This stack admits a proper good moduli space
\[
 \mathcal M^{\mathrm{Kss}}\longrightarrow M^{\mathrm{Kps}}.
\]
\end{thmintro}

Here K-polystability means that the object represents a closed point of the K-moduli stack. The construction rests on boundedness and the behavior of the mixed invariant in families. Proposition~\ref{prop--bddness} bounds the underlying pairs and the divisorial sheaves containing the linear systems. Theorems~\ref{thm:blumliu} and~\ref{thm:blumliuxu} give lower semicontinuity and constructibility, and hence openness of K-semistability, which were shown for the usual log Fano pairs by \cite{BL} and \cite{BLX}.

Although Theorem A allows us to make use of the K-moduli theory
of log Fano pairs, there are additional issues in constructing
families and degenerations of linear systems.
To parameterize such families, we use the schemes $\mathbf{W}^{\mathbb Q}\mathbf{Pic}_{X/S}$ parametrizing
$\mathbb Q$-Cartier divisorial sheaves constructed in \cite{Hat26}.
We also extend the equivariant criterion for K-stability of
log Fano pairs admitting a group action established by Zhuang \cite{Zhuang} to our setting.
These allow us to adapt the existing techniques in K-moduli theory
while keeping track of the linear systems under degenerations.

Next, we aim for properness. Theorem~\ref{thm:optimal-destabilizing--conjecture} shows that when the mixed $\delta$-invariant is at most $1$ it is computed by a prime divisor giving a special test configuration. For rational weights, we refine this to  give the $\Theta$-stratification in Theorem~\ref{thm:theta-stratification} and the semistable reduction needed for properness.
For irrational weights, we reduce the properness to Corollary  \ref{cor:projectivity-real-weights}.

\subsection*{Projectivity and the CM line bundle}

Dealing with the projectivity of the K-moduli space is unsurprisingly the difficult part.
First, we deal with the rational coefficient case and make use of the CM line bundle.
The CM line bundle is the canonically defined $\mathbb{Q}$-line bundle on the moduli space for polarized log pairs and introduced by Fujiki-Schumacher \cite{FS} and named by Tian \cite{Tia97} (\cite{FR06,PT08}).
This is shown to be ample on the K-moduli spaces for the usual log Fano pairs by \cite{XZ1} (see \cite{CP,P}).
We define the CM line bundle for our case using determinant terms for the subspaces of sections, which remove the ambiguity in choosing sheaves representing the relative divisorial classes and retain the contribution of the linear systems to the moduli problem.

\begin{thmintro}[Theorem~\ref{thm:ampleness-CM-full-generality} and Corollary~\ref{cor:projectivity-real-weights}]
\label{thmintro:proper}
$M^{\mathrm{Kps}}$ is a projective scheme.
If $w$ is further rational, then $M^{\mathrm{Kps}}$ carries an ample CM line bundle.
\end{thmintro}



A key ingredient in the proof of projectivity is an extension of the
ampleness lemma to families of polarized varieties equipped with
linear systems.
The main issue is to detect maximal variation of such families,
even when the underlying varieties and boundary divisors remain fixed.

To this end, we use the determinant divisor construction of Berman
\cite{Ber18} (see also \cite{Fuj16BG}) on fiber products to encode
linear systems independently of the choice of bases.
We show that maximal variation of a family equipped with linear
systems is equivalent to maximal variation of the underlying
geometric data together with the reduced determinant divisors
(Lemmas~\ref{lem:isom-determinant} and
\ref{lem:maximal-variation-criteria}).
This enables us to extend the ampleness lemma of Xu--Zhuang
\cite[Theorem~6.6]{XZ1} to families equipped with linear systems
(Theorem~\ref{thm:birational-ampleness}).
Combined with the positivity estimates obtained from reduced uniform
K-stability, this yields the ampleness of the CM line bundle.

For the proof of projectivity we need a corresponding statement for
K-polystability. Let $\mathbb T$ be a maximal torus in the automorphism group
of $(X,\Delta,V)$. We prove that $(X,\Delta,wV)$ is K-polystable if
and only if $(X,\Delta+wD)$ is K-polystable for every $\mathbb T$-invariant
basis type divisor $D$ of $V$. We can therefore apply reduced uniform
K-stability to these boundary pairs, allowing twists by $\mathbb T$ in the
presence of automorphisms, to obtain the estimates for the degree of
the CM line bundle over curves.

\subsection*{Variation of weights and comparison with GIT}

For small weights, we recover the classical question with which we began. Fix a K-polystable Fano variety $X$ and a divisor $L$ as above, with $\Delta=0$. For every sufficiently small positive weight, a linear system $V\subset H^0(X,\mathcal O_X(L))$ is K-semistable, K-polystable, or K-stable precisely when the corresponding point of the Grassmannian has the same GIT stability property for the automorphisms of $X$ preserving the class of $L$ (Theorem~\ref{thm:GIT-K-small-weight}). For linear systems of hypersurfaces in projective space, this recovers the usual GIT criterion (cf.~\cite{hz}). 
Moreover, we show the following, which is an analogue of the K-moduli wall crossing phenomena (\cite{Zhou}) in the familiar case of log Fano pairs.

\begin{thmintro}\label{thm:intro-wall-crossing}
Fix the numerical data as above, and write $r=r_1/r_2$.
For $0<w<r^{-1}$, let
\[
\mathcal M_w^{\mathrm{Kss}}\longrightarrow M_w^{\mathrm{Kps}}
\]
denote the K-moduli stack of log Fano pairs with a weighted linear
system with weight $w$ and its good moduli space.
There exist finitely many rational numbers
\[
0=w_0<w_1<\cdots<w_N<w_{N+1}=r^{-1},
\]
depending only on the fixed numerical data, such that the following hold.
\begin{enumerate}
\item
For each $0\leq i\leq N$, the stack
$\mathcal M_w^{\mathrm{Kss}}$ and the projective scheme
$M_w^{\mathrm{Kps}}$ are independent of $w\in(w_i,w_{i+1})$.

\item
For each $1\leq i\leq N$ and every sufficiently small rational
number $\varepsilon>0$, changing the weight induces a commutative
diagram
\[
\begin{CD}
\mathcal M_{w_i-\varepsilon}^{\mathrm{Kss}}
@>>>
\mathcal M_{w_i}^{\mathrm{Kss}}
@<<<
\mathcal M_{w_i+\varepsilon}^{\mathrm{Kss}}
\\
@VVV @VVV @VVV
\\
M_{w_i-\varepsilon}^{\mathrm{Kps}}
@>{\phi_i^-}>>
M_{w_i}^{\mathrm{Kps}}
@<{\phi_i^+}<<
M_{w_i+\varepsilon}^{\mathrm{Kps}}.
\end{CD}
\]
The upper horizontal arrows are open immersions, the vertical arrows
are good moduli space morphisms, and the morphisms
$\phi_i^-$ and $\phi_i^+$ are projective.
\item For each $w\in (w_0,w_1)$, let $(X,\Delta)$ be a K-polystable log Fano pair with $\Delta=0$ and a $\mathbb{Q}$-Cartier Weil divisor $L$.
Suppose that for some linear system $V\subset H^0(X,L)$, $(X,0,wV)$ belongs to $\mathcal{M}^{\mathrm{Kss}}_w$ and let $\mathcal{M}^{X,L}_{w}$ denotes the closure with the reduced stack structure of the substack parameterizing K-semistable log Fano pairs with a weighted linear system of the form  $(X,0,wV)$ with $V\subset H^0(X,L)$. 
Then, there exists a canonical isomorphism $\mathcal{M}^{X,L}_{w}\to \mathcal{M}^{\mathrm{GIT}}_{X,L}$, where $\mathcal{M}^{\mathrm{GIT}}_{X,L}$ is the GIT moduli stack.
\end{enumerate}    
\end{thmintro}

This immediately follows from Theorems \ref{thm:wall-crossing} and \ref{thm:GIT-K-small-weight} and Corollary \ref{cor:final}.
Theorem \ref{thm:intro-wall-crossing} provides a framework for studying the birational geometry
of moduli spaces of linear systems via K-moduli wall crossing.
Starting from the classical GIT moduli spaces, one can explore
alternative projective compactifications by varying the weights
and allowing the ambient varieties to degenerate.

\subsection*{Organization of the paper}

Section~\ref{sec:prelim} collects the background on stability, families, good moduli spaces, and positivity. Section~\ref{sec:core} introduces the mixed invariant, proves comparison and boundedness results, studies minimizing valuations, and constructs the moduli stack. Sections~\ref{sec:Zhuang} and~\ref{sec:SC-TR} establish the equivariant criteria and construct the separated good moduli space. Section~\ref{sec:stratification} constructs optimal degenerations and proves properness. Section~\ref{sec:projectivity} treats the CM line bundle and projectivity, and Section~\ref{sec:wall-crossing} concerns variation of weights and comparison with GIT.

\subsection*{Conventions}

We work over an algebraically closed field $\mathbbm k$ of characteristic zero unless otherwise stated. A log Fano pair is a projective klt pair $(X,\Delta)$ such that $-(K_X+\Delta)$ is ample. In the single linear system notation of the introduction, $d$ denotes the dimension of the vector space $V$, so its projective dimension is $d-1$. Further conventions are given in Section~\ref{sec:prelim}.

\subsection*{Acknowledgements}

We thank Takahiro Aoi, Kento Fujita, Yoshinori Hashimoto, Theodoros S.~Papazachariou, Yuji Odaka and Aline Zanardini for useful comments and fruitful conversations. This work was supported by the Royal Society ISPF International Collaboration Award ICAIR1/231019. H.A.~was partially supported by the grant ``Birational transformations of higher dimensional varieties" 200020\_\,214999 of the Swiss National Foundation. M.H.~was supported by JSPS KAKENHI Grant Number JP26K24485.

\subsection*{AI disclosure}

During the development of the projectivity argument, the authors used OpenAI's ChatGPT to discuss preliminary mathematical statements and identify potential gaps. In particular, ChatGPT suggested considering Berman's determinant divisor construction as a possible approach to the ampleness problem. Apart from this suggestion, the original mathematical ideas and arguments developed in this work are those of the authors. The authors take full responsibility for the correctness of the mathematical results and proofs. AI has also been used to make cosmetic improvements.  

\section{Preliminaries}\label{sec:prelim}

We collect the background used to pass between valuations, degenerations, and families of log Fano pairs. The ordinary stability criteria will be applied to basis-type boundary pairs in Section~\ref{sec:core}, while Theorem~\ref{thm:AHLH} and Theorem~\ref{thm:criterion-theta-stratification} provide the criteria for constructing the moduli space and proving properness. We also recall the divisorial sheaves needed to parameterize varying linear systems. The final subsections collect the reduced uniform stability and positivity results used for the CM line bundle.

\subsection*{Notations and conventions}

\begin{enumerate}[wide, labelwidth=!, labelindent=0pt]
\item Unless otherwise stated, we work over an algebraically closed field $\mathbbm{k}$ of characteristic zero. Valuations are real-valued and trivial on the ground field; our conventions are given in Subsection~\ref{ssec:val}.

    \item Let $S$ be a scheme and $\mathcal{W}\subset \mathcal{V}$ is an inclusion of locally free sheaves on $S$ such that $\mathcal{Q}:=\mathcal{V}/\mathcal{W}$ is locally free.
    Following Grothendieck's notation, we set $\mathbb{P}_S(\mathcal{V}):=\mathrm{Proj}_S(\oplus_{m\ge0}\mathrm{Sym}^m\mathcal{V})$. Then, we note that we cannot consider $\mathbb{P}_S(\mathcal{W})$ as a subscheme of $\mathbb{P}_S(\mathcal{V})$ but $\mathbb{P}_S(\mathcal{Q})\subset \mathbb{P}_S(\mathcal{V})$ is a closed subscheme.
    We say that $\mathbb{P}_S(\mathcal{Q})$ is the projective subspace corresponding to $\mathcal{W}$.
    \item Let $f\colon \mathcal{X}\to \mathcal{Y}$ be a morphism of stacks over $\mathcal{Z}$.
    For any morphism $\mathcal{Z}'\to \mathcal{Z}$, we denote the corresponding morphism $\mathcal{X}\times_{\mathcal{Z}}\mathcal{Z}'\to\mathcal{Y}\times_{\mathcal{Z}}\mathcal{Z}'$ as $f_{\mathcal{Z}'}\colon \mathcal{X}_{\mathcal{Z}'}\to \mathcal{Y}_{\mathcal{Z}'}$ for simplicity.
    If $\mathcal{Z}'=\mathrm{Spec}\,R$ for some commutative ring, we write the above concepts as $f_R$, for example. 
    \item For any discrete valuation ring (DVR for short) $R$ over $\mathbbm{k}$, take a uniformizing parameter $\varpi\in R$ that generates the maximal ideal.
    Let $\overline{\mathrm{ST}}(R)$ denote the stack $[\mathrm{Spec}\,(R[s,t]/(st-\varpi))/\mathbb{G}_{m,R}]$.
    Furthermore, we write $\overline{\mathrm{ST}}^\circ(R)$ as the complement of the image of the closed point defined by $(s,t)$.
    \item We set $\Theta_{\mathbbm{k}}:=[\mathbb{A}^1/\mathbb{G}_m]$ and for any scheme $X$ over $\mathbbm{k}$, $\Theta_X:=\Theta_{\mathbbm{k}}\times_{\mathbbm{k}}X$.
    If $X=\mathrm{Spec}\,R$ for some DVR $R$ with a uniformizing parameter $\varpi\in R$, then we set $\Theta_{R}^\circ$ as the complement of the image of the point defined by the ideal $(\varpi,t)$ in $\mathbb{A}^1_R$, where $t$ is the canonical coordinate of $\mathbb{A}^1$. 
    \item Let $f\colon X\to S$ be a projective morphism over a normal quasi-projective variety $S$.
    Let $X^{(d)}:=X\times_S\ldots\times_SX$ denote the $d$-th self fiber product over $S$ for any $d\in\mathbb{Z}_{>0}$.
    Let $f^{(d)}\colon X^{(d)}\to S$ denote the induced canonical morphism.
    If $g\colon X\to Y$ is a morphism between schemes projective over $S$, then we write $g^{(d)}\colon X^{(d)}\to Y^{(d)}$.

    Suppose that $f$ is flat and $X$ has only normal fibers.
    Then, $f^{(d)}$ is flat and $X^{(d)}$ has also normal fibers over $S$.
    Let $A$ be a line bundle on $X$ and let $A^{(d)}:=\bigotimes_{i=1}^d p_i^*A$, where $p_i\colon X^{(d)}\to X$ is the $i$-th projection.
    Let $D$ be a divisor on $X$. Then, we set $D^{(d)}:=\sum_{i=1}^d p_i^*D$, and note that $f^{(d)}_*A^{(d)}\cong \bigotimes^df_*A$ by \cite{kovacs2017projectivity} and \cite[9.24]{Xu}.
    \item Let $f\colon\mathcal X\to S$ be a flat projective morphism with a $f$-very ample line bundle $\mathcal{A}$ on $\mathcal X$.
    For any coherent sheaf $\mathscr{F}$ on $\mathcal X$ flat over $S$, we say that $\mathscr{F}$ has the Hilbert polynomial $P$ if for any geometric point $\bar{s}$, $\chi(\mathcal{X}_{\bar s},\mathscr{F}_{\bar{s}}\otimes\mathcal{A}_{\bar s}^{\otimes m})=P(m)$, where $P$ is a polynomial.
    Now, we can consider the Quot scheme as \cite[Section 5]{FGA}.
    Set $\mathcal{G}$ a coherent sheaf on $\mathcal{X}$.
    Consider the following functor $\mathfrak{Quot}^{P,\mathcal{G}}_{\mathcal{X}/S,\mathcal{A}}\colon (\mathsf{Sch}_{/S})^{\mathrm{op}}\to \mathsf{Sets}$ such that for any $S$-scheme $T$,
    \[
    \mathfrak{Quot}^{P,\mathcal{G}}_{\mathcal{X}/S,\mathcal{A}}(T):=\{q\colon \mathcal{G}_T\to \mathscr{F}|\text{$q$ is a surjective morphism to flat coherent sheaf with Hilbert polynomial $P$}\}.
    \]
    Note that there exists a scheme $\mathrm{Quot}^{P,\mathcal{G}}_{\mathcal{X}/S,\mathcal{A}}$ quasi-projective over $S$ representing $\mathfrak{Quot}^{P,\mathcal{G}}_{\mathcal{X}/S,\mathcal{A}}$ (cf.~\cite[Theorem 5.20]{FGA}).
    If $\mathcal{G}=\mathcal{O}_X$, then we set $\mathfrak{Hilb}^{P}_{\mathcal{X}/S,\mathcal{A}}:=\mathfrak{Quot}^{P,\mathcal{G}}_{\mathcal{X}/S,\mathcal{A}}$ and $\mathrm{Hilb}^{P}_{\mathcal{X}/S,\mathcal{A}}:=\mathrm{Quot}^{P,\mathcal{G}}_{\mathcal{X}/S,\mathcal{A}}$.
    If $\mathcal{X}=\mathbb{P}^n_S$ and $\mathcal{A}=\mathcal{O}_{\mathbb{P}^n_S}(1)$, then we will omit $\mathcal{A}$.
    If $\mathcal{G}$ is a locally free sheaf and $\mathcal{X}=S$, then we consider the following functor
    \[
    \mathfrak{Grass}_S(\mathcal{G},d)(T):=\{q\colon \mathcal{G}_T\to \mathscr{F}|\text{$q$ is a surjective morphism to locally free sheaves with rank $d$}\}.
    \]
As above, we know that there is a scheme $\mathbf{Grass}_S(\mathcal{G},d)$ projective over $S$ representing $\mathfrak{Grass}_S(\mathcal{G},d)$.
\item We call a dense open subset of a normal variety \emph{big} if its
complement has codimension at least two.
\end{enumerate}

The projectivization convention above will be used when describing linear systems by quotients. In the Quot and Grassmann functors, quotients are understood up to isomorphism of the target, and flatness is over the test scheme $T$.
 
\subsection{Log pairs and singularities}\label{ssec:logpairs}

We fix the discrepancy conventions and recall complements. Adding a basis-type divisor changes the discrepancy by its vanishing order, and lc places of complements will be used in Lemma~\ref{lem:sequence:Q-complement} to restrict the valuations computing the mixed invariant.
 
A \emph{log pair} $(X,\Delta)$ consists of a normal quasi-projective
variety $X$ and an effective $\mathbb{R}$-divisor $\Delta$ on $X$
such that $K_X + \Delta$ is $\mathbb{R}$-Cartier.
If $\Delta$ is not effective, we say that $(X,\Delta)$ is a sublog pair.
 
\begin{sing}
Let $(X,\Delta)$ be a sublog pair.
Let $E$ be a prime divisor on some normal variety $Y$ with a projective
birational morphism $\pi \colon Y \to X$, and write
$K_Y = \pi^*(K_X + \Delta) + \sum_E a(E,X,\Delta)\,E$.
The coefficient $a(E,X,\Delta)$ is the \emph{discrepancy} of $E$
with respect to $(X,\Delta)$, and
$A_{X,\Delta}(E) = 1 + a(E,X,\Delta)$
is the \emph{log discrepancy}.
The sublog pair $(X,\Delta)$ is called
\begin{itemize}
  \item \emph{subklt} if $A_{X,\Delta}(E) > 0$ for every $E$ over $X$;
  \item \emph{sublc} if $A_{X,\Delta}(E) \geq 0$
        for every $E$ over $X$.
\end{itemize}
If $(X,\Delta)$ is a log pair, we say that $(X,\Delta)$ is
\begin{itemize}
  \item \emph{Kawamata log terminal} (\emph{klt}) if $(X,\Delta)$ is subklt;
  \item \emph{log canonical} (\emph{lc}) if $(X,\Delta)$ is sublc.
\end{itemize}
We refer to \cite{KM} for the standard theory of log pairs.

For any lc pair $(X,\Delta)$ and an effective $\mathbb{R}$-divisor $D$, we set the {\it log canonical threshold}
\[
\mathrm{lct}(X,\Delta;D):=\inf\{t\in\mathbb{R}_{>0}|(X,\Delta +tD)\text{ is not lc}\}.
\]
It is well known that $\mathrm{lct}(X,\Delta;D)=\min_E\frac{A_{X,\Delta}(E)}{\mathrm{ord}_E(D)}$, where $E$ runs over all prime divisors over $X$ such that $\mathrm{ord}_E(D)>0$ (see \cite[Section 1.5]{BHJ}).

Let $(X,\Delta)$ be a sublog pair.
We say that $(X,\Delta)$ is {\it log smooth} if $X$ is smooth and $\mathrm{Supp}(\Delta)$ is a simple normal crossing divisor such that intersections of some of irreducible components are again irreducible.

Furthermore, we say that a reduced equidimensional scheme $Y$ of finite type over $\mathbbm{k}$ is {\it demi-normal} if $Y$ satisfies the $S_2$-condition and $Y$ has at worst nodal singularities in codimension one.
Let $\Delta_Y$ be a $\mathbb{R}$-divisor whose support does not contain any generic point of nodal singularities such that $K_Y+\Delta_Y$ is $\mathbb{R}$-Cartier.
Let $\nu\colon X\to Y$ be the normalization morphism and put $D_X$ as the reduced Weil divisor defined by the ideal sheaf $\mathcal{H}om_{\mathcal{O}_Y}(\nu_*\mathcal{O}_X,\mathcal{O}_Y)\subset \mathcal{O}_X$.
We say that $(Y,\Delta_Y)$ is {\it semi-log canonical} (\emph{slc}) if $(X,\nu_*^{-1}\Delta_Y+D_X)$ is lc. For more details, see \cite[Section 5]{kollar-mmp}.
\end{sing}

\begin{defn}\label{defn:log-fano}
Let $(X,\Delta)$ be a klt pair and let $f\colon (X,\Delta)\to S$ be a proper morphism of normal quasi-projective varieties. 
We say that $(X,\Delta)$ is a \emph{log Fano pair over $S$} if $-(K_X+\Delta)$ is $f$-ample.
If $\Delta$ is a $\mathbb{Q}$-divisor, we say that this is a {\it log Fano $\mathbb{Q}$-pair} over $S$.
If $S=\mathrm{Spec}\,\mathbbm{k}$, then we say that $(X,\Delta)$ is a log Fano ($\mathbb{Q}$-)pair.
\end{defn}

\begin{defn}
Let $(X,\Delta)$ be a log Fano $\mathbb{Q}$-pair over $S$.
We say that $\Gamma\in |-K_X-\Delta/S|_{\mathbb{Q}}$ is a {\it $\mathbb{Q}$-complement} if $(X,\Delta+\Gamma)$ is a lc pair.
If there exists $N\in\mathbb{Z}_{>0}$ such that $N(K_X+\Delta+\Gamma)\sim_S0$ and $N(\Delta+\Gamma)\ge N\lfloor \Delta\rfloor +\lfloor (N+1)\{\Delta\}\rfloor$, where $\{\Delta\}:=\Delta-\lfloor \Delta\rfloor$, then we say that $\Gamma$ is an $N$-complement.

If $(X,\Delta)$ is log Fano pair over $S$, then we say that an effective $\mathbb{R}$-divisor $\Gamma$ is an $\mathbb{R}$-complement if $(X,\Delta+\Gamma)$ is lc and $K_X+\Delta+\Gamma\sim_{\mathbb{R},S}0$. 
\end{defn}
 
\subsection{Valuations and the $S$-invariant}\label{ssec:val}
We use valuations both on the anticanonical section ring and on a fixed finite dimensional linear system. The distinction matters as the ordinary $S$-invariant is an asymptotic average, whereas the contribution of a linear system is already defined by the average vanishing of a compatible basis.

\begin{defn}
Let $X$ be a quasi-projective normal variety. 
In this paper, a valuation $v$ on $X$ over $\mathbbm{k}$ is a function $v\colon K(X)\setminus\{0\}\to \mathbb{R}$ with setting $v(0):=+\infty$ such that 
\begin{enumerate}[wide, labelwidth=!, labelindent=0pt]
    \item $v(fg)=v(f)+v(g)$ for any $f,g\in K(X)$,
    \item $v(f+g)\ge\min\{v(f),v(g)\}$, and
    \item $v(\mathbbm{k}^\times)=\{0\}$.
\end{enumerate}
Set $\mathcal{O}_{v}:=\{f\in K(X)|v(f)\ge0\}$ and $\mathfrak{m}_v$ as $\{f\in K(X)|v(f)>0\}$.
Note that $\mathcal{O}_{v}$ is a local ring with maximal ideal $\mathfrak{m}_v$. If $v$ is trivial, that is, $v(K(X)\setminus\{0\})=\{0\}$, then $\mathcal{O}_v=K(X)$ and $\mathfrak{m}_v=0$.

If there exists a point $\xi\in X$ such that a local inclusion $\mathcal{O}_{X,\xi}\subset \mathcal{O}_{v}$, meaning that $\mathfrak m_v\cap\mathcal O_{X,\xi}=\mathfrak m_{X,\xi}$, then we say that $\xi$ is a {\it center} of $v$ and denoted by $c_{X}(v)$.
Note that if $v$ has a center, then the center is unique by the separatedness of $X$.
Furthermore, if $X$ is proper, then every valuation has the center. We note that the center of the trivial valuation coincides with the generic point of $X$.
We write $\mathrm{Val}(X)$ as the set of valuations centered on $X$.
\end{defn}

Let $X$ be a quasi-projective normal variety. 
A \emph{prime divisor over $X$} is a prime divisor $E$ on some normal
variety $Y$ admitting a projective birational morphism $\pi\colon Y\to X$.
Every such $E$ defines the discrete valuation $v_E = \mathrm{ord}_E$
on the fractional field $K(X)$, which evaluates the vanishing order of a rational functions along $E$.
We write $c_X(E) = c_{X}(\mathrm{ord}_E)$ for the \emph{centre} of $E$ on $X$. 
Suppose that $(X,\Delta)$ is a projective klt pair.
Using \cite{JM,boucksom2015valuation}, it is well known that we can uniquely extend the log discrepancy $A_{X,\Delta}$ to any valuation.
See \cite[Theorem 3.2.1]{Blu18} for more details.

\begin{defn}
    Let $(X,\Delta)$ be a projective klt pair.
    Let $\Gamma$ be an $\mathbb{R}$-Cartier $\mathbb{R}$-divisor.
    Then, for any nontrivial valuation $v$, we can set $A_{X,\Delta+\Gamma}(v):=A_{X,\Delta}(v)-v(\Gamma)$.
We say that a nontrivial valuation $v$ is an {\it lc place} of $(X,\Delta+\Gamma)$ if $A_{X,\Delta+\Gamma}(v)=0$ and $(X,\Delta+\Gamma)$ is lc. If $(X,\Delta)$ is further log Fano and there exists an $\mathbb{R}$-complement $\Gamma$ such that $v$ is an lc place of $(X,\Delta+\Gamma)$, then we say that $v$ is an {\it lc place of $\mathbb{R}$-complement}. If we can further take $\Gamma$ as a $\mathbb{Q}$-complement or an $N$-complement, then we say that $v$ is an {\it lc place of $\mathbb{Q}$-complement} or that $v$ is an {\it lc place of $N$-complement}, respectively.
\end{defn}

\begin{defn}[Quasi-monomial valuation]
Suppose that $(X,\Delta)$ is a projective sublog pair.
We say that $\pi\colon (Y,E)\to (X,\Delta)$ is a {\it model} if $(Y,E)$ is a log smooth pair with $E$ reduced and $\pi$ is a projective birational morphism such that $\pi^{-1}(\mathrm{Sing}(X))$, $\mathrm{Ex}(\pi)$, and $\pi^{-1}\Delta$ are divisors whose supports are contained in $E$. 
Let $\eta$ be the generic point of a stratum of $E$ defined by $E_1\cap\ldots\cap E_r$, where $E_i$'s are irreducible components.
Then for any $\alpha:=(\alpha_1,\alpha_2,\ldots,\alpha_r)\in \mathbb{R}^r_{>0}$, we can attain a valuation $v_{\alpha}$, which is determined by the following property:
For any $f\in \mathcal{O}_{Y,\eta}$, $f=\sum_{\beta\in \mathbb{Z}^r_{\ge0}}c_{\beta}z_1^{\beta_1}\cdot\ldots\cdot z_r^{\beta_r}$ in the completion $\widehat{\mathcal{O}_{Y,\eta}}$ using Cohen's structure theorem \cite[(28.2)]{Mat}, where $(z_1,\ldots,z_r)$ is a regular system of parameters corresponding to $(E_1,\ldots,E_r)$ and $c_{\beta}\in \mathcal{O}_{Y,\eta}^\times$ or zero. 
Then, $v_{\alpha}(f)$ attains $\min_{c_\beta\ne0}(\alpha,\beta)$, where $(\cdot,\cdot)$ is the standard inner product.
We say that such $v_{\alpha}$ is a {\it quasi-monomial valuation} in the model $(Y,E)$ centered at $\eta$ and let $\mathrm{QM}_{\eta}(Y,E)\cong\mathbb{R}^{r}_{>0}$ denote the set of such quasi-monomial valuations.
Let $\mathrm{QM}(Y,E):=\bigcup_{\eta}\mathrm{QM}_{\eta}(Y,E)$ denote the set of quasi-monomial valuations in the model $(Y,E)$ and if a valuation $v$ belongs to $\mathrm{QM}(Y,E)$ for some model, then we say that $v$ is a {\it quasi-monomial valuation}.
It is easy to check that $\mathrm{QM}(Y,E)$ is a union of rational polyhedral cones.
For more details, see \cite{JM,boucksom2015valuation,Blu18}.
\end{defn}

Moreover, suppose that $(X,\Delta)$ is a log Fano pair and there exists a $\mathbb{R}$-complement $\Gamma$.
Then, we can consider $\mathcal{DMR}(X,\Delta+\Gamma)=\{v\in  \mathrm{Val}(X)|\, A_{X,\Delta}(v)=v(\Gamma)=1\}$.
For any model $(Y,E)\to(X,\Delta+\Gamma)$, the set $\mathcal{DMR}(X,\Delta+\Gamma)\cap\mathrm{QM}(Y,E)$ is compact. Indeed, on each closed monomial cone, the conditions $A_{X,\Delta+\Gamma}(v)=0$ and $A_{X,\Delta}(v)=1$ cut out a closed bounded polyhedron, since $(X,\Delta)$ is klt. There are only finitely many such cones, with their faces included.

Let $L$ be a $\mathbb{R}$-Cartier $\mathbb{R}$-divisor. We set $H^0(X,L):=\{s\in K(X)\setminus\{0\}|\mathrm{div}(s)+L\ge0\}\cup\{0\}$ on a quasi-projective normal variety $X$.
$H^0(X,L)$ can be regarded as sections defining effective $\mathbb{R}$-divisors linearly equivalent to $L$.
For any valuation $v$, take the center $c_X(v)$ and an open neighborhood $U$ of $c_X(v)$ such that $L|_U\sim_{\mathbb{R}}0$. Fix $L=\sum a_i D_i$, where $D_i$ is a Cartier divisor and $a_i\in \mathbb{R}$, and a rational function $\phi_i\in K(X)$ such that $D_i|_{U}=\mathrm{div}(\phi_i)|_U$.
Then, we set $v_L(s):=v(s)+\sum a_iv(\phi_i)$, which is the vanishing order of $s$ as a section of $H^0(X,L)$.
This does not depend on any choice of the expression of $U$, $L=\sum a_i D_i$, and $\phi_i$.
If there is no fear of confusion, we will simply write it as $v(s)$ for $s\in H^0(X,L)$.
 
\subsection{Filtrations}
We recall filtrations on vector spaces and graded section rings. Compatible bases will realize the contribution of a linear system as a basis-type divisor, while multiplicative filtrations describe the degenerations used later.

\begin{defn}
Let $V$ be a locally free sheaf over $R$ of finite rank, where $R$ is a DVR or a field over $\mathbbm{k}$.    
We say that $\mathscr{F}:=\{\mathscr{F}^{\lambda}V\}_{\lambda\in\mathbb{R}}$ is a {\it filtration} if each $\mathscr{F}^{\lambda}V$ is a $R$-submodule of $V$ that satisfies
\begin{enumerate}[wide, labelwidth=!, labelindent=0pt]
\item $\mathscr{F}^\lambda V\subset \mathscr{F}^{\lambda'}V$ for any $\lambda>\lambda'$,
\item $\bigcap_{\lambda'<\lambda} \mathscr{F}^{\lambda'}V=\mathscr{F}^\lambda V$, and
\item if we set $\mathrm{Gr}^\lambda_{\mathscr{F}}V:=\mathscr{F}^\lambda V/\bigcup_{\lambda'>\lambda}\mathscr{F}^{\lambda'}V$, then $\mathrm{Gr}^\lambda_{\mathscr{F}}V$ is also flat over $R$.
\end{enumerate}
If $R$ is a field, then we also suppose that there exists $\Lambda>0$ such that $\mathscr{F}^{\Lambda}V=0$ and $\mathscr{F}^{-\Lambda}V=V$.

Furthermore, take $r\in \mathbb{Z}_{>0}$ and consider $V_{\bullet}:=\{V_{m}\}_{m\in r\mathbb{Z}_{\ge0}}$ as a collection of locally free sheaves over $R$ of finite rank.
Suppose that $V_{\bullet}$ forms a graded $R$-algebra with $V_{0}\cong R$.
We say that $\mathscr{F}:=\{\mathscr{F}^{\lambda}V_{\bullet}\}_{\lambda\in\mathbb{R}}$ is a {\it filtration} if $\mathscr{F}^\lambda V_{m}$ forms a filtration as above and
\begin{enumerate}[wide, labelwidth=!, labelindent=0pt]
    \item $\mathscr{F}^{\lambda}V_0=0$ for $\lambda>0$ and $\mathscr{F}^{0}V_0=V_0$, and
    \item $\mathscr{F}^{\lambda}V_m\cdot \mathscr{F}^{\lambda'}V_{m'}\subset \mathscr{F}^{\lambda+\lambda'}V_{m+m'}$.
\end{enumerate}
We say that the above filtration is {\it linearly bounded} if there exists $C>0$ such that for any $m>0$, $\mathscr{F}^{mC}V_m=0$ and $\mathscr{F}^{-mC}V_m=V_m$.
We set $\mathrm{gr}_{\mathscr F}V_{\bullet}:=\oplus_{m\in r\mathbb{Z}_{\ge0},\lambda\in\mathbb{R}}\mathrm{Gr}^\lambda_{\mathscr{F}}V_m$ with the natural bigraded ring structure.
\end{defn}

Let $X$ be an irreducible and normal scheme flat and proper over $R$.
In the above situation, suppose that there exists an ample $\mathbb{Q}$-Cartier $\mathbb{Q}$-divisor $L$ such that $V_{m}\subset H^0(X,mL)$ and the canonical inclusion $\oplus_{m\in r\mathbb{Z}_{\ge0}}V_m\subset \oplus_{m\in r\mathbb{Z}_{\ge0}}H^0(X,mL)$ gives a subring structure.
Suppose also that $R$ is a field over $\mathbbm{k}$ and $v$ is a valuation centered on $X$.
Then, we can set $\mathscr{F}_v^\lambda V_m:=\{s\in V_m|v(s)\ge\lambda\}$.
Here, we note that $\mathscr{F}_v^\lambda V_m$ does not always give a linearly bounded filtration on $V_{\bullet}$.
Indeed, if we set $T_m(v;V_{\bullet}):=\frac{1}{m}\sup\{\lambda\in \mathbb{R}|\mathscr{F}_v^\lambda V_m\ne0\}$, then we see that $T_m(v;V_{\bullet})\le T_m(v;H^0(X,\bullet L))=:T_{L,m}(v)$ and $T(v;V_{\bullet}):=\sup_{m\ge1} T_m(v;V_{\bullet})\le T_{L}(v):=\sup_{m\ge1} T_{L,m}(v)=\lim_{m\to\infty}T_{L,m}(v)$ by the same argument as \cite[Section 2.4]{BlJ}.
If $v$ is a divisorial valuation, or there exists an effective $\mathbb{Q}$-divisor $\Delta$ such that $(X,\Delta)$ is klt and $A_{X,\Delta}(v)<+\infty$, then it is not hard to check that $T_{L}(v)<+\infty$ and this gives a filtration structure on $V_{\bullet}$ by \cite[Lemma 3.1]{BlJ} and \cite[Theorem 2.5]{LLX20}.

When $L=-K_X-\Delta$, we write $T_{X,\Delta,m}(v):=T_{L,m}(v)$ and $T_{X,\Delta}(v):=T_{L}(v)$.

\begin{defn}
Let $V$ be a nonzero finite dimensional vector space over $R$, where $R$ is a field over $\mathbbm{k}$ and let $\mathscr{F}$ be a filtration on $V$.  
Then, we set $S(\mathscr{F};V):=\frac{1}{\dim V}\sum_{\lambda\in\mathbb{R}} \lambda \cdot \dim\mathrm{Gr}^\lambda_{\mathscr{F}} V$.

  If there exists a projective normal variety $X$ over $R$ with a $\mathbb{Q}$-Cartier $\mathbb{Q}$-divisor $L$ and a valuation $v$ such that $V\subset H^0(X,L)$ and $\mathscr{F}=\mathscr{F}_v$ the induced filtration by $v$, then we write it as $S(v;V)=S(\mathscr{F}_v;V)$.

On the other hand, we may take a basis $\{s_1,\ldots, s_{\dim V}\}$ of $V$ such that for any $\mathrm{Gr}^\lambda_{\mathscr{F}}V$, we can take a subset of $\{s_1,\ldots, s_{\dim V}\}$ whose image forms a basis of $\mathrm{Gr}^\lambda_{\mathscr{F}}V$.
We say that such a basis is {\it compatible} with $\mathscr{F}$.
As the calculation of \cite{FO}, we see that if a basis $\{s_1,\ldots, s_{\dim V}\}$ is compatible with $\mathscr{F}=\mathscr{F}_v$ for some valuation $v$, then $S(v;V)=\frac{1}{\dim V}\sum_{i=1}^{\dim V} v(s_i)$.

For any basis $\{s_1,\ldots, s_{\dim V}\}$ of $V$, we say that $\frac{1}{\dim V}\sum_{i=1}^{\dim V}\mathrm{div}(s_i)$ is a {\it basis-type divisor} of $V$.
\end{defn}

Let $(X,\Delta)$ be a log Fano $\mathbb{Q}$-pair and consider the filtration $\mathscr{F}_v$ for any $V:=H^0(X,\mathcal{O}_X(-m(K_X+\Delta)))$, where $v$ is a valuation with $A_{X,\Delta}(v)<+\infty$.
Then, we set $S_{X,\Delta,m}(v):=\frac{1}{m}S(v;V)$.
By \cite[Lemma 2.9]{BlJ}, we see that $\lim_{m\to\infty} S_{X,\Delta,m}(v)$ exists and we write it as $S_{X,\Delta}(v)$.
In \cite[Corollary 3.9]{BlJ}, we know that if $v=\mathrm{ord}_E$ for some prime divisor over $X$, then $$S_{X,\Delta}(E):=S_{X,\Delta}(\mathrm{ord}_E)=\frac{1}{\mathrm{vol}(-K_X-\Delta)}
  \int_0^\infty \mathrm{vol}\!\left(\pi^* (-K_X-\Delta) - x\,E\right)dx,$$
  where the integral is taken on a projective birational morphism $\pi\colon Y \to X$ from a normal variety
on which $E$ appears, and $\mathrm{vol}$ denotes the volume of an $\mathbb{R}$-divisor class. We call this the \emph{expected vanishing order} (or \emph{$S$-invariant}) for $E$.

\begin{defn}[\cite{FO,BlJ}]
Let $(X,\Delta)$ be a log Fano $\mathbb{Q}$-pair.
We set $$\alpha_{m}(X,\Delta):=\inf_{E}\frac{A_{X,\Delta}(E)}{T_{X,\Delta,m}(E)}=\inf_{v}\frac{A_{X,\Delta}(v)}{T_{X,\Delta,m}(v)}=\inf_{D}\mathrm{lct}(X,\Delta;D),$$
where $D$ runs over all effective $\mathbb{Q}$-divisors such that $mD\in|-m(K_X+\Delta)|$, $E$ runs over all prime divisors over $X$, and $v$ runs over all valuations. Here, if $A_{X,\Delta}(v)=+\infty$ or $T_{X,\Delta,m}(v)=0$, then we set $\frac{A_{X,\Delta}(v)}{T_{X,\Delta,m}(v)}=+\infty$.
Furthermore, we set $\alpha(X,\Delta):=\inf_{m}\alpha_m(X,\Delta)$, where $m$ runs over all positive integers.

We say that $D_m$ is an {\it $m$-basis type divisor} of $(X,\Delta)$ if $mD_m$ is a basis type divisor of $H^0(X,\mathcal{O}_X(-m(K_X+\Delta)))$ for any $m\in\mathbb{Z}_{>0}$.
Then, we set
\[
\delta_{m}(X,\Delta):=\inf_{D_m}\mathrm{lct}(X,\Delta;D_m)=\inf_{E}\frac{A_{X,\Delta}(E)}{S_{X,\Delta,m}(E)}=\inf_{v}\frac{A_{X,\Delta}(v)}{S_{X,\Delta,m}(v)},
\]
where $D_m$ runs over all $m$-basis type divisors, $E$ runs over all prime divisors over $X$, and $v$ runs over all valuations.
Here, if $A_{X,\Delta}(v)=+\infty$ or $S_{X,\Delta,m}(v)=0$, then we set $\frac{A_{X,\Delta}(v)}{S_{X,\Delta,m}(v)}=+\infty$.

Furthermore, we set the {\it stability threshold} ({\it $\delta$-invariant}) as 
\[
\delta(X,\Delta):=\inf_{E}\frac{A_{X,\Delta}(E)}{S_{X,\Delta}(E)},
\]
where $E$ runs over all prime divisors over $X$.
\end{defn}
 
\begin{thm}[{\cite[Theorems A and C]{BlJ}}]
Let $r\in \mathbb{Z}_{>0}$ such that $r(K_X+\Delta)$ is Cartier.
Then, we have
\begin{align*}
    \alpha(X,\Delta)&=\lim_{m\to\infty}\alpha_{m}(X,\Delta)=\inf_{v}\frac{A_{X,\Delta}(v)}{T_{X,\Delta}(v)}=\inf_{E}\frac{A_{X,\Delta}(E)}{T_{X,\Delta}(\mathrm{ord}_E)}\\
    \delta(X,\Delta)&=\lim_{m\to\infty}\delta_{mr}(X,\Delta)=\inf_{v}\frac{A_{X,\Delta}(v)}{S_{X,\Delta}(v)},
\end{align*}
where $v$ runs over all valuations and $E$ runs over all prime divisors over $X$.
Here, if $A_{X,\Delta}(v)=+\infty$ or $S_{X,\Delta,m}(v)=0$, then we set $\frac{A_{X,\Delta}(v)}{S_{X,\Delta,m}(v)}=+\infty$.
Furthermore, $0<\frac{n+1}{n}\alpha(X,\Delta)\le\delta(X,\Delta)\le (n+1)\alpha(X,\Delta)$, where $n=\dim X$.
\end{thm}

On the other hand, for any log Fano $\mathbb{Q}$-pair $(X,\Delta)$, take an effective $\mathbb{R}$-divisor $\Gamma\sim_{\mathbb{R}}-w(K_X+\Delta)$ for some $w\in (0,1)$ such that $(X,\Delta+\Gamma)$ is klt. 
Then, we set $S_{X,\Delta+\Gamma}(v):=(1-w)S_{X,\Delta}(v)$ and $T_{X,\Delta+\Gamma}(v):=(1-w)T_{X,\Delta}(v)$ for any valuation $v$ and $\delta(X,\Delta+\Gamma):=\inf_{v}\frac{A_{X,\Delta+\Gamma}(v)}{S_{X,\Delta+\Gamma}(v)}$ and $\alpha(X,\Delta+\Gamma):=\inf_{v}\frac{A_{X,\Delta+\Gamma}(v)}{T_{X,\Delta+\Gamma}(v)}$.
This coincides with the $\delta$-invariant for log Fano pairs introduced by \cite{LZ} in this case.

\subsection{Test configurations}
We recall the numerical invariants of ordinary test configurations, following \cite{BHJ}. Their interpretation in terms of valuations fixes the normalization used in Lemma~\ref{lem:DF-interpretation}. A linear system also acquires a filtration along a test configuration, which is the additional datum needed in that lemma.

\begin{defn}
 Let $(X,\Delta)$ be a projective klt pair of dimension $n$ with an ample $\mathbb{Q}$-Cartier $\mathbb{Q}$-divisor $L$.  
 We say that $(\mathcal{X},\mathcal{L})$ is a {\it test configuration} for $(X,L)$ if
\begin{enumerate}[wide, labelwidth=!, labelindent=0pt]
\item there exists a $\mathbb{G}_{m}$-equivariant proper flat morphism $\pi\colon \mathcal{X}\to \mathbb{A}^1$ from a scheme, where $\mathbb{G}_m$ acts on $\mathbb{A}^1$ by the canonical multiplication,
\item $\mathcal{L}$ is a $\pi$-ample $\mathbb{Q}$-line bundle on $\mathcal{X}$ such that for some $r\in \mathbb{Z}_{>0}$, $r\mathcal{L}$ is a line bundle admitting a $\mathbb{G}_{m}$-linearization, and
\item $(\mathcal{X},\mathcal{L})_1\cong(X,L)$.
\end{enumerate}
\end{defn}

Fix $r\in \mathbb{Z}_{>0}$ such that $r\mathcal{L}$ is Cartier.
We can compactify $(\mathcal{X},\mathcal{L})$ to $(\overline{\mathcal{X}},\overline{\mathcal{L}})$ over $\mathbb{P}^1$ gluing $(\mathcal{X},\mathcal{L})\to \mathbb{A}^1$ and $(X\times(\mathbb{P}^1\setminus\{0\}),L\times(\mathbb{P}^1\setminus\{0\}))\to\mathbb{P}^1\setminus\{0\}$.
Let $\xi$ be the $\mathbb{G}_m$-action on $(\mathcal{X}_0,\mathcal{L}_0)$.
Then, let $\mathcal R_{m}:=H^0(\mathcal{X},\mathcal{O}_{\mathcal{X}}(m\mathcal{L}))$ for any $m\in r\mathbb{Z}_{>0}$.
Consider the $\mathbb{G}_m$-action on $\mathcal R_{m,0}$ and take the weight decomposition $\mathcal R_{m,0}=\oplus_{\lambda\in \mathbb Z}\mathcal R_{m,0,\lambda}$.
Here, the weight convention is the same as \cite{BHJ}, that is, if $s\in \mathcal R_{m,0,\lambda}$, then $t\cdot s=t^{\lambda}s$, where $t\in \mathbb{G}_m$. 
Let $w_m:=\sum_{\lambda\in \mathbb{Z}}\lambda\dim \mathcal R_{m,0,\lambda}$ and we call this as the weight function.
As \cite[Theorem 3.1]{BHJ}, we know that $w_m$ is a polynomial function of degree at most $n+1$ for any sufficiently large $m$.
Take $D$ as a prime divisor on $X$ and set $\mathcal{D}$ (resp.~$\overline{\mathcal{D}}$) as the Zariski closure of $D\times\mathbb{G}_m$ in $\mathcal{X}$ (resp.~$\overline{\mathcal{X}}$) and $\mathcal R'_{m}:=H^0(\mathcal{D},\mathcal{O}_{\mathcal{D}}(m\mathcal{L}|_{\mathcal{D}}))$ for any $m\in r\mathbb{Z}_{>0}$.
We say that $\mathcal{D}$ is the {\it induced test configuration} for $D$ by $\mathcal{X}$.
Let $w'_m$ be the weight function for $\mathcal R'_{m,0}$ defined in the same way.
By \cite[Proposition 3.12]{BHJ}, we see that $w_m=\frac{\overline{\mathcal{L}}^{n+1}}{(n+1)!}m^{n+1}+O(m^n)$ and $w'_m=\frac{\overline{\mathcal{D}}\cdot\overline{\mathcal{L}}^{n}}{n!}m^{n}+O(m^{n-1})$.
Furthermore, if $\mathcal{X}$ is normal, then we see that $w_m=\frac{\overline{\mathcal{L}}^{n+1}}{(n+1)!}m^{n+1}-\frac{K_{\overline{\mathcal X}/\mathbb P^1}\cdot \overline{\mathcal{L}}^n}{2n!}m^n+O(m^{n-1})$ by the proof of \cite[Proposition 3.12]{BHJ}.
Let $N_m:=h^0(X,\mathcal{O}_X(mL))$ and $N'_m:=h^0(D,\mathcal{O}_D(mL|_D))$.
We set the Chow invariant as $$\mathrm{Chow}(\mathcal{D},\mathcal{L}):=\lim_{m\to\infty}\frac{w'_m}{mN'_m}=\frac{\overline{\mathcal{D}}\cdot\overline{\mathcal{L}}^{n}}{n(D\cdot L^{n-1})}.$$
Let $\Delta:=\sum a_i D_i$ be the irreducible decomposition and set $\mathcal{D}_i$ as the test configuration for $D_i$ induced by $\mathcal{X}$.
Then, if $\mathcal{X}$ is normal, then we set the log Donaldson-Futaki invariant as 
\[
\mathrm{DF}_{\Delta}(\mathcal{X},\mathcal{L}):=\frac{1}{L^n}\left((K_{\overline{\mathcal{X}}/\mathbb P^1}+\sum a_i \overline{\mathcal{D}_i})\cdot \overline{\mathcal{L}}^n-\frac{n(K_{X}+\Delta)\cdot L^{n-1}}{(n+1)L^n}\overline{\mathcal{L}}^{n+1}\right).
\]
Note that $\frac{w_m}{mN_m}:=F_0+m^{-1}F_1+\ldots$ as \cite[Corollary 3.2]{BHJ} and if $\Delta=0$, then $\mathrm{DF}_{\Delta}(\mathcal{X},\mathcal{L})$ coincides with $-2F_1$.
We set $\Delta_{\mathcal{X}}:=\sum a_i {\mathcal{D}_i}$.
We also define $\overline{\lambda}$ the barycenter such that $\overline{\lambda}=F_0$.
On the other hand, let $\mathcal{Y}$ be the graph of the birational map $\overline{\mathcal{X}}\dashrightarrow X\times\mathbb{P}^1$ and let $\sigma\colon \mathcal{Y}\to \overline{\mathcal{X}}$ and $p\colon \mathcal{Y}\to X$ be the canonical morphisms.
We set 
\begin{align*}
    \|\mathcal{X},\Delta_{\mathcal{X}},\mathcal{L}\|_{\mathrm{m}}&:=\frac{1}{L^n}\left(p^*L\cdot \sigma^*\overline{\mathcal{L}}^n-\frac{n}{n+1}\overline{\mathcal{L}}^{n+1}\right)\\
    \|\mathcal{X},\Delta_{\mathcal{X}},\mathcal{L}\|_{2}&:=\sqrt{\lim_{m\to\infty}\frac{1}{N_m}\sum_{\lambda\in\mathbb{Z}}|m^{-1}\lambda-\overline{\lambda}|^2\dim \mathcal R_{m,0,\lambda}}.
\end{align*}
This coincides with the minimum norm and the $L^2$-norm, which are introduced by \cite{dervan2016uniform,BHJ} (see \cite[Remark 6.10]{BHJ}).
If $\mathcal{X}$ is normal, note by \cite[Theorem 6.8]{BHJ} that the following are equivalent:
\begin{enumerate}[wide, labelwidth=!, labelindent=0pt]
    \item $(\mathcal{X},\Delta_{\mathcal X})\cong (X\times\mathbb{A}^1,\Delta\times\mathbb{A}^1)$ with the $\mathbb{G}_{m}$-actions, where the latter one admits the trivial action on the first component,
    \item $\|\mathcal{X},\Delta_{\mathcal{X}},\mathcal{L}\|_{\mathrm{m}}=0$, and 
    \item $\|\mathcal{X},\Delta_{\mathcal{X}},\mathcal{L}\|_{2}=0$.
\end{enumerate}
Furthermore, using $H^0(\mathcal{X},\mathcal{L})$, we can define the corresponding filtration on $H^0(X,L)$ in the same way as \cite[Section 1.2]{BHJ}. Let $V\subset H^0(X,L)$ be a subspace and set a $\mathbb{G}_m$-invariant $\mathbbm{k}[t]$-submodule $\mathcal{V}:=V\otimes\mathcal{O}_{\mathbb{G}_m}\cap H^0(\mathcal{X},\mathcal{L})\subset H^0(\mathcal{X},\mathcal{L})$ such that $H^0(\mathcal{X},\mathcal{L})/\mathcal{V}$ is flat over $\mathbb{A}^1$.
We can set a filtration $\mathscr{F}=\mathscr{F}_{(\mathcal{X},\mathcal{L})}$ on $V$ such that $\mathcal{V}=\oplus_{\lambda\in\mathbb{Z}}t^{-\lambda}\mathscr{F}^\lambda V$ as the weighted decomposition as a $\mathbb{G}_m$-equivariant $\mathbbm{k}$-vector space.
We call $\mathscr{F}_{(\mathcal{X},\mathcal{L})}$ as the filtration induced by $(\mathcal{X},\mathcal{L})$.
In the same way, we can define the filtration $\mathscr{F}_{(\mathcal{X},\mathcal{L})}$ on $R:=\oplus_{m\ge0}R_m=\oplus_{m\ge0}H^0(X,\mathcal{O}_X(mL))$.

We consider the case where $(\mathcal{X},\Delta_{\mathcal{X}},\mathcal{L})$ satisfies that $\mathcal{L}=-K_{\mathcal{X}/\mathbb{A}^1}-\Delta_{\mathcal{X}}$ and the central fiber $\mathcal{X}_0$ is irreducible and reduced. In this case, $(X,\Delta)$ is a log Fano $\mathbb{Q}$-pair.
We note that $\mathrm{ord}_{\mathcal{X}_0}$ is obtained as the Gauss extension of a valuation $v$ on $X$ which is either divisorial or trivial, that is, $\mathrm{ord}_{\mathcal{X}_0}$ is the unique $\mathbb{G}_m$-invariant valuation such that $\mathrm{ord}_{\mathcal{X}_0}(t)=1$ for the canonical coordinate $t$ of $\mathbb{A}^1$ and $\mathrm{ord}_{\mathcal{X}_0}|_{K(X)}=v$ (see \cite[Lemma 4.5]{BHJ}).
Furthermore, we can easily deduce that $\|\mathcal{X},\Delta_{\mathcal{X}},\mathcal{L}\|_{\mathrm{m}}=F_0-\lambda_{\min}$, where we set $\lambda_{\min}:=\inf_{m\in\mathbb Z_{>0}}{\frac{\lambda_{\min,m}}{m}}$ and $\lambda_{\min,m}:=\min\{\lambda|\mathcal R_{m,0,\lambda}\ne0\}$, by \cite[Theorem 5.16 and Remark 7.12]{BHJ} (see \cite[Section 2.3]{BHLLX}).
In this case, Fujita \cite[Theorem 6.13]{Fjt} showed that
\[
\mathrm{DF}_{\Delta}(\mathcal{X},\mathcal{L})=\frac{-(-(K_{\overline{\mathcal{X}}/\mathbb P^1}+\sum a_i \overline{\mathcal{D}_i}))^{n+1}}{(n+1)\mathrm{vol}(-K_X-\Delta)}=A_{X,\Delta}(v)-S_{X,\Delta}(v).
\]
Furthermore, Fujita also showed that $\|\mathcal{X},\Delta_{\mathcal{X}},\mathcal{L}\|_{\mathrm{m}}=S_{X,\Delta}(v)$ and for any sufficiently divisible $m\in\mathbb{Z}_{>0}$, $\mathscr{F}_{(\mathcal{X},\mathcal{L})}^jR_m=\mathscr{F}_v^{j+mA_{X,\Delta}(v)}R_m$ (for example, see the proof of \cite[Claim 5.4]{Fjt}).

\begin{defn}
    We consider the case where $(\mathcal{X},\Delta_{\mathcal{X}},\mathcal{L})$ satisfies that $\mathcal{L}=-K_{\mathcal{X}/\mathbb{A}^1}-\Delta_{\mathcal{X}}$. In this case, $(X,\Delta)$ is a log Fano $\mathbb{Q}$-pair.
    Let $\Gamma\sim_{\mathbb{R}}-w(K_X+\Delta)$ be an effective $\mathbb{R}$-divisor such that $(X,\Delta+\Gamma)$ is a klt pair for some $w\in [0,1)$.
    We say that $(\mathcal{X},\Delta_{\mathcal{X}}+\Gamma_{\mathcal{X}})$ is a {\it special test configuration} for $(X,\Delta+\Gamma)$ if $(\mathcal{X},\Delta_{\mathcal{X}}+\Gamma_{\mathcal{X}}+\mathcal{X}_0)$ is plt, where $\Gamma_{\mathcal{X}}:=\overline{\mathbb{G}_m\times\Gamma}$.
If the valuation induced by such $\mathcal{X}$ is nontrivial, write it as $v=c\mathrm{ord}_E$ for some $c>0$ and prime divisor $E$ over $X$; in this case, we say that $v$ or $E$ is {\it special} with respect to $(X,\Delta+\Gamma)$.

    In this case, we set 
    \[
    \mathrm{DF}(\mathcal{X},\Delta_{\mathcal{X}}+\Gamma_{\mathcal{X}}):=-\frac{(-K_{\overline{\mathcal{X}}/\mathbb{P}^1}-\overline{\Delta_{\mathcal{X}}}-\overline{\Gamma_{\mathcal{X}}})^{n+1}}{(n+1)\mathrm{vol}(-(K_X+\Delta+\Gamma))}.
    \]
\end{defn}
In the above case, suppose that $\Gamma=0$ and then we see that $\mathrm{DF}(\mathcal{X},\Delta_{\mathcal{X}})=\mathrm{DF}_{\Delta}(\mathcal{X},\mathcal{L})$.
We write $\|\mathcal{X},\Delta_{\mathcal{X}}\|_{\mathrm{m}}:=\|\mathcal{X},\Delta_{\mathcal{X}},\mathcal{L}\|_{\mathrm{m}}$ and $\|\mathcal{X},\Delta_{\mathcal{X}}\|_{2}:=\|\mathcal{X},\Delta_{\mathcal{X}},\mathcal{L}\|_{2}$ for special test configurations.

Furthermore, see \cite[Theorem 4.27]{Xu} equivalent characterizations of special divisorial valuations.
In addition, if $v=c\,\mathrm{ord}_E$, where $E$ is a special valuation of a log Fano $\mathbb{Q}$-pair and $c\in \mathbb{Z}_{>0}$, using $\mathscr{F}_v$, we can take a special test configuration $(\mathcal{X},\Delta_{\mathcal{X}})$ whose valuation induced coincides with $v$ by \cite[Lemma 4.18]{Xu}.
We say that $(\mathcal{X},\Delta_{\mathcal{X}})$ is the {\it special test configuration induced by} $v$.

Due to the result of Li-Xu \cite{LX} and Liu-Zhou \cite{LZ}, we can define the K-stability for the log Fano pairs in the following way in this paper.

\begin{defn}
 Let $(X,\Delta)$ be a log Fano $\mathbb{Q}$-pair and let $\Gamma\sim_{\mathbb{R}}-w(K_X+\Delta)$ be an effective $\mathbb{R}$-divisor such that $(X,\Delta+\Gamma)$ is a klt pair for some $w\in [0,1)$.  
 We say that the log Fano pair $(X,\Delta+\Gamma)$ is {\it K-semistable} if $\mathrm{DF}(\mathcal{X},\Delta_{\mathcal{X}}+\Gamma_{\mathcal{X}})\ge0$ for special test configuration $(\mathcal{X},\Delta_{\mathcal{X}}+\Gamma_{\mathcal{X}})$ for $(X,\Delta+\Gamma)$.
If $\Gamma=0$, we say that the log Fano $\mathbb{Q}$-pair $(X,\Delta)$ is {\it uniformly K-stable} if there exists $\epsilon>0$ such that $\mathrm{DF}(\mathcal{X},\Delta_{\mathcal{X}})\ge\epsilon\|\mathcal{X},\Delta_{\mathcal{X}}\|_{\mathrm{m}}$.
Furthermore, we say that the log Fano $\mathbb{Q}$-pair $(X,\Delta)$ is {\it K-polystable} if $(X,\Delta)$ is K-semistable and $\mathrm{DF}(\mathcal{X},\Delta_{\mathcal{X}})=0$ if and only if $(\mathcal{X}_0,\Delta_{\mathcal{X}_0})\cong (X,\Delta)$ without preserving $\mathbb{G}_m$-actions.
\end{defn}
The above definition coincides with the original definition for log Fano $\mathbb{Q}$-pairs as \cite{BHJ}.
Theorem~\ref{thm:delta-kss} allows us to pass from the numerical invariant of a degeneration to the ordinary stability threshold. In Section~\ref{sec:core}, we apply it after choosing a basis-type boundary compatible with a valuation.

\begin{thm}[{\cite[Theorem B]{BlJ}, \cite{FO, Fjt,Li2017Equivariant,LZ}}]\label{thm:delta-kss}
Let $(X,\Delta)$ be a log Fano $\mathbb{Q}$-pair and let $\Gamma\sim_{\mathbb{R}}-w(K_X+\Delta)$ be an effective $\mathbb{R}$-divisor such that $(X,\Delta+\Gamma)$ is a klt pair for some $w\in [0,1)$.  
Then, a log Fano pair $(X,\Delta+\Gamma)$ is K-semistable
if and only if $\delta(X,\Delta+\Gamma) \geq 1$.
Furthermore, if $\Gamma=0$, then $(X,\Delta)$ is uniformly K-stable
if and only if $\delta(X,\Delta) > 1$, which is also equivalent to the strict K-stability.
\end{thm}
 Note that if $(X,\Delta)$ is a log Fano pair, then $\mathrm{Aut}(X,\Delta)$ is a linear algebraic group. 
We also note the following.

\begin{thm}[\cite{ABHLX}]
    If $(X,\Delta)$ is K-polystable, then $\mathrm{Aut}(X,\Delta)$ is reductive.
\end{thm}

\begin{proof}
    When $\Delta$ is not a $\mathbb{Q}$-divisor, this follows from \cite[Theorem 7.9]{LZ} and \cite[Proposition 12.14]{alper}.
\end{proof}

 Let $(X,\Delta)$ be a log Fano $\mathbb{Q}$-pair.
Let $\mathbb{T}\to \mathrm{Aut}(X,\Delta)$ be a homomorphism of algebraic groups from an algebraic torus.
Let $N(\mathbb{T}):=\mathrm{Hom}(\mathbb{G}_m,\mathbb{T})$ and $\xi\in N(\mathbb{T})$ induces a $\mathbb{G}_m$-action on $(X,\Delta)$.
Using $\xi$, we can construct a special test configuration $(\mathcal{X},\Delta_{\mathcal{X}})$ such that the induced action on the central fiber coincides with $\xi$.
We write $\mathrm{DF}(X,\Delta;\xi):=\mathrm{DF}(\mathcal{X},\Delta_{\mathcal{X}})$,
$\|X,\Delta;\xi\|_{\mathrm{m}}:=\|\mathcal{X},\Delta_{\mathcal{X}}\|_{\mathrm{m}}$, and $\|X,\Delta;\xi\|_{2}:=\|\mathcal{X},\Delta_{\mathcal{X}}\|_{2}$.


\subsection{Geometric Invariant Theory}
We recall the GIT conventions of \cite{GIT}. One-parameter subgroups give the numerical tests used in quotient presentations, and invariant sections will be used in the proof of Theorem~\ref{thm:birational-ampleness}.

\begin{defn}
 Let $X$ be a projective scheme admitting an action of a reductive algebraic group $G$.
 Suppose that there exists an ample line bundle $L$ with $G$-linearlization.
 Let $X^{\mathrm{ss}}(L)\subset X$ be the union of $X_s:=\{x\in X|s(x)\ne0\}$, where $s\in H^0(X,mL)$ is a $G$-invariant section for some $m>0$.
 We say that a geometric point of $X^{\mathrm{ss}}(L)$ is GIT-{\it semistable}.
 On the other hand, if a geometric point $\bar{x}\in X^{\mathrm{ss}}(L)$ has a $G$-orbit closed in $X^{\mathrm{ss}}(L)$, then we say that $\bar{x}$ is GIT-{\it polystable}.
 If further $\bar{x}$ has a finite stabilizer, we say that $\bar{x}$ is GIT-{\it stable}.
By \cite[Theorem 1.10]{GIT}, we can take the categorical quotient $X^{\mathrm{ss}}(L)\mathbin{/\!\!/} G$ gluing $X_s\mathbin{/\!\!/} G$ for above $X_s$.
If $X_s=\mathrm{Spec}\,A$, then $X_s\mathbin{/\!\!/} G\cong\mathrm{Spec}\, A^G$, where $A^G$ is the invariant ring (see \cite[Theorem 1.1]{GIT}).
\end{defn}

For any closed point $x\in X$ and {\it one-parameter subgroup}, that is, a homomorphism $\lambda\colon\mathbb{G}_m\to G$, we take the morphism $\overline{\lambda}_x\colon \mathbb{A}^1\to X$ such that for any $t\in \mathbb{A}^1\setminus\{0\}$, $\overline{\lambda}_x(t)=\lambda(t)\cdot x$.
$\overline{\lambda}_x$ exists by the properness of $X$ and let $y:=\overline{\lambda}_x(0)$.
$y$ is preserved by the $\mathbb{G}_m$-action induced by $\lambda$ and we define the {\it Hilbert-Mumford weight} $\mu^L(\lambda,x)$ of $\lambda$ and $x$ as the $\mathbb{G}_m$-weight of $L\otimes_{\mathcal{O}_X}\kappa(y)$.

\begin{thm}[{\cite[Theorem 2.1]{GIT}}]
    Let $x\in X$ be a closed point.
    Then,
    \begin{enumerate}[wide, labelwidth=!, labelindent=0pt]
        \item $x\in X$ is semistable if and only if $\mu^L(\lambda,x)\ge0$ for any one-parameter subgroup,
        \item $x\in X$ is stable if and only if $\mu^L(\lambda,x)>0$ for any nontrivial one-parameter subgroup,
        \item $x\in X$ is polystable if and only if $x\in X$ is semistable and $\mu^L(\lambda,x)=0$ if and only if $\overline{\lambda}_x(0)$ is contained in the orbit of $x$.
    \end{enumerate}
\end{thm}

Replacing $L$ by a positive tensor power with the induced $G$-linearization does not change the semistable, stable, or polystable loci. We omit $L$ when the linearized polarization is fixed in this sense. Picard rank one alone does not remove the dependence on the $G$-linearization, which may be changed by a character of $G$.

\subsection{Good moduli spaces}\label{ssec:gms}
We recall Alper's notion of a good moduli space \cite{alper}. Theorem~\ref{thm:AHLH} separates the construction into two extension properties, $\mathsf S$-completeness and $\Theta$-reductivity. Properness requires the additional existence of semistable limits; this is where the $\Theta$-stratification constructed in Section~\ref{sec:stratification} enters.

\begin{defn}[{\cite{alper}}]\label{defn:gms}
Let $\mathcal{X}$ be an Artin stack of finite type over $\mathbbm{k}$.
A morphism $\phi\colon\mathcal{X}\to X$ to an algebraic space $X$
is a \emph{good moduli space} if:
\begin{enumerate}[wide, labelwidth=!, labelindent=0pt]
  \item $\phi$ is cohomologically affine
    (i.e. the pushforward $\phi_*$ preserves the exactness of short exact sequences of quasi-coherent sheaves);
  \item the natural map
    $\mathcal{O}_X \to \phi_*\mathcal{O}_{\mathcal{X}}$
    is an isomorphism.
\end{enumerate}
\end{defn}
 
Good moduli spaces generalise GIT quotients: when
$\mathcal{X} = [Z/G]$ with $G$ reductive and $Z$ is affine,
the good moduli space is the GIT quotient $Z\mathbin{/\!\!/} G$ by
\cite{alper}.
 
\begin{defn}[{\cite{AHLH}}]\label{defn:S-complete-Theta-red}
Let $\mathcal{X}$ be an Artin stack of finite type over $\mathbbm{k}$ with affine diagonal.
\begin{enumerate}[wide, labelwidth=!, labelindent=0pt]
  \item $\mathcal{X}$ is \emph{$\mathsf S$-complete} if for every discrete valuation ring
    $(R,\mathfrak{m})$ essentially of finite type over $\mathbbm{k}$
    and every diagram
    \[
      \xymatrix{
        \overline{\mathrm{ST}}^\circ(R)\ar[r]\ar[d]
          & \mathcal{X} \\
        \overline{\mathrm{ST}}(R)\ar^{f}@{-->}[ur]
      }
    \]
    there exists a unique morphism $f$ that makes the above diagram commutative.
  \item $\mathcal{X}$ is \emph{$\Theta$-reductive} if for every discrete valuation ring
    $(R,\mathfrak{m})$ essentially of finite type over $\mathbbm{k}$
    and every diagram
    \[
      \xymatrix{
        \Theta_R^\circ\ar[r]\ar[d]
          & \mathcal{X} \\
        \Theta_R\ar^{f}@{-->}[ur]
      }
    \]
    there exists a unique morphism $f$ that makes the above diagram commutative.
\end{enumerate}
\end{defn}
 
We note that if $\mathcal{X}$ is $\mathsf S$-complete or $\Theta$-reductive, then for the above commutative diagrams for any DVR over $\mathbbm{k}$, we can take a unique $f$ that makes the diagram commutative, respectively (see \cite[Propositions 3.18 and 3.42]{AHLH}).
 
\begin{thm}[{\cite[Theorem A]{AHLH}}]
\label{thm:AHLH}
Let $\mathcal{X}$ be an Artin stack of finite type over $\mathbbm{k}$
with affine diagonal.
Then, $\mathcal{X}$ is $\mathsf S$-complete and $\Theta$-reductive if and only if $\mathcal{X}$ admits a separated good moduli space
$\mathcal{X}\to X$.
Furthermore, $\mathcal{X}$ satisfies the existence part of the valuative criterion if and only if $X$ is proper.
\end{thm}
 
We verify $\mathsf S$-completeness and $\Theta$-reductivity for our moduli stack
in Section~\ref{sec:SC-TR},
following the approach of Alper--Blum--Halpern-Leistner--Xu \cite{ABHLX}.
To show the properness, we need the following concept, $\Theta$-stratification, introduced by Halpern-Leistner \cite{HL22}.

\begin{defn}
    Let $\mathcal{X}$ be an Artin stack locally of finite type over $\mathbbm{k}$ with affine diagonal. 
    Let $\underline{\mathrm{Map}}(\Theta,\mathcal{X})$ denote the presheaf such that for any scheme $T$, we attain $\underline{\mathrm{Map}}(\Theta,\mathcal{X})(T)={\mathrm{Map}}(\Theta\times T,\mathcal{X})$.
    Let $\mathrm{ev}_1$ and $\mathrm{ev}_0$ denote the evaluation morphisms at the image of $1$ and $0$ in $\Theta$.

    \begin{enumerate}[wide, labelwidth=!, labelindent=0pt]
        \item A {\it $\Theta$-stratum} in $\mathcal{X}$ is a union of connected components $\mathfrak{S}\subset \underline{\mathrm{Map}}(\Theta,\mathcal{X})$ such that $\mathrm{ev}_1\colon \mathfrak{S}\to \mathcal{X}$ is a closed immersion.
        \item Let $\Gamma$ be a totally order set with $\mathbf 0$ a maximal element.
        We say that a family of open substacks $\{\mathcal{X}_{\ge\gamma}\}_{\gamma\in \Gamma}$ of $\mathcal{X}$  is a {\it $\Theta$-stratification} if for any $\gamma\in \Gamma$, there exists a $\Theta$-stratum $\mathfrak{S}_\gamma$ of $\mathcal{X}_{\ge\gamma}$ such that $\mathrm{ev}_1(\mathfrak{S}_\gamma)\cong\mathcal{X}_{\ge\gamma}\setminus\bigcup_{\gamma'>\gamma}\mathcal{X}_{\ge\gamma'}$ and for any $x\in |\mathcal{X}|$, there exists a maximal element $\gamma_x\in \Gamma$ such that $x\in|\mathcal{X}_{\ge\gamma}|$.
        \item We that a $\Theta$-stratification as above is {\it well-ordered} if for any $x\in |\mathcal{X}|$, the subset $\{\gamma\in \Gamma|\mathrm{ev}_1(\mathfrak{S}_\gamma)\cap\overline{\{x\}}\ne\emptyset\}$ has a maximal element.
    \end{enumerate}
\end{defn}

\begin{thm}[{\cite[Theorem 6.5]{AHLH}}]
    Let $\mathcal{X}$ be an Artin stack locally of finite type over $\mathbbm{k}$ with affine diagonal.
    Suppose that $\mathcal{X}$ admits a well-ordered $\Theta$-stratification and a totally order set $\Gamma$ with a maximal element $\mathbf0$.
    Let $\eta\colon\mathrm{Spec}\,R\to \mathcal{X}$ be a morphism from a spectrum of a DVR over $\mathbbm{k}$. If $K$ is the fractional field of $R$ and $\mathrm{Spec}\,K$ is mapped to $\mathcal{X}_{\ge\mathbf0}$, then there exists an extension $R\subset R'$ of DVRs with the inclusion of the fractional field $K\subset K'$ being finite such that $\eta_{K'}$ can be extended to $f\colon \mathrm{Spec}\,R'\to \mathcal{X}_{\ge0}$.
\end{thm}

Theorem~\ref{thm:criterion-theta-stratification} gives the criterion we use to construct a well ordered $\Theta$-stratification. The numerical function must select an optimal degeneration, uniquely up to rescaling, and this degeneration must extend over a DVR.

\begin{defn}
Let $\mathcal{X}$ be an Artin stack locally of finite type over $\mathbbm{k}$ with affine diagonal.   
Set $\Gamma'$ as a totally ordered set with $\mathbf 0$.
We say that $\mu\colon \underline{\mathrm{Map}}(\Theta,\mathcal{X})\to \Gamma'$ is a {\it numerical function} if $\mu$ is a locally constant function that takes the value $\mathbf0$ on the connected components of the trivial map.
We assume also that $\mu(f^{(k)})=\mu(f)$ for any $k\in\mathbb{Z}_{>0}$ and $f\in \underline{\mathrm{Map}}(\Theta,\mathcal{X})(S)$ for some scheme $S$, where $f^{(k)}$ is the composition of $f$ and the morphism induced by $\mathbb{A}^1\ni z\mapsto z^k\in \mathbb{A}^1$.
If $f$ is constant, we will set $\mu(f)=\mathbf{0}$.

We say that $x\in |\mathcal{X}|$ is {\it unstable} if $\mu(f)<\mathbf{0}$ for some $f\in \underline{\mathrm{Map}}(\Theta,\mathcal{X})(\kappa(x))$ such that $\mathrm{ev}_1(f)=x$.
We say that $f\in \underline{\mathrm{Map}}(\Theta,\mathcal{X})(\kappa(x))$ such that $\mathrm{ev}_1(f)=x$ with $\mu(f)<\mathbf{0}$ is a {\it Harder-Narasimhan filtration} if $\mu(f)\le\mu(f')$ among $f'\in \underline{\mathrm{Map}}(\Theta,\mathcal{X})(\kappa(x))$ such that $\mathrm{ev}_1(f')=x$ with $\mu(f')<\mathbf{0}$ and if $\mu(f)=\mu(f')$, then there exist $k,k'\in\mathbb{Z}_{>0}$ such that $f^{(k)}=f'^{(k')}$.
We say that $\mu$ satisfies
the \emph{destabilization property} if, for any unstable $x\in|\mathcal X|$, there exists a Harder--Narasimhan filtration $f$ of $x$.

In this case, we define the stability function
\[
M^\mu(x)=\begin{cases} \mu(f),&\text{if $x$ is unstable and $f$ is a Harder--Narasimhan filtration of $x$,}\\ \mathbf 0,&\text{if $x$ is not unstable.}
\end{cases}
\]
\end{defn}

Suppose that $\mu$ satisfies the stability theory and the conditions as \cite[Theorem 8.40 and Lemma 8.42]{Xu}, then $\mathcal{X}$ admits a well-ordered $\Theta$-stratification.
We will use this fact in the proof of the properness of our moduli space.

\begin{thm}\label{thm:criterion-theta-stratification}
 Let $\mathcal{X}$ be an Artin stack locally of finite type over $\mathbbm{k}$ with affine diagonal.
 Let $\mu$ be the numerical function as above satisfying the destabilization property and set $\Gamma:=\{M^\mu(x)|x\in |\mathcal{X}|\}\subset \Gamma'$.
 Suppose further the following hold.
\begin{enumerate}[wide, labelwidth=!, labelindent=0pt]
    \item For any $\gamma\in \Gamma$, $\mathcal{X}_{\ge\gamma}:=\{x\in |\mathcal{X}||M^\mu(x)\ge\gamma\}$ forms an open substack with the form $[Z/G]$, where $Z$ is a quasi-projective scheme admitting a group action of a linear algebraic group $G$,
    \item If $f\in \underline{\mathrm{Map}}(\Theta,\mathcal{X})(\kappa(x))$ satisfies
    $\operatorname{ev}_1(f)=x$ and $
    \mu(f)=M^\mu(x)$,
    then
    $M^\mu(x)=M^\mu(x_0)$, where
    $x_0:=\operatorname{ev}_0(f)$,
    \item Let $R$ be a DVR essentially of finite type over $\mathbbm{k}$ with fractional field $K$ and residue field
    $\kappa$. For any $x_R\in\mathcal X(R)$ and
$f_K\in\operatorname{Map}(\Theta,\mathcal X)(K)$
    with
    $\operatorname{ev}_1(f_K)=x_K$ and 
    $\mu(f_K)\le M^\mu(x_\kappa)$,
    we can take an extension
$f_R\in\operatorname{Map}(\Theta,\mathcal X)(R)$
    of $f_K$.
\end{enumerate}
Then, $\mathcal{X}$ has a $\Theta$-stratification $\{\mathcal{X}_{\ge\gamma}\}_{\gamma\in \Gamma}$.
Furthermore, if $\{\gamma'\ge\gamma|\gamma'\in\Gamma\}$ is a finite subset for any $\gamma\in \Gamma$, then the $\Theta$-stratification is well-ordered.
\end{thm}

\begin{proof}
To show that $\{\mathcal{X}_{\ge\gamma}\}_{\gamma\in \Gamma}$ is a $\Theta$-stratification and it is well-ordered, we may replace $\mathcal{X}$ with $\mathcal{X}_{\ge\gamma}$ for any $\gamma\in \Gamma$.
If the third item is the condition for any DVR $R$ over $\mathbbm{k}$ as the third condition of \cite[Theorem 8.40]{Xu}, then the theorem is nothing but \cite[Theorem 8.40 and Lemma 8.42]{Xu}.  
 We explain only how to reduce the assertion to \cite[Theorem 8.40 and Lemma 8.42]{Xu}.
In the proof of \cite[Theorem 8.40]{Xu}, we need the third condition only in the proof of \cite[Claim 8.41]{Xu}, that is, $\mathrm{ev}_1\colon \mathfrak{S}_{\gamma'}\to \mathcal{X}_{\ge\gamma}$ is proper for the constructed connected components $\mathfrak{S}_{\gamma'}\in\underline{\mathrm{Map}}(\Theta,\mathcal{X}_{\ge\gamma})$ for any $\gamma'\in\Gamma$ with $\gamma'\ge\gamma$.
In the proof, we used the valuative criterion for properness of the representable morphism of Artin stacks of finite type over $\mathbbm{k}$, but due to \cite[Lemma A.11]{AHLH}, we can use our third condition instead of the third condition of \cite[Theorem 8.40]{Xu}.
We complete the proof.
\end{proof}

\subsection{K-flat divisors and locally stable families}\label{ssec:weil}
The boundary divisors and the sheaves containing our linear systems must vary in families, including over nonreduced bases. We recall K-flatness and universal hulls to specify the required compatibility with base change. Theorem~\ref{thm:K-flat-moduli} provides the parameter space for the divisors; Theorem~\ref{thm:q-cartier-picard} will provide the corresponding parameter space for divisorial classes.

\begin{defn}
    Let $f\colon X\to S$ be a projective flat morphism of schemes such that each fiber is of dimension $n$ and demi-normal.
    Let $D\subset X$ be a closed subscheme.
We say that $D$ is a {\it relative Mumford divisor} if there exists an open subset $U\subset X$ such that for any $s\in S$, $\mathrm{codim}_{X_s}(X_s\setminus U)\ge2$, $D|_U$ is a relative Cartier divisor, and $D=\overline{D|_U}$.
We say that a relative Mumford divisor $D$ is {\it K-flat} if for any $s\in S$ and finite morphism $\pi\colon X\times_S\mathrm{Spec}\,\mathcal{O}_{S,s}\to \mathbb{P}^n_{\mathcal{O}_{S,s}}$, $\mathbf{DSupp}(\pi_*\mathcal{O}_D)$ is a relative Cartier divisor over $\mathcal{O}_{S,s}$ (cf.~\cite[Definition 7.1]{kollar-moduli}).
Here, for any coherent sheaf $\mathscr{F}$ on $\mathbb{P}^n_{\mathcal{O}_{S,s}}$ such that there exists an open subset $V\subset \mathbb{P}^n_{\mathcal{O}_{S,s}}$ such that $\mathrm{codim}_{\mathbb{P}^n_s}(\mathbb{P}^n\setminus V_s)\ge2$, $\mathscr{F}|_V$ is a Cohen-Macaulay sheaf flat over $\mathcal{O}_{S,s}$, and $\mathrm{Supp}(F_s)$ is equidimensional of dimension $n-1$, we set $\mathbf{DSupp}(\mathscr{F})$ as the Zariski closure of the closed subscheme of $V$ defined by the $0$-th Fitting ideal of $\mathscr{F}|_V$. See \cite[Section 7.3, in particular 7.28]{kollar-moduli} for more details of the $0$-th Fitting ideal.
\end{defn}

We can set $\Delta:=\sum_{i=1}^l a_i D_i$ as a {\it relative Mumford $\mathbb{K}$-divisor} if $D_i$ is a relative Mumford divisor and $a_i\in \mathbb{K}$ for any $i=1,\ldots,l$, where $\mathbb{K}=\mathbb{Z},\mathbb{Q}$ or $\mathbb{R}$.
If $a_i\ge0$, we say that $\Delta$ is effective.
We say that $\Delta$ is K-flat if each $D_i$ is K-flat. If the base $S$ is reduced, then every relative Mumford divisor is K-flat (\cite[(7.4.2)]{kollar-moduli}). 

\begin{defn}
Let $f\colon X\to S$ be a projective flat morphism of schemes such that each fiber is of dimension $n$ and demi-normal.
Take $U$ as above and a coherent sheaf $\mathscr{F}$ on $X$ such that $\mathscr{F}|_U$ is locally free.
Suppose that there exists a homomorphism of coherent sheaves $j\colon \mathscr{F}\to\mathscr{G}$ such that $\mathscr{G}$ is flat over $S$ and for any $s\in S$, $j_s$ is isomorphic to the homomorphism $\mathscr{F}_s\to(\mathscr{F}_s)^{[**]}$, where $(\mathscr{F}_s)^{[**]}$ denotes the hull of the fiber (the reflexive hull when the fiber is normal).
Then, we say that $\mathscr{G}$ is the {\it universal hull} of $\mathscr{F}$ and denoted by $\mathscr{F}^{[**]}$ because $j$ is unique up to isomorphism if the universal hull exists (\cite[Lemma 10.6]{kollar-moduli}).
See \cite[Section~9, in particular Definition~9.16 and Theorem~9.17]{kollar-moduli} for more details.
\end{defn}

We note that for any relative Mumford $\mathbb{Z}$-divisor $\Delta$, there exists an open subscheme $U\subset X$ such that for any $s\in S$, $\mathrm{codim}_{X_s}(X_s\setminus U)\ge2$, $\Delta|_U$ is a relative Cartier divisor, and $\Delta=\overline{\Delta|_U}$.
If $\Delta$ is entirely relative Cartier, then $\mathcal{O}_X(\Delta)$ coincides with its universal hull.
Here, we can take a relative ample line bundle $\mathcal{L}$ on $X$ such that $\mathcal{O}_U(\Delta|_U)\subset \mathcal{L}|_U$ and if $\iota\colon U\hookrightarrow X$, then we can take $\mathcal{O}_X(\Delta):=\iota_*\mathcal{O}_U(\Delta|_U)\subset \mathcal{L}$ as a coherent sheaf.
In general, it is not the universal hull but if $\mathcal{O}_X(\Delta)$ has the universal hull, then it coincides with $\mathcal{O}_X(\Delta)$ itself.

\begin{defn}
Let $f\colon X\to S$ be a projective flat morphism of schemes such that each fiber is of dimension $n$ and demi-normal with an effective relative Mumford $\mathbb{Q}$-divisor $\Delta$. 
We say that $f$ is {\it locally stable} if the universal hull $\mathcal{O}_X(mK_{X/S}+m\Delta)$ of $\omega_{X/S}^{\otimes m}\otimes \mathcal{O}_X(m\Delta)$ exists for any $m\in\mathbb{Z}$ such that $m\Delta$ is a $\mathbb{Z}$-divisor, $\mathcal{O}_X(mK_{X/S}+m\Delta)$ is $\mathbb{Q}$-Cartier, and for any geometric point $\bar{s}\in S$, $(X_{\bar{s}},\Delta_{\bar{s}})$ is slc.
If $\mathcal{O}_X(-mK_{X/S}-m\Delta)$ is further ample for any $m>0$ and $(X_{\bar{s}},\Delta_{\bar{s}})$ is klt, then we say that $f$ is a locally stable family of log Fano $\mathbb{Q}$-pairs.

Let $f$ be a locally stable family of log Fano $\mathbb{Q}$-pairs and $\mathcal{D}_1,\ldots,\mathcal{D}_r\subset X$ be relative Mumford divisors such that $\mathcal{D}_i\sim_{\mathbb{Q},f}-r_i(K_{X/S}+\Delta)$ for some $r_i\in \mathbb{Q}_{>0}$.
Take $w_i\in\mathbb{R}_{>0}$ such that $\sum_{i=1}^rr_iw_i<1$ and assume that $(X_{\bar{s}},\Delta_{\bar{s}}+\sum w_i\mathcal{D}_{i,\bar{s}})$ is slc for any geometric point $\bar s\in S$.
Then, we say that $f\colon (X,\Delta+\sum w_i\mathcal{D}_{i})\to S$ is locally stable.
If $(X_{\bar{s}},\Delta_{\bar{s}}+\sum w_i\mathcal{D}_{i,\bar{s}})$ is further klt for any geometric point $\bar s\in S$, then we say that $f\colon (X,\Delta+\sum w_i\mathcal{D}_{i})\to S$ is a locally stable family of log Fano pairs.
\end{defn}

\begin{thm}\label{thm:K-flat-moduli}
    Let $f\colon X\to S$ be a flat family with only deminormal fibers such that  $f$ has relative dimension $n$ and there is a closed immersion $X\subset \mathbb{P}^N_S$ for some $N\in\mathbb{Z}_{>0}$.
    Let $A$ be a $f$-ample line bundle on $X$.    Then, there exists a fine moduli scheme $\mathbf{KDiv}_{X/S}^d$ parameterizing all K-flat relative Mumford divisors in $X$ over $S$ with degree $d$.
    More precisely, for any $S$-scheme $T$, an $S$-morphism $T\to\mathbf{KDiv}_{X/S}^d$ corresponds bijectively to a K-flat relative Mumford divisor $\mathcal{D}\subset X_T$ such that $\mathcal{D}_{\bar t}\cdot A_{\bar t}^{n-1}=d$ for any geometric point $\bar t\in T$.
    Moreover, $\mathbf{KDiv}_{X/S}^d$ is a quasi-projective scheme.
\end{thm}

\begin{proof}
    This follows from the proof of \cite[Theorem 7.3]{kollar-moduli}.
Indeed, this proof shows that $\mathbf{KDiv}_{X/S}^d$ is a subscheme of some projective space, which is constructed in \cite[Theorem 4.76]{kollar-moduli}.
\end{proof}
 
\subsection{$\mathbb{Q}$-Cartier divisorial sheaves}
\label{subsec:q-cartier-divisorial-sheaves}

We recall the terminology of \cite[Section~3]{Hat26}.
Throughout this subsection, let
\[
f\colon (\mathcal X,\Delta)\longrightarrow S
\]
be a projective locally stable family over a Noetherian
scheme $S$ over $\mathbbm{k}$, and assume that its geometric fibers are
connected and klt.
A coherent sheaf $\mathscr L$ on $\mathcal X$ is called a
\emph{divisorial sheaf flat over $S$} if it is $S$-flat and
each geometric fiber $\mathscr L_{\bar s}$ is an $S_2$ sheaf
of rank one, locally free in codimension one.
In our setting, the fibers $\mathcal X_{\bar s}$ are normal,
so $\mathscr L_{\bar s}$ is a rank-one reflexive sheaf and hence $\mathscr{L}$ coincides with its universal hull $\mathscr{L}^{[**]}$.
Here $\mathscr L^{[m]}$ denotes the universal hull of the $m$-th tensor power; for negative $m$, we use tensor powers of the dual. Requiring these hulls to exist includes their flatness and the prescribed compatibility with the fibers.

\begin{defn}\label{def:q-cartier-divisorial-sheaf}
We say that a divisorial sheaf $\mathscr L$ flat over $S$ is
\emph{$\mathbb Q$-Cartier} if $\mathscr L^{[m]}$ exists
for every $m\in\mathbb Z$ and $\mathscr L^{[q]}$ is invertible
for some integer $q>0$.
\end{defn}

For two such sheaves, write $\mathscr L\sim_S\mathscr M$ if
\[
\mathscr L\simeq\mathscr M\otimes f^*\mathcal N
\]
for some line bundle $\mathcal N$ on $S$.
For an $S$-scheme $T$, put the set
\[
\mathfrak W^{\mathbb Q}\mathfrak{Pic}_{\mathcal X/S}(T)
:=
\left\{
\begin{array}{c}
\mathbb Q\text{-Cartier divisorial sheaves on }\mathcal X_T\\
\text{flat over }T
\end{array}
\right\}\big/\sim_T.
\]
Its etale sheafification is denoted by $\mathbf W^{\mathbb Q}\mathbf{Pic}_{\mathcal X/S}$.

Fix an $f$-very ample line bundle $\mathcal H$ and a
polynomial $P$.
We say that $\mathscr{L}$ has a {\it Hilbert polynomial $P$ with respect to $\mathcal{H}$} if 
$\chi\bigl(
\mathcal X_{\bar t},
\mathscr L_{\bar t}\otimes\mathcal H_{\bar t}^{\otimes m}
\bigr)=P(m)$.
Set \[
\mathfrak W^{\mathbb Q}\mathfrak{Pic}_{\mathcal X/S}^P(T)
:=
\left\{
\begin{array}{c}
\mathbb Q\text{-Cartier divisorial sheaves on }\mathcal X_T\\
\text{flat over }T\text{ with Hilbert polynomial $P$}
\end{array}
\right\}\big/\sim_T
\]
and $\mathbf W^{\mathbb Q}\mathbf{Pic}_{\mathcal X/S}^{P}$ as the \'etale sheafification.
\begin{thm}[{\cite[Theorem~3.5]{Hat26}}]
\label{thm:q-cartier-picard}
$\mathbf W^{\mathbb Q}\mathbf{Pic}_{\mathcal X/S}$
is represented by a separated $S$-scheme.
The usual relative Picard scheme admits a canonical open
immersion
\[
\mathbf{Pic}_{\mathcal X/S}
\hookrightarrow
\mathbf W^{\mathbb Q}\mathbf{Pic}_{\mathcal X/S}.
\]
Moreover, fixing a polynomial $P$, we have an open and closed immersion
\[
\mathbf W^{\mathbb Q}\mathbf{Pic}_{\mathcal X/S}^{P}
\hookrightarrow
\mathbf W^{\mathbb Q}\mathbf{Pic}_{\mathcal X/S}
\]
and $\mathbf W^{\mathbb Q}\mathbf{Pic}_{\mathcal X/S}^{P}$ is quasi-projective over $S$.
\end{thm}
Here, $\mathbf{Pic}_{\mathcal X/S}$ is the Picard scheme, which one can define as the open subscheme of $\mathbf{W}^\mathbb{Q}\mathbf{Pic}_{\mathcal X/S}$, which parameterizes line bundles.
Let $\mathbf{Pic}^0_{\mathcal X/S}$ denote the open subset, which is the connected component containing the identity section.
See \cite[Section 9]{FGA} for more details.
A section
\[
\lambda\in
\mathbf W^{\mathbb Q}\mathbf{Pic}_{\mathcal X/S}(S)
\]
is a relative divisorial class; it does not include a choice
of a globally defined sheaf on $\mathcal X$.
After base change with a suitable \'etale cover $T\to S$, it is represented by an
actual $\mathbb Q$-Cartier divisorial sheaf $\mathscr L_T$.
We distinguish the class $\lambda$ from such a representative
throughout the paper.
 
Let $\lambda$ be a $S$-valued point of $\mathbf{W}^{\mathbb{Q}}\mathbf{Pic}_{X/S}$.
Then we want to define the direct image sheaf $f_*\lambda$.
However, $\lambda$ specifies a divisorial class represented only \'etale locally, and changing the representative by a line bundle from the base changes its direct image by the same twist. Thus $f_*\lambda$ is not, in general, a globally defined vector bundle. To bypass this difficulty, we observe the following.

\begin{lem}\label{lem--divisorial--pushforward}
Let $f\colon (\mathcal{X},\Delta)\to S$ be a projective locally stable family over a scheme with all geometric fibers klt and let $\lambda$ be a $S$-valued point of $\mathbf{W}^{\mathbb{Q}}\mathbf{Pic}_{X/S}$.  
Suppose that there exists an \'etale surjection $\pi\colon S'\to S$ such that $\pi^*\lambda$ is represented by a $\mathbb{Q}$-Cartier divisorial sheaf $\mathscr{L}$ flat over $S'$ such $H^1(\mathcal{X}_{s'},\mathscr{L}_{s'})=0$ for any $s'\in S'$.
Let $p_1,p_2\colon S'\times_SS'\to S'$ be the first and second projections.

Then $\mathbb{P}(f_{S'*}\mathscr{L})$ with $-K_{\mathbb{P}(f_{S'*}\mathscr{L})/S}$ defines an effective descent datum of a polarized scheme with respect to $p_1,p_2$ (see \cite[Definition 4.2.6]{Ols} for the definition of effective descent data).
\end{lem}

\begin{proof}
  Note that $\mathbb{P}(f_{S'*}\mathscr{L})\times_{S',p_1}(S'\times_SS')$ and $\mathbb{P}(f_{S'*}\mathscr{L})\times_{S',p_2}(S'\times_SS')$ are canonically isomorphic by the fact that there is a canonical relative linear equivalence of $p_1^*\pi^*\lambda$ and $p_2^*\pi^*\lambda$. 
  It is easy to check that this defines the desired effective descent datum as a polarized family.
  The details are quite similar to the proof of \cite[Lemma 2.15]{HH}, and we omit them.
\end{proof}

\begin{defn}
    Notations as Lemma \ref{lem--divisorial--pushforward}.
    We set $\mathbb{P}_S(f_*\lambda)$ as the projective scheme that is defined by the effective descent datum in Lemma \ref{lem--divisorial--pushforward}.
    If $\lambda$ and $\lambda'\in \mathbf{W}^{\mathbb{Q}}\mathbf{Pic}_{X/S}(S)$ satisfy that $\lambda\sim_{S}\lambda'$, then there exists the induced isomorphism $\mathbb{P}_{S}(f_*\lambda)\cong \mathbb{P}_{S}(f_*\lambda')$.

\end{defn}
 
\subsection{K-moduli of log Fano pairs}
\label{subsec:k-moduli-log-fano}
We recall the K-moduli theory of log Fano pairs with a fixed boundary coefficient. 

Let $S$ be a scheme over $\mathbbm k$. We say that $\pi\colon(\mathcal X,\Delta)\longrightarrow S$ is a \emph{family of log Fano pairs} if the following conditions hold:
\begin{enumerate}[wide, labelwidth=!, labelindent=0pt]
    \item $\pi\colon\mathcal X\to S$ is a flat projective
    morphism.

    \item $\Delta=c\mathcal D$ for some
    $c\in\mathbb Q\cap(0,1)$, where $\mathcal D$ is an
    effective K-flat family of divisors on $\mathcal X$
    over $S$ in the sense of
    \cite[Definition~7.1]{kollar-moduli}.

    \item $K_{\mathcal X/S}+\Delta$ is relatively
    $\mathbb Q$-Cartier and
    $-(K_{\mathcal X/S}+\Delta)$ is $\pi$-ample.

    \item $(\mathcal X_{\bar s},\Delta_{\bar s})$ is
    klt for every geometric point $\bar s\in S$.
\end{enumerate}
Here the relative canonical and boundary divisors are
understood in the sense of locally stable families, with
the required compatibility with base change.

We say that $\pi$ is a \emph{family of K-semistable
log Fano pairs} if
\[
\delta(\mathcal X_{\bar s},\Delta_{\bar s})\geq 1
\]
for every geometric point $\bar s\in S$.

\begin{defn}\label{def:k-moduli-log-fano}
Fix
\[
c\in\mathbb Q\cap(0,1),\qquad
n\in\mathbb Z_{>0},\qquad
v\in\mathbb Q_{>0}.
\]
We define the moduli stack
$\mathcal M^{\mathrm{Kss}}_{c,n,v}$ of K-semistable
log Fano pairs as the following category fibered in groupoids.

For any scheme $S$, the objects of
$\mathcal M^{\mathrm{Kss}}_{c,n,v}(S)$ are
\[
\left\{
\pi\colon(\mathcal X,\Delta)\to S
\ \middle|\
\begin{aligned}
(i)\,&\text{$\pi$ is a family of K-semistable
log Fano pairs,}\\
(ii)\,&\Delta=c\mathcal D
\text{ with $\mathcal D$ a
relative Mumford K-flat divisor over $S$,}\\
(iii)\,&\dim\mathcal X_{\bar s}=n,\\
(iv)\,&\bigl(-(K_{\mathcal X_{\bar s}}
+\Delta_{\bar s})\bigr)^n=v
\quad\text{for every geometric point $\bar s\in S$}
\end{aligned}
\right\}.
\]
Morphisms in
$\mathcal M^{\mathrm{Kss}}_{c,n,v}(S)$ are
isomorphisms of families of log pairs over $S$.
\end{defn}

We recall the following fundamental result, which follows
from the construction of K-moduli spaces of log Fano pairs
in \cite{ABHLX,BLX,BHLLX,XZ1,LXZ}.

\begin{thm}[K-moduli of log Fano pairs]
\label{thm:k-moduli-log-fano}
$\mathcal M^{\mathrm{Kss}}_{c,n,v}$ is an
Artin stack of finite type over $\mathbbm{k}$ with affine diagonal.
Furthermore, it admits a good moduli space
\[
\phi\colon
\mathcal M^{\mathrm{Kss}}_{c,n,v}
\longrightarrow
M^{\mathrm{Kps}}_{c,n,v}
\]
such that $M^{\mathrm{Kps}}_{c,n,v}$ is projective
over $\mathbbm{k}$.
\end{thm}
We note that the closed points of
$\mathcal M^{\mathrm{Kss}}_{c,n,v}$
correspond to K-polystable log Fano pairs.

We briefly recall the construction of the CM line bundle.
Let $\pi\colon(\mathcal X,\Delta)\to S$ be a family of
log Fano $\mathbb{Q}$-pairs of relative dimension $n$ and
anticanonical volume $v$.
Choose a sufficiently divisible integer $m>0$ such that
\[
\mathscr A
:=
\mathcal O_{\mathcal X}
\bigl(-m(K_{\mathcal X/S}+\Delta)\bigr)
\]
is a relatively ample line bundle.
For $k\gg 0$, the Knudsen--Mumford expansion \cite{KnMu} gives
\[
\det\pi_*\mathscr A^{\otimes k}
\simeq
\bigotimes_{i=0}^{n+1}
\lambda_i^{\otimes\binom{k}{i}},
\]
where each $\lambda_i$ is a line bundle on $S$.
We define
\[
\lambda_{\mathrm{CM},\pi,\Delta}
:=
-\frac{1}{m^{n+1}}
\lambda_{n+1}
\in\operatorname{Pic}(S)_{\mathbb Q}.
\]
This construction is compatible with base change and
defines the CM line bundle
$\lambda_{\mathrm{CM}}$ on
$\mathcal M^{\mathrm{Kss}}_{c,n,v}$.

We call $M^{\mathrm{Kps}}_{c,n,v}$ the
\emph{K-moduli space of log Fano $\mathbb{Q}$-pairs} with fixed
numerical invariants $(c,n,v)$, and
$\Lambda_{\mathrm{CM}}$ its CM line bundle.
 
\subsection{$G$-equivariant K-stability}\label{ssec:G-equiv}
 Let $K$ be a field over $\mathbbm{k}$ not necessarily algebraically closed.

\begin{defn}\label{defn:G-delta}
Let $G$ act on a log Fano $\mathbb{Q}$-pair $(X,\Delta)$.
The \emph{$G$-equivariant $\delta$-invariant} is
\[
  \delta^G(X,\Delta)
  \;=\;
  \inf_{E}
  \frac{A_{X,\Delta}(E)}{S_{X,\Delta}(E)},
\]
where $E$ runs over all geometrically irreducible $G$-invariant prime divisors over $X$. See \cite{Zhuang} for more details.
\end{defn}
 
\begin{thm}[{\cite{Zhuang}}]\label{thm:G-equiv-kss}
Let $G$ be a linear algebraic group acting on a log Fano pair
$(X,\Delta)$ over $K$.
Then $\min\{\delta(X_{\overline{K}},\Delta_{\overline{K}}),1\}=\min\{\delta^G(X,\Delta),1\}$, where $\overline{K}$ is the algebraic closure of $K$.
If $G$ is further reductive, then $(X_{\overline{K}},\Delta_{\overline{K}})$ is K-polystable if and only if $\delta^G(X,\Delta)\ge1$ and for any $G$-equivariant special test configuration $(\mathcal{X},\Delta_{\mathcal{X}})$ for $(X,\Delta)$ such that $\mathrm{DF}(\mathcal{X},\Delta_{\mathcal{X}})=0$,  $(\mathcal{X}_0,\Delta_{\mathcal{X}_0})\cong (X,\Delta)$.
\end{thm}
 
 
\subsection{Filtrations and log canonical slopes}
\label{subsec:xz-filtrations}

We return to working over an algebraically closed field $\mathbbm k$ of characteristic zero.
Let $(X,\Delta)$ be an $n$-dimensional log Fano pair with
$\mathbb Q$-boundary. Choose an integer $r>0$ such that
$ L:=-r(K_X+\Delta)$
is Cartier, and put
\[
  R:=\bigoplus_{m\geq0}R_m,
  \qquad R_m:=H^0(X,mL),
  \qquad N_m:=\dim R_m.
\]
We follow the conventions of \cite[Sections~2--4]{XZ1}.

Let $\mathcal F$ be a linearly bounded filtration of $R$.
Set
\begin{align*}
  S_m(\mathcal F)
    &:=\frac{1}{mN_m}\sum_{\lambda\in\mathbb R}
       \lambda\dim\operatorname{Gr}_{\mathcal F}^{\lambda}R_m,
  &S(\mathcal F)&:=\lim_{m\to\infty}S_m(\mathcal F),\\
  \lambda_{\max}(\mathcal F)
    &:=\lim_{m\to\infty}\frac{1}{m}
       \sup\{\lambda\mid\mathcal F^\lambda R_m\neq0\}.
\end{align*}
The sum is finite, and the limits exist by \cite[Lemma 2.9 and Section 2.4]{BlJ}. We use
$  J^{\mathrm{NA}}(\mathcal F)
  :=\frac{\lambda_{\max}(\mathcal F)-S(\mathcal F)}{r}$.

\begin{defn}[Log canonical slopes and $\beta$-invariants]
\label{def:xz-beta}
For $m\geq1$ and $\lambda\in\mathbb R$, set
\[
  I_{m,\lambda}(\mathcal F)
  :=\operatorname{Im}\left(
      \mathcal F^\lambda R_m\otimes\mathcal O_X(-mL)
      \longrightarrow\mathcal O_X\right),
  \qquad
  I_m^{(t)}(\mathcal F):=I_{m,mt}(\mathcal F).
\]
For each $t\in\mathbb R$, the ideals $I_m^{(t)}(\mathcal F)$ form
a graded sequence. For a graded sequence of ideals $\mathfrak a_\bullet=\{\mathfrak{a}_m\}$ (see \cite[Section 2.1]{JM} for the definition of graded sequences), we use
\cite[Lemma 1.49]{Xu}
\[
  \operatorname{lct}(X,\Delta;\mathfrak a_\bullet)
  :=\sup_{m\geq1}
      m\operatorname{lct}(X,\Delta;\mathfrak a_m).
\]
Here, we set $\operatorname{lct}(X,\Delta;\mathfrak a):=\min_{E}\frac{A_{X,\Delta}(E)}{\mathrm{ord}_E(\mathfrak{a})}$, where $E$ runs over all prime divisors such that $\mathrm{ord}_E(\mathfrak{a})\ne0$, for any nontrivial ideal $\mathfrak{a}\subsetneq\mathcal{O}_X$.
We use $\operatorname{lct}(X,\Delta;0)=0$ and
$\operatorname{lct}(X,\Delta;\mathcal O_X)=+\infty$.
For $\delta>0$, define
\begin{align*}
  \mu_{X,\Delta,\delta}(\mathcal F)
    &:=\sup\left\{t\in\mathbb R\ \middle|\
       \operatorname{lct}
       \bigl(X,\Delta;I_\bullet^{(t)}(\mathcal F)\bigr)
       \geq\frac{\delta}{r}\right\},\\
  \beta_{X,\Delta,\delta}(\mathcal F)
    &:=\frac{\mu_{X,\Delta,\delta}(\mathcal F)-S(\mathcal F)}{r}.
\end{align*}
The number $\mu_{X,\Delta,\delta}(\mathcal F)$ is the
$\delta$-log canonical slope. We omit $\delta$ when $\delta=1$,
and omit $(X,\Delta)$ when the pair is understood
\cite[Definition~4.1]{XZ1}.
\end{defn}

\begin{prop}[{\cite[Theorem~4.3, Corollary~4.4,
and Theorem~1.4(2)]{XZ1}}]
\label{prop:xz-basic-beta}
The following hold.
\begin{enumerate}[wide, labelwidth=!, labelindent=0pt]
  \item $(X,\Delta)$ is K-semistable if and only if
  $\beta_{X,\Delta}(\mathcal F)\geq0$ for every $\mathcal F$;
  \item $(X,\Delta)$ is uniformly K-stable if and only if there is
  a constant $\delta>1$ for which
  $\beta_{X,\Delta,\delta}(\mathcal F)\geq0$ for every $\mathcal F$.
\end{enumerate}
\end{prop}

\subsection{Reduced uniform K-stability}
\label{subsec:xz-reduced-stability}
When the automorphism group has positive dimension, the positivity estimates must allow twists by a maximal torus. 
Fix a torus $\mathbb T\subseteq\operatorname{Aut}(X,\Delta)$ and set
\[
  M:=\operatorname{Hom}(\mathbb T,\mathbb G_m),
  \qquad N:=\operatorname{Hom}(\mathbb G_m,\mathbb T),
  \qquad N_{\mathbb R}:=N\otimes_{\mathbb Z}\mathbb R.
\]
The natural  linearization gives
$R_m=\bigoplus_{\chi\in M}R_{m,\chi}$.
A filtration is $\mathbb T$-equivariant if every $\mathcal F^\lambda R_m$
is $\mathbb T$-invariant.

\begin{defn}[Torus twists and the reduced $J$-functional]
\label{def:xz-torus-twist}
For a $\mathbb T$-equivariant filtration $\mathcal F$ and $\xi\in N_{\mathbb R}$,
define
\[
  (\mathcal F_\xi)^\lambda R_m
  :=\bigoplus_{\chi\in M}
       \left(\mathcal F^{\lambda-\langle\chi,\xi\rangle}R_m
             \cap R_{m,\chi}\right),
  \qquad
  J_{\mathbb T}^{\mathrm{NA}}(\mathcal F)
  :=\inf_{\xi\in N_{\mathbb R}}J^{\mathrm{NA}}(\mathcal F_\xi).
\]
We use the same notation for the associated filtration of an
equivariant test configuration
\cite[Definitions~3.1 and~3.2]{XZ1}.
Test configurations may have arbitrary positive exponent: when the
generic polarization is $qL$, the invariants are computed on
$R(X,qL)$ using $qr$ in place of $r$.
\end{defn}

\begin{defn}[Reduced uniform stability and its slope]
\label{def:xz-reduced-stability}
The log Fano $\mathbb{Q}$-pair $(X,\Delta)$ is \emph{reduced uniformly K-stable} if there is
$\eta>0$ such that
\[
  \operatorname{DF}(\mathcal X,\mathcal D;\mathcal L)
  \geq\eta J_{\mathbb T}^{\mathrm{NA}}(\mathcal X,\mathcal D;\mathcal L)
\]
for every $\mathbb T$-equivariant normal ample test configuration
$(\mathcal X,\mathcal D;\mathcal L)$ of $(X,\Delta;L)$.
 If
there is $\eta>0$ such that 
  \[
    \beta_{X,\Delta}(\mathcal F)
    \geq\eta J^{\mathrm{NA}}_{\mathbb{T}}(\mathcal F)
  \]
  for every $\mathbb T$-equivariant filtration
  $\mathcal F$,
we say that $(X,\Delta)$ has \emph{reduced uniform Ding slope at least} $\eta$.
The choice of maximal torus $\mathbb T$ does not affect these notions
\cite[Definition~3.4 and Remark~3.5]{XZ1}.
\end{defn}

For a $\mathbb T$-invariant valuation $v$, let $v_\xi$ denote the twist by $\xi\in N_{\mathbb R}$
as in \cite[Section~3.1]{XZ1}. In terms of rational
$\mathbb T$-eigenfunctions, it is characterized by
\[
  v_\xi\left(\sum_{\chi}f_\chi\right)
  =\min_{\chi}\{v(f_\chi)+\langle\chi,\xi\rangle\},
\]
for finite sums with distinct characters, and by extension to fractions.
The trivial valuation is allowed, with $A_{X,\Delta}(0)=S_{X,\Delta}(0)=0$.
In other words, we can consider $\xi$ to be a quasi-monomial valuation on $X$ (see \cite[Section 3.1]{XZ1} for more details).

\begin{thm}
\label{thm:xz-reduced-criteria}
The following conditions are equivalent:
\begin{enumerate}[wide, labelwidth=!, labelindent=0pt]
\item $(X,\Delta)$ is K-polystable and $\mathbb T\subseteq\operatorname{Aut}(X,\Delta)$ is maximal;
  \item $(X,\Delta)$ is reduced uniformly K-stable;
  \item there exists $\eta>0$ such that $(X,\Delta)$ is reduced uniformly Ding-stable at least slope $\eta$;
  \item $(X,\Delta)$ is K-semistable and there is $\delta>1$
  such that every $\mathbb T$-invariant valuation $v$ of finite log discrepancy
  admits $\xi\in N_{\mathbb R}$ with
  \[
    A_{X,\Delta}(v_\xi)\geq\delta S_{X,\Delta}(v_\xi);
  \]
  \item $(X,\Delta)$ is K-semistable and there is $\delta>1$
  such that every $\mathbb T$-equivariant filtration $\mathcal F$ admits
  $\xi\in N_{\mathbb R}$ with
  \[
    \beta_{X,\Delta,\delta}(\mathcal F_\xi)\geq0.
  \]
\end{enumerate}
\end{thm}

\begin{proof}
 This follows from \cite[Theorem~3.7 and Corollary~4.17]{XZ1}, \cite[Theorem 5.2]{LXZ} and \cite[Lemma 3.8 and Remark 3.10]{BLXZ23}.   
\end{proof}

When $(X,\Delta)$ is K-semistable, \cite[Lemma~3.3]{XZ1} and \cite[Lemma 3.8 and Remark 3.10]{BLXZ23}
give
\[
  S(\mathcal F_\xi)=S(\mathcal F),
  \qquad \beta_{X,\Delta}(\mathcal F_\xi)=\beta_{X,\Delta}(\mathcal F),
\]
and $J_{\mathbb T}^{\mathrm{NA}}(\mathcal F)
  =J^{\mathrm{NA}}(\mathcal F_\xi)$ for some $\xi\in N_{\mathbb R}$.

\begin{prop}[{\cite[Theorem~4.18]{XZ1}}]
\label{prop:xz-uniform-delta}
Fix $n\geq1$ and $\eta,\alpha_0>0$. There is
$\delta=\delta(n,\eta,\alpha_0)>1$ such that, for any
$n$-dimensional log Fano $\mathbb{Q}$-pair $(X,\Delta)$ with reduced uniform Ding slope
at least $\eta$ and $\alpha(X,\Delta)\geq\alpha_0$, every
$\mathbb T$-equivariant filtration $\mathcal F$ admits
$\xi\in N_{\mathbb R}$ satisfying
\[
  \beta_{X,\Delta,\delta}(\mathcal F_\xi)\geq0.
\]
\end{prop}

In Proposition~\ref{prop:xz-uniform-delta}, we can always choose $\alpha_0=\frac{1}{n+1}$ by \cite[Theorems A and B]{BlJ} and Theorem \ref{thm:xz-reduced-criteria}.

\subsection{Harder--Narasimhan filtrations and CM degrees}
\label{subsec:xz-hn}\label{subsec:xz-hn-cm}
We now pass from stability on a fiber to degrees on the base curve. The Harder--Narasimhan filtration of a direct image records these degrees as filtration weights. This will allow Proposition~\ref{prop:xz-cm-beta} to translate the nonnegativity of a filtration invariant into a lower bound for the CM degree.

Let $C$ be a smooth projective curve over $\mathbbm{k}$.
For a nonzero vector bundle $E$ on $C$, set
\[
  \mu(E):=\frac{\deg_C E}{\operatorname{rk}E}.
\]
Recall that $E$ is {\it semistable} if $\mu(E')\leq\mu(E)$ for
every nonzero proper subsheaf $E'\subset E$.
Its {\it Harder--Narasimhan filtration} is the unique filtration by subbundles
\[
  0=E_0\subsetneq E_1\subsetneq\cdots\subsetneq E_\ell=E
\]
whose quotients are semistable with strictly decreasing slopes
\[
  \mu_i:=\mu(E_i/E_{i-1}),
  \qquad \mu_1>\cdots>\mu_\ell.
\]
Write $\mu_{\max}(E):=\mu_1$ and $\mu_{\min}(E):=\mu_\ell$.
We use the decreasing real-indexed convention
\[
  \mathcal F_{\mathrm{HN}}^\lambda E:=E_{i(\lambda)},
  \qquad
  i(\lambda):=
  \max\bigl(\{i\in\{1,\ldots,\ell\}\mid\mu_i\geq\lambda\}
                 \cup\{0\}\bigr).
\]
See \cite{huybrechts2010geometry} for more details.

We say that $f:(\mathcal X,\mathcal D)\to C$ is a {\it generic log Fano family} if $f$ is a flat projective morphism such that $-K_{\mathcal{X}}-\mathcal{D}$ is a relatively ample $\mathbb{Q}$-Cartier $\mathbb{Q}$-divisor, with all fibers being of klt type and generic fibers being log Fano $\mathbb{Q}$-pairs. Let $\mathcal L$ be an $f$-ample $\mathbb{Q}$-Cartier Weil divisorial sheaf.
For any $m\in\mathbb{Z}_{\ge1}$, put
\[
  \mathcal E_m:=f_*\mathcal O_{\mathcal X}(m\mathcal L).
\]
Choose a general point $t\in C$. Suppose that
\[
  \mathcal E_m\otimes \kappa(t')
  \xrightarrow{\sim}H^0(\mathcal X_{t'},m\mathcal L_{t'})
\]
are isomorphisms for all $t'\in C$ and $m\in\mathbb{Z}_{>0}$.
Set $R_{t,m}:=H^0(\mathcal X_t,m\mathcal L_t)$ and
$R_t:=\bigoplus_{m\geq0}R_{t,m}$. Define
\[
  \mathcal F_{\mathrm{HN}}^\lambda R_{t,m}
  :=\operatorname{Im}\left(
     (\mathcal F_{\mathrm{HN}}^\lambda\mathcal E_m)\otimes \kappa(t)
     \longrightarrow R_{t,m}\right).
\]

By \cite[Lemma--Definition~2.26]{XZ1}, $\mathcal F_{\mathrm{HN}}$ gives a linearly
bounded filtration of $R_t$. Its weights give
\[
  S_m(\mathcal F_{\mathrm{HN}})
    =\frac{\deg_C\mathcal E_m}{m\operatorname{rk}\mathcal E_m}
    =\frac{\mu(\mathcal E_m)}{m},
  \qquad
  S(\mathcal F_{\mathrm{HN}})
    =\lim_{m\to\infty}\frac{\mu(\mathcal E_m)}m.
\]
If a torus $\mathbb T$ acts on $(\mathcal X,\mathcal D;\mathcal L)$ over
$C$, the uniqueness of the Harder--Narasimhan filtration makes the induced filtration
$\mathbb T$-equivariant.

Equation~\eqref{eq:xz-hn-cm} identifies the asymptotic average of the Harder--Narasimhan weights with the CM degree. Proposition~\ref{prop:xz-cm-beta} gives the resulting positivity estimate. Proposition~\ref{prop:xz1-section-five-cor} allows a torus twist after finite base change, which is the form needed for the boundary pairs appearing in the proof of Theorem~\ref{thm:ampleness-CM-full-generality}.

Let $f:(\mathcal X,\mathcal D)\to C$ be as above.
Choose $r>0$ sufficiently divisible and use the relative polarization
\[
  \mathcal L:=-r(K_{\mathcal X/C}+\mathcal D),
  \qquad V:=(-K_{\mathcal X_t}-\mathcal D_t)^n.
\]
By the Serre vanishing theorem, we see that this $\mathcal{L}$ satisfies the assumption above.
We normalize the CM $\mathbb Q$-line bundle as in
\cite[Definition~2.23]{XZ1}:
\[
\lambda_{\mathrm{CM},f,\mathcal D}=-f_*(H^{n+1}),\qquad H:=-(K_{\mathcal X/C}+\mathcal D),
  \qquad
\deg_C\lambda_{\mathrm{CM},f,\mathcal D}
=-H^{n+1}.
\]
Riemann--Roch and the preceding formula for $S_m$ give
\begin{equation}\label{eq:xz-hn-cm}
  S(\mathcal F_{\mathrm{HN}})
  =\frac{\mathcal L^{n+1}}{(n+1)\mathcal L_t^n}
  =-\frac{r\deg_C\lambda_{\mathrm{CM},f,\mathcal D}}{(n+1)V}.
\end{equation}

\begin{prop}[{\cite[Propositions~4.6 and~4.9]{XZ1}}]
\label{prop:xz-cm-beta}
In the above setting,
\[
  \mu_{\mathcal X_t,\mathcal D_t,1}
      (\mathcal F_{\mathrm{HN}})\leq0,
\]
and hence
\begin{equation}\label{eq:xz-cm-beta}
  \deg_C\lambda_{\mathrm{CM},f,\mathcal D}
  \geq(n+1)V\,
       \beta_{\mathcal X_t,\mathcal D_t}
         (\mathcal F_{\mathrm{HN}}).
\end{equation}
In particular, the CM degree is nonnegative if the fibre
$(\mathcal X_t,\mathcal D_t)$ is K-semistable.
Furthermore, if for some $\delta>1$ one has
\[
  \beta_{\mathcal X_t,\mathcal D_t,\delta}
        (\mathcal F_{\mathrm{HN}})\geq0,
\]
then
\[
  -(K_{\mathcal X/C}+\mathcal D)+\frac{\delta}{(n+1)V(\delta-1)}f^*\lambda_{\mathrm{CM},f,\mathcal D}
\]
is nef.
\end{prop}

From now on, suppose that a torus $\mathbb T$ acts on $(\mathcal X,\mathcal D)$ over $C$.
Put $A$ as an ample Cartier divisor on $C$.
    Then, we can consider the twisted family.
Let $\mathcal{E}_m$ as above for $(\mathcal X,\mathcal D)$ and $\mathcal{L}$.
Then, we can take the weight decomposition with respect to $\mathbb{T}$ such that $\mathcal{E}_m:=\oplus_{\chi\in M}\mathcal{E}_{m,\chi}$.
For any $\xi\in N$, we can take the twisted family as 
\[
f_{\xi}\colon \mathcal{X}_{\xi}(:=\mathrm{Proj}_C(
\oplus_{\chi\in M,m\in\mathbb{Z}_{\ge0}}\mathcal{E}_{m,\chi}\otimes
\mathcal{O}_C(\langle\xi,\chi\rangle A)))\to C,
\]
where we set $\mathcal{E}_0:=\mathcal{O}_C$ and define an effective $\mathbb{Q}$-divisor $\mathcal{D}_{\xi}$ in the same way.
If there exists a $\mathbb{T}$-linearized $\mathbb{Q}$-Cartier Weil divisorial sheaf $\mathcal{L}'$ flat over $C$ such that $H^1(\mathcal{X}_t,\mathcal{L}'_t)=0$ for every $t\in C$, and a $\mathbb{T}$-invariant coherent subsheaf $\mathcal{V}\subset f_*\mathcal{L}'$ with $f_*\mathcal{L}'/\mathcal{V}$ flat over $C$, then we can also define $\mathcal{L}'_{\xi}$ and $\mathcal{V}_{\xi}$. Indeed, $f_{\xi}$ is isomorphic to $f$ Zariski locally over $C$, and the twist changes the gluing by the torus action.
Suppose that $(\mathcal{X}_t,\mathcal D_{t})$ is K-semistable.
Then, 
$\lambda_{\mathrm{CM},f,\mathcal D}\sim_{\mathbb{Q}}\lambda_{\mathrm{CM},f_\xi,\mathcal D_{\xi}}$ by \cite[Corollary 5.4]{XZ1}.
Furthermore, we have the following.
\begin{prop}\label{prop:xz1-section-five-cor}
Let $\eta>0$ and $f\colon (\mathcal{X},\mathcal{D})\to C$ be as above with the $\mathbb{T}$-action.   
For some closed point $t\in C$, suppose that $(\mathcal{X}_t,\mathcal{D}_t)$ is reduced uniformly Ding stable at least slope $\eta$. 
Then, there exist $\delta>1$ depending only on $n$ and $\eta$, and $d\in\mathbb{Z}_{>0}$ depending only on $(\mathcal{X}_t,\mathcal{D}_t)$, $\mathcal{X}$, and the rational relative linear equivalence class of $K_{\mathcal{X}/C}+\mathcal{D}$ such that for any finite morphism $g\colon C'\to C$ from a smooth curve with degree divisible by $d$, there exists $\xi\in N$ such that
\[
  -(K_{\mathcal X'_{\xi}/C'}+\mathcal D'_{\xi})+\frac{\delta}{(n+1)V(\delta-1)}f_{\xi}'^*g^*\lambda_{\mathrm{CM},f,\mathcal D}
\]
is nef, where $(\mathcal{X}',\mathcal{D}')$ is the base change of $(\mathcal{X},\mathcal{D})$ under $g$, $(\mathcal{X}'_\xi,\mathcal{D}'_\xi)$ is the twisted family of $(\mathcal{X}',\mathcal{D}')$ by $\xi$, and $f'_{\xi}\colon \mathcal{X}'_\xi\to C'$ is the canonical morphism.
Here, $A$ is chosen to be $\mathcal{O}_{C'}(P)$ for some point.
\end{prop}

\begin{proof}
    It follows from the proof of \cite[Corollaries 5.4 and 5.7]{XZ1} and Propositions \ref{prop:xz-cm-beta} and \ref{prop:xz-uniform-delta}.
    Indeed, $d$ is chosen as the denominator of some $\eta_0\in N_{\mathbb{Q}}$ such that $\beta_{\mathcal{X}_t,\mathcal{D}_t,\delta}((\mathcal{F}_{\mathrm{HN}})\eta_0)\ge0$ in the proof of \cite[Corollary 5.7]{XZ1}.
    Take an arbitrary $\mathbb T$-invariant effective $\mathbb{Q}$-divisor $\mathcal{D}'$ on $\mathcal{X}$ such that $-K_{\mathcal{X}/C}-\mathcal{D}'\sim_{\mathbb{Q},C}-K_{\mathcal{X}/C}-\mathcal{D}$ and $\mathcal{D}'_t=\mathcal{D}_t$.
    We see that there exists $c\in\mathbb{Q}$ such that
    for any sufficiently divisible $m\in\mathbb{Z}_{>0}$, if we let $\mathcal{E}'_m:=f_*\mathcal{O}_{\mathcal{X}}(-mr(K_{\mathcal{X}/C}+\mathcal{D}'))$, then $$(\mathcal{F}')_{\mathrm{HN}}^{\lambda}R_{t,m}:=\operatorname{Im}\left(
     (\mathcal F_{\mathrm{HN}}^{\lambda}\mathcal E'_m)\otimes \kappa(t)
     \longrightarrow R_{t,m}\right)=\mathcal{F}_{\mathrm{HN}}^{\lambda+mc}R_{t,m}.$$
     Hence, $\beta_{\mathcal{X}_t,\mathcal{D}_t,\delta}(((\mathcal{F}')_{\mathrm{HN}})_{\eta_0})\ge0$ and the argument of \cite[Corollaries 5.4 and 5.7]{XZ1} works.
\end{proof}

\section{Log Fano pairs with linear systems}\label{sec:core}

The central objects of this paper are log Fano pairs $(X,\Delta)$ equipped with weighted linear systems $V$. We first introduce a mixed $\delta$-invariant, in which the average vanishing along the linear systems is combined with the usual $S$-invariant. The point is that, for each valuation, the contribution of the linear systems can be represented by a basis-type divisor compatible with that valuation. This allows us to apply results for ordinary log Fano pairs, although the basis-type divisor must in general vary with the valuation.

Subsection~\ref{subsec:mixed-threshold} introduces the mixed invariant and its approximation by finite dimensional linear systems. Subsection~\ref{subsec:mixed-comparison} compares stability with that of basis-type boundary pairs and proves boundedness. In Subsection~\ref{subsec:mixed-minimizers}, we study valuations computing the mixed invariant. Finally, Subsection~\ref{subsec:mixed-families} establishes constructibility and lower semicontinuity in families and constructs the moduli stack. In the family construction, we must also keep track of the divisorial sheaves and the subspaces of their sections, including their descent over the base. To warm up, we begin in Subsection~\ref{subsec:mixed-threshold} with a single linear system.

\subsection{Linear systems and the mixed stability threshold}\label{subsec:mixed-threshold}

\begin{rem}[Single linear system]\label{rem:warmup}
Let $V \subset H^0(X,\mathcal{O}_X(L))$ be a nonzero finite dimensional
subspace of dimension $N$, for some $\mathbb{Q}$-Cartier
$\mathbb{Q}$-divisor $L$.  For a prime divisor $E$ over $X$, recall that we defined
\[
  S(E;V) \;:=\max_{\{s_1,\ldots,s_N\}}\; \frac{1}{N}\sum_{j=1}^{N}\mathrm{ord}_E(s_j),
\]
where $\{s_1,\ldots,s_N\}$ runs over all bases of $V$.    If $(X,\Delta)$ is klt, the
\emph{$\delta$-invariant of the linear system $V$} is
\[
  \delta(X,\Delta,V) \;:=\; \inf_E \frac{A_{X,\Delta}(E)}{S(E;V)},
\]
where $E$ runs through all prime divisors over $X$.  This is a direct
analogue of the classical $\delta$-invariant $\delta(X,\Delta)$, with
the anticanonical average order of vanishing $S_{X,\Delta}(E)$
replaced by the linear system quantity $S(E;V)$.
\end{rem}

In this article, we allow several linear systems with positive real weights. Their contributions to the average vanishing are additive, which is the reason for introducing weighted multi linear series before defining the mixed invariant.

\begin{defn}\label{defn:WMLS}
Let $X$ be a quasi-projective variety over a field $K$ with $\mathbb{Q}$-Cartier
$\mathbb{Q}$-divisors $L_1,\ldots,L_r$.
Here, we do not assume $K$ is an algebraically closed field but of characteristic zero.
We say that
$\mathcal{V}:=\sum_{i=1}^r a_i V_i$ is a \emph{weighted multi linear
series} if
\begin{enumerate}[wide, labelwidth=!, labelindent=0pt]
    \item $a_i\in\mathbb{R}_{>0}$,
    \item $V_i\subset H^0(X,\mathcal{O}_X(L_i))$ is a nonzero finite
    dimensional subspace.
\end{enumerate}
We say that each $V_i$ is a \emph{component} of $\mathcal{V}$.  If every
$a_i$ is rational, we say that $\mathcal{V}$ is \emph{rational}.  Set
$\mathrm{c}_1(\mathcal{V}):=\sum a_i L_i \in \mathrm{Pic}_{\mathbb{R}}(X):=\mathrm{Pic}(X)\otimes\mathbb{R}$.
Let $N_i := \dim V_i$.  We say that $D$ is a \emph{basis-type divisor
of $\mathcal{V}$} if $D = \sum a_i D_i$, where each $D_i$ is a
basis-type divisor of $V_i$.

We say that $\mathscr{F}$ is a \emph{decreasing filtration of
$\mathcal{V}$} if $\mathscr{F}$ is defined on each $V_i$ as a decreasing
filtration.  Given such a filtration, set
\[
  S(\mathscr{F};\mathcal{V})
  \;:=\;
  \sum_{i=1}^r \frac{a_i}{N_i}
  \sum_{\lambda\in\mathbb{R}} \lambda \cdot
  \dim\mathrm{Gr}^\lambda_{\mathscr{F}} V_i
  \;=\;
  \sum_{i=1}^r a_i \cdot S(\mathscr{F};V_i),
\]
where $S(\mathscr{F};V_i)$ is the average jumping number of the
filtration on $V_i$.  In particular, when $\mathscr{F}=\mathscr{F}_E$
is the filtration by order of vanishing along a prime divisor $E$,
$S(\mathscr{F}_E;\mathcal{V})$ reduces to
$\sum_i a_i \cdot S(E;V_i)$ in the sense of
Remark~\ref{rem:warmup}.

If $(X,\Delta)$ is klt, we set
\[
  \delta(X,\Delta,\mathcal{V})
  \;:=\; \inf_E \frac{A_{X,\Delta}(E)}{S(\mathscr{F}_E;\mathcal{V})}
\]
for any prime divisor $E$ over $X$.  On the other hand, if an
algebraic group $G$ over $K$ acts on $(X,\Delta)$ and on each $V_i$, then we
say that $G$ \emph{acts on $\mathcal{V}$} and set
\[
  \delta_G(X,\Delta,\mathcal{V})
  \;:=\; \inf_E \frac{A_{X,\Delta}(E)}{S(\mathscr{F}_E;\mathcal{V})}
\]
for any geometrically irreducible $G$-invariant divisor $E$ over $X$.
\end{defn}

For the next definition, we continue to allow a field $K$ of characteristic zero which is not necessarily algebraically closed. The invariant $\delta(X,\Delta,\mathcal{V})$ only involves the given linear systems. To retain the anticanonical contribution, we assume that their classes are positive rational multiples of $-(K_X+\Delta)$ and that their total weighted class is $-\rho(K_X+\Delta)$ with $\rho<1$. The remaining proportion $1-\rho$ is assigned to the complete anticanonical series. Thus the mixed basis-type divisors have class $-(K_X+\Delta)$, and the limiting denominator is
\[
S^V_{X,\Delta}(v)=(1-\rho)S_{X,\Delta}(v)+\sum_{j=1}^a w_jS(v;V_j).
\]
We call the above value the {\it mixed S-invariant}.
When $v=\mathrm{ord}_E$ for some prime divisor $E$ over $X$, then we write $S^V_{X,\Delta}(E)=S^V_{X,\Delta}(\mathrm{ord}_E)$.
We first define this invariant at finite level.

\begin{defn}[Log Fano pairs with linear systems]\label{defn:mixed-delta} Let $(X,\Delta)$ be a log Fano $\mathbb{Q}$-pair of dimension $n$ over $K$.
This means that $(X_{\overline{K}},\Delta_{\overline{K}})$ is a projective log Fano $\mathbb{Q}$-pair, where $\overline{K}$ is the algebraic closure of $K$.
Fix
$r^{(j)}_1,r^{(j)}_2\in\mathbb Z_{>0}$ and divisorial sheaves $L_j$ on $X$ for $j=1,2,\ldots,a$ such that
$r_1^{(j)}(K_X+\Delta)+r_2^{(j)}L_j\sim 0$ and $r_1^{(j)}(K_X+\Delta)$ is Cartier.  Let
$V_j\subset H^0(X,\mathcal{O}_X(L_j))$ be a finite dimensional
$K$-vector space of dimension $d_j\geq 1$.  Set
$r^{(j)}:=\frac{r_1^{(j)}}{r_2^{(j)}}$ and $w_j>0$ such that $\rho:=\sum w_jr^{(j)}<1$.  
Then we can define a weighted multi linear series $V:=\sum_{i=1}^aw_iV_i$ and for
any $m\in (\prod _{j=1}^ar_1^{(j)})\mathbb{Z}_{>0}$, we set
\[
  S^{V}_{X,\Delta,m}(\mathscr{F})
  := S\!\left(\mathscr{F};\,
       V+\frac{1-\rho}{m}H^0(X,\mathcal{O}_X(-m(K_X+\Delta)))\right)
\]
for any decreasing filtration $\mathscr{F}$ on
\[V+\frac{1-\rho}{m}H^0(X,\mathcal{O}_X(-m(K_X+\Delta))).\] 
For any valuation $v$
of $X$, we set
$S^{V}_{X,\Delta,m}(v):=S^{V}_{X,\Delta,m}(\mathscr{F}_v)$.  We
set $\delta^{V}_m(X,\Delta):=\inf_v
\frac{A_{X,\Delta}(v)}{S^{V}_{X,\Delta,m}(v)}$ for any valuation
$v$ on $X$, where we set
$\frac{A_{X,\Delta}(v)}{S^{V}_{X,\Delta,m}(v)}=+\infty$ if
$A_{X,\Delta}(v)=+\infty$.  We set
$\delta^{V}(X,\Delta):=\limsup_{m\to\infty}\delta^{V}_m(X,\Delta)$, which we call the {\it mixed $\delta$-invariant}.
On the other hand, if $\mathscr{F}$ also defines a linearly bounded
multiplicative decreasing filtration on
\[
  \oplus_{m\in (\prod _{j=1}^ar_1^{(j)})\mathbb{Z}_{\geq 0}}
  H^0(X,\mathcal{O}_X(-m(K_X+\Delta))),
\]
then we say that $\mathscr{F}$ is linearly bounded and we set
$S^{V}_{X,\Delta}(\mathscr{F}):=\lim_{m\to\infty}S^{V}_{X,\Delta,m}(\mathscr{F})$.
If $\mathscr{F}=\mathscr{F}_v$ for some valuation $v$, then we set
$S^{V}_{X,\Delta}(v):=S^{V}_{X,\Delta}(\mathscr{F}_v)$.

We say that the above datum is a {\it log Fano $\mathbb{Q}$-pair with weighted linear system} and it is denoted by $(X,\Delta,V)$ for simplicity.
\end{defn}

We now record the basic properties of the invariants introduced in
Definitions~\ref{defn:WMLS} and~\ref{defn:mixed-delta}.  The first
is a base change statement: $\delta(X,\Delta,\mathcal{V})$ does not
depend on the ambient algebraically closed field.  This is the direct
analogue of the field extension invariance for the classical
$\delta$-invariant, and will be used later to reduce constructibility
and lower semicontinuity arguments to the algebraically closed case.

\begin{lem}\label{lem:CP--enhancement--unchange}
 Suppose that $(X,\Delta)$ is a projective klt pair with $-(K_X+\Delta)$ ample over an algebraically closed field $\mathbbm{k}$ of characteristic zero.
 Let $\mathcal{V}=\sum a_i V_i$ be a weighted multi linear series.
 Then, for any algebraically closed field extension $\mathbb{K}/\mathbbm{k} $, we have
     $\delta(X,\Delta,\mathcal{V})=\delta(X_{\mathbb{K}},\Delta_{\mathbb{K}},\mathcal{V}_{\mathbb{K}})$.
\end{lem}

\begin{proof}
Let $\mathcal{B}_i$ be the largest open subscheme $\mathbb{P}(V_i^\vee)^{\mathrm{dim}\,V_i}$ such that for any $(D_1,\ldots ,D_{\mathrm{dim}\,V_i})\in\mathbb{P}(V_i^\vee)^{\mathrm{dim}\,V_i} $, $(D_1,\ldots ,D_{\mathrm{dim}\,V_i})\in \mathcal{B}_i$ if and only if $\frac{1}{\mathrm{dim}\,V_i}\sum D_j$ is a basis-type divisor, and then we can set the universal basis-type divisor $\mathcal{D}_i$ on $X\times \mathcal{B}_i$.    
Consider $X\times \mathcal{B}_1\times\ldots\times \mathcal{B}_r$ and let $\mathcal{D}_i$ denote the pullback of the universal basis-type divisor with respect to $\mathcal{B}_i$.
Here, $\delta(X,\Delta,\mathcal{V})=\mathrm{min}_{s\in \mathcal{B}_1\times\ldots\times \mathcal{B}_r}\mathrm{lct}(X,\Delta;\sum_{i=1}^ra_i\mathcal{D}_{i,s})$.
Note that the correspondence 
\[
\mathcal{B}_1\times\ldots\times \mathcal{B}_r\ni s\mapsto \mathrm{lct}(X,\Delta;\sum_{i=1}^ra_i\mathcal{D}_{i,s})
\]
is constructible.
Choose a finite stratification of $\mathcal{B}_1\times\ldots\times\mathcal{B}_r$ by irreducible locally closed subschemes $S$ on each of which $\mathrm{lct}(X,\Delta;\sum_{i=1}^ra_i\mathcal{D}_{i,s})$ is constant. Let $D'_i$ be a basis-type divisor with respect to $V_{i,\mathbb{K}}$. We note that $(D'_i)_{i=1}^r$ corresponds to a morphism $ \mu\colon \mathrm{Spec}\,\mathbb{K}\to \mathcal{B}_1\times\ldots\times \mathcal{B}_r$ and assume that there exists $S$ as above such that $\mu$ factors through $S$.
We may replace $S$ with its open subscheme and then we have $\mathrm{lct}(X_{\mathbb{K}},\Delta_{\mathbb{K}};\sum_{i=1}^ra_i\mu^*\mathcal{D}_{i})=\mathrm{lct}(X,\Delta;\sum_{i=1}^ra_i\mathcal{D}_{i,s})$ by \cite[Lemma 8.8]{kovacs2017projectivity}.
This means that $\mathrm{lct}(X_{\mathbb{K}},\Delta_{\mathbb{K}};\sum_{i=1}^ra_i\mu^*\mathcal{D}_{i})$ can only take a value in $\{\mathrm{lct}(X,\Delta;\sum_{i=1}^ra_i\mathcal{D}_{i,s})\}_{s\in\mathcal{B}_1\times\ldots\times \mathcal{B}_r(\mathbbm{k})}$.
Therefore, we obtain that $\delta(X,\Delta,\mathcal{V})=\delta(X_{\mathbb{K}},\Delta_{\mathbb{K}},\mathcal{V}_{\mathbb{K}})$.
\end{proof}

We next compare the finite level mixed $S$-invariants with their limits. 
This gives one side of the convergence argument for $\delta_m^V$; it does not assert that the sequence is monotone. Throughout these limits, $m$ runs through the positive multiples specified in Definition~\ref{defn:mixed-delta}.

\begin{lem}\label{lem:blum-jonsson}
Let $(X,\Delta,V)$ be a log Fano $\mathbb{Q}$-pair with weighted linear system as Definition \ref{defn:mixed-delta} over $K$.
For any $\epsilon>0$, there exists $m(\epsilon)\in\mathbb{N}$ such that for any $m\ge m(\epsilon)$,
\[
S_{X,\Delta,m}^{V}(\mathscr{F})\le(1+\epsilon)S_{X,\Delta}^{V}(\mathscr{F}),
\]
    where $\mathscr{F}$ is a linearly bounded filtration such that $\mathscr{F}^0H^0(X,\mathcal{O}_{X}(-m(K_X+\Delta)))=H^0(X,\mathcal{O}_{X}(-m(K_X+\Delta)))$ for any $m\in (\prod _{j=1}^ar_1^{(j)})\cdot\mathbb{Z}_{\ge0}$ and $\mathscr{F}^0V=V$.
\end{lem}

\begin{proof}
    Note that $S_{X,\Delta}^{V}(\mathscr{F})=S(\mathscr{F};V)+(1-\rho)S_{X,\Delta}(\mathscr{F})$ and $S_{X,\Delta,m}^{V}(\mathscr{F})=S(\mathscr{F};V)+(1-\rho)S_{X,\Delta,m}(\mathscr{F})$ by \cite[Lemma 2.9]{BlJ}.
    Therefore, the assertion follows from \cite[Corollary 2.10]{BlJ}.
    Note that the  assertions cited from \cite{BlJ} also work for projective normal varieties over $K$.
\end{proof}

Theorem~\ref{thm--bljon} shows that the finite level approximations $\delta^{V}_m$ converge to $\delta^{V}$, and that the infimum can always be computed on prime divisors. This is the mixed analogue of \cite[Theorem~4.4]{BlJ}.

\begin{thm}\label{thm--bljon}
Let $(X,\Delta,V)$ be a log Fano $\mathbb{Q}$-pair with weighted linear system as Definition \ref{defn:mixed-delta} over $K$.
   Then, $\delta^{V}(X,\Delta)=\lim_{m\to\infty}\delta_{m}^{V}(X,\Delta)$. Furthermore, \[
    \delta^{V}(X,\Delta)=\inf_v\frac{A_{X,\Delta}(v)}{S_{X,\Delta}^{V}(v)}=\inf_E\frac{A_{X,\Delta}(E)}{S_{X,\Delta}^{V}(\mathrm{ord}_E)},
    \]
    where $v$ runs over all valuations with $0<A_{X,\Delta}(v)<+\infty$ and $E$ runs over all prime divisors over $X$.
\end{thm}

\begin{proof}
We can run the same argument as
\cite[Theorem~4.4]{BlJ} as follows. 
First, we note that $\delta^{V}(X,\Delta) = \limsup_{m \to \infty} \delta^{V}_m(X,\Delta)\le\lim _{m \to \infty}\frac{A_{X,\Delta}(v)}{S^{V}_{X,\Delta,m}(v)}= \frac{A_{X,\Delta}(v)}{S^{V}_{X,\Delta}(v)}$ for all valuations $v$ with
$A_{X,\Delta}(v) < +\infty$.
On the other hand, the inequality
\[
    \inf_v \frac{A_{X,\Delta}(v)}{S^{V}_{X,\Delta}(v)}
    \;\leq\;
    \inf_E \frac{A_{X,\Delta}(E)}{S^{V}_{X,\Delta}(\mathrm{ord}_E)}
\]
is immediate since every prime divisor is a valuation. 
Then, it suffices to show  that $$\liminf_{m\to\infty}\delta^{V}_m(X,\Delta)\ge\inf_E \frac{A_{X,\Delta}(E)}{S^{V}_{X,\Delta}(\mathrm{ord}_E)}.$$
Note that for any sufficiently divisible $m \in  \mathbb{Z}_{>0}$, the quantity
$\delta^{V}_m(X,\Delta)$ is the minimum of log canonical thresholds of a family of
$\mathbb{R}$-divisors on $X$. Hence, it is computed by some prime divisor
$E_m$ over $X$ by \cite[Lemma 8.8]{kovacs2017projectivity}.  By Lemma~\ref{lem:blum-jonsson}, for any $\epsilon > 0$
there exists $m_0$ such that for all $m $ divisible by $ m_0$,
\[
    S^{V}_{X,\Delta,m}(\mathrm{ord}_{E_m})
    \;\leq\;
    (1+\epsilon)\,S^{V}_{X,\Delta}(\mathrm{ord}_{E_m}).
\]
Hence
\[
    \delta^{V}_m(X,\Delta)
    \;=\;
    \frac{A_{X,\Delta}(E_m)}{S^{V}_{X,\Delta,m}(\mathrm{ord}_{E_m})}
    \;\geq\;
    \frac{1}{1+\epsilon}
    \cdot
    \frac{A_{X,\Delta}(E_m)}{S^{V}_{X,\Delta}(\mathrm{ord}_{E_m})}
    \;\geq\;
    \frac{1}{1+\epsilon}
    \inf_E \frac{A_{X,\Delta}(E)}{S^{V}_{X,\Delta}(\mathrm{ord}_E)}.
\]
Taking $m \to \infty$ and then $\epsilon \to 0$ gives
$\liminf_{m\to\infty}\delta^{V}_m(X,\Delta) \geq \inf_E A_{X,\Delta}(E)/S^{V}_{X,\Delta}(\mathrm{ord}_E)$,
as required.
\end{proof}
From now on, we work over an algebraically closed field $\mathbbm{k}$ of characteristic zero throughout this paper.
The field extension invariance of $\delta^{V}$ follows immediately.

\begin{cor}\label{cor:CP-unchange}
    Let $(X,\Delta,V)$ be a log Fano $\mathbb{Q}$-pair with weighted linear system as Definition \ref{defn:mixed-delta}.
    Let $\mathbbm{k}\subset \mathbb{K}$ be an extension of algebraically closed fields.
    Then, $\delta^{V}(X,\Delta)=\delta^{V_{\mathbb{K}}}(X_{\mathbb{K}},\Delta_{\mathbb{K}})$.
\end{cor}

\begin{proof}
 By Theorem \ref{thm--bljon}, it suffices to check that $\delta_{m}^{V}(X,\Delta)=\delta_m^{V_{\mathbb{K}}}(X_{\mathbb{K}},\Delta_{\mathbb{K}})$ for any sufficiently divisible $m\in\mathbb{Z}_{>0}$.  
 This follows from Lemma \ref{lem:CP--enhancement--unchange}.
\end{proof}

We can now define K-stability in terms of $\delta^V$. 

\begin{defn}\label{defn:Kss}
Let $(X,\Delta,V)$ be a log Fano $\mathbb{Q}$-pair with weighted linear system as Definition \ref{defn:mixed-delta}.
    We say that $(X,\Delta,V)$ is \emph{K-stable} if and only if $\delta^{V}(X,\Delta)>1$ and is \emph{K-semistable} if and only if $\delta^{V}(X,\Delta)\ge1$.
\end{defn}

We begin by recording a basic positivity property of the
mixed $\delta$-invariant, which will be used implicitly throughout.

\begin{lem}\label{lem:delta-positivity}
Let $(X,\Delta,V)$ be a log Fano $\mathbb{Q}$-pair with weighted linear system as Definition \ref{defn:mixed-delta}.
Then,
$0<\delta^{V}(X,\Delta)<\min_{i\in \{1,\ldots,a\}}\frac{d_i}{w_i}$.
\end{lem}

\begin{proof}
$\delta^{V}(X,\Delta)>0$ follows from \cite[Theorem 9.14]{BHJ} and the fact that $S_{X,\Delta}^{V}(v)\le T_{X,\Delta}(v)$ for any valuation. 
Let $D_i$ be an arbitrary basis type divisor of $V_i$, where $V=\sum _{i=1}^aw_i V_i$. Let $F$ be an irreducible component of $\mathrm{Supp}(D_i)$.
Then, $S(V_i;F)\ge \frac{1}{d_i}$.
Since $S_{X,\Delta}(F)>0$, we see that
\[
A_{X,\Delta}(F)> \delta^{V}(X,\Delta)\frac{w_i}{d_i}.
\]
Since $A_{X,\Delta}(F)\le1$, we see that $\delta^{V}(X,\Delta)<\frac{d_i}{w_i}$ for any $1\le i\le a$.
\end{proof}

\subsection{Comparison with basis-type boundary pairs and boundedness}\label{subsec:mixed-comparison}

As a first application, we derive a lower bound on the classical
$\delta$-invariant of the log pairs $(X, \Delta + \alpha D)$,
uniform over all basis-type divisors $D$ of $V$ for some suitable $\alpha>0$.
This bound is the key input for the log boundedness result below.

\begin{lem}\label{lem--delta--comparison}
Let $(X,\Delta,V)$ be a log Fano $\mathbb{Q}$-pair with weighted linear system 
such that $ \rho:=\sum_{i=1}^ar^{(i)}w_i<1$. Let $\alpha \in \bigl(0, \delta^{V}(X,\Delta)\bigr]$ with $\alpha\rho<1$.
Then for any basis-type divisor $D$ of $V$, $(X,\,\Delta + \alpha  D)$ is a log Fano pair and 
\[
    \delta\!\left(X,\,\Delta + \alpha  D\right)
    \;\geq\;
    \frac{\alpha(1-\rho)}{1-\alpha \rho }.
\]
\end{lem}

\begin{proof}
By definition of $\delta^{V}(X,\Delta)$, for every valuation $v$ with finite
log discrepancy,
\[
    A_{X,\Delta}(v)
    \;\geq\;
    \delta^{V}(X,\Delta)\bigl((1-\rho)S_{X,\Delta}(v) + S(v;V)\bigr).
\]
Since $\alpha \leq \delta^{V}(X,\Delta)$ and $v(D) \leq S(v;V)$ for every
basis-type divisor $D$ of $V$, we have
\begin{align*}
    A_{X,\Delta+\alpha D}(v)
    &= A_{X,\Delta}(v) - \alpha \,v(D) \\
    &\geq \alpha\bigl((1-\rho)S_{X,\Delta}(v) + S(v;V)\bigr) - \alpha \,v(D) \\
    &\geq \alpha(1-\rho)S_{X,\Delta}(v).
\end{align*}
In particular, $(X,\Delta+\alpha D)$ is klt.  Moreover, since
$D \sim_{\mathbb{R}} -\rho(K_X+\Delta)$,
\[
    -(K_X + \Delta + \alpha D) \sim_{\mathbb{R}} -(1-\alpha \rho)(K_X + \Delta),
\]
which is ample since $\alpha \rho < 1$ by assumption.  Hence
$(X,\Delta+\alpha D)$ is log Fano.  By the homogeneity of the
$S$-invariant,
\[
    S_{X,\Delta+\alpha D}(v) = (1-\alpha \rho)\,S_{X,\Delta}(v).
\]
Therefore
\[
    \frac{A_{X,\Delta+\alpha D}(v)}{S_{X,\Delta+\alpha  D}(v)}
    \;\geq\;
    \frac{\alpha(1-\rho)}{1-\alpha \rho}.
\]
Taking the infimum over $v$ proves the assertion.
\end{proof}

\begin{rem}\label{rem:rw-leq-1}
By the condition $\rho< 1$, the hypothesis $\alpha\rho<1$ in
Lemma~\ref{lem--delta--comparison} is automatically satisfied for $\alpha\leq 1$.
\end{rem}

Lemma~\ref{lem--delta--comparison} gives a positive lower bound for the ordinary $\delta$-invariant after adding a suitable multiple of any basis-type divisor. Hence, we can apply boundedness for log Fano pairs in this situation. However, for our moduli problem we also need to bound the supports of the basis-type divisors and the divisorial sheaves containing the linear systems, which are done in the following proposition.

\begin{prop}\label{prop--bddness}
    Fix $d_1,\ldots,d_a,n\in\mathbb{Z}_{>0}$, $c,r^{(1)},\ldots,r^{(a)},v_1\in\mathbb{Q}_{>0}$ and $\delta,w_1,\ldots,w_a\in\mathbb{R}_{>0}$ such that $ \rho:=\sum_{i=1}^ar^{(i)}w_i<1$ and $\delta\rho<1$.
We fix numerical data controlling dimension, boundary coefficients, the linear system, and a lower bound on the $\delta$-invariant. Let $\mathfrak{F}_{d_j,n,c,r^{(j)},v_1,w_j,\delta}$ be the set of $(X,\Delta+D)$ where $(X,\Delta,V)$ is a log Fano pair of dimension $n$ with weighted linear system such that 
\begin{enumerate}[wide, labelwidth=!, labelindent=0pt]
    \item $\mathrm{vol}(-K_X-\Delta)= v_1$,
    \item $\Delta=cD'$ for some Weil divisor $D'$,
    \item $V_i\subset H^0(X,L_i)$ is a vector subspace of dimension $d_i$ for some Weil divisor $L_i$ such that $L_i\sim_{\mathbb{Q}}-r^{(i)}(K_X+\Delta)$ for $1\le i\le a$ such that $V=\sum_{i=1}^a w_iV_i$,
    \item $D=\sum w_j D_j$ is a basis-type divisor of $V$, where $D_j$ is a basis type divisor of $V_j$ and
    \item $\delta^{V}(X,\Delta)\ge\delta$.
\end{enumerate}
Then $\mathfrak{F}_{d_j,n,c,r^{(j)},v_1,w_j,\delta}$ is log bounded.
Furthermore, $L_j$ as above is also bounded and we can choose $r^{(j)}_1,r^{(j)}_2\in\mathbb{Z}_{>0}$ such that $L_j^{[r^{(j)}_2]}\sim -r^{(j)}_1(K_X+\Delta)$.
\end{prop}

\begin{proof}
By Lemma \ref{lem--delta--comparison}, we see that $\delta(X,\Delta+\delta D)\ge\frac{\delta (1-\rho)}{1-\delta \rho}$ for any $(X,\Delta+D)\in \mathfrak{F}_{d_j,n,c,r^{(j)},v_1,w_j,\delta}$.
    Note that the set 
    \[
    \{X|(X,\Delta+D)\in \mathfrak{F}_{d_j,n,c,r^{(j)},v_1,w_j,\delta}\}
    \]
    is bounded by \cite[Corollary 2.22]{LZ} since $\mathrm{vol}(-K_X-\Delta-\delta D)\ge (1-\delta \rho)^nv_1$.
Hence, by \cite[Corollary 2.22]{LZ}, there exists $r'>0$ such that for any $X$ of the above set, there exists a very ample line bundle $A$ on $X$ such that $\max\{A^n,|A^{n-1}\cdot K_X|\}\le r'$.
By \cite[Lemma 2.20]{birkar-compl}, it suffices to show that there exists a positive constant $r''$ independent from $X$ such that $\mathrm{Supp}(\Delta+\delta D)\cdot A^{n-1}\le r''$ for any $(X,\Delta+D)\in \mathfrak{F}_{d_j,n,c,r^{(j)},v_1,w_j,\delta}$.
Now, we see that $\Delta=cD'$ for some Weil divisor $D'$ and 
\[
\mathrm{Supp}(\Delta)\cdot A^{n-1}\le  D'\cdot A^{n-1}\le \frac{1}{c}(-K_X)\cdot A^{n-1}\le \frac{r'}{c} 
\]
because $-K_X-\Delta$ is ample.
By this and \cite[Lemmas 2.20 and 2.21]{birkar-compl}, we may replace $r'$ such that $(-K_X-\Delta)\cdot A^{n-1}\le r'$ for any $(X,\Delta+D)\in \mathfrak{F}_{d_j,n,c,r^{(j)},v_1,w_j,\delta}$. 
Therefore, we see that
\[
\mathrm{Supp}(D)\cdot A^{n-1}\le r'\sum_{j=1}^ad_jr^{(j)}
\]
for any $(X,\Delta+D)\in \mathfrak{F}_{d_j,n,c,r^{(j)},v_1,w_j,\delta}$.
Therefore, $\mathfrak{F}_{d_j,n,c,r^{(j)},v_1,w_j,\delta}$ is log bounded.

Since $\mathfrak{F}_{d_j,n,c,r^{(j)},v_1,w_j,\delta}$ is log bounded, we see that the set of $\mathcal{O}_X(d_jD_j)\sim L_j^{[d_j]}$ is also bounded due to the Kawamata--Viehweg vanishing theorem and the fact that the Hilbert polynomials of $D_j$ are bounded (cf.~\cite[Exercise 3.28.1]{kollar2013rational}). 
By \cite[Lemma 3.9]{Hat26}, the set of $L$ is also bounded and the last assertion follows since $H^1(X,\mathcal{O}_X)=0$.
We complete the proof.
\end{proof}

We now compare K-(semi)stability with the ordinary K-(semi)stability of the pairs $(X,\Delta+D)$. Here it is essential to consider every basis-type divisor $D$, since the divisor realizing $S(v;V)$ depends on $v$. For semistability, the comparison follows directly by choosing a compatible basis. 

\begin{thm}\label{lem:characterization}
    $(X,\Delta,V)$ is K-(semi)stable if and only if $(X,\Delta+D)$ is
    K-(semi)stable for any basis-type divisor $D$ of $V$.
\end{thm}

\begin{proof}
We first handle the easier direction.  
If $(X,\Delta,V)$ is K-semistable, then $\delta(X,\Delta+D)\ge1$ for any basis type divisor $D$ of $V$ by Lemma \ref{lem--delta--comparison}.
Furthermore, if $(X,\Delta,V)$ is K-stable, take $\alpha\in (1,\delta^V(X,\Delta))$ such that $\alpha\rho<1$. For any divisorial valuation $v$, we have
\[
A_{X,\Delta+D}(v)
\geq \alpha(1-\rho)S_{X,\Delta}(v)+(\alpha-1)S(v;V)
\geq \alpha(1-\rho)S_{X,\Delta}(v).
\]
Since $S_{X,\Delta+D}(v)=(1-\rho)S_{X,\Delta}(v)$, this gives $\delta(X,\Delta+D)\geq\alpha>1$.

Next, suppose $(X,\Delta+D)$ is
K-semistable for every basis-type divisor $D$ of $V$.  For any valuation
$v$ over $X$, choose a basis-type divisor $D_v$ of $V$ compatible with
$v$, so that $v(D_v) = S(v;V)$.  Then
\[
    A_{X,\Delta}(v)
    = A_{X,\Delta+D_v}(v) + v(D_v)
    \geq S_{X,\Delta+D_v}(v) + S(v;V)
    = (1-\rho)S_{X,\Delta}(v) + S(v;V)
    = S^{V}_{X,\Delta}(v),
\]
where we used K-semistability of $(X,\Delta+D_v)$ and the identity
$-(K_X+\Delta+D_v)\sim_{\mathbb{R}}-(1-\rho)(K_X+\Delta)$.
Taking the infimum over $v$ gives $\delta^{V}(X,\Delta)\geq 1$, i.e.\
$(X,\Delta,V)$ is K-semistable.

For the K-stability, let $\mathcal{B}_j$ for $j=1,\ldots,a$ be the largest open subscheme of
$\mathbb{P}(V_j^\vee)^{\dim V_j}$ such that $(D^{(j)}_1,\ldots,D^{(j)}_{\dim V_j})\in\mathcal{B}_j$
if and only if $\frac{1}{\dim V_j}\sum D^{(j)}_i$ is a basis-type divisor, and
let $\mathcal{D}^{(j)}$ be the universal basis-type divisor on $X\times\mathcal{B}_j$.
Note that $(X\times\mathcal{B}_1\times\ldots\times\mathcal{B}_a,\Delta\times\mathcal{B}_1\times\ldots\times\mathcal{B}_a+\sum w_j\mathcal{D}^{(j)})$ is a family with only geometric normal fibers and relative Mumford divisors and $-(K_{X\times\mathcal{B}/\mathcal{B}}+\Delta\times\mathcal{B}
+\mathcal{D})$ is relatively ample, where we set $\mathcal{B}:=\mathcal{B}_1\times\ldots\times\mathcal{B}_a$, $\mathcal{D}:=\sum w_j\mathcal{D}^{(j)}$ and $\mathcal{D}^{(j)}$ denotes the pullback of $\mathcal{D}^{(j)}$.
By \cite[Corollary~4.10]{kollar-mmp},
there exists a largest open subset $U\subset\mathcal{B}$ such that
$(X,\Delta+\mathcal{D}_s)$ is klt for any $s\in U$.  Applying
\cite[Theorems~5.2 and~5.3]{LZ} to the family
$(X\times U,\Delta\times U+\mathcal{D}|_U)$, the map
\[
U(\mathbbm{k})
\ni u\mapsto \min\bigl\{a,\,\delta(X,\Delta+\mathcal{D}_u)\bigr\}
\]
is constructible and lower-semicontinuous for any $a\in(1,\frac{n+1}{n})$.
Fixing such $a$, if $(X,\Delta+\mathcal{D}_u)$ is K-stable then
$\delta(X,\Delta+\mathcal{D}_u)>b$ for some $b>1$ independent of $u$.

Now assume $(X,\Delta+D)$ is K-stable for every basis-type divisor $D$
of $V$.  By the constructibility argument above, there exists $b>1$ such
that $\delta(X,\Delta+D)\geq b$ for every basis-type divisor $D$ of $V$.
Let $v$ be a divisorial valuation over $X$, and choose a basis-type
divisor $D_v$ of $V$ compatible with $v$, so that $v(D_v)=S(v;V)$.
Since $-(K_X+\Delta+D_v)\sim_{\mathbb{R}}-(1-\rho)(K_X+\Delta)$, we have
\[
    A_{X,\Delta}(v) \geq b(1-\rho)S_{X,\Delta}(v) + S(v;V).
\]
On the other hand, by \cite[Lemma~2.6]{BlJ},
\[
    S(v;V)\leq \rho T_{X,\Delta}(v)\leq \rho(n+1)S_{X,\Delta}(v),
    \qquad n=\dim X,
\]
so that $(1-\rho)S_{X,\Delta}(v)+S(v;V)\leq (1+n\rho)S_{X,\Delta}(v)$.  Therefore
\begin{align*}
    A_{X,\Delta}(v)
    &\geq (1-\rho)S_{X,\Delta}(v)+S(v;V)+(b-1)(1-\rho)S_{X,\Delta}(v)\\
    &\geq \left(1+\frac{(b-1)(1-\rho)}{1+n\rho}\right)
          \bigl((1-\rho)S_{X,\Delta}(v)+S(v;V)\bigr).
\end{align*}
Taking the infimum over $v$ gives
\[
    \delta^{V}(X,\Delta)
    \;\geq\;
    1+\frac{(b-1)(1-\rho)}{1+n\rho}
    \;>\;1,
\]
so $(X,\Delta,V)$ is K-stable.  Note that the gap
$\frac{(b-1)(1-\rho)}{1+n\rho}$ depends 
only on $n$, $\rho$, and the uniform
lower bound $b$, but not on the linear series $V_1,\ldots,V_a$ itself.
\end{proof}

\subsection{Valuations computing the mixed threshold}\label{subsec:mixed-minimizers}

We next study valuations computing the mixed invariant. At the threshold $\delta^V=1$, Theorem~\ref{lem:characterization} provides a basis-type boundary pair with ordinary $\delta$-invariant equal to $1$. Equality in the discrepancy comparison then identifies its minimizing valuations with mixed minimizing valuations, as follows.

\begin{thm}\label{thm:delta=1-minimizer}
Let $(X,\Delta,V)$ be a K-semistable log Fano pair with weighted linear system $V$. 
Suppose that $\delta^{V}(X,\Delta)=1$.
Then for any valuation $v$ of $X$, $v$ computes $\delta^{V}(X,\Delta)$ if and only if $v$ computes $\delta(X,\Delta+D_0)$ for some basis-type divisor $D_0$ of $V$ such that $\delta(X,\Delta+D_0)=1$.
In particular, there exists a divisorial valuation $v$ that computes $\delta^{V}(X,\Delta)$.
\end{thm}

\begin{proof}
By Theorem~\ref{lem:characterization}, $\delta(X,\Delta+D_0)=1$ for some basis-type divisor $D_0$ of $V$ but $\delta(X,\Delta+D)\ge1$ for any basis-type divisor $D$ of $V$. 
If $v$ computes $\delta(X,\Delta+D_0)=1$, then $A_{X,\Delta}(v)=(1-\rho)S_{X,\Delta}(v)+v(D_0)$ and $A_{X,\Delta}(v)\ge (1-\rho)S_{X,\Delta}(v)+v(D)$. 
Since $\sup_Dv(D)=S(v;V)$, where $D$ runs over all basis-type divisors of $V$, $v$ also computes $\delta^{V}(X,\Delta)$.
Moreover, by \cite[Theorem 1.2]{LZ}, there exists a divisorial valuation $v$ that computes $\delta(X,\Delta+D_0)=1$.
By what we have shown, this also computes $\delta^{V}(X,\Delta)$.

On the other hand, suppose that $v$ computes $\delta^{V}(X,\Delta)$.
Let $D_0$ be a basis-type divisor of $V$ compatible with $v$.
Then 
\[
A_{X,\Delta}(v)=(1-\rho)S_{X,\Delta}(v)+v(D_0)=S_{X,\Delta}^{V}(v),
\]
which completes the proof.
\end{proof}

To treat the whole range $\delta^V\leq1$, we first restrict the infimum to lc places of complements of bounded index. 

\begin{lem}\label{lem:sequence:Q-complement}
Suppose that $\delta^{V}(X,\Delta)\le1$.
Then there exists $N\in \mathbb{Z}_{>0}$ depending only on $\mathrm{dim}\,X$ and the set of coefficients of $\Delta$ such that $$\delta^{V}(X,\Delta)=\inf_E\frac{A_{X,\Delta}(E)}{S^{V}_{X,\Delta}(E)},$$
where $E$ runs over all lc places of some $N$-complements of $(X,\Delta)$.
\end{lem}

\begin{proof}
First, we deal with the case where $\delta^{V}(X,\Delta)=1$. 
Theorem \ref{thm:delta=1-minimizer} shows that there exists a prime divisor $E$ over $X$ that computes $\delta^{V}(X,\Delta)$ and $\delta(X,\Delta+D_0)$ for some basis-type divisor $D_0$ of $V$ such that $\delta(X,\Delta+D_0)=1$.
Then $E$ induces a special test configuration for $(X,\Delta+D_0)$ by \cite[Theorem 1.2]{LZ}.
By \cite[Theorem 4.22]{Xu}, we see that $E$ is an lc place of a $\mathbb{Q}$-complement of $(X,\Delta)$.
By \cite[Lemma 4.24]{Xu}, there exists $N\in\mathbb{Z}_{\ge0}$ depending only on the dimension of $X$ and the coefficients of $\Delta$ such that $E$ is an lc place of an $N$-complement of $(X,\Delta)$.

    Next, we deal with the case where $\delta^{\sum w_iV_i}(X,\Delta)<1$. 
    It is easy to see that $\delta^{\sum w_iV_i}(X,\Delta)$ is continuous in $w_1,\ldots,w_a$. 
    Indeed, we can check $S(v;V)\le \rho T_{X,\Delta}(v)\le \rho(n+1)S_{X,\Delta}(v)$ for any valuation $v$ and the assertion follows from this. 
    Therefore, for any $w^0_1,\ldots,w^0_a\in\mathbb{Q}_{>0}$ sufficiently close to $w_1,\ldots,w_a$, $\delta^{\sum w^0_jV_j}(X,\Delta)<1$.
    We claim that there exists a sequence of prime divisors $\{E_{m}\}_{m\in l_1\mathbb{Z}_{>0}}$ such that $E_m$ is an lc place of a $\mathbb{Q}$-complement of $X$ for any sufficiently large $m\in l_1\mathbb{Z}_{>0}$ and $E_m$ computes $\delta^{\sum w^0_jV_j}_m(X,\Delta)$, where $l_1$ is a fixed sufficiently divisible positive integer depending only on the data $(X,\Delta,\sum w^0_jV_j)$.
    
 If we fix one $w_1^0,\ldots,w^0_a\in\mathbb{Q}_{>0}$ sufficiently close to $w$ such that $\delta^{\sum w^0_jV_j}(X,\Delta)<1$, then $\delta^{\sum w^0_jV_j}_m(X,\Delta)<1$ for any sufficiently large $m$ due to Theorem \ref{thm--bljon}.
Note that there exists a prime divisor $E_m$ over $X$ that computes $\delta^{\sum w^0_jV_j}_m(X,\Delta)$ for any sufficiently divisible $m\in \mathbb{Z}_{>0}$.
Then, $E_m$ is an lc place of $(X,\Delta+\delta^{\sum w^0_jV_j}_m(X,\Delta)((1-\sum_{j=1}^ar_jw^0_j)D_m+\sum_{j=1}^aw^0_jD_j^{(m)}))$ for some $m$-basis type divisor $D_m$ and some basis-type divisor $D_j^{(m)}$ of $V_j$.
Here, $r_j\in\mathbb{Q}_{>0}$ such that $L_j\sim_{\mathbb{Q}}-r_j(K_X+\Delta)$.
If you choose a general ample $\mathbb{Q}$-divisor $H\in|-K_{X}-\Delta|_{\mathbb{Q}}$, then 
$$(X,\Delta+\delta^{\sum w^0_jV_j}_m(X,\Delta)((1-\sum_{j=1}^ar_jw^0_j)D_m+\sum_{j=1}^aw^0_jD_j^{(m)})+(1-\delta^{\sum w^0_jV_j}_m(X,\Delta))H)$$
is a lc pair such that $E_m$ is an lc place.
Fix $\{E_m\}$ as above. By \cite[Lemma 4.24]{Xu}, there exists $N\in\mathbb{Z}_{\ge0}$ depending only on the dimension of $X$ and the coefficients of $\Delta$ such that $E_m$ is an lc place of an $N$-complement of $(X,\Delta)$ for any sufficiently large $m$.

Finally, we claim that \[\lim_{m\to\infty}\frac{A_{X,\Delta}(E_m)}{S_{X,\Delta}^{\sum_{j=1}^aw^0_jV_j}(E_m)}=\delta^{\sum_{j=1}^aw^0_jV_j}(X,\Delta).\]
By Lemma \ref{lem:blum-jonsson} and Theorem \ref{thm--bljon}, we see that for any sufficiently small $\epsilon>0$, there exists $m(\epsilon)\in\mathbb{N}$ such that 
\begin{align*}
S_{X,\Delta,m}^{\sum_{j=1}^aw^0_jV_j}(v)&\le(1+\epsilon)S_{X,\Delta}^{\sum_{j=1}^aw^0_jV_j}(v),\\
\delta_m^{\sum_{j=1}^aw^0_jV_j}(X,\Delta)&\le(1+\epsilon)\delta^{\sum_{j=1}^aw^0_jV_j}(X,\Delta)
\end{align*}
for any divisorial valuation $v$ as Lemma \ref{lem:blum-jonsson}.
Therefore,
\[
\frac{A_{X,\Delta}(E_m)}{S_{X,\Delta}^{\sum_{j=1}^aw^0_jV_j}(E_m)}\le (1+\epsilon)\frac{A_{X,\Delta}(E_m)}{S_{X,\Delta,m}^{\sum_{j=1}^aw^0_jV_j}(E_m)}=(1+\epsilon)\delta^{\sum_{j=1}^aw^0_jV_j}_m(X,\Delta)\le(1+\epsilon)^2\delta^{\sum_{j=1}^aw^0_jV_j}(X,\Delta) 
\]
for any $m\ge m(\epsilon)$.
By definition, we obtain $\frac{A_{X,\Delta}(E_m)}{S_{X,\Delta}^{\sum_{j=1}^aw^0_jV_j}(E_m)}\ge\delta^{\sum_{j=1}^aw^0_jV_j}(X,\Delta)$.
Thus \begin{equation}\label{eq:limit--delta--lc--complements}
\lim_{m\to\infty}\frac{A_{X,\Delta}(E_m)}{S_{X,\Delta}^{\sum_{j=1}^aw^0_jV_j}(E_m)}=\delta^{\sum_{j=1}^aw^0_jV_j}(X,\Delta).
\end{equation}
Again by the continuity of $\delta^{V}(X,\Delta)$ in $w_1,\ldots,w_a$, we see that 
$$\delta^{V}(X,\Delta)=\inf_E\frac{A_{X,\Delta}(E)}{S^{V}_{X,\Delta}(E)},$$
where $E$ runs over all lc places of some $N$-complements of $(X,\Delta)$.
\end{proof}

Proposition~\ref{prop:lc-place} strengthens Lemma~\ref{lem:sequence:Q-complement}
by locating a single quasimonomial valuation that simultaneously
achieves the infimum and is an lc place.

\begin{prop}\label{prop:lc-place}
Suppose that $\delta^{V}(X,\Delta)\le1$.
Then there exist $N\in \mathbb{Z}_{>0}$ depending only on $\mathrm{dim}\,X$ and the coefficients of $\Delta$, and a quasi-monomial valuation $v$ of $X$ such that $$\delta^{V}(X,\Delta)=\frac{A_{X,\Delta}(v)}{S^{V}_{X,\Delta}(v)}$$
and $v$ is an lc place of some $N$-complement of $(X,\Delta)$.    
\end{prop}

\begin{proof}
The argument proceeds in two steps: first we show that the ratio
$A_{X,\Delta}(v)/S^{V}_{X,\Delta}(v)$ factors through a compact set of valuations,
then we find a minimizer in that set.

    Let $\mathcal{B}_i$ be the largest open subscheme $\mathbb{P}(V_i^\vee)^{\mathrm{dim}\,V_i}$ such that for any $(D_1,\ldots ,D_{\mathrm{dim}\,V_i})\in\mathbb{P}(V_i^\vee)^{\mathrm{dim}\,V_i} $, $(D_1,\ldots ,D_{\mathrm{dim}\,V_i})\in \mathcal{B}_i$ if and only if $\frac{1}{\mathrm{dim}\,V_i}\sum_{j=1}^{\mathrm{dim}\,V_i} D_j$ is a basis-type divisor, and then we can set the universal basis-type divisor $\mathcal{D}_i$ on $X\times \mathcal{B}_i$.
    Let $\mathbb{P}:=\mathbb{P}^{h^0(X,-N(K_X+\Delta))-1}$ and then let $\mathcal{H}$ be the universal divisor on $X\times \mathbb{P}$.
On $X\times\mathcal{B}_1\times\ldots\times\mathcal{B}_a\times\mathbb{P}$, we abusively write $\mathcal{D}_j$ and $\mathcal{H}$ as the pullbacks of $\mathcal{D}_j$ and $\mathcal{H}$, respectively.
Set $\mathcal{D}:=\sum_{i=1}^a w_i\mathcal{D}_i$ and $\mathcal{B}:=\mathcal{B}_1\times\ldots\times\mathcal{B}_a$.
Take $N$ as Lemma \ref{lem:sequence:Q-complement}.
By \cite[Corollary 4.10]{kollar-mmp}, take a locally closed subscheme $S\subset \mathcal{B}\times\mathbb{P}$ such that for any $s\in \mathcal{B}\times\mathbb{P}$, $(X,\Delta+\frac{1}{N}\mathcal{H}_s)$ is lc but not klt if and only if $s\in S$.
Furthermore, there exists a surjective morphism $T\to S$ from a smooth scheme of finite type such that $ (X\times T,\Delta\times{T}+\mathcal{D}_{T}+\frac{1}{N}\mathcal{H}_T)$ admits a fiberwise log resolution $\mu\colon \mathcal{Y}\to X\times T$.
Let $\Delta_{\mathcal{Y}}$ be the $\mathbb{Q}$-divisor such that $\mu_*\Delta_{\mathcal{Y}}=\Delta\times{T}$ and $K_{\mathcal{Y}}+\Delta_{\mathcal{Y}}\sim_{\mathbb{Q}}\mu^*(K_{X\times T}+\Delta\times T)$.
Set $\Gamma=\Delta_{\mathcal{Y}}+\frac{1}{N}\mu^*\mathcal{H}_T$.
Let $\mathcal{E}$ be the support of $\mu_*^{-1}(\Delta\times T+\mathcal{D}_T+\mathcal{H}_T)+\mathrm{Ex}(\mu)$ and note that $\mathcal{E}$ is relatively simple normal crossing.
Fix a connected component $T'$ of $T$.
Considering the natural simplicial cone isomorphism 
\[
\mathrm{QM}(\mathcal{Y}_{T'},\mathcal{E}_{T'})\cong\mathrm{QM}(\mathcal{Y}_t,\mathcal{E}_t),
\]
we see that $A_{\mathcal{Y}_{b},\Delta_{\mathcal{Y},b}}(v_t)$ and $v_t(\mathcal{D}_t)$ are independent of $t\in T'$, where $v_t\in \mathrm{QM}(\mathcal{Y}_t,\mathcal{E}_t)$ is the image of $v\in \mathrm{QM}(\mathcal{Y}_{T'},\mathcal{E}_{T'})$.
On the other hand, restricting the above isomorphism to
\[
\mathrm{QM}(\mathcal{Y}_{T'},\Gamma_{T'})\cap \mathcal{DMR}(\mathcal{X}\times{T'},\Delta\times T'+\frac{1}{N}\mathcal{H}_{T'})\cong\mathrm{QM}(\mathcal{Y}_t,\Gamma_t)\cap \mathcal{DMR}(\mathcal{X}_t,\Delta_t+\frac{1}{N}\mathcal{H}_t),
\]
$S_{X,\Delta}(v_t)$ is independent of $t\in T'$, where $v_t\in \mathrm{QM}(\mathcal{Y}_t,\Gamma_t)$ is the image of $v\in \mathrm{QM}(\mathcal{Y}_{T'},\Gamma_{T'})$
by the proof of \cite[Proposition 4.2]{BLX}.
This means that for any $t\in T'$, the map
\[
\mathrm{QM}(\mathcal{Y}_t,\Gamma_t)\cap \mathcal{DMR}(\mathcal{X}_t,\Delta_t+\frac{1}{N}\mathcal{H}_t)\ni v_t\mapsto \frac{A_{X,\Delta}(v_t)}{(1-\rho)S_{X,\Delta}(v_t)+v_t(\mathcal{D}_t)}
\]
factors through $\mathrm{QM}(\mathcal{Y}_{T'},\Gamma_{T'})\cap \mathcal{DMR}(\mathcal{X}\times{T'},\Delta\times T'+\frac{1}{N}\mathcal{H}_{T'})$.
Since $(1-\rho)S_{X,\Delta}(v_t)+v_t(\mathcal{D}_t)$ is continuous on $\mathrm{QM}(\mathcal{Y}_t,\Gamma_t)\cap \mathcal{DMR}(\mathcal{X}_t,\Delta_t+\frac{1}{N}\mathcal{H}_t)$ due to \cite[Proposition 4.5 (ii)]{Xu}, we can find a minimizer $v_0\in \mathrm{QM}(\mathcal{Y}_t,\Gamma_t)\cap \mathcal{DMR}(\mathcal{X}_t,\Delta_t+\frac{1}{N}\mathcal{H}_t)$ of $\frac{A_{X,\Delta}(v_t)}{(1-\rho)S_{X,\Delta}(v_t)+v_t(\mathcal{D}_t)}$. Therefore, the assertion follows from Lemma \ref{lem:sequence:Q-complement}.
\end{proof}

Proposition~\ref{prop:lc-place} provides a quasi-monomial minimizer. For any such minimizer, choosing a compatible basis-type divisor turns the mixed equality into an equality for the ordinary $\delta$-invariant of a boundary pair. Theorem~\ref{thm:finitegeneration:LXZ} makes this reduction precise and applies finite generation for that pair.

\begin{thm}\label{thm:finitegeneration:LXZ}
Suppose that $\delta^{V}(X,\Delta)\le1$ and $v$ is a quasimonomial valuation that computes $\delta^{V}(X,\Delta)$.    
Then, for any basis type divisor $D$ of $V$ compatible with $v$, \[
0<\delta\!\left(X,\,\Delta + \delta^{V}(X,\Delta)  D\right)
    \;=\;
    \frac{(1-\rho)\delta^{V}(X,\Delta)}{1-\delta^{V}(X,\Delta) \rho}\le1
\] 
and $v$ computes $\delta\!\left(X,\,\Delta + \delta^{V}(X,\Delta)  D\right)$.
In particular, $\mathrm{gr}_vR$ is finitely generated. 
\end{thm}

\begin{proof}
    For any divisorial valuation $v'$, we see that
\[
A_{X,\Delta}(v')\ge \delta^{V}(X,\Delta) v'(D)+\delta^{V}(X,\Delta)(1-\rho)S_{X,\Delta}(v').
\]
This implies that $\delta(X,\Delta+\delta^{V}(X,\Delta) D)\ge\frac{(1-\rho)}{(1-\rho\delta^{V}(X,\Delta))}\delta^{V}(X,\Delta)$.
Since \[
A_{X,\Delta}(v)=\delta^{V}(X,\Delta) v(D)+\delta^{V}(X,\Delta)(1-\rho)S_{X,\Delta}(v),
\]
we see that $\delta(X,\Delta+\delta^{V}(X,\Delta) D)=\frac{(1-\rho)}{(1-\rho\delta^{V}(X,\Delta))}\delta^{V}(X,\Delta)$ and hence $v$ computes $\delta(X,\Delta+\delta^{V}(X,\Delta) D)$.
Since $\frac{(1-\rho)}{(1-\rho\delta^{V}(X,\Delta))}\delta^{V}(X,\Delta)\le 1$ and $D\sim_{\mathbb{R}}-\rho(K_X+\Delta)$, we see that $$\mathrm{gr}_v(\oplus_{m\ge0}H^0(X,\mathcal{O}_X(-lm(K_X+\Delta))))$$ is finitely generated by \cite[Theorem 4.4]{LZ}, where $l\in\mathbb{Z}_{>0}$ satisfies that $l(K_X+\Delta)$ is Cartier. By \cite[Proposition 5.1]{FM2}, we obtain the assertion.
\end{proof}

We can now pass from the existence of a quasi-monomial minimizer to the existence of a divisorial one. Moreover, every divisorial minimizer is special with respect to $(X,\Delta)$. This is the input needed later to relate the mixed invariant to special test configurations.

\begin{thm}\label{thm:optimal-destabilizing--conjecture}
    If $\delta^{V}(X,\Delta)\le1$, then there exists a prime divisor $E$ over $X$ that computes $\delta^{V}(X,\Delta)$.
    Furthermore, such $E$ is always special with respect to $(X,\Delta)$.
\end{thm}

\begin{proof}
As Proposition \ref{prop:lc-place}, we take a minimizer $v$ of $\delta^{V}(X,\Delta)\le1$ as a quasi-monomial valuation.
Take $D$ as a basis-type divisor of $V$ compatible with $v$.
By Theorem \ref{thm:finitegeneration:LXZ}, we see that $\delta\!\left(X,\,\Delta + \delta^{V}(X,\Delta)  D\right)
    \;=\;
    \frac{(1-\rho)\delta^{V}(X,\Delta)}{1-\delta^{V}(X,\Delta) \rho}\le 1$ and it is computed by $v$. 
By \cite[Theorem 1.2]{LZ}, we can take a prime divisor $E$ over $X$ that computes $\delta\!\left(X,\,\Delta + \delta^{V}(X,\Delta) D\right)$.
This means that
$$A_{X,\Delta}(E)=\mathrm{ord}_E(\delta^{V}(X,\Delta)D)+\delta^{V}(X,\Delta)(1-\rho)S_{X,\Delta}(E)\le\delta^{V}(X,\Delta)(S(V;E)+(1-\rho)S_{X,\Delta}(E)).$$
By the definition of $\delta^{V}(X,\Delta)$, the above is an equality and hence $E$ computes $\delta^{V}(X,\Delta)$.

If $E$ is an arbitrary prime divisor over $X$ computing $\delta^{V}(X,\Delta)$, then it is easy to see that $E$ is a special valuation.
 Indeed, in the proof of Theorem \ref{thm:finitegeneration:LXZ}, we showed that $E$ computes $\delta(X,\Delta+\delta^{V}(X,\Delta) D)\le1$.
 By \cite[Proposition 4.2]{LZ}, there exists a sufficiently small $\alpha>0$ such that for any $B\in |-K_X-\Delta|_{\mathbb{R}}$, there exists $\Gamma\in |-K_X-\Delta-\alpha B|_{\mathbb{R}}$ such that $(X,\Delta+\alpha B+\Gamma)$ is lc and $A_{X,\Delta+\alpha B+\Gamma}(E)=0$.
 Set $\mathcal{B}:=\overline{B\times\mathbb{G}_m}$ and $\Gamma_{\mathcal{X}}=\overline{\Gamma\times\mathbb{G}_m}$ as the Zariski closures in $\mathcal{X}$, where $\mathcal{X}$ is the test configuration induced by $E$. 
 Then, we see that $(\mathcal{X}_0,\Delta_{\mathcal{X},0}+\alpha\mathcal{B}_0+\Gamma_{\mathcal{X},0})$ is slc by the same argument as \cite[Proposition 4.9]{ABB+}.
 Since we can choose $B$ so that the support of $\mathcal{B}_0$ contains any divisor, we see that $(\mathcal{X}_0,\Delta_0)$ is klt.
\end{proof}

\subsection{Families and construction of the moduli stack}\label{subsec:mixed-families}

We now turn from individual objects to families. We first assume that each divisorial class is represented by a sheaf on the total space and that each linear system is a locally free subsheaf with locally free quotient. This form is convenient for constructing relative basis-type divisors. At the end of the section, we give the formulation which allows these data to descend from an \'etale cover.

\begin{defn}\label{defn:locally-stable--family--genuine-weighted-linear-series}
Let $f\colon (X,\Delta)\to S$ be a locally stable family of log Fano $\mathbb{Q}$-pairs of relative dimension $n$.   
Fix $r^{(j)}_1,r^{(j)}_2\in\mathbb{Z}_{>0}$ and a $\mathbb{Q}$-Cartier divisorial sheaf $L_j$ on $X$ flat over $S$ for $j=1,2,\ldots,a$ such that $r_1^{(j)}(K_{X/S}+\Delta)+r_2^{(j)}L_j\sim 0$ and $r_1^{(j)}(K_{X/S}+\Delta)$ is Cartier.  
Let $V_j\subset f_*L_j$ be a locally free subsheaf of rank $d_j\geq 1$ such that $f_*L_j/V_j$ 
is locally free over $S$. 
Set $r^{(j)}:=\frac{r_1^{(j)}}{r_2^{(j)}}$ and $w_j>0$ such that $\rho:=\sum w_jr^{(j)}<1$.  
Then we set $V:=\sum_{i=1}^aw_iV_i$; its geometric fibers are weighted multi linear series as in Definition~\ref{defn:mixed-delta}.
We say that $f\colon (X,\Delta,V)\to S$ is a {\it locally stable family of log Fano $\mathbb{Q}$-pairs with genuine weighted multi linear series}.
\end{defn}


\begin{lem}\label{lem:lower-semi-conti}
As Definition \ref{defn:locally-stable--family--genuine-weighted-linear-series},
let $f\colon (X,\Delta)\to S$ be a locally stable family of log Fano $\mathbb{Q}$-pairs with a genuine weighted linear systems $V$ over $S$, the spectrum of a DVR $R$. 
Let $\kappa$ be the residue field of $R$ and $K$ the fractional field of $R$.
Then, $\delta^{V_{\kappa}}(X_{\kappa},\Delta_{\kappa})\le \delta^{V_{K}}(X_{K},\Delta_{K})$.
\end{lem}

\begin{proof}
Let $V=\sum_{i=1}^aw_iV_i$.
By \cite[Lemma 7.26]{Xu}, $\delta^{V_{\kappa}}_m(X_{\kappa},\Delta_{\kappa})\le \delta_m^{V_{K}}(X_{K},\Delta_{K})$ for any sufficiently divisible $m\in (\prod_{j=1}^a r_1^{(j)})\mathbb{Z}_{>0}$ and rational weights $w_1,\ldots,w_a>0$ satisfying $\rho<1$. Since $\delta^{V_{\kappa}}_m(X_{\kappa},\Delta_{\kappa})$ and $\delta_m^{V_{K}}(X_{K},\Delta_{K})$ are continuous in $w_1,\ldots,w_a$, we obtain that $\delta^{V_{\kappa}}_m(X_{\kappa},\Delta_{\kappa})\le\delta_m^{V_{K}}(X_{K},\Delta_{K})$ for any $w_1,\ldots,w_a\in\mathbb{R}_{>0}$ with $\rho<1$. Therefore, $\delta^{V_{\kappa}}(X_{\kappa},\Delta_{\kappa})\le \delta^{V_{K}}(X_{K},\Delta_{K})$ by Theorem \ref{thm--bljon}.
\end{proof}

\begin{lem}\label{lem:blumliu}
    Let $f\colon (\mathcal{X},\Delta)\to S$ be a locally stable family of log Fano $\mathbb{Q}$-pairs of dimension $n$, where $\Delta$ is a relative Mumford $\mathbb{Q}$-divisor over a scheme $S$ of finite type over $\mathbbm{k}$. 
Suppose that there exist flat $\mathbb{Q}$-Cartier divisorial sheaves $\mathcal{L}_1,\ldots,\mathcal{L}_a$ such that $\mathcal{L}_j^{[r^{(j)}_2]}\sim_S\mathcal{O}_{\mathcal{X}}(-r^{(j)}_1(K_{\mathcal{X}/S}+\Delta))$ and a locally free subsheaf $\mathcal{V}_j\subset f_*\mathcal{L}_j$ of rank $d_j$ such that $f_*\mathcal{L}_j/\mathcal{V}_j$ is locally free again for any $i=1,\ldots,a$. 
Set $r^{(j)}:=\frac{r^{(j)}_1}{r^{(j)}_2}$ and fix $w_1,\ldots,w_a\in \mathbb{R}_{>0}$ such that $\rho:=\sum_{j=1}^aw_jr^{(j)}<1$ and $\mathcal{V}:=\sum_{j=1}^aw_j\mathcal{V}_j$. Then the map $S\ni s\mapsto \delta_m^{\mathcal{V}_{\bar{s}}}(\mathcal{X}_{\bar{s}},\Delta_{\bar{s}})$ is constructible and lower-semicontinuous for any sufficiently divisible $m\in \mathbb{Z}_{>0}$.
\end{lem}

\begin{proof}
Let $\mathcal{U}^{(j)}_1\subset \mathbb{P}_S(\mathcal{V}_j^\vee)^{d_j}$ be the largest open subset such that for any closed point $t\in\mathbb{P}_S(\mathcal{V}_j^\vee)^{d_j}$, $t\in \mathcal{U}_1$ if and only if $\frac{1}{d_j}\sum_{i=1}^{d_j}D_i$ is a basis-type divisor of $\mathcal{V}_{j,s}$, where $s\in S$ is the corresponding point to $t$ and $(D_1,\ldots,D_{d_j})\in\mathbb{P}(\mathcal{V}_{j,s}^\vee)^{d_j}$ corresponds to $t$.
Then, we can set the universal basis-type $\mathbb{Q}$-divisor $\mathcal{D}^{(j)}\subset \mathcal{X}\times_S\mathcal{U}_1^{(j)}$ of $\mathcal{V}_j$.
On the other hand, the question is local on $S$ and we may fix $N_m\in\mathbb{Z}_{>0}$ such that $N_m=h^0(\mathcal{X}_s,\mathcal{O}_{\mathcal{X}_s}(-m(K_{\mathcal{X}_s}+\Delta_s)))$ for any $s\in S$, which is locally constant by the Kawamata--Viehweg vanishing theorem.
Let $\mathcal{U}_1:=\mathcal{U}^{(1)}_1\times_S\ldots\times_S\mathcal{U}^{(a)}_1$ and $\mathcal{D}^{(j)}\subset\mathcal{X}\times_S\mathcal{U}_1$ denote the pullback of $\mathcal{D}^{(j)}$ abusively.
Set $\mathcal{D}_1:=\sum_{i=1}^aw_i\mathcal{D}^{(i)}$.
Then, we set $\mathcal{U}_2\subset \mathbb{P}_S((f_*\mathcal{O}_{\mathcal{X}}(-m(K_{\mathcal{X}/S}+\Delta)))^\vee)^{N_m}$ as the largest open subset such that for any closed point $t\in\mathbb{P}_S((f_*\mathcal{O}_{\mathcal{X}}(-m(K_{\mathcal{X}/S}+\Delta)))^\vee)^{N_m}$, $t\in \mathcal{U}_2$ if and only if $\frac{1}{mN_m}\sum_{i=1}^{N_m}D_i$ is a basis-type divisor of $\frac1m H^0(\mathcal{X}_s,\mathcal{O}_{\mathcal{X}_s}(-m(K_{\mathcal{X}_s}+\Delta_s)))$, where $s\in S$ is the corresponding point to $t$ and $(D_1,\ldots,D_{N_m})\in\mathbb{P}(H^0(\mathcal{X}_s,\mathcal{O}_{\mathcal{X}_s}(-m(K_{\mathcal{X}_s}+\Delta_s)))^\vee)^{N_m}$ corresponds to $t$.
Then we can set the universal basis-type $\mathbb{Q}$-divisor $\mathcal{D}_2\subset \mathcal{X}\times_S\mathcal{U}_2$.
We abusively write $\mathcal{D}_1$ and $\mathcal{D}_2$ as the pullbacks on $\mathcal{X}\times_S\mathcal{U}_1\times_S\mathcal{U}_2$ of $\mathcal{D}_1$ and $\mathcal{D}_2$ from $\mathcal{X}\times_S\mathcal{U}_1$ and $\mathcal{X}\times_S\mathcal{U}_2$, respectively.
Let $\pi\colon\mathcal{U}_1\times_S\mathcal{U}_2\to S$ be the canonical morphism.
We note that 
\[
\mathcal{U}_1\times_S \mathcal{U}_2\ni t\mapsto \mathrm{lct}(\mathcal{X}_{\pi(t)},\Delta_{\pi(t)};(\mathcal{D}_1)_t+(1-\rho)(\mathcal{D}_2)_t)
\]
is constructible and $\mathrm{lct}(\mathcal{X}_{\pi(\bar{t})},\Delta_{\pi(\bar{t})};(\mathcal{D}_1)_{\bar{t}}+(1-\rho)(\mathcal{D}_2)_{\bar{t}})=\mathrm{lct}(\mathcal{X}_{\pi(t)},\Delta_{\pi(t)};(\mathcal{D}_1)_t+(1-\rho)(\mathcal{D}_2)_t)$ for any $t\in \mathcal{U}_1\times_S \mathcal{U}_2$ by \cite[Lemma 1.42]{Xu}.
Therefore, there exists a locally closed decomposition $\sqcup_{j\in J} B_j\to \mathcal{U}_1\times_S \mathcal{U}_2$ such that $\mathrm{lct}(\mathcal{X}_{\pi(\bar{t})},\Delta_{\pi(\bar{t})};(\mathcal{D}_1)_{\bar{t}}+(1-\rho)(\mathcal{D}_2)_{\bar{t}})$ is independent from $t\in B_j$.
For any non-empty subset $J'\subset J$, we can take constructible subsets $S_{J'}:=(\bigcap_{j'\in J'}\pi(B_{j'}))\setminus\bigcup_{j\in J\setminus J'}\pi(B_j)$.
Note that $\bigcup_{\emptyset\ne J'\subset J}S_{J'}=S$.
For any ${J'}$, 
\[
\delta_m^{\mathcal{V}_{\bar{s}}}(\mathcal{X}_{\bar{s}},\Delta_{\bar{s}})=\inf_{t\in \pi^{-1}(s)}\mathrm{lct}(\mathcal{X}_{\pi(\bar{t})},\Delta_{\pi(\bar{t})};(\mathcal{D}_1)_{\bar{t}}+(1-\rho)(\mathcal{D}_2)_{\bar{t}})
\]
is constant in $s\in S_{J'}$.
This means that $\delta_m^{\mathcal{V}_{\bar{s}}}(\mathcal{X}_{\bar{s}},\Delta_{\bar{s}})$ is constructible.

From now on, we will show that $\delta_m^{\mathcal{V}_{\bar{s}}}(\mathcal{X}_{\bar{s}},\Delta_{\bar{s}})$ is lower-semicontinuous.
By the constructibility of the map, it suffices to check the case where $S$ is a spectrum of a DVR $R$.
By \cite[Theorem 83]{Mat}, we may assume that the residue field $\kappa$ is algebraically closed. 
Let $K$ be the fractional field of $R$ and $\overline{K}$ the algebraically closure of $K$, and let $E_{\overline{K}}$ be the prime divisor over $X_{\overline{K}}$ that computes $\delta_m^{\mathcal{V}_{\overline{K}}}(\mathcal{X}_{\overline{K}},\Delta_{\overline{K}})$. Then there exists a finite extension $K'/K$ such that $X_{K'}$ admits a prime divisor $E_{K'}$ whose base change to $\overline{K}$ coincides with $E_{\overline{K}}$. Let $\overline{R}$ be the integral closure of $R$ in $K'$. For a closed point $s\in\mathrm{Spec}\,\overline{R}$, let $R'$ be the localization of $\overline{R}$ at $s$.
Note that $\kappa$ is isomorphic to the residue field of $R'$.
By \cite[Lemma 1.42]{Xu},  we see that 
\[
\delta_m^{\mathcal{V}_{\overline{K}}}(\mathcal{X}_{\overline{K}},\Delta_{\overline{K}})=\delta_m^{\mathcal{V}_{K'}}(\mathcal{X}_{K'},\Delta_{K'})\ge \delta_m^{\mathcal{V}_{\kappa}}(\mathcal{X}_{\kappa},\Delta_{\kappa}).
\]
Since the left hand side and the right hand side are continuous in $w$, we see that the above inequality also holds for $w\in\mathbb{R}_{>0}$. The proof is now complete.
\end{proof}

\begin{thm}\label{thm:blumliu}
Notations as in Lemma \ref{lem:blumliu}.
Then $S\ni s\mapsto \delta^{\mathcal{V}_{\bar{s}}}(\mathcal{X}_{\bar{s}},\Delta_{\bar{s}})$ is lower-semicontinuous.
\end{thm}

\begin{proof}
    By \cite[Theorem 5.13]{BL}, for any $\epsilon>0$, there exists $m(\epsilon)\in\mathbb{N}$ such that for any $m$ divisible by $m(\epsilon)$, $S_{\mathcal{X}_{\bar{s}},\Delta_{\bar{s}}}(v)-S_{\mathcal{X}_{\bar{s}},\Delta_{\bar{s}},m}(v)\le \epsilon A_{\mathcal{X}_{\bar{s}},\Delta_{\bar{s}}}(v)$ for any $s\in S$ and valuation $v$ on $\mathcal{X}_{\bar{s}}$.
    This shows that
    \[
    \delta^{\mathcal{V}_{\bar{s}}}(\mathcal{X}_{\bar{s}},\Delta_{\bar{s}})^{-1}-\delta^{\mathcal{V}_{\bar{s}}}_m(\mathcal{X}_{\bar{s}},\Delta_{\bar{s}})^{-1}\le (1-\rho)\epsilon.
    \]
    We note that $\delta^{\mathcal{V}_{\bar{s}}}(\mathcal{X}_{\bar{s}},\Delta_{\bar{s}})>0$, which follows from \cite[Lemma 2.6]{BlJ}, $S(v;\mathcal{V}_{\bar{s}})\le \rho T_{\mathcal{X}_{\bar{s}},\Delta_{\bar{s}}}(v)$ for any valuation $v$ of $\mathcal{X}_{\bar{s}}$, and \cite[Theorem 9.14]{BHJ}, and $\delta^{\mathcal{V}_{\bar{s}}}_m(\mathcal{X}_{\bar{s}},\Delta_{\bar{s}})>0$ for any geometric point $\bar s\in S$ and sufficiently divisible $m>0$.
    Furthermore, $\delta^{\mathcal{V}_{\bar{s}}}(\mathcal{X}_{\bar{s}},\Delta_{\bar{s}})\le\frac{n+1}{1-\rho}\alpha(\mathcal{X}_{\bar{s}},\Delta_{\bar{s}})$ by \cite[Lemma 2.6]{BlJ} and the right hand side is bounded from above by \cite[Proposition 5.3]{BL}.
    Thus, there exists a positive constant $C>0$ independent from $s\in S$ such that 
    \[
    \delta_m^{\mathcal{V}_{\bar{s}}}(\mathcal{X}_{\bar{s}},\Delta_{\bar{s}})-\delta^{\mathcal{V}_{\bar{s}}}(\mathcal{X}_{\bar{s}},\Delta_{\bar{s}})\le C\epsilon
    \]
    for any $m$ divisible by $m(\epsilon)$.
    We obtain the conclusion by \cite[Proposition 6.1]{BL} and Lemma \ref{lem:blumliu}.
\end{proof}

For the moduli construction we need openness of the condition $\delta^V\geq\epsilon$, including the case of $\epsilon=1$. Lower semicontinuity alone does not give openness at this nonstrict threshold. We therefore prove that $\min\{1,\delta^V\}$ is also constructible. The bounded complement description provides the required finite stratification, which combined with lower semicontinuity gives the desired openness.

\begin{thm}\label{thm:blumliuxu}
Notations as in Lemma \ref{lem:blumliu}.
Then the map
\[
 S\ni s\mapsto \min\{1,\delta^{\mathcal{V}_{\bar{s}}}(\mathcal{X}_{\bar{s}},\Delta_{\bar{s}})\}
 \]
 is constructible and lower-semicontinuous.
\end{thm}

\begin{proof}
Let $\mathcal{U}^{(j)}\subset \mathbb{P}_S(\mathcal{V}_j^\vee)^{d_j}$ be the largest open subset such that for any closed point $t\in\mathbb{P}_S(\mathcal{V}_j^\vee)^{d_j}$, $t\in \mathcal{U}^{(j)}$ if and only if $\frac{1}{d_j}\sum_{i=1}^{d_j}D_i$ is a basis-type divisor of $\mathcal{V}_{j,t}$, where $s\in S$ is the corresponding point to $t$ and $(D_1,\ldots,D_{d_j})\in\mathbb{P}(\mathcal{V}_{j,s}^\vee)^{d_j}$ corresponds to $t$ for any $1\le j\le a$.
Then we can set the universal basis-type $\mathbb{Q}$-divisor $\mathcal{D}^{(j)}\subset \mathcal{X}\times_S\mathcal{U}^{(j)}$ of $\mathcal{V}_j$.
Set $\mathcal{U}:=\mathcal{U}^{(1)}\times_S\ldots\times_S\mathcal{U}^{(a)}$ and let $\mathcal{D}^{(j)}\subset \mathcal{X}\times_S\mathcal{U}$ denote the pullback of $\mathcal{D}^{(j)}$ abusively.
Set $\mathcal{D}:=\sum_{j=1}^aw_j\mathcal{D}^{(j)}$.
Let $\mathbb{P}:=\mathbb{P}_{\mathcal{U}}((f_{\mathcal{U}})_*(\mathcal{O}_{\mathcal{X}\times_S\mathcal{U}}(-r_1N(K_{\mathcal{X}\times_S\mathcal{U}/\mathcal{U}}+\Delta_{\mathcal{U}})))^\vee)$ and $\mathcal{H}$ the universal divisor on $\mathcal{X}_\mathbb{P}$, where $r_1\in\mathbb{Z}_{>0}$ satisfies that $r_1(K_{\mathcal{X}\times_S\mathcal{U}/\mathcal{U}}+\Delta_{\mathcal{U}})$ is Cartier.
Consider the family $(\mathcal{X}_\mathbb{P},\Delta_{\mathbb{P}}+\mathcal{D}_{\mathbb{P}}+\frac{1}{r_1N}\mathcal{H})\to \mathbb{P}$.
By \cite[Corollary 4.10]{kollar-mmp}, we see that there exists a locally closed subscheme $S'\subset \mathbb{P}$ such that $s\in S'$ if and only if $(\mathcal{X}_s,\Delta_s+\frac{1}{r_1N}\mathcal{H}_s)$ is lc but not klt. 
Furthermore, there exists a surjective morphism $T\to S'$ from a smooth scheme of finite type such that $ (\mathcal{X}_T,\Delta_{T}+\mathcal{D}_{T}+\frac{1}{r_1N}\mathcal{H}_T)$ admits a fiberwise log resolution $\mu\colon \mathcal{Y}\to \mathcal{X}_T$.
Let $\Delta_{\mathcal{Y}}$ be the $\mathbb{Q}$-divisor such that $\mu_*\Delta_{\mathcal{Y}}=\Delta_{T}$ and $K_{\mathcal{Y}}+\Delta_{\mathcal{Y}}\sim_{\mathbb{Q}}\mu^*(K_{\mathcal{X}_T}+\Delta_T)$.
Set $\Gamma=\Delta_{\mathcal{Y}}+\frac{1}{r_1N}\mu^*\mathcal{H}_T$.
Let $\mathcal{E}$ be the support of $\mu_*^{-1}(\Delta_T+\mathcal{D}_T+\mathcal{H}_T)+\mathrm{Ex}(\mu)$ and note that $\mathcal{E}$ is relatively simple normal crossing.
Let $T'$ be an arbitrary connected component of $T$.
Considering the natural simplicial cone isomorphism 
\[
\mathrm{QM}(\mathcal{Y}_{T'},\mathcal{E}_{T'})\cong\mathrm{QM}(\mathcal{Y}_t,\mathcal{E}_t),
\]
we see that $A_{\mathcal{Y}_{b},\Delta_{\mathcal{Y},b}}(v_t)$ and $v_t(\mathcal{D}_t)$ are independent of $t\in T'$, where $v_t\in \mathrm{QM}(\mathcal{Y}_t,\mathcal{E}_t)$ is the image of $v\in \mathrm{QM}(\mathcal{Y}_{T'},\mathcal{E}_{T'})$.
On the other hand, restricting the above isomorphism to
\[
\mathrm{QM}(\mathcal{Y}_{T'},\mathcal{E}_{T'})\cap \mathcal{DMR}\left(\mathcal{X}_{T'},\Delta_{T'}+\frac{1}{r_1N}\mathcal{H}_{T'}\right)\cong\mathrm{QM}(\mathcal{Y}_t,\mathcal{E}_t)\cap \mathcal{DMR}\left(\mathcal{X}_t,\Delta_t+\frac{1}{r_1N}\mathcal{H}_t\right),
\]
$S_{\mathcal{X}_t,\Delta_t}(v_t)$ is independent of the choice of $t\in T'$, where $v_t\in \mathrm{QM}(\mathcal{Y}_t,\mathcal{E}_t)\cap \mathcal{DMR}\left(\mathcal{X}_t,\Delta_t+\frac{1}{r_1N}\mathcal{H}_t\right)$ is the image of $v\in \mathrm{QM}(\mathcal{Y}_{T'},\mathcal{E}_{T'})\cap \mathcal{DMR}\left(\mathcal{X}_{T'},\Delta_{T'}+\frac{1}{r_1N}\mathcal{H}_{T'}\right)$
by the proof of \cite[Proposition 4.2]{BLX}.

For any closed point $t\in T$, set 
\[
d_t:=\inf\left\{\frac{A_{\mathcal{X}_t,\Delta_t}(v)}{(1-\rho)S_{\mathcal{X}_t,\Delta_t}(v)+v(\mathcal{D}_t)}\middle| \text{$v\in \mathrm{Val}^*_{\mathcal{X}_t}$ and $A_{\mathcal{X}_t,\Delta_t+\frac{1}{r_1N}\mathcal{H}_t}(v)=0$}\right\}.
\]
Note that $d_t \geq \min\bigl\{1,\, \delta^{V_t}(\mathcal{X}_t,\Delta_t)\bigr\}$ by definition of $\delta^{V}$.
Let $\pi\colon T\to S$ be the canonical morphism.
By Lemma \ref{lem:sequence:Q-complement}, if $s\in S$ is a closed point, then $\min\{1,\delta^{\mathcal{V}_{s}}(\mathcal{X}_s,\Delta_s)\}$ equals the infimum of $\{1\}\cup\{d_t\}_{t\in \pi^{-1}(s)}$.
By what we have shown, $d_t$ is locally constant on $T$ and thus we can decompose $S$ into finitely many locally closed irreducible subsets $S_j$ such that $\min\{1,\delta^{\mathcal{V}_{s}}(\mathcal{X}_s,\Delta_s)\}$ is independent of any closed point $s\in S_j$ (cf.~the last part of the proof of \cite[Proposition 4.3]{BLX}). 
By Theorem \ref{thm:blumliu}, we see that the map
\[
 S\ni s\mapsto \min\{1,\delta^{\mathcal{V}_{\bar{s}}}(\mathcal{X}_{\bar{s}},\Delta_{\bar{s}})\}
 \]
 is constructible and lower-semicontinuous.
\end{proof}

We now give the family definition used in the moduli stack. 
We therefore encode the linear system by the projectivization of its quotient in the space of sections. This description is unchanged when a representative sheaf is tensored with a line bundle from the base, and allows the local linear system data to descend.

\begin{defn}
Let $f\colon (\mathcal{X},\Delta)\to S$ be a locally stable family of log Fano $\mathbb{Q}$-pairs of dimension $n$.
Take $\lambda_1,\ldots,\lambda_a\in \mathbf{W}^\mathbb{Q}\mathbf{Pic}_{\mathcal{X}/S}(S)$ sections and consider $\mathbb{P}(f_*\lambda_j)$ for $j=1,\ldots,a$.
Consider $\mathcal{Q}_j\subset \mathbb{P}_S(f_*\lambda_j)$ a closed subscheme flat over $S$.
Take $r^{(j)}_1,r^{(j)}_2\in\mathbb{Z}_{>0}$ such that $\lambda_{j}^{[r_2^{(j)}]}\sim_{S}-r_1^{(j)}(K_{\mathcal{X}/S}+\Delta)$.
Suppose that for some \'etale surjective morphism $T\to S$ such that $\lambda_{j,T}$ is represented by a divisorial sheaf and there exists a locally free sheaf $\mathcal{V}_j$ of rank $d_j$ such that $f_{T*}\lambda_{j,T}/\mathcal{V}_j$ is locally free and $\mathcal{Q}_{j,T}=\mathbb{P}_T(f_{T*}\lambda_{j,T}/\mathcal{V}_j)$.
We say that $f\colon (\mathcal X,\Delta;(\mathcal{Q}_j)_{j=1}^a,(\lambda_j)_{j=1}^a)\to S$ is a {\it locally stable family of log Fano $\mathbb{Q}$-pairs with linear systems}.
Fix $w_1\ldots,w_a\in\mathbb{R}_{>0}$.
Then, we say that $f\colon (\mathcal X,\Delta;\sum_{j=1}^aw_j\mathcal{Q}_j)\to S$ is a {\it locally stable family of log Fano $\mathbb{Q}$-pairs with weighted linear systems} such that the pullback of $f\colon (\mathcal X,\Delta;\sum_{j=1}^aw_j\mathcal{Q}_j)\to S$ via $T\to S$ coincides with $f\colon (\mathcal X_T,\Delta_T;\sum_{j=1}^aw_j\mathcal{V}_j)\to S$.
\end{defn}
In the above definition, we see that if $\lambda_j$ is represented by a divisorial sheaf, then $\mathcal{Q}_j\cong\mathbb{P}_S(f_{*}\lambda_{j}/\mathcal{V}_j)$ for some locally free subsheaf $\mathcal{V}$ of $f_{*}\lambda_{j}$ such that $f_{*}\lambda_{j}/\mathcal{V}_j$ is locally free again.
Indeed, $H^1(\mathcal{X}_{\bar{s}},\lambda_{j,\bar s})=0$ by the Kawamata-Viehweg vanishing theorem and hence $f_{*}\lambda_{j}$ is a locally free sheaf if let $\lambda_j$ denote the sheaf representing the class.
Since geometric fibers of $\mathcal Q_j$ are projective spaces, $H^1(\mathcal{Q}_j,\mathcal{O}_{\mathbb{P}_S(f_{*}\lambda_{j})}(1)|_{\mathcal{Q}_j})=0$.
Let $\pi\colon \mathbb{P}_S(f_{*}\lambda_{j})\to S$ be the canonical morphism.
Therefore,  $(\pi|_{\mathcal{Q}_j})_*\mathcal{O}_{\mathbb{P}_S(f_{*}\lambda_{j})}(1)|_{\mathcal{Q}_j}$ is a locally free sheaf and we see that $\mathbb{P}_S((\pi|_{\mathcal{Q}_j})_*\mathcal{O}_{\mathbb{P}_S(f_{*}\lambda_{j})}(1)|_{\mathcal{Q}_j})\cong\mathcal{Q}_j$.
Setting $\mathcal{V}_j$ as the kernel of $f_{*}\lambda_{j}\to (\pi|_{\mathcal{Q}_j})_*\mathcal{O}_{\mathbb{P}_S(f_{*}\lambda_{j})}(1)|_{\mathcal{Q}_j}$, we obtain the assertion.

We now fix the numerical data and impose the geometric fiber condition $\delta^V\geq\epsilon$. The isomorphisms in the following definition preserve both the relative divisorial classes and the projective subspaces encoding the linear systems. In particular, the chosen representatives of the divisorial classes are not part of the moduli data.

\begin{defn}
Fix $n,a,d_1,\ldots,d_a,r_1^{(1)},\ldots,r_1^{(a)},r_2^{(1)},\ldots,r_2^{(a)}\in \mathbb{Z}_{>0}$, $c,v\in\mathbb{Q}_{>0}$,  $w_1,\ldots,w_a\in\mathbb{R}_{>0}$, and $\epsilon \in(0,1]$.
Assume that $\rho:=\sum_{j=1}^a w_jr_1^{(j)}/r_2^{(j)}<1$.

Let $\mathcal{M}^{\mathrm{Fano}}_{a,d_j,n,c,r^{(j)}_1,r^{(j)}_2,v,w_j,\epsilon}$ be the moduli stack such that for any scheme $S$, $\mathcal{M}^{\mathrm{Fano}}_{a,d_j,n,c,r^{(j)}_1,r^{(j)}_2,v,w_j,\epsilon}(S)$ is the following collection:
    \[
    \left\{
\pi\colon(\mathcal{X},\Delta;(\mathcal{Q}_j)_{j=1}^a,(\lambda_j)_{j=1}^a)\to S
\;\middle|
\begin{array}{rl}
(i)&\text{$\pi\colon (\mathcal X,\Delta;(\mathcal{Q}_j)_{j=1}^a,(\lambda_j)_{j=1}^a)\to S$ is a locally stable family}\\
&\text{of log Fano $\mathbb{Q}$-pairs with linear systems of relative dim $n$,}\\
(ii)&\text{$\lambda_j\in\mathbf{W}^{\mathbb{Q}}\mathbf{Pic}_{\mathcal{X}/S}(S)$ such that $\lambda_j^{[r_2^{(j)}]}\sim_S-r^{(j)}_1(K_{\mathcal{X}/S}+\Delta)$}\\
&\text{and $\mathcal{Q}_{j,\bar{s}}\subset\mathbb{P}(H^0(\mathcal{X}_{\bar{s}},\lambda_{j,\bar{s}}))$ is isomorphic to}\\
&\text{$\mathbb{P}(H^0(\mathcal{X}_{\bar{s}},\lambda_{j,\bar{s}})/\mathcal{V}_{j,\bar{s}})$, where $\mathcal{V}_{j,\bar{s}}$ is $d_j$-dimensional subspace}\\
(iii)&\text{$\delta^{\sum_{j=1}^aw_j\mathcal{V}_{j,\bar{s}}}(\mathcal X_{\bar{s}},\Delta_{\bar{s}})\ge\epsilon$ for any geometric point $\bar{s}\in S$,}\\
(iv)&\text{$\mathrm{vol}(-(K_{\mathcal{X}_{\bar{s}}}+\Delta_{\bar{s}}))=v$ for any geometric point $\bar{s}\in S$,}\\
(v)&\text{$\Delta=c\mathscr{D}$ for some K-flat relative Mumford divisor $\mathscr{D}$.}
\end{array}\right\}.
    \]
Here, we set an isomorphism $\varphi$ from $\pi_1\colon(\mathcal{X}^1,\Delta^1;(\mathcal{Q}^1_j)_{j=1}^a,(\lambda^1_j)_{j=1}^a)\to S$ to $\pi_2\colon(\mathcal{X}^2,\Delta^2;(\mathcal{Q}^2_j)_{j=1}^a,(\lambda^2_j)_{j=1}^a)\to S\in \mathcal{M}^{\mathrm{Fano}}_{a,d_j,n,c,r^{(j)}_1,r^{(j)}_2,v,w_j,\epsilon}(S)$ as an isomorphism $\varphi\colon (\mathcal{X}^1,\Delta^1)\to (\mathcal{X}^2,\Delta^2)$ of locally stable families over $S$ such that $\varphi^*\lambda^2_j\sim_S\lambda^1_j$ and that induces an isomorphism $\mathbb{P}_{S}(\pi_{1*}\lambda^1_j)\cong\mathbb{P}_{S}(\pi_{2*}\lambda^2_j)$ that maps $\mathcal{Q}_j^1$ to $\mathcal{Q}_j^2$.  
\end{defn}

We can check that $\mathcal{M}^{\mathrm{Fano}}_{a,d_j,n,c,r^{(j)}_1,r^{(j)}_2,v,w_j,\epsilon}$ is indeed a stack. 
When $\epsilon=1$, set \[\mathcal{M}^{\mathrm{Kss}}_{a,d_j,n,c,r^{(j)}_1,r^{(j)}_2,v,w_j}:=\mathcal{M}^{\mathrm{Fano}}_{a,d_j,n,c,r^{(j)}_1,r^{(j)}_2,v,w_j,\epsilon}.\]

We check that sufficiently divisible choices of the integers expressing the proportionality of the divisorial classes give the same stack.

\begin{thm}\label{thm:K-moduli-construction}
Fix $n,a,d_1,\ldots,d_a\in \mathbb{Z}_{>0}$, $c,v,r^{(1)},\ldots,r^{(a)}\in\mathbb{Q}_{>0}$, $\epsilon \in(0,1]$, and $w_1,\ldots,w_a\in\mathbb{R}_{>0}$.   
Assume that $\rho:=\sum_{j=1}^a w_jr^{(j)}<1$. Then, set $r_1^{(1)},\ldots,r_1^{(a)},r_2^{(1)},\ldots,r_2^{(a)}\in \mathbb{Z}_{>0}$ such that 
$\frac{r_1^{(j)}}{r_2^{(j)}}=r^{(j)}$ sufficiently divisible as Proposition \ref{prop--bddness} and
$\mathcal{M}^{\mathrm{Fano}}_{a,d_j,n,c,r^{(j)}_1,r^{(j)}_2,v,w_j,\epsilon}$ is an Artin stack of finite type over $\mathbbm{k}$ with affine diagonal. 

Furthermore, the stack structure of $\mathcal{M}^{\mathrm{Fano}}_{a,d_j,n,c,r^{(j)}_1,r^{(j)}_2,v,w_j,\epsilon}$ is independent of the choice of sufficiently divisible $r_1^{(1)},\ldots,r_1^{(a)},r_2^{(1)},\ldots,r_2^{(a)}$.
\end{thm}

\begin{proof}
By Proposition \ref{prop--bddness}, \cite[Lemma 2.25]{birkar-compl}, \cite[Theorem 1.1]{kollar-eff-basepoint-free} and \cite[Lemma 7.1]{fujino-eff-slc}, we see that there exist $l\in\mathbb{Z}_{>0}$ such that $-l(K_X+\Delta)$ is a very ample Cartier divisor for any object $(X,\Delta,(V_j)_{j=1}^a,(L_j)_{j=1}^a)\in \mathcal{M}^{\mathrm{Fano}}_{a,d_j,n,c,r^{(j)}_1,r^{(j)}_2,v,w_j,\epsilon}(\mathbbm{k})$, where $V_j$ is the corresponding subspace.
Furthermore, there are only finitely many possibilities of the Hilbert polynomial of $(X,\Delta)$ with respect to $-l(K_X+\Delta)$ by \cite[Lemma 3.9]{HH}.
There are also only finitely many possibilities of the Hilbert polynomial of $L_j$ with respect to $-l(K_X+\Delta)$ by \cite[Lemma 3.9]{Hat26}.
By boundedness, there are only finitely many possibilities of $\Delta\cdot (-(K_X+\Delta))^{n-1}$.
For any polynomials $h_1,h^{(1)}_2,\ldots,h^{(a)}_2\in\mathbb{Q}[T]$ and $d'\in \mathbb{Q}_{\ge0}$, let $\mathcal{M}^{\mathrm{Fano}}_{h_1,h^{(j)}_2,d'}$ be the following substack of $\mathcal{M}^{\mathrm{Fano}}_{a,d_j,n,c,r^{(j)}_1,r^{(j)}_2,v,w_j,\epsilon}$ such that for any scheme $S$, $\mathcal{M}^{\mathrm{Fano}}_{h_1,h^{(j)}_2,d'}(S)$ is the following collection:
    \[
    \left\{
\pi\colon(\mathcal{X},\Delta;(\mathcal{Q}_j)_{j=1}^a,(\lambda_j)_{j=1}^a)\to S
\;\middle|
\begin{array}{rl}
&\text{$\chi(\mathcal{X}_{\bar s},\mathcal{O}_{\mathcal{X}_{\bar s}}(-ml(K_{\mathcal{X}_{\bar s}}+\Delta_{\bar s})))=h_1(m)$,}\\
&\text{$\Delta_{\bar s}\cdot (-(K_X+\Delta))^{n-1}=d'$ and}\\
&\text{$\chi(\mathcal{X}_{\bar s},\lambda_{j,{\bar s}}(-ml(K_{\mathcal{X}_{\bar s}}+\Delta_{\bar s})))=h^{(j)}_2(m)$}\\
&\text{for any geometric point $s\in S$.}
\end{array}\right\}.
    \]
Then $\mathcal{M}^{\mathrm{Fano}}_{h_1,h^{(j)}_2,d'}$ is an open and closed substack. Hence, it suffices to show that $\mathcal{M}^{\mathrm{Fano}}_{h_1,h^{(j)}_2,d'}$ is an Artin stack of finite type with affine diagonal.

Let $\pi_{\mathcal{U}}\colon\mathcal{U}\to\mathbf{Hilb}_{\mathbb{P}^{h_1(1)-1}}^{h_1}$ be the universal family.
Take $U\subset \mathbf{Hilb}_{\mathbb{P}^{h_1(1)-1}}^{h_1}$ the largest open subset such that if $u\in U$, then $\mathcal{X}_u$ is normal and Cohen-Macaulay.
Set $H:=\mathbf{KDiv}^{c^{-1}l^{n-1}d'}_{\mathcal{U}_U/U}$. 
Let $\iota\colon \mathcal{U}\hookrightarrow \mathbb{P}^{h_1(1)-1}_{\mathbf{Hilb}_{\mathbb{P}^{h_1(1)-1}}^{h_1}}$ be the canonical closed immersion.
Let $\mathfrak{D}$ denote the universal K-flat relative Mumford divisor on $\mathcal{U}_H$.
By \cite[Corollary 3.22]{kollar-moduli} and \cite[Theorem 3.11]{HK}, we can take a locally closed subset $U_1\subset H$ such that for any morphism $g\colon T\to H$ from a scheme, $g$ factors through $U_1$ if and only if the universal hull $\omega_{\mathcal{X}_T/T}^{[m]}(mc\mathfrak{D}_T)$ exists for any $m\in\mathbb{Z}$ and $\iota_T^*\mathcal{O}(1)\sim_T\omega_{\mathcal{U}_T/T}^{[-l]}(-cl\mathfrak{D}_T)$ and $\kappa(t)^{\oplus h_1(1)}\to H^0(\mathcal{U}_t,\omega_{\mathcal{U}_t}^{[-l]}(-cl\mathfrak{D}_t))$ is isomorphism for any $t\in T$, which is induced by the linear equivalence $\iota_T^*\mathcal{O}(1)\sim_T\omega_{\mathcal{U}_T/T}^{[-l]}(-cl\mathfrak{D}_T)$. 
Since the klt condition is open (cf.~\cite[Corollary 4.10]{kollar-moduli}), there exists the largest open subscheme $U_2\subset U_1$ such that $(\mathcal{U}_{\bar{u}},c\mathfrak{D}_{\bar{u}})$ is klt for any geometric point $\bar{u}\in U$.
Consider $Q^{(j)}:=\mathbf{Quot}^{\mathcal{O}(-1)^{\oplus h^{(j)}_2(1)},h^{(j)}_2}_{\mathcal{U}_{U_2}/U_2}$.
Let $Q:=Q^{(1)}\times_{U_2}\ldots\times_{U_2}Q^{(a)}$ and let $\mathfrak{L}_j$ on $\mathcal{U}_{Q}$ be the pullback of universal quotient sheaf over $\mathcal{U}_{Q^{(j)}}$.
By the argument of the proof of \cite[Theorem 3.5]{Hat26}, we see that there exists a locally closed subscheme $Q_1\subset Q$ such that for any morphism $g\colon T\to Q$ from a scheme, $g$ factors through $Q_1$ if and only if $\mathfrak{L}_{j,T}$ is a $\mathbb{Q}$-Cartier divisorial flat sheaf over $T$ and the natural homomorphism $\kappa(t)^{\oplus h^{(j)}_2(1)}\to H^0(\mathcal{U}_t,\mathfrak{L}_{j,t}(1))$ is isomorphic for any $t\in T$ and $j=1,\ldots,a$.
By \cite[Theorem 9.40 and Corollary 3.22]{kollar-moduli}, there exists a locally closed subscheme $Q_2\subset Q_1$ such that for any morphism $g\colon T\to Q_1$ from a scheme, $g$ factors through $Q_2$ if and only if $r^{(j)}_2\mathfrak{L}_{j,T}\sim_T\omega_{\mathcal{U}_T/T}^{[-r^{(j)}_1]}(-cr_1\mathfrak{D}_T)$.
By the Kawamata-Viehweg vanishing theorem and \cite[III, Theorem 12.11]{Ha}, we see that $\pi_{\mathcal{U}_{Q_2}*}(\mathfrak{L}_{j,Q_2})$ is a locally free sheaf of rank $h^{(j)}_2(0)$.
Consider $G_j:=\mathbf{Grass}_{Q_2}(\pi_{\mathcal{U}_{Q_2}*}(\mathfrak{L}_{j,Q_2}),h^{(j)}_2(0)-d_j)$ and set $G:=G_1\times_{Q_2}\ldots\times_{Q_2}G_a$.
Let $\mathfrak{Q}_j$ denote the pullback of the universal projective subspaces.
By Theorem \ref{thm:blumliuxu} combined with the fact that a normalization morphism of schemes of finite type over $\mathbbm{k}$ is finite, we see that there exists an open subset $W\subset G$ such that for any geometric point $\bar{u}\in U$, $\delta^{\sum_{j=1}^aw_j\mathfrak{Q}_{j,\bar{u}}}(\mathcal{U}_{\bar{u}},c\mathfrak{D}_{\bar{u}})\ge\epsilon$ if and only if $\bar{u}\in W$.
 Since $W$ admits a natural action of $\mathrm{PGL}(h_1(1))\times \mathrm{PGL}(h^{(1)}_2(1))\times \ldots\times\mathrm{PGL}(h^{(a)}_2(1))$, we can consider $$[W/\mathrm{PGL}(h_1(1))\times \mathrm{PGL}(h^{(1)}_2(1))\times \ldots\times\mathrm{PGL}(h^{(a)}_2(1))].$$
 It is easy to check that this stack is isomorphic to $\mathcal{M}^{\mathrm{Fano}}_{h_1,h^{(j)}_2,d'}$ by a standard argument.

 Finally, we show that the stack structure is independent of the choice of $r_1^{(1)},\ldots,r_1^{(a)},r_2^{(1)},\ldots,r_2^{(a)}$.
 Indeed, fix sufficiently divisible $r_1^{(1)},\ldots,r_1^{(a)},r_2^{(1)},\ldots,r_2^{(a)}$ and consider $\mathcal{M}^{\mathrm{Fano}}_{a,d_j,n,c,mr^{(j)}_1,mr^{(j)}_2,v,w_j,\epsilon}$ for any $m\in\mathbb{Z}_{>0}$.
 It is easy to see that there exists a canonical morphism $\mathcal{M}^{\mathrm{Fano}}\to \mathcal{M}^{\mathrm{Fano}}_{a,d_j,n,c,mr^{(j)}_1,mr^{(j)}_2,v,w_j,\epsilon}$.
 On the other hand, take an arbitrary family $\pi\colon(\mathcal{X},\Delta;(\mathcal{Q}_j)_{j=1}^a,(\lambda_j)_{j=1}^a)\to S$ that is an object of $\mathcal{M}^{\mathrm{Fano}}_{a,d_j,n,c,mr^{(j)}_1,mr^{(j)}_2,v,w_j,\epsilon}(S)$ for any scheme $S$.
 Replacing $S$ with its \'etale cover, we may assume that $\lambda_j$ is represented by a sheaf $\mathcal{L}_l$ for any $1\le j\le a$.
 By \cite[Lemma 2.21]{Hat26}, since $\mathcal{O}_{\mathcal{X}}(-mr^{(j)}_1(K_{\mathcal{X}/S}+\Delta))[\otimes]\mathcal{L}_j^{[-mr^{(j)}_2]}\sim_S\mathcal{O}_{\mathcal X}$ and $-r^{(j)}_1(K_{\mathcal{X}_{s}}+\Delta_s)\sim r^{(j)}_2\mathcal{L}_{j,s}$, we see that $\mathcal{O}_{\mathcal{X}}(r^{(j)}_1(K_{\mathcal{X}/S}+\Delta))[\otimes]\mathcal{L}_j^{[r^{(j)}_2]}\sim_S\mathcal{O}_{\mathcal X}$.
 This means that the canonical morphism $\mathcal{M}^{\mathrm{Fano}}\to \mathcal{M}^{\mathrm{Fano}}_{a,d_j,n,c,mr^{(j)}_1,mr^{(j)}_2,v,w_j,\epsilon}$ has a quasi-inverse. This completes the proof.
\end{proof}

For the later construction of the $\Theta$-stratification, we need a quotient presentation with a single projective linear group. The extra groups introduced to choose presentations of the divisorial sheaves act freely on their parameter space. We record how to remove these factors and descend the universal data.

\begin{rem}\label{rem:tilde-W-construction}
The group $\mathrm{PGL}(h^{(1)}_2(1))\times \ldots\times\mathrm{PGL}(h^{(a)}_2(1))$ freely acts on $Q_2$ since the isomorphism groups of divisorial sheaves are isomorphic to $\mathbb{G}_m$.
Therefore, we can consider the algebraic space $\widetilde{Q_2}:=Q_2/\mathrm{PGL}(h^{(1)}_2(1))\times \ldots\times\mathrm{PGL}(h^{(a)}_2(1))$.
By the proof of \cite[Theorem 3.5]{Hat26}, we see that $\widetilde{Q_2}\subset\mathbf{W}^{\mathbb{Q}}\mathbf{Pic}_{\mathcal{U}_{U_2}/U_2}\times_{U_2}\ldots\times_{U_2}\mathbf{W}^{\mathbb{Q}}\mathbf{Pic}_{\mathcal{U}_{U_2}/U_2}$ is an open subscheme, where the right hand side is the $a$-th self fiber product. Hence, $\widetilde{Q_2}$ is quasi-projective due to Theorems \ref{thm:K-flat-moduli} and \ref{thm:q-cartier-picard}.
By \cite[Proposition 7.1]{GIT}, we see that there exists a quasi-projective scheme $\widetilde{W}$ such that $\widetilde{W}=W/\mathrm{PGL}(h^{(1)}_2(1))\times \ldots\times\mathrm{PGL}(h^{(a)}_2(1))$ as a quotient of a principal fiber bundle.
Indeed, $G$ admits a $\mathrm{PGL}(h_1(1))\times \mathrm{PGL}(h^{(1)}_2(1))\times \ldots\times\mathrm{PGL}(h^{(a)}_2(1))$-linearlized ample line bundle $L$ using the relative ample line bundle $-K_{G/Q_2}$ over $Q_2$.
Thus, $[W/\mathrm{PGL}(h_1(1))\times \mathrm{PGL}(h^{(1)}_2(1))\times \ldots\times\mathrm{PGL}(h^{(a)}_2(1))]\cong [\widetilde{W}/\mathrm{PGL}(h_1(1))]$.
$L$ also can be descended to a $\mathrm{PGL}(h_1(1))$-linearlized ample line bundle $M$ on (see \cite[Proposition 7.1]{GIT}).
By \cite[Proposition 1.7]{GIT}, we can take a $\mathrm{PGL}(h_1(1))$-equivariant immersion of $\widetilde{W}\hookrightarrow\mathbb{P}^N$ for some $N\in \mathbb{Z}_{>0}$ using some exponent of $M$.
Let $\pi_{\mathcal{U}_{W}}\colon (\mathcal{U}_W,c\mathfrak{D}_{W})\to W$ be the universal family with the universal $\mathbb{Q}$-Cartier divisorial sheaves $\mathfrak{L}_{j,W}$ and the universal projective subspaces  $\mathfrak{Q}_{j,W}\subset \mathbb{P}(\pi_{\mathcal{U}_{W}*}(\mathfrak{L}_{j,W}))$.
Using \cite[Proposition 1.7]{GIT} again, we can descend $\pi_{\mathcal{U}_{W}}\colon (\mathcal{U}_W,c\mathfrak{D}_{W})\to W$ to $\pi_{\mathcal{U}_{\widetilde{W}}}\colon (\mathcal{U}_{\widetilde{W}},c\mathfrak{D}_{\widetilde{W}})\to \widetilde{W}$ the locally stable family of log Fano pairs.
Furthermore, we can descend $\mathfrak{L}_{j,W}$ to $\Lambda_j\in \mathbf{W}^\mathbb{Q}\mathbf{Pic}_{\mathcal{U}_{\widetilde{W}}/\widetilde{W}}(\widetilde{W})$.
Let $\mathbb{P}_{\widetilde{W}}(\pi_{\mathcal{U}_{\widetilde W},*}\Lambda_j)$ and note that $\mathbb{P}_{\widetilde{W}}(\pi_{\mathcal{U}_{\widetilde W},*}\Lambda_j)$ is equivalent to the descent datum defined by $\mathbb{P}_W(\pi_{\mathcal{U}_{W}*}(\mathfrak{L}_{j,W}))$.
Moreover, the descent datum defined by $\mathcal{Q}_j$ defines a closed subscheme $\mathfrak{P}_j\subset \mathbb{P}_{\widetilde{W}}(\pi_{\mathcal{U}_{\widetilde W},*}\Lambda_j)$, which is flat over $\widetilde{W}$.
We denote $\pi_{\mathcal{U}_{\widetilde{W}}}\colon (\mathcal{U}_{\widetilde{W}},c\mathfrak{D}_{\widetilde{W}},(\mathfrak{P}_j)_{j=1}^a,(\Lambda_j)_{j=1}^a)\to \widetilde{W}$ the universal family over $\widetilde{W}$.
\end{rem}

\section{Equivariant criteria for K-stability}\label{sec:Zhuang}
In this section, we fix a field $K$ of characteristic zero, not necessarily algebraically closed, and a log Fano $\mathbb{Q}$-pair with weighted linear system $(X,\Delta;V=\sum_{i=1}^a w_iV_i)$ as in Definition~\ref{defn:mixed-delta}. Let $\overline{K}$ be an algebraic closure of $K$. In general, we have
\[
\delta^{V_{\overline{K}}}(X_{\overline{K}},\Delta_{\overline{K}})\leq\delta^V(X,\Delta).
\]
For the arguments in the next section, we need to detect geometric instability by divisors defined over $K$, whilst preserving a given group action. Theorem~\ref{thm:zhuang} gives this equivariant form of the valuative criterion in the range where the geometric mixed invariant is less than $1$. In particular, taking $G$ to be trivial shows that K-semistability can be checked after passing to $\overline{K}$. The proof follows the approach of \cite{Zhuang}. At finite level, the mixed invariant is the invariant of a weighted multi linear series, so the equivariant result for such series applies directly. The additional step is to pass to the mixed limit without losing equivariance property. The latter follows from the uniform estimate of Lemma~\ref{lem:blum-jonsson}. Finally, a uniform approximation of the normalized $S$-invariants treats real weights.

\begin{thm}\label{thm:zhuang}
Suppose a linear algebraic group $G$ over $K$ acts on $(X,\Delta,V)$ with $\delta^{V_{\overline{K}}}(X_{\overline{K}},\Delta_{\overline{K}})~<~1$. Then $\delta^V(X,\Delta)=\delta^{V_{\overline{K}}}(X_{\overline{K}},\Delta_{\overline{K}})=\inf_E\frac{A_{X,\Delta}(E)}{S^{V}_{X,\Delta}(E)}$, where $E$ runs over all $G$-invariant geometrically irreducible prime divisors over $X$.
\end{thm}

\begin{proof}
First, we deal with the case where all $w_i\in\mathbb{Q}$. 
Set $$\mathcal{V}_m=V+\frac{1-\rho}{m}H^0(X,\mathcal{O}_{X}(-m(K_X+\Delta)))$$ for any sufficiently divisible $m$, where we set $\rho$ as Definition \ref{defn:mixed-delta}.
Then we note that $\delta_m^{V_{\overline{K}}}(X_{\overline{K}},\Delta_{\overline{K}})=\delta(X_{\overline{K}},\Delta_{\overline{K}},\mathcal{V}_{m,{\overline{K}}})$ for any sufficiently divisible $m>0$.
For any sufficiently large and divisible $m>0$, $\delta(X_{\overline{K}},\Delta_{\overline{K}},\mathcal{V}_{m,{\overline{K}}})<1$ due to Theorem \ref{thm--bljon}.
By \cite[Theorem 4.61]{Xu}, there exists a $G$-invariant geometrically irreducible prime divisor $E_m$ over $X$ that computes $\delta(X_{\overline{K}},\Delta_{\overline{K}},\mathcal{V}_{m,{\overline{K}}})$.
Then, by the definition of
$\delta^{V_{\overline{K}}}(X_{\overline{K}},\Delta_{\overline{K}})$,
\[
\delta^{V_{\overline{K}}}(X_{\overline{K}},\Delta_{\overline{K}})
\leq
\frac{A_{X,\Delta}(E_m)}
     {S^{V}_{X,\Delta}(E_m)}.
\]
On the other hand, for any $\epsilon>0$, Lemma~\ref{lem:blum-jonsson} shows that,
for every sufficiently large $m$,
\[
S^{V}_{X,\Delta,m}(E_m)
\leq
(1+\epsilon)S^{V}_{X,\Delta}(E_m).
\]
Hence
\[
\frac{A_{X,\Delta}(E_m)}
     {S^{V}_{X,\Delta}(E_m)}
\leq
(1+\epsilon)
\frac{A_{X,\Delta}(E_m)}
     {S^{V}_{X,\Delta,m}(E_m)}
=
(1+\epsilon)\delta^{V_{\overline{K}}}_m(X_{\overline{K}},\Delta_{\overline{K}}).
\]
Since
\[
\lim_{m\to\infty}\delta^{V_{\overline{K}}}_m(X_{\overline{K}},\Delta_{\overline{K}})
=
\delta^{V_{\overline{K}}}(X_{\overline{K}},\Delta_{\overline{K}})
\]
by Theorem~\ref{thm--bljon}, we obtain
\[
\delta^{V_{\overline{K}}}(X_{\overline{K}},\Delta_{\overline{K}})
\leq
\liminf_{m\to\infty}
\frac{A_{X,\Delta}(E_m)}
     {S^{V}_{X,\Delta}(E_m)}
\leq
\limsup_{m\to\infty}
\frac{A_{X,\Delta}(E_m)}
     {S^{V}_{X,\Delta}(E_m)}
\leq
(1+\epsilon)\delta^{V_{\overline{K}}}(X_{\overline{K}},\Delta_{\overline{K}}).
\]
Since $\epsilon>0$ is arbitrary, it follows that
\[
\lim_{m\to\infty}
\frac{A_{X,\Delta}(E_m)}
     {S^{V}_{X,\Delta}(E_m)}
=
\delta^{V_{\overline{K}}}(X_{\overline{K}},\Delta_{\overline{K}}).
\]
To conclude in the rational case, let $\mathcal{E}_G$ be the set of $G$-invariant geometrically irreducible prime divisors over $X$. Then
\[
\delta^{V_{\overline{K}}}(X_{\overline{K}},\Delta_{\overline{K}})
\leq\delta^V(X,\Delta)
\leq\inf_{E\in\mathcal{E}_G}\frac{A_{X,\Delta}(E)}{S^V_{X,\Delta}(E)}.
\]
The sequence $E_m\in\mathcal{E}_G$ above gives the reverse inequality, showing all three quantities are equal.

Next, we deal with real weights. Write $\mathbf{w}=(w_1,\ldots,w_a)$, and for another positive weight vector $\mathbf{u}=(u_1,\ldots,u_a)$ with $\rho_{\mathbf{u}}:=\sum_i u_i r^{(i)}<1$, set $V_{\mathbf{u}}:=\sum_i u_iV_i$. For every nontrivial valuation $v$ with finite log discrepancy, we have
\[
\left|S^V_{X,\Delta}(v)-S^{V_{\mathbf{u}}}_{X,\Delta}(v)\right|
\leq \sum_{i=1}^a|w_i-u_i|\bigl(S(v;V_i)+r^{(i)}S_{X,\Delta}(v)\bigr)
\leq 2\sum_{i=1}^a r^{(i)}|w_i-u_i|\,T_{X,\Delta}(v).
\]
Put $\alpha_{\overline{K}}:=\alpha(X_{\overline{K}},\Delta_{\overline{K}})>0$. Since $T_{X,\Delta}(v)\leq\alpha_{\overline{K}}^{-1}A_{X,\Delta}(v)$, $S^{V_{\mathbf{u}}}_{X,\Delta}(v)/A_{X,\Delta}(v)$ converges uniformly to $S^{V}_{X,\Delta}(v)/A_{X,\Delta}(v)$  as $\mathbf{u}\to\mathbf{w}$.
The same estimate holds after base change to $\overline{K}$. 
Choose positive rational vectors $\mathbf{w}^{(l)}\to\mathbf{w}$ with $\rho_{\mathbf{w}^{(l)}}<1$ such that $|S^{V_{\mathbf{w}^{(l)}}}_{X,\Delta}(v)/A_{X,\Delta}(v)-S^{V}_{X,\Delta}(v)/A_{X,\Delta}(v)|<1/l$.
The same estimate holds after base change to $\overline{K}$. . Set $V^{(l)}:=\sum_i w_i^{(l)}V_i$ and
\[
\delta_l:=\delta^{V^{(l)}_{\overline{K}}}(X_{\overline{K}},\Delta_{\overline{K}}),
\qquad
\delta_{\mathrm{geom}}:=\delta^{V_{\overline{K}}}(X_{\overline{K}},\Delta_{\overline{K}}).
\]
Then $\delta_l\to\delta_{\mathrm{geom}}<1$, so, after discarding finitely many terms, the rational case applies to every $V^{(l)}$. Thus there exists $E_l\in\mathcal{E}_G$ such that
\[
\left|\delta_l^{-1}-\frac{S^{V^{(l)}}_{X,\Delta}(E_l)}{A_{X,\Delta}(E_l)}\right|<\frac{1}{l}.
\]
It follows that
\[
\left|\delta_l^{-1}-\frac{S^V_{X,\Delta}(E_l)}{A_{X,\Delta}(E_l)}\right|<\frac{2}{l},
\qquad
\lim_{l\to\infty}\frac{A_{X,\Delta}(E_l)}{S^V_{X,\Delta}(E_l)}=\delta_{\mathrm{geom}}.
\]
The same chain of inequalities as in the rational case now proves the assertion.
\end{proof}

For the next section, we need the following criterion for K-stability when the group is a split torus. Corollary~\ref{cor:key-to-S-cpltandtheta} puts the criterion in the form used to prove $\mathsf{S}$-completeness and $\Theta$-reductivity.

\begin{cor}\label{cor:key-to-S-cpltandtheta}
 Let $(X,\Delta,V)$ be a log Fano $\mathbb{Q}$-pair with weighted linear system $V$ such that $\delta^{V_{\overline{K}}}(X_{\overline{K}},\Delta_{\overline{K}})<1$ and suppose that  a split algebraic torus $\mathbb{T}$ over $K$ acts on $(X,\Delta,V)$.
 Then $$\delta^{V_{\overline{K}}}(X_{\overline{K}},\Delta_{\overline{K}})=\inf_{E,D}\frac{A_{X,\Delta}(E)}{(1-\rho)S_{X,\Delta}(E)+\mathrm{ord}_E(D)},$$
 where $E$ runs over all $\mathbb{T}$-invariant geometrically irreducible prime divisors over $X$ and $D$ runs over all $\mathbb{T}$-invariant basis-type divisors of $V$.
\end{cor}

\begin{proof}
Note that $\delta^{V_{\overline{K}}}(X_{\overline{K}},\Delta_{\overline{K}})\le\inf_{E,D}\frac{A_{X,\Delta}(E)}{(1-\rho)S_{X,\Delta}(E)+\mathrm{ord}_E(D)}$ by the definition. By Theorem \ref{thm:zhuang}, we know that $\inf_E\frac{A_{X,\Delta}(E)}{S^{V}_{X,\Delta}(E)}=\delta^{V_{\overline{K}}}(X_{\overline{K}},\Delta_{\overline{K}})<1$, where $E$ runs over all $\mathbb{T}$-invariant geometrically irreducible prime divisors over $X$. Note that $S^{V}_{X,\Delta}(E)=(1-\rho)S_{X,\Delta}(E)+\mathrm{ord}_E(D)$ for any basis-type divisor $D$ of $V$ compatible with $E$. It remains to choose $D$ both $\mathbb{T}$-invariant and compatible with $E$. Since $E$ is invariant, each step of the filtration by $\mathrm{ord}_E$ on $V_j$ is preserved by $\mathbb{T}$. Since $\mathbb{T}$ is split, we can decompose $V_j$ into weight spaces and choose in each weight space a basis compatible with this filtration. Their union is a basis of $V_j$ consisting of weight vectors and compatible with $E$. The divisors of these sections are $\mathbb{T}$-invariant. Applying this to every $V_j$ gives a $\mathbb{T}$-invariant basis-type divisor $D$ of $V$ with $\mathrm{ord}_E(D)=S(E;V)$, as in the proof of \cite[Lemma 4.9]{Mallory}. Taking the infimum over $E$ gives the reverse inequality and proves the assertion.
\end{proof}

\section{$\mathsf{S}$-completeness and $\Theta$-reductivity}\label{sec:SC-TR}
In this section, we work over $\mathbbm{k}$. We prove $\mathsf{S}$-completeness and $\Theta$-reductivity for the K-semistable moduli stack constructed in Section~\ref{sec:core}, following the approach of \cite{ABHLX}. These properties give a separated good moduli space. The main point is to extend the linear system data together with the underlying pair. We first choose equivariant bases and use their basis-type divisors to apply the extension results for ordinary log Fano pairs. We then check that the resulting model is independent of the chosen bases, that the extended spaces of sections remain subbundles, and that the central fiber is K-semistable as an object with linear systems. 

\begin{thm}\label{thm:theta-s-complete}
Consider $\mathcal{M}^{\mathrm{Kss}}_{a,d_j,n,c,r^{(j)}_1,r^{(j)}_2,v,w_j}$ as in Theorem \ref{thm:K-moduli-construction} fixing $r_1^{(1)},\ldots,r_1^{(a)},r_2^{(1)},\ldots,r_2^{(a)}\in \mathbb{Z}_{>0}$ sufficiently divisible.
    Then, $\mathcal{M}^{\mathrm{Kss}}_{a,d_j,n,c,r^{(j)}_1,r^{(j)}_2,v,w_j}$ is $\mathsf{S}$-complete and $\Theta$-reductive.
\end{thm}

\begin{proof}
In this proof, for brevity we write $\mathcal{M}^{\mathrm{Kss}}$ instead of $\mathcal{M}^{\mathrm{Kss}}_{a,d_j,n,c,r^{(j)}_1,r^{(j)}_2,v,w_j}$.
 We first deal with the $\mathsf{S}$-completeness of $\mathcal{M}^{\mathrm{Kss}}$.  
 To show this, it suffices to show the following interpreting morphisms from $\overline{\mathrm{ST}}(R)$ and $\overline{\mathrm{ST}}^\circ(R)$ to $\mathcal{M}^{\mathrm{Kss}}$:
 Let $R$ be a DVR essentially of finite type over $\mathbbm{k}$ with the fractional field $K$ and the residue field $\kappa$. Choose a uniformizer $\varpi\in R$ and set $S:=\mathrm{Spec}\,R[s,t]/(st-\varpi)$. Let $S^\circ$ be the complement of the closed point $\mathbf{0}$ defined by $(s,t)$. Suppose that $(\mathcal{X}^\circ,\Delta^\circ;(\mathcal{Q}^\circ_j)_{j=1}^a,(\lambda_j^\circ)_{j=1}^a)$ is a $\mathbb{G}_m$-equivariant family of K-semistable log Fano $\mathbb{Q}$-pairs with linear systems over $S^\circ$. Then there exists an extension, unique up to a unique isomorphism restricting to the given identification over $S^\circ$, $(\mathcal{X},\Delta;(\mathcal{Q}_j)_{j=1}^a,(\lambda_j)_{j=1}^a)$ of $(\mathcal{X}^\circ,\Delta^\circ;(\mathcal{Q}^\circ_j)_{j=1}^a,(\lambda_j^\circ)_{j=1}^a)$ as a $\mathbb{G}_m$-equivariant family of K-semistable log Fano $\mathbb{Q}$-pairs with linear systems over $S$ considering $\sum w_j\mathcal{Q}_j$.
 Note that $\mathcal{M}^{\mathrm{Kss}}$ has affine diagonal by Theorem \ref{thm:K-moduli-construction}.
 To show the $\mathsf{S}$-completeness, by \cite[Proposition 3.41]{AHLH}, we may replace $R$ with its \'etale cover.
 Therefore, we may assume that all $\lambda_j^\circ$ are represented by divisorial sheaves $\mathscr{L}_j^\circ$ and there exist locally free subsheaves $\mathcal{V}_j^\circ\subset \pi^\circ_*\mathscr{L}_j^\circ$ corresponding to $\mathcal{Q}_j^\circ$.

\textbf{Existence}: we first extend the vector bundles on the base before constructing the total space. The complement of $S^\circ$ has codimension two in the regular surface $S$, so reflexive extension provides the desired vector bundles. The point of choosing equivariant bases is that the resulting boundary pairs still define morphisms from the quotient test surface. Set $\mathcal{V}_j:=\iota_*\mathcal{V}_j^\circ$, where $\iota\colon S^\circ\to S$.
Since $S$ is a regular surface and $\mathcal{V}_j$ is an $S_2$-sheaf, we see that $\mathcal{V}_j$ is Cohen--Macaulay and $\mathcal{V}_j$ is locally free by the Auslander--Buchsbaum theorem (cf.~\cite[Chapter 6, Exercise 4]{Mat}). Choose a basis of weight vectors in $\mathcal{V}_{j,\mathbf0}$. By diagonalizability, these vectors lift to sections $s_1,\ldots,s_{d_j}$ of $\mathcal{V}_j$. They form a free basis on a $\mathbb{G}_m$-invariant neighborhood of $\mathbf0$, by Nakayama's lemma. It suffices to construct the extension on this neighborhood, since it can then be glued to the given family on $S^\circ$.
Then $s_i|_{S^\circ}$ defines a $\mathbb{Q}$-Cartier relative Mumford divisor $D^\circ_i$ on $\mathcal{X}^\circ$. Let $\mathcal{D}_j^\circ:=\frac{1}{d_j}\sum_{i=1}^{d_j}D_i^\circ$. By Theorem~\ref{lem:characterization}, we see that $(\mathcal{X}^\circ,\Delta^\circ+\sum_{j=1}^aw_j\mathcal{D}_j^\circ)$ is a $\mathbb{G}_m$-equivariant family of K-semistable log Fano pairs.
By \cite[Theorem 7.9]{LZ}, there exists a $\mathbb{G}_m$-equivariant family $(\mathcal{X},\Delta+\sum_{j=1}^aw_j\mathcal{D}_j)$ over $S$ of K-semistable log Fano pairs uniquely. Here, we note that this $\mathcal{X}$ is uniquely determined as $\mathbf{Proj}_{S}(\oplus_{m\ge0}\iota_*\pi^\circ_*\mathcal{O}_{\mathcal{X}^\circ}(-ml(K_{\mathcal{X}^\circ}+\Delta^\circ)))$ by the proof of \cite[Corollary 8.23]{Xu}, where $\pi\colon \mathcal{X}\to S$ is the canonical morphism because $\mathcal{D}_j\sim_{\mathbb{Q},S}-r^{(j)}(K_{\mathcal{X}}+\Delta)$ and $l\in\mathbb{Z}_{>0}$ such that $l(K_{\mathcal{X}}+\Delta)$ is Cartier.
This means that our $\mathcal{X}$ is independent of the choice of $\{s_1,\ldots,s_{d_j}\}$.

We now recover the sheaf and the subspace for each component of the linear system. Fix $j$ and let $D_1$ be the Zariski closure of the divisor $D_1^\circ$ belonging to the first chosen section of $\mathcal{V}_j^\circ$. Then $D_1$ is a $\mathbb{Q}$-Cartier relative Mumford divisor. By the Kawamata--Viehweg vanishing theorem, we see that $H^i(\mathcal{X}_{\mathbf{0}},\mathcal{O}_{\mathcal{X}_{\mathbf{0}}}((D_1)_{\mathbf{0}}))=0$ for any $i>0$ and hence $\pi_*\mathcal{O}_{\mathcal{X}}(D_1)$ is a locally free sheaf on $S$.
Thus, the embedding $\mathcal{V}_j^\circ\subset (\pi|_{\mathcal{X}^\circ})_*\mathcal{O}_{\mathcal{X}^\circ}(D_1^\circ)$ can be uniquely extended to $\mathcal{V}_j\hookrightarrow \pi_*\mathcal{O}_{\mathcal{X}}(D_1)$ by the $S_2$-ness. 
  Since the kernel on the central fiber is a torus invariant subspace, any nonzero kernel would contain a weight vector and this vector could be included in one of the chosen bases. Furthermore, by the choice of $\mathcal{X}$, we see that $(\mathcal{X}_{\mathbf{0}},\Delta_{\mathbf{0}}+\sum_{j=1}^aw_j\mathcal{D}_{j,\mathbf{0}})$ is K-semistable for any homogeneous basis $\{s_1,\ldots,s_{d_j}\}$ and $\mathcal{D}_j$ coincides with the basis-type divisor corresponding to $\{s_1,\ldots,s_{d_j}\}$. This means that the image of $(s_i)_{\mathbf{0}}$ in $H^0(\mathcal{X}_{\mathbf{0}},\mathcal{O}_{\mathcal{X}_{\mathbf{0}}}(D_{1,{\mathbf{0}}}))$ does not vanish for any $1\le i\le d_j$ and any homogeneous choice of $\{s_1,\ldots,s_{d_j}\}$.
  Hence, we can regard $\mathcal{O}_{\mathcal{X}}(D_1)$ as $\mathcal{L}_j$ the desired extension of $\mathcal{L}_j^\circ$ and the quotient sheaf $\pi_*\mathcal{L}_j/\mathcal{V}_j$ is locally free over $S$ for all $1\le j\le a$ (cf.~\cite[Theorem 49]{Mat}). It remains to check K-semistability of the central fiber with its extended linear systems.
  The construction gives K-semistability for every boundary obtained from a homogeneous basis. Corollary~\ref{cor:key-to-S-cpltandtheta} is what allows us to restrict to such boundaries.
  Suppose, to the contrary, that $(\mathcal{X}_{\mathbf{0}},\Delta_{\mathbf{0}},\mathcal{V}_{\mathbf{0}})$ is K-unstable, where $\mathcal{V}:=\sum_jw_j\mathcal{V}_j$. By Corollary \ref{cor:key-to-S-cpltandtheta}, then we have that for some basis-type divisor $\mathcal{D}$ as above and a $\mathbb{G}_{m}$-equivariant geometrically irreducible prime divisor $E$ over $\mathcal{X}_{\mathbf{0}}$, 
\[
\frac{A_{\mathcal{X}_{\mathbf{0}},\Delta_{\mathbf{0}}}(E)}{(1-\rho)S_{\mathcal{X}_{\mathbf{0}},\Delta_{\mathbf{0}}}(E)+\mathrm{ord}_E(\mathcal{D}_{\mathbf{0}})}<1.
\]
This contradicts the K-semistability of $(\mathcal{X}_{\mathbf{0}},\Delta_{\mathbf{0}}+\sum_{j=1}^aw_j\mathcal{D}_{j,\mathbf{0}})$. Therefore, $(\mathcal{X}_{\mathbf{0}},\Delta_{\mathbf{0}},\mathcal{V}_{\mathbf{0}})$ is K-semistable.

\textbf{Uniqueness}: the extended vector bundles on $S$ are determined by their restrictions to $S^\circ$. Choosing corresponding bases therefore reduces uniqueness of the total spaces to uniqueness for ordinary boundary pairs. The resulting isomorphism restricts to the prescribed one over $S^\circ$, and hence also identifies the original boundary and the extended linear system data. Take another extension $(\mathcal{X}',\Delta',\mathcal{V}')$ of $(\mathcal{X}^\circ,\Delta^\circ,\mathcal{V}^\circ)$ as a $\mathbb{G}_m$-equivariant family of K-semistable log Fano pairs  with weighted linear systems $\mathcal{V}'=\sum_jw_j\mathcal{V}'_j$ over $S$. By the $S_2$-property of $\mathcal{V}_j$ and $\mathcal{V}'_j$, we see that $\mathcal{V}\cong\mathcal{V}'$.
Take an arbitrary $\mathbb{G}_m$-equivariant free basis $\{s_1,\ldots,s_{d_j}\}$ of $\mathcal{V}_j$ and let $\{s'_1,\ldots,s'_{d_j}\}$ be the corresponding free basis of $\mathcal{V}_j'$.
Then $s_i|_{S^\circ}$ defines a $\mathbb{Q}$-Cartier relative Mumford divisor $D^\circ_i$ on $\mathcal{X}^\circ$ and set $\mathcal{D}_j^\circ:=\frac{1}{d_j}\sum_{i=1}^{d_j}D_i^\circ$ and $\mathcal{D}_j$ as the Zariski closure of $\mathcal{D}_j^\circ$ as the previous paragraph. On the other hand, set $\mathcal{D}_j'$ as the basis-type divisor of $\mathcal{X}'$ that corresponds to $\{s'_1,\ldots,s'_{d_j}\}$.
Set $\mathcal{D}:=\sum_{j=1}^aw_j\mathcal{D}_j$ and $\mathcal{D}':=\sum_{j=1}^aw_j\mathcal{D}'_j$.
By Theorem~\ref{lem:characterization}, we see that $(\mathcal{X},\Delta+\mathcal{D})$ and $(\mathcal{X}',\Delta'+\mathcal{D}')$ are K-semistable families over $S$.
By \cite[Theorem 7.9]{LZ}, we see that $(\mathcal{X},\Delta+\mathcal{D})\cong(\mathcal{X}',\Delta'+\mathcal{D}')$.
By this isomorphism, $\mathcal{V}_j$ and $\mathcal{V}'_j$ are the same subsheaf of $\pi_*\mathcal{O}_{\mathcal{X}}(D_1)$.
We complete the proof of $\mathsf{S}$-completeness.

For $\Theta$-reductivity, we use $\Theta_R$ and its complement of the closed origin in place of $\overline{\mathrm{ST}}(R)$ and $\overline{\mathrm{ST}}^\circ(R)$.  We use \cite[Proposition 3.17]{AHLH} for the \'etale localization and \cite[Theorem 6.2]{LZ} for the extension of the boundary pairs. 
The proof is complete.
\end{proof}

We now apply Theorem~\ref{thm:AHLH}. Finite type and the affine diagonal properties of the moduli stack were established in Theorem~\ref{thm:K-moduli-construction}. On the other hand, Theorem~\ref{thm:theta-s-complete} supplies the two extension properties required to make the conclusion.

\begin{cor}\label{cor:existence--good--moduli}
 $\mathcal{M}^{\mathrm{Kss}}_{a,d_j,n,c,r^{(j)}_1,r^{(j)}_2,v,w_j}$ admits a separated good moduli space $M^{\mathrm{Kps}}_{a,d_j,n,c,r^{(j)}_1,r^{(j)}_2,v,w_j}$ of finite type over $\mathbbm{k}$.   
\end{cor}

\begin{proof}
    This follows from \cite[Theorem A]{AHLH}.
\end{proof}

The good moduli space identifies objects whose orbit closures have the same closed point. We use these closed points to define K-polystability for our objects.

\begin{defn}
Notations as above. Let $(X,\Delta,V)$ be a log Fano $\mathbb{Q}$-pair with a weighted linear system that belongs to $\mathcal{M}^{\mathrm{Kss}}_{a,d_j,n,c,r^{(j)}_1,r^{(j)}_2,v,w_j}(\mathbbm{k})$. If $(X,\Delta,V)$ corresponds to a closed point of $\mathcal{M}^{\mathrm{Kss}}_{a,d_j,n,c,r^{(j)}_1,r^{(j)}_2,v,w_j}(\mathbbm{k})$, then we say that $(X,\Delta,V)$ is {\it K-polystable}.
\end{defn}

To describe the stabilizers of the stack, we record precisely which automorphisms preserve our data. Since the divisorial sheaves are recorded up to linear equivalence, their scalar automorphisms do not give additional stabilizer factors. It is the induced projective actions on the spaces of sections that must preserve the linear systems.

Let $(X,\Delta,V)$ be a log Fano $\mathbb{Q}$-pair with a weighted linear system, where $V=\sum_{j=1}^aw_jV_j$ and there are $\mathbb Q$-Cartier divisorial sheaves $L_j$ such that $V_j\subset H^0(X,L_j)$.
Note that the automorphism group $\mathrm{Aut}(X,\Delta)$ is naturally a linear algebraic group by the argument using Hilbert schemes (cf.~\cite[Section 5.6]{FGA}).
We set $\mathrm{Aut}(X,\Delta;([L_j])_{j=1}^a)\subset \mathrm{Aut}(X,\Delta)$ as the subgroup that preserves the linear equivalence classes of $L_j$ for $j=1,\ldots,a$.
We claim that $\mathrm{Aut}(X,\Delta;([L_j])_{j=1}^a)$ is naturally a closed subgroup that contains the identity component $\mathrm{Aut}_0(X,\Delta)$.
Indeed, let $\sigma,p_2\colon\mathrm{Aut}_0(X,\Delta)\times X\to X$ be the action morphism and the second projection.
Then, we see that $\sigma^*L_j\sim_{\mathrm{Aut}_0(X,\Delta)}p_2^*L_j$.
Indeed, consider $\sigma^*L_j[\otimes]p_2^*L_j^{[-1]}$.
This is also a family of $\mathbb{Q}$-Cartier Weil divisorial sheaves over $\mathrm{Aut}_0(X,\Delta)$.
Over $\mathrm{id}_{X}\in \mathrm{Aut}_0(X,\Delta)$, the fiber of $\sigma^*L_j[\otimes]p_2^*L_j^{[-1]}$ is linearly equivalent to the trivial line bundle.
Therefore, $(\sigma^*L_j[\otimes]p_2^*L_j^{[-1]})_g$ for any closed point $g\in \mathrm{Aut}_0(X,\Delta)$ belongs to $\mathbf{Pic}^0_X$ by \cite[Lemma 3.1 and Corollary 3.11]{Hat26}. Since $H^1(X,\mathcal{O}_X)=0$ by Kawamata--Viehweg vanishing, these fiber classes are trivial. Thus $\sigma^*L_j[\otimes]p_2^*L_j^{[-1]}\sim_{\mathrm{Aut}_0(X,\Delta)}0$, as claimed. In particular, the subgroup preserving all the classes $[L_j]$ contains the identity component and is a union of connected components of $\mathrm{Aut}(X,\Delta)$, so it is closed. By this, we checked the above assertion and it is not hard to see that $\mathrm{Aut}(X,\Delta;([L_j])_{j=1}^a)$ acts on $\mathbb{P}(H^0(X,L_j))$ in a canonical way for all $j=1,\ldots,a$.
We set $\mathrm{Aut}(X,\Delta;([V_j],[L_j])_{j=1}^a)\subset \mathrm{Aut}(X,\Delta;([L_j])_{j=1}^a)$ as the closed subgroup that preserves $\mathbb{P}(H^0(X,L_j)/V_j)$ for all $1\le j\le a$.
If there is no fear of confusion, we write $\mathrm{Aut}(X,\Delta;([V_j],[L_j])_{j=1}^a)$ as $\mathrm{Aut}(X,\Delta,[V])$. We also explain the meaning of invariant basis-type divisors when the torus is initially given only through these projective actions. Let $\mathbb{T}\to\mathrm{Aut}(X,\Delta,[V])$ be a homomorphism from a split torus. By Lemma~\ref{lem:action-lift} below, its action on $\mathbb{P}(V_j^\vee)$ lifts to a linear action on $V_j$. Choose such a lift. A nonzero section $s\in V_j$ is semi-invariant if it is a weight vector; equivalently, its line is fixed by the projective action. Its divisor is then $\mathbb{T}$-invariant. Since $\mathbb{T}$ is split, we may choose a basis $s_1,\ldots,s_{d_j}$ of weight vectors and form
\[
D_j=\frac{1}{d_j}\sum_{i=1}^{d_j}\mathrm{div}(s_i).
\]
Then $D:=\sum_jw_jD_j$ is a $\mathbb{T}$-invariant basis-type divisor of $V$. Changing the lift by a character changes all weights by the same character and does not change which lines are invariant. Thus, this construction depends only on the projective action, not on the chosen lift. Finally, the stabilizer of a closed point in the good moduli space construction is reductive. With the description of the stabilizer above, this gives the following statement for the automorphism group of a K-polystable object.

\begin{cor}\label{cor:reductive-aut}
If $(X,\Delta,V)$ is K-polystable, then $\mathrm{Aut}(X,\Delta;([V_j],[L_j])_{j=1}^a)$ is reductive.    
\end{cor}

\begin{proof}
 It follows from Corollary \ref{cor:existence--good--moduli} and \cite[Proposition 12.14]{alper}.   
\end{proof}

\section{Optimal degenerations, $\Theta$-stratification, and properness}\label{sec:stratification}	
The purpose of this section is to  obtain a $\Theta$-stratification and deduce properness of the good moduli space following the strategy of \cite{BHLLX}. 

We fix the numerical invariants as Theorem \ref{thm:K-moduli-construction}.
We note that there exists $m_{\epsilon}$ that depends on $\epsilon$ such that if $r_1^{(1)},\ldots,r_1^{(a)},r_2^{(1)},\ldots,r_2^{(a)}$ are divisible by $m_{\epsilon}$, then the stack structure of $\mathcal{M}^{\mathrm{Fano}}_{a,d_j,n,c,r^{(j)}_1,r^{(j)}_2,v,w_j,\epsilon}$ is independent of the choice of $r_1^{(1)},\ldots,r_1^{(a)},r_2^{(1)},\ldots,r_2^{(a)}$.
Fix one of them as $\mathcal{M}^{\mathrm{Fano}}_{\delta\ge\epsilon}$.
Suppose further that $w_1,\ldots,w_a\in \mathbb{Q}_{>0}$. Thus, $\rho:=\sum_{j=1}^aw_jr^{(j)}<1$ is also rational.
Furthermore, to show the properness, we may assume that $\mathbbm{k}$ is uncountable.

\subsection{Numerical invariants of degenerations}\label{subsec:degeneration-invariants}
We begin by extending the linear systems along a special test configuration of the underlying pair. The subspace is extended by saturation so that its rank is preserved on the central fiber. The divisorial sheaf is considered up to the ambiguity of twisting by the central fiber, which does not affect the projective linear system data.

\begin{defn}
Let $(X,\Delta,V=\sum_{j=1}^aw_jV_j)\in \mathcal{M}^{\mathrm{Fano}}_{a,d_j,n,c,r^{(j)}_1,r^{(j)}_2,v,w_j,\epsilon}(\mathbbm{k})$ be a log Fano $\mathbb{Q}$-pair with linear system. Let $\pi\colon(\mathcal{X},\Delta_{\mathcal{X}})\to \mathbb{A}^1$ be a special test configuration and choose an equivariant divisorial extension $\mathscr{L}_j$ of $L_j\times\mathbb{G}_m$, where $L_j$ is the divisorial sheaf whose complete linear system contains $V_j$. Two extensions with the given identification away from $0$ differ by an integral multiple of $\mathcal{X}_0$. Since $\mathcal{X}_0$ is the principal Cartier divisor defined by the base parameter, this changes only the choice of trivialization and the equivariant character. It is easy to see that $\mathscr{L}_j$ is $\mathbb{Q}$-Cartier since $\mathcal{X}_0$ is irreducible.
Set $\mathcal{V}_j$ as the $\mathbb{G}_m$-equivariant extension of $V_j\times \mathbb{G}_m$ in $\pi_*\mathscr{L}_j$ such that $\pi_*\mathscr{L}_j/\mathcal{V}_j$ is locally free. Writing $\iota\colon\mathbb{G}_m\hookrightarrow\mathbb{A}^1$ for the inclusion, we can set $\mathcal{V}_j:=\iota_*(V_j\times\mathbb{G}_m)\cap\pi_*\mathscr{L}_j$. The condition that $\pi_*\mathscr{L}_j/\mathcal{V}_j$ is locally free implies the uniqueness and that $\mathbb{G}_m$ preserves $\mathcal{V}_j$.
We say that $(\mathcal{X},\Delta_{\mathcal X},\mathcal V)$ is a {\it special test configuration} for $(X,\Delta,V)$, where we set $\mathcal V:=\sum_{j=1}^aw_j\mathcal{V}_j$.
\end{defn}

Next, we define the mixed Donaldson--Futaki invariant by allowing the basis-type boundary to vary. Lemma~\ref{lem:DF-interpretation} shows that the infimum is attained by a compatible basis and is precisely the discrepancy minus the mixed $S$-invariant. Thus, the numerical invariant of a degeneration agrees with the valuative definition of stability.

\begin{defn}
    Let $(\mathcal{X},\Delta_{\mathcal X},\mathcal V)$ be a special test configuration for $(X,\Delta,V)$.
    Then, we set 
    \[
    \mathrm{DF}(\mathcal{X},\Delta_{\mathcal X},\mathcal V):=\inf_{D}\mathrm{DF}_{\Delta+D}(\mathcal{X},\Delta_{\mathcal X}+\mathcal D),
    \]
    where $D$ runs over all basis-type divisors of $V$ and $\mathcal{D}$ is the Zariski closure of $D\times\mathbb{G}_m$ in $\mathcal{X}$.
    We call this the {\it mixed Donaldson-Futaki invariant}.
\end{defn}

\begin{lem}\label{lem:DF-interpretation}
In the above situation, let $v$ be the special divisorial valuation associated with the test configuration. Then,
    \[
    \mathrm{DF}(\mathcal{X},\Delta_{\mathcal X},\mathcal V)=\mathrm{DF}_{\Delta+D}(\mathcal{X},\Delta_{\mathcal X}+\mathcal D)
    \]
    for every basis-type divisor $D$ of $V$ compatible with $v$. 
    Furthermore, we see that 
    \[
    \mathrm{DF}(\mathcal{X},\Delta_{\mathcal X},\mathcal V)=A_{X,\Delta}(v)-S^{V}_{X,\Delta}(v).
    \]
\end{lem}

\begin{proof}
 As \cite[Theorem 6.13]{Fjt}, we see that 
 \[
 \mathrm{DF}_{\Delta+D}(\mathcal{X},\Delta_{\mathcal X}+\mathcal D)=A_{X,\Delta+D}(v)-(1-\rho)S_{X,\Delta}(v)
 \]
 for every basis-type divisor $D$ of $V$.
 Note that $\inf_{D} A_{X,\Delta+D}(v)$, where $D$ runs over all basis-type divisors of $V$, achieves the minimum when $D$ is compatible with $v$.
 Therefore, we obtain the assertion.
\end{proof}

Theorem~\ref{thm:optimal-destabilizing--conjecture} now gives a  criterion for K-semistability using test configurations.

\begin{prop}
 $(X,\Delta,V)$ is K-semistable if and only if $\mathrm{DF}(\mathcal{X},\Delta_{\mathcal X},\mathcal V)\ge0$ for any special test configuration $(\mathcal{X},\Delta_{\mathcal X},\mathcal V)$.   
\end{prop}

\begin{proof}
 This follows from Lemma \ref{lem:DF-interpretation} and Theorem \ref{thm:optimal-destabilizing--conjecture}.   
\end{proof}

We also record a consequence of the rationality of the weights. At a special divisorial minimizer, the discrepancy and the mixed Donaldson--Futaki invariant are rational, so the mixed $S$-invariant, and hence $\delta^V$, are rational. This will be used when choosing rational boundary coefficients below.

\begin{prop}
If $\delta^{V}(X,\Delta)\le1$, then $\delta^{V}(X,\Delta)\in \mathbb{Q}$.    
\end{prop}

\begin{proof}
By Theorem \ref{thm:optimal-destabilizing--conjecture}, we can take a special prime divisor $E$ over $X$ that computes $\delta^V(X,\Delta)$. 
If you consider the special test configuration $(\mathcal X,\Delta_{\mathcal X},\mathcal V)$ induced by $E$, then $\mathrm{DF}(\mathcal{X},\Delta_{\mathcal X},\mathcal V)=A_{X,\Delta}(E)-S^{V}_{X,\Delta}(E)$ by Lemma \ref{lem:DF-interpretation}.      
Choose a basis type divisor $D$ of $V$ compatible with $E$.
Since the weights $w_j$ are rational, $D$ is a $\mathbb Q$-divisor.
By Lemma~\ref{lem:DF-interpretation}, the mixed Donaldson--Futaki
invariant equals the log Donaldson--Futaki invariant for this boundary,
which is rational by the intersection formula.
Since $A_{X,\Delta}(E)$ is also rational, the preceding equality gives
$S^V_{X,\Delta}(E)\in\mathbb Q$.
As $E$ computes $\delta^V(X,\Delta)$, we conclude that
\[
\delta^V(X,\Delta)
=\frac{A_{X,\Delta}(E)}{S^V_{X,\Delta}(E)}
\in\mathbb Q.
\]
We complete the proof.
\end{proof}

To compare destabilizations independently of base change, we divide the mixed Donaldson--Futaki invariant by a homogeneous norm. We use the following mixed minimum norm, chosen so that for the corresponding nontrivial valuation $v$ the first quotient becomes $A_{X,\Delta}(v)/S^V_{X,\Delta}(v)-1$. We retain the ordinary $L^2$-norm for the second quotient. Set $\|\mathcal{X},\Delta_{\mathcal X},\mathcal V\|_{\mathrm{m}}:=\mathrm{DF}(\mathcal{X},\Delta_{\mathcal X})-\mathrm{DF}(\mathcal{X},\Delta_{\mathcal X},\mathcal V)+\|\mathcal{X},\Delta_{\mathcal X}\|_{\mathrm{m}}$.
If you set $v$ as the valuation corresponding to $(\mathcal{X},\Delta_{\mathcal X})$, then we see that $\|\mathcal{X},\Delta_{\mathcal X},\mathcal V\|_{\mathrm{m}}=S_{X,\Delta}^{V}(v)\ge (1-\rho)S_{X,\Delta}(v)=(1-\rho)\|\mathcal{X},\Delta_{\mathcal X}\|_{\mathrm{m}}$.

\begin{defn}
For any nontrivial special test configuration $(\mathcal{X},\Delta_{\mathcal X},\mathcal V)$, we set the following value:
\begin{equation}
    \mu_1(\mathcal{X},\Delta_{\mathcal X},\mathcal V):=\frac{\mathrm{DF}(\mathcal{X},\Delta_{\mathcal X},\mathcal V)}{\|\mathcal{X},\Delta_{\mathcal X},\mathcal{V}\|_{\mathrm{m}}},\quad\text{and }\mu_2(\mathcal{X},\Delta_{\mathcal X},\mathcal V):=\frac{\mathrm{DF}(\mathcal{X},\Delta_{\mathcal X},\mathcal V)}{\|\mathcal{X},\Delta_{\mathcal X}\|_{2}}.
\end{equation}
Set $\mu(\mathcal{X},\Delta_{\mathcal X},\mathcal V):=(\mu_1(\mathcal{X},\Delta_{\mathcal X},\mathcal V),\mu_2(\mathcal{X},\Delta_{\mathcal X},\mathcal V))$.
Furthermore, we set \[M^w(X,\Delta,V):=\inf_{(\mathcal{X},\Delta_{\mathcal X},\mathcal V)}\mu(\mathcal{X},\Delta_{\mathcal X},\mathcal V)\in (\mathbb{R}\cup\{+\infty\})^2\] if $(X,\Delta,V)$ is K-unstable, where we set $\mu(\mathcal{X},\Delta_{\mathcal X},\mathcal V):=(0,0)$ if $(\mathcal{X},\Delta_{\mathcal X},\mathcal V)$ is trivial. We use the lexicographic order on $\mathbb{R}^2$, by first minimizing $\mu_1$ and then minimizing $\mu_2$ among the minimizers of $\mu_1$. For a K-semistable object, we set $M^w(X,\Delta,V):=(0,0)$. All infima of pairs below are taken in this order.
\end{defn}

We next express these invariants for one parameter subgroups of a fixed torus. The anticanonical weight decomposition gives a linear Donaldson--Futaki function, a piecewise linear minimum norm, and a quadratic form for the $L^2$-norm. We will check that adding the linear systems preserves the properties needed for optimization on rational polyhedral cones.

Suppose that a $s$-dimensional torus $\mathbb{T}$ acts on $(X,\Delta,V)$ such that $\mathbb{T}\to \mathrm{Aut}(X,\Delta,([V_j],[L_j])_{j=1}^a)$ has finite kernel.
Set $N:=\mathrm{Hom}(\mathbb{G}_m,\mathbb{T})$ and $M=\mathrm{Hom}(\mathbb{T},\mathbb{G}_m)\cong \mathrm{Hom}(N,\mathbb{Z})$. 
Fix a sufficiently divisible $l\in\mathbb{Z}_{>0}$ such that $-l(K_X+\Delta)$ is Cartier and set
\[
R:=\oplus_{m\ge0}R_m=\oplus_{m\ge0}H^0(X,\mathcal{O}_X(-ml(K_X+\Delta))).
\]

The anticanonical sheaves carry their natural $\mathbb{T}$-linearizations and we use the resulting action on $R$ throughout. Note $R$ admits the weight decomposition with respect to $\mathbb{T}$: $R_m=\oplus_{\vec{u}\in M}R_{m,u}$, where $R_{m,u}$ is the collection of sections $s$ such that for any $\chi\in N$, $\chi(t)\cdot s=t^{\langle\chi, \vec{u}\rangle}s$.
In \cite[Section 3]{BHLLX}, the moment polytope of $(X,\Delta)$ is introduced as follows:
For each integer $m \geq 1$, set
\[
P_m := \operatorname{conv.hull}
\{u \in M \mid R_{m,u} \neq 0\}
\subseteq M_{\mathbb R}.
\]
Then, the moment polytope $P$ is defined as
\[
P := \operatorname{conv.hull}
\bigcup_{m \geq 1} \frac{1}{ml} P_m.
\]
Since $R$ is  finitely generated, $P$ is also the convex hull of finitely many points in $M_{\mathbb Q}$.
Furthermore,
\[
P = \frac{1}{ml}P_m
\]
for $m>0$ sufficiently divisible.
Also, the weighted barycenter of $P$ is defined by
\begin{equation}\label{eq:weighted-barycenter}
b_P := \lim_{m \to \infty}
\frac{1}{ml\mathrm{dim}R_m}
\sum_{u \in M} \dim(R_{m,u})u\in M_{\mathbb{R}}.
\end{equation}

They also introduce the associated quadratic form
$Q \colon N_{\mathbb R} \to \mathbb R$
of the weight decomposition such that
\[
Q(v) :=
\lim_{m \to \infty}
\frac{1}{(ml)^2\dim R_m}
\sum_{u \in M}
\dim(R_{m,u})
\langle u-ml b_P,v\rangle^2.
\]

In \cite[Lemma 3.1]{BHLLX}, it is shown that $b_P\in M_{\mathbb Q}$, for any $v \in N$,
$\operatorname{DF}(X,\Delta;v) = -\langle b_P,v\rangle$
and
$\|X,\Delta;v\|_m
= \langle b_P,v\rangle
- \min_{u \in P}\langle u,v\rangle$, where $\langle \bullet,\bullet\rangle$ is the canonical pairing. 
Furthermore, \[
Q(v) = \|X,\Delta;v\|_2^2
\]
for any $v \in N$ and $Q$ is defined as a rational quadratic nonnegative form. 

\begin{lem}\label{lem:action-lift} Let $X$ be a projective normal variety and $\mathbb{P}_X(\mathcal{V})$ a projective bundle of a locally free sheaf $\mathcal{V}$ on $X$. Suppose that a connected linear algebraic group $G$ acts on $\mathbb{P}_X(\mathcal{V})$ and $X$ equivariantly and $\mathrm{Pic}(G)=0$. Then, the action on $\mathbb{P}_X(\mathcal{V})$ lifts up to $\mathcal{V}$ (not uniquely).
\end{lem}

\begin{proof}
We argue as \cite[Proposition 1.5]{GIT}. Let $\pi\colon \mathbb{P}_X(\mathcal{V})\to X$ be the canonical morphism and note that $\pi_*\mathcal{O}_{\mathbb{P}_X(\mathcal{V})}(1)\cong\mathcal{V}$. For any $x\in X$, we see that $H^1(\mathbb{P}_X(\mathcal{V})_x,\mathcal{O}(1)|_{\mathbb{P}_X(\mathcal{V})_x})=0$. Thus, if $\mathcal{O}_{\mathbb{P}_X(\mathcal{V})}(1)$ admits an action of $G$, so does $\mathcal{V}$ using base change and cohomology  \cite[III, Theorem 12.11]{Ha}. Since $\mathbb{P}_X(\mathcal{V})$ is normal, each connected component of $\mathbf{Pic}_{\mathbb{P}_X(\mathcal{V})}$ is a torsor under an abelian variety (\cite[Theorem 9.5.4]{FGA}) and the corresponding point of $\mathbf{Pic}_{\mathbb{P}_X(\mathcal{V})}$ to $\mathcal{O}_{\mathbb{P}_X(\mathcal{V})}(1)$ is fixed by $G$. As the proof of \cite[Proposition 1.5]{GIT}, we see that there exists the see-saw exact sequence
\[
0\to H^1(\mathcal{O}_{G}^*)\to H^1(\mathcal{O}_{G\times\mathbb{P}_X(\mathcal{V})}^*)\to H^0(G,R^1p_{1,*}(\mathcal{O}_{G\times\mathbb{P}_X(\mathcal{V})}^*)),
\]
where $p_1$ and $p_2$ denote the first and second projections of $G\times\mathbb{P}_X(\mathcal{V})$. Since $H^1(\mathcal{O}_{G}^*)=0$ and the image of $p_2^*\mathcal{O}_{\mathbb{P}_X(\mathcal{V})}(1)\otimes\sigma^*\mathcal{O}_{\mathbb{P}_X(\mathcal{V})}(-1)$ in $H^0(G,R^1p_{1,*}(\mathcal{O}_{G\times\mathbb{P}_X(\mathcal{V})}^*))$ is trivial by the same discussion as the proof of \cite[Proposition 1.5]{GIT}, we see that the class of $p_2^*\mathcal{O}_{\mathbb{P}_X(\mathcal{V})}(1)\otimes\sigma^*\mathcal{O}_{\mathbb{P}_X(\mathcal{V})}(-1)$ in $H^1(\mathcal{O}_{G\times\mathbb{P}_X(\mathcal{V})}^*)$ is trivial. Therefore, we see that there exists an isomorphism $\chi\colon p_2^*\mathcal{O}_{\mathbb{P}_X(\mathcal{V})}(1)\cong\sigma^*\mathcal{O}_{\mathbb{P}_X(\mathcal{V})}(1)$, where $\sigma\colon G\times\mathbb{P}_X(\mathcal{V})\to \mathbb{P}_X(\mathcal{V})$ is the action morphism. By the same discussion as the last paragraph of \cite[Proposition 1.5]{GIT}, we see that $\chi$ defines a $G$-linearlization of $\mathcal{O}_{\mathbb{P}_X(\mathcal{V})}(1)$. The induced action on $\mathcal{V}=\pi_*\mathcal{O}_{\mathbb{P}_X(\mathcal{V})}(1)$ recovers the original projective action by the equivariant evaluation map $\pi^*\mathcal{V}\to\mathcal{O}_{\mathbb{P}_X(\mathcal{V})}(1)$.
\end{proof}

By Lemma~\ref{lem:action-lift}, the projective action on $V_j$ admits a linear lift. We normalize the lift so that taking the power prescribed by $r_1^{(j)},r_2^{(j)}$ agrees with the anticanonical linearization. This removes the character ambiguity for the numerical calculations. Let $V_j=\oplus_{u\in M}V_{j,u}$ be the weight decomposition in the same way. Take $s'\in V_{j,u}\setminus\{0\}$ and we can regard $s'^{r_2^{(j)}l}\in H^0(X,-lr_1^{(j)}(K_X+\Delta))$. We can see that the character of $\mathbb{T}$-action on $s'^{r_2^{(j)}l}$ is given by $r_2^{(j)}lu+r_1^{(j)}l\lambda$ for some $\lambda\in M_{\mathbb{Q}}$ if we regard $s'^{r_2^{(j)}l}$ as an element of $H^0(X,-lr_1^{(j)}(K_X+\Delta))$.
Note that this $\lambda$ is independent of the choice of $u$ or $s'$.
Replacing $\mathbb{T}$ with the finite cover $\mathbb{T}'$ such that $\mathbb{T}'$ is a $s$-dimensional torus such that $M':=\mathrm{Hom}(\mathbb T',\mathbb G_m)=\frac{1}{l'}M$ in $M_{\mathbb Q}$ for some $l'\in\mathbb{Z}_{>0}$, we may assume that 
there exists $\lambda'\in M'$ such that $r_2^{(j)}l\lambda'=r_1^{(j)}l\lambda$ and we modify the action on $V_j$ such that the character of $\mathbb{T}'$ on $s'$ is given by $u+\lambda'$.
We say that this $\mathbb{T}'$-action is the {\it canonical action} on $V_j$ (unique up to replacing $\mathbb{T}'$ with its finite cover).
Let $D_j:=\frac{1}{d_j}\sum_{i=1}^{d_j} \mathrm{div}(s_i)$ be a basis-type divisor of $V_j$ that comes from a basis $\{s_1,\ldots,s_{d_j}\}$ such that for any $V_{j,u'}$, a subset of $\{s_1,\ldots,s_{d_j}\}$ forms a basis of $V_{j,u'}$, where $V_j:=\oplus_{u'\in M'}V_{j,u'}$ is the new weight decomposition with respect to the canonical action.
We say that such a basis type divisor $D_j$ is {\it compatible} with the action of $\mathbb{T}'$.
Set $D_j^{(i)}:=\mathrm{div}(s_i)$ and \[
R^{(j,i)}:=\oplus_{m\ge0}R^{(j,i)}_m=\oplus_{m\ge0}H^0(D_j^{(i)},\mathcal{O}_{D_j^{(i)}}(-ml(K_X+\Delta)|_{D_j^{(i)}})).
\]
Note $R^{(j,i)}$ admits the weight decomposition with respect to $\mathbb{T}'$: $R^{(j,i)}_m=\oplus_{{u}'\in M'}R^{(j,i)}_{m,u'}$.
As above, we set the moment polytope of $D_j^{(i)}$ as follows:
For each integer $m \geq 1$, set
\[
P^{(j,i)}_m := \operatorname{conv.hull}
\{u \in M^\prime \mid R^{(j,i)}_{m,u} \neq 0\}
\subseteq M_{\mathbb R}=M'_{\mathbb R}.
\]
Then, the moment polytope $P^{(j,i)}$ is defined as
\[
P^{(j,i)} := \operatorname{conv.hull}
\bigcup_{m \geq 1} \frac{1}{ml} P^{(j,i)}_m.
\]
Since $R^{(j,i)}$ is  finitely generated, $P^{(j,i)}$ is also the convex hull of finitely many points in $M_{\mathbb Q}$.
Furthermore,
\[
P^{(j,i)} = \frac{1}{ml}P^{(j,i)}_m
\]
for $m>0$ sufficiently divisible.
The weighted barycenter of $P^{(j,i)}$ is defined by
\begin{equation}\label{eq:weighted-barycenter-divisor}
b^{(j,i)} := \lim_{m \to \infty}
\frac{1}{ml\mathrm{dim}R^{(j,i)}_m}
\sum_{u \in M^\prime} \dim(R^{(j,i)}_{m,u})u\in M_{\mathbb{R}}.
\end{equation}
Then, as \cite[Lemma 3.1]{BHLLX}, we see that $\mathrm{Chow}(X,\Delta,D_j^{(i)};v)=\langle b^{(j,i)},v\rangle$. 

The boundary contributions can now be written as Chow weights. The following definition extends the mixed invariant to real cocharacters. Its independence of the compatible basis is essential: the function must depend on the linear system, rather than on the chosen weight vectors.

\begin{defn}
    For any $v\in N_{\mathbb{R}}$, we set $$\mathrm{DF}^{V}(X,\Delta;v):=(1+n\rho)\mathrm{DF}(X,\Delta;v)+n\sum_{j=1}^a\frac{w_jr^{(j)}}{d_j}\sum_{i=1}^{d_j} \mathrm{Chow}(X,\Delta,D_j^{(i)};v),$$
   where $\{D_j^{(i)}\}$ comes from a basis of $V_j$ compatible with $\mathbb{T}$. This is also compatible with $\mathbb{T}'$.
   Note that the above value is independent of the choice of $\{D_j^{(i)}\}$. Indeed, if $D_j^{(i)}$ and $D_j^{(k)}$ belong to the same $V_{j,u'}$ for $u'\in M'$, then $D_j^{(i)}$ and $D_j^{(k)}$ are $\mathbb{T}'$-equivariantly linear equivalent. 
Using the same argument as \cite[Lemma 2.4]{BHLLX}, it is not hard to see that $\mathrm{Chow}(X,\Delta,D_j^{(i)};v)=\mathrm{Chow}(X,\Delta,D_j^{(k)};v)$.
Furthermore, we set 
\[
\|X,\Delta,{V};v\|_m:=\mathrm{DF}(X,\Delta;v)-\mathrm{DF}^{V}(X,\Delta;v)+\|X,\Delta;v\|_m.
\]
Note that $\mathrm{DF}^{V}(X,\Delta;v)$ is linear on $N_{\mathbb{R}}$ but $\|X,\Delta,{V};v\|_m$ is rational piecewise linear and convex since so is $\|X,\Delta;v\|_m$.
\end{defn}

We check that this weight formula agrees with the mixed Donaldson--Futaki invariant already defined for test configurations. The passage to a finite torus cover causes no change, since both the invariant and the norms scale by the degree of the corresponding base change.

\begin{lem}\label{lem::fundamental-fact}
If $(\mathcal{X},\Delta_{\mathcal{X}},\mathcal{V})$ is the special test configuration induced $v\in  N$, then $\mathrm{DF}^{V}(X,\Delta;v)=\mathrm{DF}(\mathcal{X},\Delta_{\mathcal X},\mathcal V)$ and $\|\mathcal X,\Delta_{\mathcal X},\mathcal{V}\|_m=\|X,\Delta,{V};v\|_m$.
\end{lem}

\begin{proof}
First we assume that $v\in N':=\mathrm{Hom}(\mathbb{G}_m,\mathbb T')\subset N$.
Let $\mathcal{D}_j^{(i)}$ be the induced test configuration for $D_j^{(i)}$ by $\mathcal{X}$ using the same notation as above.
As the calculation of the proof of \cite[Proposition 2.25]{ascher2024wall}, we see that
\begin{align*}
&\mathrm{DF}\left(\mathcal{X},\Delta_{\mathcal X}+\sum_{j=1}^a\left(\frac{w_j}{d_j}\sum_{i=1}^{d_j}\mathcal{D}_j^{(i)}\right)\right)=(1-\rho)\mathrm{DF}\left(\mathcal{X},\Delta_{\mathcal X}\right) \\
&+\rho\frac{\left(K_{\overline{\mathcal{X}}/\mathbb{P}^1}+\Delta_{\overline{\mathcal{X}}}+\rho^{-1}\sum_{j=1}^a\left(\frac{w_j}{d_j}\sum_{i=1}^{d_j}\mathcal{D}_j^{(i)}\right)\right)\cdot (-K_{\overline{\mathcal{X}}/\mathbb{P}^1}-\Delta_{\overline{\mathcal{X}}})^n}{(-K_X-\Delta)^n}.
\end{align*}
By a direct computation, we see that 
$$\mathrm{DF}(\mathcal{X},\Delta_{\mathcal{X}},\mathcal{V}):=(1+n\rho)\mathrm{DF}(\mathcal{X},\Delta_{\mathcal{X}})+n\sum_{j=1}^a\frac{w_jr^{(j)}}{d_j}\sum_{i=1}^{d_j} \mathrm{Chow}(\mathcal X,\Delta_{\mathcal X},\mathcal D_j^{(i)};v).$$
Therefore, we complete the proof by Lemma \ref{lem:DF-interpretation} when $v\in N'$.

If $v\in N$ in general, we can take an integer $l'>0$ such that $l'v\in N'$.
Let $(\mathcal{X}^{(l')},\Delta_{\mathcal{X}}^{(l')},\mathcal{V}^{(l')})$ be the test configuration induced by $l'v$.
It is easy to check that $(\mathcal{X}^{(l')},\Delta_{\mathcal{X}}^{(l')},\mathcal{V}^{(l')})$ is special again and $\|\mathcal{X}^{(l')},\Delta_{\mathcal{X}}^{(l')},\mathcal{V}^{(l')}\|_{\mathrm{m}}=l'\|\mathcal X,\Delta_{\mathcal X},\mathcal{V}\|_m$ and $\mathrm{DF}(\mathcal{X}^{(l')},\Delta_{\mathcal{X}}^{(l')},\mathcal{V}^{(l')})=l'\mathrm{DF}(\mathcal X,\Delta_{\mathcal X},\mathcal{V})$ by \cite[Propositions 7.8 and 7.16]{BHJ}.
Thus, the assertion follows from what we have shown and the linearity of $\mathrm{DF}^{V}(X,\Delta;v)$ on $N_{\mathbb{R}}$ and the piecewise linearity of $\|X,\Delta,{V};v\|_m$.
\end{proof}

We also need these numerical functions to be constant in connected equivariant families. For the new linear system terms, this follows from the local freeness of the weight subbundles: their ranks are constant on a connected base. This gives the following analogue of \cite[Lemma 2.4]{BHLLX}.

\begin{lem}\label{lem:BHHLX--Lem2.4}
 Let $f\colon(\mathcal{X},\Delta,\mathcal{V}=\sum_{i=1}^aw_i\mathcal{V}_i)\to T$ be a locally stable family of log Fano $\mathbb{Q}$-pairs over a connected scheme $T$ of finite type with genuinely weighted linear systems with the fixed numerical data.
 Suppose that there exists the family of $\mathbb{Q}$-Cartier divisorial sheaves $\mathscr{L}_j$, whose geometric fibers give complete linear systems containing the fiber of $\mathcal{V}_j$ such that $f_*\mathscr{L}_j/\mathcal{V}_j$ is locally free for any $1\le j\le a$.
 Suppose also that an algebraic torus $\mathbb{T}$ acts on $(X,\Delta,\mathcal{V})$ fiberwisely, then $\mathrm{DF}(\mathcal X_t,\Delta_t,\mathcal{V}_t;v)$ and $\|\mathcal X_t,\Delta_t,\mathcal{V}_t;v\|_{\mathrm{m}}$ for any $v\in N$ are independent of the choice of closed points $t\in T$.
\end{lem}

\begin{proof}
By the Kawamata--Viehweg vanishing theorem and \cite[III, Theorem 12.11]{Ha}, $f_*\mathscr{L}_j$ is locally free and hence so is $\mathcal{V}_j$.
Here, as the proof of Lemma \ref{lem::fundamental-fact}, we may replace $\mathbb{T}$ with its finite cover and assume that the action of $\mathbb{T}$ lifts to $\mathcal{V}_j$ as the canonical action fiberwisely.
By the diagonalizabitility of $\mathbb T$, for any $u\in M$, the weight spaces satisfy that $(\mathcal{V}_{j,u})_t=\mathcal{V}_{j,t,u}$ for any $t\in T$, where $\mathcal{V}_{j,u}$ is the weight $u\in M$ part of $\mathcal{V}_j$. 
Therefore, the same reasoning as \cite[Lemma 2.4]{BHLLX} works and we obtain the proof.
\end{proof}

\subsection{Extension of degenerations}\label{subsec:degeneration-extension}

We now establish the degeneration results needed for the stratification. The first says that a degeneration induced by a divisor computing $\delta^V$ preserves the value of $\delta^V$ on the central fiber. Lower semicontinuity gives one inequality. For the other, an invariant destabilizing divisor on the central fiber would produce a compatible basis-type boundary contradicting the corresponding result for ordinary log pairs.

\begin{thm}\label{thm:BLZ--2.5.2}
Let $(X,\Delta,V)$ be a log Fano $\mathbb{Q}$-pair with a weighted linear system  and with the fixed numerical invariants.
Let $E$ be a prime divisor over $X$ that computes $\delta^{V}(X,\Delta)$. If $\delta^{V}(X,\Delta)\le1$, then $E$ induces a special test configuration $(\mathcal{X},\Delta_{\mathcal{X}},\mathcal{V})$ such that $\delta^{\mathcal{V}_0}(\mathcal{X}_0,\Delta_{\mathcal{X},0})=\delta^{V}(X,\Delta)$.  
\end{thm}

\begin{proof}
 Note that $\delta^{\mathcal{V}_0}(\mathcal{X}_0,\Delta_{\mathcal{X},0})\le\delta^{V}(X,\Delta)\le1$ by Theorem \ref{thm:blumliu}.
 To show the converse inequality, we may assume that $\delta^{\mathcal{V}_0}(\mathcal{X}_0,\Delta_{\mathcal{X},0})<\delta^{V}(X,\Delta)$.
 There exists a $\mathbb{G}_m$-invariant prime divisor $F$ over $\mathcal{X}_0$ such that $\frac{A_{\mathcal{X}_0,\Delta_{\mathcal{X},0}}(F)}{S_{\mathcal{X}_0,\Delta_{\mathcal{X},0}}^{\mathcal{V}_0}(F)}<\delta^{V}(X,\Delta)$ by Corollary \ref{cor:key-to-S-cpltandtheta}. 
 Let $v'$ be the valuation, which is induced by the $\mathbb{G}_m$-action on $\mathcal{X}_0$.
 By \cite[Lemma 4.9]{Mallory}, take a $\mathbb{G}_m$-invariant basis type divisor $D$ of $\mathcal{V}_0$ compatible with $v'$ and $F$. Let $\mathcal{D}$ be a $\mathbb{G}_m$-equivariant lift of $D$ to $\mathcal{X}$ such that $\mathcal{D}_1$ is a basis type divisor of $V$, where $\mathcal{D}_1$ is the fiber over $1\in\mathbb A^1$.
 Here, we may take $\mathcal{D}_1$ compatible with $E$ by the choice of $D$.
 It is not hard to check that $E$ also computes $\delta(X,\Delta+\delta^{V}(X,\Delta)\mathcal{D}_1)\le1$ and $\delta(X,\Delta+\delta^{V}(X,\Delta)\mathcal{D}_1)=\frac{1-\rho}{1-\rho\delta^{V}(X,\Delta)}\delta^{V}(X,\Delta)$.
 By \cite[Theorem 4.11]{LZ}, we see that $\delta(X,\Delta+\delta^{V}(X,\Delta)\mathcal{D}_1)=\delta(\mathcal{X}_0,\Delta_{\mathcal X,0}+\delta^{V}(X,\Delta)D)$.
 However, since $\frac{A_{\mathcal{X}_0,\Delta_{\mathcal{X},0}}(F)}{S_{\mathcal{X}_0,\Delta_{\mathcal{X},0}}^{\mathcal{V}_0}(F)}<\delta^{V}(X,\Delta)$, we see that 
 \[
 A_{\mathcal{X}_0,\Delta_{\mathcal{X},0}+\delta^{V}(X,\Delta)D}(F)<(1-\rho)\delta^{V}(X,\Delta)S_{\mathcal{X}_0,\Delta_{\mathcal{X},0}}(F).
 \]
 This is a contradiction.
 Therefore, we see that $\delta^{\mathcal{V}_0}(\mathcal{X}_0,\Delta_{\mathcal{X},0})=\delta^{V}(X,\Delta)$.
\end{proof}

To compare two minimizing degenerations, we place them in a common two parameter family, as in \cite[Theorem 5.4]{BLZ}. A basis compatible with both valuations reduces the construction of the underlying family to the ordinary boundary pair case. The additional point is to extend each linear system as a subbundle, including at the origin of $\mathbb{A}^2$. This family will later give uniqueness of the optimal degeneration.

\begin{thm}\label{thm:BLZ-Theta-like}
    Let $(\mathcal{X}^1,\Delta^1,\mathcal{V}^1)$ and
$(\mathcal{X}^2,\Delta^2,\mathcal{V}^2)$ be special test configurations
of a K-unstable log Fano $\mathbb{Q}$-pair $(X,\Delta,V=\sum_{j=1}^aw_j V_j)$ with a weighted linear system induced by special divisorial valuations $v_1$ and $v_2$, respectively. 
Let $L_j$ denote the $\mathbb Q$-Cartier divisorial sheaf such that $V_j\subset H^0(X,L_j)$. Choose compatible equivariant divisorial extensions $\mathcal{L}_j^1$ and $\mathcal{L}_j^2$ of $L_j\times\mathbb{G}_m$ on $\mathcal{X}^1$ and $\mathcal{X}^2$, respectively, as in the definition of a special test configuration above. If the induced valuations $v_1$ and $v_2$ by $(\mathcal{X}^1,\Delta^1,\mathcal{V}^1)$ and $(\mathcal{X}^2,\Delta^2,\mathcal{V}^2)$ compute $\delta^{V}(X,\Delta)$, then there exists a $\mathbb{G}_m^2$-equivariant family of log Fano pairs with genuinely weighted linear systems
\[
g \colon (\mathfrak{X},\mathfrak{D},\mathscr{V}=\sum_{j=1}^aw_j\mathscr{V}_j) \to \mathbb{A}^2
\]
with the data of an isomorphism
\[
(\mathfrak{X}_{(1,1)},\mathfrak{D}_{(1,1)},\mathscr{V}_{(1,1)}) \simeq (X,\Delta,V)
\]
such that there are isomorphisms of test configurations
\[
(\mathcal{X}^1,\Delta^1,\mathcal{V}^1)
\simeq
(\mathfrak{X},\mathfrak{D},\mathscr{V})|_{\mathbb{A}^1\times\{1\}}
\quad\text{and}\quad
(\mathcal{X}^2,\Delta^2,\mathcal{V}^2)
\simeq
(\mathfrak{X},\mathfrak{D},\mathscr{V})|_{\{1\}\times\mathbb{A}^1}.
\]

Furthermore, there exist $\mathbb{G}_m^2$-equivariant families of $\mathbb{Q}$-Cartier divisorial sheaves $\mathscr{L}_j$ on $\mathfrak{X}$ flat over $\mathbb{A}^2$ such that $\mathscr{L}_j|_{\mathbb{A}^1\times\{1\}}=\mathcal L_j^1$ and $\mathscr{L}_j|_{\{1\}\times\mathbb{A}^1}=\mathcal L_j^2$ with inclusions $\mathscr{V}_j\subset g_*\mathscr{L}_j$ such that $g_*\mathscr{L}_j/\mathscr{V}_j$ is locally free for $1\le j\le a$.
\end{thm}

\begin{proof}
Take a basis type divisor $D$ of $V$ compatible with both of $v_1$ and $v_2$ by \cite[Lemma 3.1]{abban2022k}.
Note that $D$ is a $\mathbb{Q}$-divisor since we assumed that $w_1,\ldots,w_a\in\mathbb Q$.
It is easy to check that $(X,\Delta+\delta^V(X,\Delta)D)$ is not K-semistable and $v_1$ and $v_2$ compute $\delta(X,\Delta+\delta^V(X,\Delta)D)$ by Theorem \ref{thm:finitegeneration:LXZ}.
Therefore, we can apply \cite[Theorem 5.4]{BLZ} and take a locally stable $\mathbb{G}_m^2$-equivariant family
of log Fano pairs 
\[
g \colon (\mathfrak{X},\mathfrak{D}+\delta^V(X,\Delta)\mathscr{D}) \to \mathbb{A}^2
\]
with the data of an isomorphism
\[
(\mathfrak{X}_{(1,1)},\mathfrak{D}_{(1,1)},\mathscr{D}_{(1,1)}) \simeq (X,\Delta,D)
\]
such that there are isomorphisms of test configurations
\[
(\mathcal{X}^1,\Delta^1,\mathcal{D}^1)
\simeq
(\mathfrak{X},\mathfrak{D},\mathscr{D})|_{\mathbb{A}^1\times\{1\}}
\quad\text{and}\quad
(\mathcal{X}^2,\Delta^2,\mathcal{D}^2)
\simeq
(\mathfrak{X},\mathfrak{D},\mathscr{D})|_{\{1\}\times\mathbb{A}^1},
\]
where $\mathcal{D}^i$ is the test configuration induced by $\mathcal{X}$ for $D$ for $i=1,2$.
Note that $g \colon (\mathfrak{X},\mathfrak{D})\to \mathbb{A}^2$ is a locally stable family of log Fano pairs, which is independent of the choice of $D$ above.
Indeed, since $\mathcal{D}^i\sim_{\mathbb{Q}}-\rho(K_{\mathcal{X}^i}+\Delta^i)$ for $i=1,2$ and $\mathfrak{X}_{(0,0)}$ is of codimension two, we see that $\mathscr{D}\sim_{\mathbb{Q},\mathbb{A}^2}-\rho(K_{\mathfrak{X}}+\mathfrak{D})$.
Therefore, $g \colon (\mathfrak{X},\mathfrak{D})\to \mathbb{A}^2$ is a locally stable family of log Fano pairs.
This implies that $\mathfrak{X}=\mathbf{Proj}_{\mathbb{A}^2}(\oplus_{m\ge0}\iota_*g^{\circ}_*\mathcal{O}_{\mathfrak{X}^\circ}(-ml(K_{\mathfrak{X}^\circ}+\mathfrak{D}^\circ)))$ by \cite[Theorem 11.39]{kollar-moduli}, where $\iota\colon \mathbb{A}^2\setminus\{(0,0)\}\hookrightarrow\mathbb{A}^2$ and let the restriction of $g$ on the inverse image $\mathbb{A}^2\setminus\{(0,0)\}$ denote $g^{\circ}\colon (\mathfrak{X}^\circ,\mathfrak{D}^\circ)\to \mathbb{A}^2\setminus\{(0,0)\}$ for any sufficiently divisible $l>0$.
By this formula, we see that $D$ does not affect the isomorphism class of $g$.
Let $\mathscr{L}_j$ denote the extension of $\mathcal{L}_j^1\times\mathbb{G}_m$ and $\mathbb{G}_m\times\mathcal{L}_j^2$ in $\mathfrak{X}$.
It is easy to see that $\mathscr{L}_j$ is a $\mathbb{G}_{m}^2$-equivariant $\mathbb{Q}$-Cartier divisorial sheaf flat over $\mathbb{A}^2$ by \cite[Proposition 2.79]{kollar-moduli}.
Consider $g^{\circ}_*\mathscr{L}_j|_{\mathfrak{X}^\circ}$ and we can patch $\mathcal{V}^1_j\times\mathbb{G}_m$ and $\mathbb G_m\times\mathcal{V}^2_j$ together to obtain $\mathscr{V}_j^\circ\subset g^{\circ}_*\mathscr{L}_j|_{\mathfrak{X}^\circ}$ on $\mathbb{A}^2\setminus\{(0,0)\}$.
Consider $\mathscr{V}_j:=\iota_*\mathscr{V}_j^\circ\subset g_*\mathscr{L}_j$ by the $S_2$-ness of $\mathscr{L}_j$.
Due to the Auslander-Buchsbaum theorem, we see that $\mathscr{V}_j$ is locally free.
We have to show that $g_*\mathscr{L}_j/\mathscr{V}_j$ is locally free.
To show this, by \cite[(3.G) and (20.E)]{Mat}, it suffices to show that $\mathscr{V}_{j,(0,0)}\hookrightarrow H^0(\mathfrak{X}_{(0,0)},\mathscr{L}_{j,(0,0)})$.
Since this is a $\mathbb{G}_m^2$-equivariant linear map, if this is not injective, then there is a $\mathbb{G}_{m}^2$-semi-invariant section $s_j\in\Gamma(\mathbb{A}^2,\mathscr{V}_{j})$ with nonzero fiber at $(0,0)$ that is mapped to zero in $H^0(\mathfrak{X}_{(0,0)},\mathscr{L}_{j,(0,0)})$.
In this case, change $D$ and suppose that $D$ contains $\frac{w_j}{d_j}\mathrm{div}(s_j)_{(1,1)}$.
Indeed, we can choose $D$ containing $\frac{w_j}{d_j}\mathrm{div}(s_j)_{(1,1)}$ and compatible with $v_1$ and $v_2$ by the proof of \cite[Lemma 3.1]{abban2022k}.
Then, $\frac{w_j}{d_j}\mathrm{div}(s_j)\subset \mathscr{D}$.
By assumption on $s_j$, $\mathfrak{X}_{(0,0)}\subset\mathrm{div}(s_j)$.
However, this contradicts the fact that $g \colon (\mathfrak{X},\mathfrak{D}+\delta^V(X,\Delta)\mathscr{D}) \to \mathbb{A}^2$ is locally stable.
Therefore, $\mathscr{V}_{j,(0,0)}\hookrightarrow H^0(\mathfrak{X}_{(0,0)},\mathscr{L}_{j,(0,0)})$ for all $1\le j\le a$.
\end{proof}

We record separately the existence of an extension over a DVR after base change. At this stage the special fiber need not be K-semistable. The underlying log Fano pair is extended using \cite{LX}, and saturation extends the linear systems. At the end of the section, the $\Theta$-stratification will be used to replace such an extension by one with K-semistable special fiber.

\begin{lem}\label{lem:lx-extend}
Let $R$ be a DVR essentially of finite type over $\mathbbm{k}$ with the fractional field $K$.

Let $ (X^\circ,\Delta^\circ,(\mathcal{P}^\circ_j)_{j=1}^a,(\lambda^\circ_j)_{j=1}^a)\to \mathrm{Spec}\,K$ be a family of log Fano $\mathbb{Q}$-pair with linear systems. 
Then, there exist an extension of DVRs $R\hookrightarrow R'$ with the fractional field $K'$ and $(X',\Delta',(\mathcal{P}'_j)_{j=1}^a,(\lambda'_j)_{j=1}^a)\to \mathrm{Spec} \,R'$ such that $(X',\Delta',(\mathcal{P}'_j)_{j=1}^a,(\lambda'_j)_{j=1}^a)_{K'}\cong (X^\circ,\Delta^\circ,(\mathcal{P}^\circ_j)_{j=1}^a,(\lambda^\circ_j)_{j=1}^a)\times_{K}K'$.
\end{lem}

\begin{proof}
Replacing $K$ with its suitable unramified cover and $R$, we may assume that there exist a $\mathbb{Q}$-Cartier divisorial sheaf $\mathscr{L}_j^\circ$ on $X^\circ$ representing $\lambda^\circ_j$ and the corresponding sub $K$-vector space $\mathcal{V}_j^\circ\subset H^0(X^\circ,\mathscr{L}_j^\circ)$ for any $1\le j\le a$.  
As noted in the proof of \cite[Corollary 7.4]{BHLLX}, we can apply \cite[Theorem 1]{LX} (this also holds for the case where the boundary divisor is not zero and for families over Dedekind schemes essentially of finite type over $\mathbbm{k}$) to this case and show that there exist an extension of DVRs $R\hookrightarrow R'$ with the fractional field $K'$ and a locally stable family of log Fano pairs $(X',\Delta')\to \mathrm{Spec} \,R'$ such that $(X',\Delta')_{K'}\cong (X^\circ,\Delta^\circ)\times_{K}K'$.
Choose a divisorial extension $\mathscr{L}_j'$ of $\mathscr{L}^\circ_{j,K'}$ to $X'$. Since the special fiber is irreducible and Cartier, the proportionality with $-(K_{X'/R'}+\Delta')$ extends up to a multiple of that fiber; in particular, $\mathscr{L}_j'$ is $\mathbb{Q}$-Cartier. The ambiguity of a vertical twist does not affect the relative divisorial class.
By the Kawamata--Viehweg vanishing theorem and \cite[III, Theorem 12.11]{Ha}, we see that $H^0(X',\mathscr{L}'_j)$ is a free $R'$-module.
Let $\mathcal{F}\subset H^0(X',\mathscr{L}'_j)$ be an extension of $\mathcal{V}^\circ_{j,K'}$ as a coherent sheaf.
Take the saturation $\mathcal{V}'_j$ of $\mathcal{F}\subset H^0(X',\mathscr{L}'_j)$ and let $\mathcal{P}_j':=\mathbb{P}_{R'}(H^0(X',\mathscr{L}'_j)/\mathcal{V}'_j)$.
Hence, we obtain the assertion.
\end{proof}

We next extend a minimizing test configuration along a family over a DVR when the mixed $\delta$-invariant does not drop. The hypothesis and the specialization inequality force the generic and special values to agree. The construction must preserve both this minimizing property and the ranks of the linear systems; these are the two points needed for the specialization argument for $M^w$ below.

\begin{thm}\label{thm:bhllx--6.2}
Let $R$ be a DVR essentially of finite type over $\mathbbm{k}$ with the fractional field $K$ and the residue field $\kappa$.
Let $ (X,\Delta,V=\sum_{j=1}^aw_jV_j)\to \mathrm{Spec}\,R$ be a family of log Fano pair with genuinely weighted linear systems with the fixed numerical data. 
Suppose that there exists a special test configuration $(\mathcal X_K, \Delta_{\mathcal X_K},\mathcal V_K)$ of $(X_K,\Delta_K,V_K)$, which is induced by a minimizer $v_K=c\mathrm{ord}_{E_K}$ of $\delta^{V_K}(X_K,\Delta_K)$, where $c\in\mathbb{Q}_{>0}$ and $E_K$ is a prime divisor over $X_K$.
Suppose further that $\delta^{V_K}(X_K,\Delta_K)\le \delta^{V_\kappa}(X_\kappa,\Delta_\kappa)\le1$.

Then, we can extend $(\mathcal X_K, \Delta_{\mathcal X_K},\mathcal V_K)$ to a $\mathbb{G}_m$-equivariant locally stable family $(\mathcal X, \Delta_{\mathcal X},\mathcal V)\to \mathbb{A}^1_R$ such that $(\mathcal X_{\kappa}, \Delta_{\mathcal X_\kappa},\mathcal V_\kappa)$ is a special test configuration of $(X_{\kappa},\Delta_{\kappa},V_\kappa)$ such that $$\mathrm{DF}(\mathcal X_{\kappa}, \Delta_{\mathcal X_\kappa},\mathcal V_\kappa)/\|\mathcal X_{\kappa}, \Delta_{\mathcal X_\kappa},\mathcal V_\kappa\|_{\mathrm{m}}=\delta^{V_{\kappa}}(X_{\kappa},\Delta_{\kappa})-1.$$

\end{thm}

\begin{proof}
Note that $\delta^{V_K}(X_K,\Delta_K)\ge \delta^{V_\kappa}(X_\kappa,\Delta_\kappa)$ by Lemma \ref{lem:lower-semi-conti} and hence $\delta^{V_K}(X_K,\Delta_K)=\delta^{V_\kappa}(X_\kappa,\Delta_\kappa)$.
If $\delta^{V_\kappa}(X_\kappa,\Delta_\kappa)=1$, this is nothing but Theorem \ref{thm:theta-s-complete}.
Indeed, by Theorem \ref{thm:theta-s-complete}, there exists a $\mathbb{G}_m$-equivariant locally stable family $(\mathcal X, \Delta_{\mathcal X},\mathcal V)\to \mathbb{A}^1_R$ such that $(\mathcal X_{\kappa}, \Delta_{\mathcal X_\kappa},\mathcal V_\kappa)$ is a special test configuration of $(X_{\kappa},\Delta_{\kappa},V_\kappa)$ such that $(\mathcal X_{\kappa,0}, \Delta_{\mathcal X_{\kappa,0}},\mathcal V_{\kappa,0})$ is K-semistable.
Let $v$ denote the $\mathbb{G}_m$-action on $(\mathcal X_{\kappa,0}, \Delta_{\mathcal X_{\kappa,0}},\mathcal V_{\kappa,0})$ induced by $(\mathcal X_{\kappa}, \Delta_{\mathcal X_\kappa},\mathcal V_\kappa)$ then $\mathrm{DF}(\mathcal X_{\kappa}, \Delta_{\mathcal X_\kappa},\mathcal V_{\kappa})=\mathrm{DF}^{\mathcal V_{\kappa,0}}(\mathcal X_{\kappa,0}, \Delta_{\mathcal X_{\kappa,0}};v)\ge0$.
Since $(\mathcal X_{\kappa,0}, \Delta_{\mathcal X_{\kappa,0}},\mathcal V_{\kappa,0})$ is K-semistable, 
\[
-\mathrm{DF}^{\mathcal V_{\kappa,0}}(\mathcal X_{\kappa,0}, \Delta_{\mathcal X_{\kappa,0}};v)=\mathrm{DF}^{\mathcal V_{\kappa,0}}(\mathcal X_{\kappa,0}, \Delta_{\mathcal X_{\kappa,0}};-v)\ge 0.
\]
Hence,
$$\mathrm{DF}(\mathcal X_{\kappa}, \Delta_{\mathcal X_\kappa},\mathcal V_{\kappa})/\|\mathcal X_{\kappa}, \Delta_{\mathcal X_\kappa},\mathcal V_{\kappa}\|_{\mathrm{m}}=\delta^{V_{\kappa}}(X_{\kappa},\Delta_{\kappa})-1=0$$
in this case.

Suppose that $\delta^{V_{\kappa}}(X_{\kappa},\Delta_{\kappa})<1$. We set $V_m:=V+\frac{(1-\rho)}{m}H^0(X,-m(K_X+\Delta))$, for any sufficiently divisible $m>0$. Note that $E_K$ can be extended to a prime divisor $E$ over $X$.
Let $\mathscr{F}_E$ denote the filtration induced by $E$ on $V_m$.
We can take a relative basis-type divisor $D_m$ of $V_m$ as \cite[Section 3.1.4]{BLXZ} that is compatible with $E$.
Here, we note that for any basis type divisor of $V_{m,\kappa}$ can be extended to a relative basis type divisor of $V_m$.
Take $\delta_m\in \mathbb{Q}_{>0}$ such that $\delta_m<\min\{\delta_m^{V_K}(X_K,\Delta_K),\delta_m^{V_\kappa}(X_\kappa,\Delta_\kappa)\}$ and $$\lim_{m\to\infty}\delta_m=\lim_{m\to\infty}\delta_m^{V_K}(X_K,\Delta_K)=\lim_{m\to\infty}\frac{A_{X_K,\Delta_K}(E_K)}{S_{X_K,\Delta_K,m}^{V_K}(E_K)}=\delta^{V_K}(X_K,\Delta_K)<1.$$
We may assume for any sufficiently divisible $m$, $\delta_m<1$.
Therefore, for any $\epsilon>0$, there exists $m\in \mathbb{Z}_{>0}$ sufficiently divisible such that $(X,\Delta+\delta_mD_m+X_{\kappa})$ is lc and $A_{X,\Delta+\delta_mD_m+X_{\kappa}}(E)<\epsilon$.
Take a very general $H\in |-K_X-\Delta/R|_{\mathbb{Q}}$ such that $(X,\Delta+\delta_mD_m+X_{\kappa}+(1-\delta_m)H)$ is lc for any sufficiently divisible $m$. 
We can do this since we assumed that $\mathbbm{k}$ is uncountable.
From now on, we fix a relative basis type divisor $D'$ of $V$ compatible with $E$ and we may assume that $D'\le D_m$ for any sufficiently divisible $m$.
By \cite[Lemma 4.4]{BLXZ}, we see that there exist $\alpha\in \mathbb{Q}_{>0}$ and $\Gamma\in |-K_X-\Delta/R|_{\mathbb{Q}}$ such that $(X,\Delta+\Gamma+X_{\kappa})$ is lc, $\Gamma\ge \alpha D'+\alpha H$ and $A_{X,\Delta+\Gamma+X_{\kappa}}(E)=0$.
This means that $(X,\Delta+\Gamma)\to \mathrm{Spec}\,R$ is a locally stable family of boundary polarized CY pairs (see \cite[Definition 2.9]{ABB+} for the definition).
By \cite[Theorem 6.3]{ABB+}, there exists a $\mathbb{G}_m$-equivariant locally stable family of boundary polarized CY pairs $\pi\colon (\mathcal{X},\Delta_{\mathcal{X}}+\mathcal{G})\to \mathbb{A}^1_R$ such that $(\mathcal{X}_\kappa,\Delta_{\mathcal{X}_\kappa}+\mathcal{G}_\kappa)$ is a test configuration of $(X_\kappa,\Delta_\kappa+\Gamma_\kappa)$.
Let $(\mathbb{A}^1_R)^\circ$ be the complement the zero point $\mathbf{0}$ of $\mathbb{A}^1_\kappa$.
Then, $\mathcal{X}=\mathbf{Proj}_{\mathbb{A}^1_R}(\oplus_{m}H^0(\mathcal{X}\times_{\mathbb{A}^1_R}(\mathbb{A}^1_R)^\circ,\mathcal{O}_{\mathcal{X}\times_{\mathbb{A}^1_R}(\mathbb{A}^1_R)^\circ}(-ml(K_{\mathcal{X}^\circ}+\Delta_{\mathcal{X}}^\circ))))$ and $\mathcal{X}$ is independent of the choice of $\Gamma$, $D'$ or $H$.
Let $v$ be the $\mathbb{G}_m$-action on $(\mathcal{X}_{0},\Delta_{\mathcal{X}_0})$ induced by the test configuration.
Set $\mathcal{D}'$ as the Zariski closure of $D'\times\mathbb{G}_m$ in $\mathcal{X}$ and note that $\mathcal{D}'$ is relative Mumford and $\mathbb{Q}$-Cartier.
Since $\delta^{V_K}(X_K,\Delta_K)=\delta^{V_\kappa}(X_\kappa,\Delta_\kappa)$, \begin{align*}
\delta(\mathcal{X}_K,\Delta_K+\delta^{V_{\kappa}}(X_{\kappa},\Delta_\kappa)\mathcal{D}'_K)=\delta(\mathcal{X}_\kappa,\Delta_\kappa+\delta^{V_{\kappa}}(X_{\kappa},\Delta_\kappa)\mathcal{D}'_\kappa).
\end{align*}
Indeed, Lemma \ref{lem--delta--comparison} shows that $\delta(\mathcal{X}_\kappa,\Delta_\kappa+\delta^{V_{\kappa}}(X_{\kappa},\Delta_\kappa)\mathcal{D}'_\kappa)\ge\frac{\delta^{V_{\kappa}}(X_{\kappa},\Delta_\kappa)(1-\rho)}{(1-\rho\delta^{V_{\kappa}}(X_{\kappa},\Delta_\kappa))}$ but \[\delta(\mathcal{X}_K,\Delta_K+\delta^{V_{\kappa}}(X_{\kappa},\Delta_\kappa)\mathcal{D}'_K)=\frac{\delta^{V_{\kappa}}(X_{\kappa},\Delta_\kappa)(1-\rho)}{(1-\rho\delta^{V_{\kappa}}(X_{\kappa},\Delta_\kappa))}\]
since $\mathcal{D}_K$ is compatible with $E_K$. Thus, the reverse inequality follows from \cite[Theorem 7.27]{Xu}.
Using the uniqueness of the family of \cite[Proposition 6.2]{BHLLX}, we can conclude that $$(\mathcal{X}_\kappa,\delta^{V_{\kappa}}(X_{\kappa},\Delta_\kappa)\mathcal{D}'_\kappa+\Delta_{\mathcal{X}_\kappa})$$ is a special test configuration as the argument of the proof of \cite[Corollary 3.13]{BLZ}.
This means that $(\mathcal{X}_{\kappa},\delta^{V_{\kappa}}(X_{\kappa},\Delta_\kappa)\mathcal{D}'_{\kappa}+\Delta_{\mathcal{X}_{\kappa}})$ is a special test configuration and hence we have that $(\mathcal{X}_{\kappa,0},\delta^{V_{\kappa}}(X_{\kappa},\Delta_\kappa)\mathcal{D}'_{\kappa,0}+\Delta_{\mathcal{X}_{\kappa,0}})$ is klt.
Using the argument of \cite[Lemma 2.4]{BHLLX}, since $E_K$ computes $\delta(\mathcal{X}_K,\delta^{V_{\kappa}}(X_{\kappa},\Delta_\kappa)\mathcal{D}'_K+\Delta_{\mathcal{X}_K})$, we see that 
\begin{align*}
\delta(\mathcal{X}_K,\delta^{V_{\kappa}}(X_{\kappa},\Delta_\kappa)\mathcal{D}'_K+\Delta_{\mathcal{X}_K})-1&=\frac{\mathrm{DF}(\mathcal{X}_K,\delta^{V_{\kappa}}(X_{\kappa},\Delta_\kappa)\mathcal{D}'_K+\Delta_{\mathcal{X}_K})}{\|\mathcal{X}_K,\delta^{V_{\kappa}}(X_{\kappa},\Delta_\kappa)\mathcal{D}'_K+\Delta_{\mathcal{X}_K}\|_{\mathrm{m}}}\\
&=\frac{\mathrm{DF}(\mathcal{X}_{K,0},\delta^{V_{\kappa}}(X_{\kappa},\Delta_\kappa)\mathcal{D}'_{K,0}+\Delta_{\mathcal{X}_{K,0}};v)}{\|\mathcal{X}_{K,0},\delta^{V_{\kappa}}(X_{\kappa},\Delta_\kappa)\mathcal{D}'_{K,0}+\Delta_{\mathcal{X}_{K,0}};v\|_{\mathrm{m}}}\\
&=\frac{\mathrm{DF}(\mathcal{X}_{\kappa,0},\delta^{V_{\kappa}}(X_{\kappa},\Delta_\kappa)\mathcal{D}'_{\kappa,0}+\Delta_{\mathcal{X}_{\kappa,0}};v)}{\|\mathcal{X}_{\kappa,0},\delta^{V_{\kappa}}(X_{\kappa},\Delta_\kappa)\mathcal{D}'_{\kappa,0}+\Delta_{\mathcal{X}_{\kappa,0}};v\|_{\mathrm{m}}}\\
&=\frac{\mathrm{DF}(\mathcal{X}_\kappa,\delta^{V_{\kappa}}(X_{\kappa},\Delta_\kappa)\mathcal{D}'_\kappa+\Delta_{\mathcal{X}_\kappa})}{\|\mathcal{X}_\kappa,\delta^{V_{\kappa}}(X_{\kappa},\Delta_\kappa)\mathcal{D}'_\kappa+\Delta_{\mathcal{X}_\kappa}\|_{\mathrm{m}}}.
\end{align*}
Note that the $\mathbb{Q}$-Cartier divisorial sheaf $L_j$ on $X$ such that $V_j\subset H^0(X,L_j)$ and $H^0(X,L_j)/V_j$ is locally free can be extended to a $\mathbb{G}_{m,R}$-equivariant $\mathbb{Q}$-Cartier divisorial sheaf $\mathscr{L}_j$ on $\mathcal{X}$ flat over $\mathbb A_R^1$ uniquely.
Set $\mathscr{L}_j^\circ:=\mathscr{L}_j|_{\mathcal{X}\times_{\mathbb{A}^1_R}(\mathbb{A}^1_R)^\circ}$ and let $\pi^\circ\colon \mathcal{X}\times_{\mathbb{A}^1_R}(\mathbb{A}^1_R)^\circ\to(\mathbb{A}^1_R)^\circ$ be the canonical morphism.
Then, let $\mathcal{V}^\circ _j$ be the subsheaf of $\pi^\circ_*\mathscr{L}_j^\circ$ such that $\mathcal{V}_j^\circ|_{\{1\}\times \mathrm{Spec}\,R}=V_j$ and $(\mathcal{V}^\circ_{j})_{K}=\mathcal{V}_{j,K}$.
Let $\iota\colon (\mathbb{A}^1_R)^\circ\hookrightarrow\mathbb{A}^1_R$ be the inclusion and $\mathcal{V}_j:=\iota_*\mathcal{V}_j^\circ\subset \pi_*\mathscr{L}_j$.
Assume that $\mathcal{V}_{j,\mathbf{0}}\to H^0(\mathcal{X}_{\mathbf{0}},\mathscr{L}_{j,\mathbf{0}})$ is not injective and then we would be able to take a $\mathbb{G}_{m}$-semi-invariant section with nonzero fiber at $\mathbf{0}$ $s_j\in \Gamma(\mathbb{A}^1_R,\mathcal{V}_j)$ such that $\mathrm{div}(s_j)$ is not relative Mumford.
However, we can take $\mathcal{D}'$ such that $\frac{w_j}{d_j}\mathrm{div}(s_j)\le \mathcal{D}'$ and it contradicts that $\mathcal{D}'$ is relative Mumford.
Hence, $\mathcal{V}_{j,\mathbf{0}}\to H^0(\mathcal{X}_{\mathbf{0}},\mathscr{L}_{j,\mathbf{0}})$ is injective and $\pi_*\mathscr{L}_j/\mathcal{V}_j$ is locally free for every $j$, hence is a locally free $\mathbb{A}^1_R$-module by \cite[(3.G) and (20.E)]{Mat}.
Using Lemma \ref{lem:BHHLX--Lem2.4} and \cite[Lemma 2.4]{BHLLX}, we see as above that
\[
\mathrm{DF}(\mathcal X_{\kappa}, \Delta_{\mathcal X_\kappa},\mathcal V_{\kappa})/\|\mathcal X_{\kappa}, \Delta_{\mathcal X_\kappa},\mathcal V_{\kappa}\|_{\mathrm{m}}=\mathrm{DF}(\mathcal X_{K}, \Delta_{\mathcal X_K},\mathcal{V}_K)/\|\mathcal X_{K}, \Delta_{\mathcal X_K},\mathcal{V}_K\|_{\mathrm{m}}=\delta^{V_{\kappa}}(X_{\kappa},\Delta_{\kappa})-1.
\]
The proof is now complete.
\end{proof}

\subsection{Optimal destabilizations}\label{subsec:optimal-degenerations}

Let $(X,\Delta,V)\in\mathcal{M}^{\mathrm{Fano}}_{a,d_j,n,c,r^{(j)}_1,r^{(j)}_2,v,w_j,\epsilon}(\mathbbm{k})$.
Suppose that an algebraic torus $\mathbb{T}$ acts on $(X,\Delta,V)$ such that the natural homomorphism $\mathbb{T}\to \mathrm{Aut}(X,\Delta,([V_j],[L_j])_{j=1}^a)$ has a finite kernel.
Then, we consider the stability function as \cite{BHLLX}:
\[
\mu \colon N_{\mathbb R} \setminus \{0\}
\longrightarrow \mathbb R^2
\]
defined by
\[
\mu(v) := \bigl(\mu_1(v),\mu_2(v)\bigr),
\]
where
\[
\mu_1(v) := \frac{\mathrm{DF}^{V}(X,\Delta;v)}{\|X,\Delta,V;v\|_m}
\quad\text{and}\quad
\mu_2(v) := \frac{\mathrm{DF}^{V}(X,\Delta;v)}{\|X,\Delta;v\|_2}.
\]
We put the lexicographic order on $\mathbb R^2$.
Since $\mu_1$ and $\mu_2$ are invariant under scaling
by $\mathbb R_{>0}$, the function $\mu$ induces a function
on
\[
\Delta_{\mathbb R}
:= (N_{\mathbb R}\setminus\{0\})/\mathbb R_{>0}.
\]
This is an analogue of $\mu$, which is introduced in \cite{BHLLX} for usual log Fano $\mathbb{Q}$-pairs.

In \cite[Section 3]{BHLLX}, they showed a series of propositions, which are key ingredients to prove the existence of the $\Theta$-stratification for the moduli stack of log Fano pairs.
They only used the properties that $\mathrm{DF}(X,\Delta;v)$ is linear in $v$ and the norm $\|X,\Delta;v\|_m$ and the same $L^2$-norm $\|X,\Delta;v\|_2$ with the same properties as $\mathrm{DF}^V(X,\Delta;v)$ and $\|X,\Delta,V;v\|_m$.
Thus, we can show the following as the same discussion.

\begin{prop}\label{prop:quasi-convexity-mu}
Fix $v,w \in N_{\mathbb R}\setminus\{0\}$ with distinct images in $\Delta_{\mathbb R}$ and let $t\in(0,1)$. Suppose that $\mathrm{DF}^{V}(X,\Delta;v)<0$ and $\mathrm{DF}^{V}(X,\Delta;w)<0$. Then we have that
\[
\mu_i(tv+(1-t)w)
\leq \max\{\mu_i(v),\mu_i(w)\}
\quad\text{for } i=1,2.
\]
Furthermore, the inequality is strict when $i=2$.
\end{prop}

\begin{proof}
    It follows from the same argument as \cite[Proposition 3.4]{BHLLX}.
\end{proof}

Let $\sigma \subset N_{\mathbb R}$ be a rational polyhedral cone. Then, we set $\Delta(\sigma) := (\sigma\setminus\{0\})/\mathbb R_{>0} \subset \Delta_{\mathbb R}$ as in \cite{BHLLX}. The minimization is performed in two stages, in accordance with the lexicographic order. First we minimize $\mu_1$ on the cone of rays, and then minimize $\mu_2$ on that minimizing locus. Rational polyhedrality and the rational quadratic form ensure that the resulting ray is rational.

\begin{prop}\label{prop:minimizer-mu}
Assume that $\mathbb T \to \mathrm{Aut}(X,\Delta,([V_j],[L_j])_{j=1}^a)$ has finite kernel.
Suppose that
\[
\sigma \cap \{\mathrm{DF}^{V}(X,\Delta;v)<0\}\neq\emptyset.
\]
Set $\Delta_0:=\Delta(\sigma)$ and, successively for $i=1,2$, define
\[
\Delta_i:=\left\{v\in\Delta_{i-1}\;\middle|\;
\mu_i(v)=\inf_{w\in\Delta_{i-1}}\mu_i(w)\right\}.
\]
Then $\Delta_1$ is the image of a nonempty rational
polyhedral cone and $\Delta_2$ is a rational point.
In particular, the infimum
$\inf_{v\in\Delta(\sigma)}\mu(v)$
is achieved at a unique point in $\Delta(\sigma)$, and the point is rational.
\end{prop}

\begin{proof}
    This follows from the same argument as \cite[Proposition 3.5 and Lemma 3.6]{BHLLX}
\end{proof}

We pass from a fixed torus to the moduli stack using the quotient presentation of Section~\ref{sec:core}. One parameter subgroups give special test configurations whenever their limits remain in the parameter space. The preceding constancy and cone minimization results allow us to compare these degenerations on finitely many locally closed pieces.

Recall the arguments and notations (for example $\widetilde{W}$) of Theorem \ref{thm:K-moduli-construction} and just after this proof.
$\mathcal{M}^{\mathrm{Fano}}_{a,d_j,n,c,r^{(j)}_1,r^{(j)}_2,v,w_j,\epsilon}$ consists of open and closed substacks in the form of $\mathcal{M}^{\delta\ge\epsilon}:= [\widetilde{W}/\mathrm{PGL}(h_1(1))]$, where $\widetilde{W}$ can be $\mathrm{PGL}(h_1(1))$-equivariantly embedded into some projective space $\mathbb{P}^N$. 
We write $\mathbf{P}$ as the Zariski closure of $\widetilde{W}$ and let $\mathrm{PGL}$ denote $\mathrm{PGL}(h_1(1))$.
Let $\pi_{\mathcal{U}_{\widetilde{W}}}\colon (\mathcal{U}_{\widetilde{W}},c\mathfrak{D}_{\widetilde{W}},(\mathfrak{P}_j)_{j=1}^a,(\Lambda_j)_{j=1}^a)\to \widetilde{W}$ be the universal family.
For any geometric point $\bar{w}\in \widetilde{W}$ and $1\le j\le a$, $\Lambda_{j,\bar{w}}$ is just a $\mathbb{Q}$-Cartier divisorial sheaf and from $\mathfrak{P}_{j,\bar{w}}$, we can recover a vector subspace $V_j\subset H^0(\mathcal{U}_{\bar{w}},\Lambda_{j,\bar{w}})$ such that $\mathbb{P}(H^0(\mathcal{U}_{\bar{w}},\Lambda_{j,\bar{w}})/V_j)\subset\mathbb P(H^0(\mathcal{U}_{\bar{w}},\Lambda_{j,\bar{w}}))$ coincides with $\mathfrak{P}_{j,\bar{w}}$.

For a one-parameter subgroup
$\lambda \colon \mathbb G_m \to \operatorname{PGL}$
and a geometric point
\[
\bar{z} \in \widetilde{W},
\]
consider the $\mathbb G_m$-equivariant map
\[
\mathbb A^1\setminus\{0\}
\longrightarrow \widetilde{W} \hookrightarrow \mathbb P^N
\]
defined by $t\mapsto \lambda(t)\cdot \bar z$.
By the valuative criterion for properness applied to $\mathbf{P}$, there is a
unique extension to a $\mathbb G_m$-equivariant morphism
$\mathbb A^1\longrightarrow \mathbb P^N$.
In particular,
$\bar{z_0}:=\lim_{t\to 0}\lambda(t)\cdot \bar z$
exists and is fixed by $\lambda$.

If $\bar{z_0}\in \widetilde{W}$, then the pullback of
$\pi_{\mathcal{U}_{\widetilde{W}}}\colon (\mathcal{U}_{\widetilde{W}},c\mathfrak{D}_{\widetilde{W}},(\mathfrak{P}_j)_{j=1}^a,(\Lambda_j)_{j=1}^a)\to \widetilde{W}$ by $\mathbb A^1\to \widetilde{W}$ is 
a special test configuration $(\mathcal{X},\Delta_{\mathcal{X}},\mathcal{V})$ of the fiber at $1\in \mathbb{A}^1$, which we denote by
$(X,\Delta,V)$, where we recovered the information $V$ as we noted.
In this case, we set
\[
\mu(\bar z,\lambda)
:=
\mu(\lambda)
\in\mathbb R^2,
\]
where $\mu(\lambda)$ is the function we defined above for $(\mathcal{X}_0,\Delta_{\mathcal{X}_0},\mathcal{V}_0)$ with the $\mathbb{G}_m$-action defined by $\lambda$.
If the geometric point $\bar{z_0}$ does not belong to $ \widetilde{W}$,then we set $\mu(\bar z,\lambda):=(+\infty,+\infty)$.

Proposition~\ref{prop:mu-GIT} compares the infimum over all special test configurations with the infimum visible in this fixed quotient presentation. For an unstable object the two agree, that is, the optimal first component degenerations remain in the bounded locus, by Theorem~\ref{thm:BLZ--2.5.2}.

\begin{prop}\label{prop:mu-GIT}
For a geometric point $\bar z\in \widetilde{W}$, let $(X,\Delta,V)$ denote the corresponding fiber of $\pi_{\mathcal{U}_{\widetilde{W}}}$. Then, we have
\[
M^w(X,\Delta,V)
\leq
\inf_{\lambda\in
\operatorname{Hom}(\mathbb G_m,\operatorname{PGL})}
\mu(z,\lambda).
\]
Furthermore, if $(X,\Delta,V)$ is K-unstable, then equality holds.
\end{prop}

\begin{proof}
We can run the same discussion as \cite[Proposition 4.2]{BHLLX}, replacing \cite[Theorem 2.5]{BHLLX} with Theorems \ref{thm:BLZ--2.5.2} and \ref{thm:optimal-destabilizing--conjecture}.
\end{proof}

We now collect the consequences needed for the stratification. Only finitely many optimal values occur on each bounded parameter space, their level sets are constructible, and every unstable object has a unique optimal degeneration up to scaling. Existence is obtained from the cone calculation and uniqueness uses the common two parameter family constructed above.

\begin{prop}\label{ref:bhllx--4.4}
    Set
\[
\Gamma
:=
\left\{
M^w(X,\Delta,V)
\right\},
\]
where $(X,\Delta,V)$ runs over all geometric fibers of $\pi_{\mathcal{U}_{\widetilde{W}}}$ over $\widetilde{W}$. 
Then the following statements hold:
\begin{enumerate}[wide, labelwidth=!, labelindent=0pt]
    \item The set $\Gamma\subset \mathbb{R}^2_{\le\mathbf0}$ is finite, and
    \[
    \widetilde{W}_{\geq \mathbf{m}}
    :=
    \left\{z\in \widetilde{W}
    \;\middle|\;
    M^w(X,\Delta,V)\geq\mathbf{m}
    \right\}
    \]
    is constructible for each $\mathbf{m}\in\Gamma$, where $(X,\Delta,V)$ corresponds to a geometric point $\bar z$.
In particular, the first component of $M^w(X,\Delta,V)$ is $\min\{\delta^{V}(X,\Delta)-1,0\}$.
    \item If $(X,\Delta,V)$ corresponds to a geometric point of $\bar z\in\widetilde{W}$
    and $(X,\Delta,V)$ is K-unstable, then the infimum
    $M^w(X,\Delta,V)$ is attained by a unique special test configuration up to the scaling.
\end{enumerate}
\end{prop}

\begin{proof}
This assertion relates to \cite[Theorem 1.2, Propositions 4.4 and 4.6]{BHLLX}.
We will explain how to run the same argument as the proof of \cite{BHLLX}.

    First, fix a maximal torus $\mathbb T\subset \operatorname{PGL}$ and observe as \cite[(4.1)]{BHLLX} that
\begin{equation*}
\inf_{\lambda\in\operatorname{Hom}(\mathbb G_m,\operatorname{PGL})}
\mu(\bar z,\lambda)
=
\inf_{g\in\operatorname{PGL}}
\inf_{v\in N}\mu(g\bar z,v)
\end{equation*}
because of the following facts:
\begin{enumerate}[wide, labelwidth=!, labelindent=0pt]
    \item[(i)]
    $\mu(\bar z,\lambda)=\mu(g\bar z,g\lambda g^{-1})$
    for any $g\in\operatorname{PGL}$ and
    $\lambda\in\operatorname{Hom}(\mathbb G_m,\operatorname{PGL})$;

    \item[(ii)]
    For any $\lambda\in\operatorname{Hom}(\mathbb G_m,\operatorname{PGL})$,
    there exists $g\in\operatorname{PGL}$ such that
    $g\lambda g^{-1}\in N$.
\end{enumerate}

From now on, we will show the following key claim, which corresponds to \cite[Proposition 4.3]{BHLLX}.

\begin{claim}\label{claim:stratification-mu}
In this case, we conclude the following hold.
\begin{enumerate}[wide, labelwidth=!, labelindent=0pt]
    \item
    There exists a locally closed decomposition
    $\widetilde{W}=\bigsqcup_{i=1}^{s}\widetilde{W}_i$
    such that
    \[
    \widetilde{W}_i\times N\ni(\bar z,v)\longmapsto\mu(\bar z,v)
    \]
    is independent of closed points $z\in \widetilde{W}_i$.

    \item
    Fix a geometric point $\bar z\in \widetilde{W}$.
    If the function
    \[
    \mu\colon N\longrightarrow\mathbb R^2,
    \qquad v\longmapsto\mu(\bar z,v)
    \]
    takes a value $<\mathbf 0$, then it achieves a minimum.
\end{enumerate}
\end{claim}
Claim \ref{claim:stratification-mu} follows from the same argument as \cite[Proposition 4.3]{BHLLX} using Proposition \ref{prop:minimizer-mu}, \cite[Lemma 2.4]{BHLLX} and Lemma \ref{lem:BHHLX--Lem2.4}.
Therefore, using Claim \ref{claim:stratification-mu} and Proposition \ref{prop:minimizer-mu}, we can conclude the finiteness of $\Gamma$, the existence and constructibility of $\widetilde{W}_{\geq \mathbf{m}}$, and the existence of the minimum of $M^w(X,\Delta,V)$ when $(X,\Delta,V)$ is K-unstable as \cite[Proposition 4.4]{BHLLX}.
Furthermore, using the same discussion as \cite[Proposition 4.6]{BHLLX} combined with Theorems \ref{thm:BLZ--2.5.2} and \ref{thm:optimal-destabilizing--conjecture}, we can conclude that $\Gamma\subset\mathbb{R}^2_{\le\mathbf0}$.

The remaining part is the uniqueness in item (2). 
Suppose that there exist two test configurations $(\mathcal{X}^1,\Delta^1,\mathcal{V}^1)$ and $(\mathcal{X}^2,\Delta^2,\mathcal{V}^2)$ attaining $M^w(X,\Delta,V)$.
By scaling them, we may assume that $\mathrm{DF}^{V}(\mathcal{X}^1,\Delta^1)=\mathrm{DF}^{V}(\mathcal{X}^2,\Delta^2)$.
Take $g\colon (\mathfrak{X},\mathfrak{D})\to \mathbb{A}^2$ with $\mathscr{V}$ and $\mathscr{L}$ as the conclusion of Theorem \ref{thm:BLZ-Theta-like} applied to $(\mathcal{X}^1,\Delta^1,\mathcal{V}^1)$ and $(\mathcal{X}^2,\Delta^2,\mathcal{V}^2)$.
As the same argument as the proof of \cite[Theorem 1.2.2]{BHLLX} combined with Proposition \ref{prop:minimizer-mu} and Lemma \ref{lem::fundamental-fact} applied to $(\mathfrak{X}_{(0,0)},\mathfrak{D}_{(0,0)},\mathscr{V}_{(0,0)})$ with the $\mathbb{G}_m^2$-action, we observe that there exists a positive dimensional subtorus of $\mathbb{G}_m^2$ acting on $(\mathfrak{X}_{(0,0)},\mathfrak{D}_{(0,0)},\mathscr{V}_{(0,0)})$ trivially. 
Let $v_{(a,b)}\in \mathrm{Hom}(\mathbb{G}_m,\mathbb{G}_m^2)\cong\mathbb{Z}^2$ be the one parameter subgroup, which is defined by the subtorus, and then we see that
\[
\mathrm{DF}^{\mathscr{V}_{(0,0)}}(\mathfrak{X}_{(0,0)},\mathfrak{D}_{(0,0)};v_{(a,b)})=a\mathrm{DF}^{V}(\mathcal{X}^1,\Delta^1)+b\mathrm{DF}^{V}(\mathcal{X}^2,\Delta^2)
\]
by Lemma \ref{lem::fundamental-fact}. Thus, $a=-b$ by the assumption.
Therefore, \cite[Proposition 5.2]{BHLLX} concludes the desired uniqueness because $\mathcal{V}^1$ and $\mathcal{V}^2$ are uniquely determined by $(\mathcal{X}^1,\Delta^1)$ and $(\mathcal{X}^2,\Delta^2)$.
This completes the proof.
\end{proof}

The uniqueness of the minimizer of $M^w(X,\Delta,V)$, where $(X,\Delta,V,w)$ is K-unstable, gives the following corollary.

\begin{cor}\label{cor:bhllx-5.5}
    Let $\mathbbm{k}\subset\mathbb{K}$ be an extension of algebraically closed fields.
    Then, $M^w(X,\Delta,V)=M^w(X_{\mathbb{K}},\Delta_{\mathbb{K}},V_{\mathbb{K}})$.
\end{cor}

\begin{proof}
It follows from Theorem \ref{thm:zhuang} and Proposition \ref{ref:bhllx--4.4} using similar arguments to \cite[Proposition 5.5]{BHLLX}.   
\end{proof}

Due to Corollary \ref{cor:bhllx-5.5}, for any field $K$ over $\mathbbm{k}$ and family $(X,\Delta,(P_j)_{j=1}^a,(L_j)_{j=1}^a)\in [\widetilde{W}/\mathrm{PGL}](K)$, we may define $M^w(X,\Delta,(P_j)_{j=1}^a,(L_j)_{j=1}^a):=M^w(X_{\mathbb{K}},\Delta_{\mathbb{K}},V_{\mathbb{K}})$, where $\mathbb{K}$ is an algebraically closed field over $K$ and $V_{\mathbb{K}}$ is the corresponding weighted linear system.

As usual, constructibility must be supplemented by a specialization inequality to obtain open loci on the stack. The first component is controlled by lower semicontinuity of $\delta^V$. When this component is unchanged and negative, we extend a minimizing degeneration by Theorem~\ref{thm:bhllx--6.2} and compare the second component using constancy of the equivariant numerical invariants.

\begin{prop}\label{prop:specialization-Mmu}
Let $R$ be a DVR essentially of finite type over $\mathbbm{k}$.
Write $K$ and $\kappa$ for the fraction field
and residue field of $R$, respectively.
If
\[
\pi\colon(X,\Delta,(P_j)_{j=1}^a,(L_j)_{j=1}^a)\longrightarrow \operatorname{Spec}(R)
\]
is a family of log Fano pairs with linear systems, then
\[
M^w(X_K,\Delta_K,(P_{j,K})_{j=1}^a,(L_{j,K})_{j=1}^a)\geq M^w(X_\kappa,\Delta_\kappa,(P_{j,\kappa})_{j=1}^a,(L_{j,\kappa})_{j=1}^a).
\]  
\end{prop}

\begin{proof}
Replacing $R$ with its extension, we may assume that $\pi$ is a family of log Fano $\mathbb{Q}$-pairs with genuinely weighted linear systems $(X,\Delta,V)\to \mathrm{Spec}\,R$ (cf.~the proof of \cite[Theorem 83]{Mat}).
 The first components of $M^w(X_\kappa,\Delta_\kappa,V_\kappa)$ and $M^w(X_K,\Delta_K,V_K)$ are exhibited as the $\delta$-invariants of them after the base change to some algebraically closed fields, that is, if we let $\overline{\kappa}$ and $\overline{K}$ be the algebraic closures, then the first components are $\min\{\delta^{V_{\overline{\kappa}}}(X_{\overline{\kappa}},\Delta_{\overline{\kappa}})-1,0\}$ and $\min\{\delta^{V_{\overline{K}}}(X_{\overline{K}},\Delta_{\overline{K}})-1,0\}$. By Theorem~\ref{thm:blumliu}, the first component cannot increase under specialization. If it strictly decreases, the desired lexicographic inequality already holds. If both first components are zero, both objects are K-semistable and both values of $M^w$ are $(0,0)$. Thus it remains to consider
\[
\delta^{V_{\overline{K}}}(X_{\overline{K}},\Delta_{\overline{K}})
=\delta^{V_{\overline{\kappa}}}(X_{\overline{\kappa}},\Delta_{\overline{\kappa}})<1.
\]

Let $(\mathcal{X}_{\overline{K}},\Delta_{\mathcal{X}_{\overline{K}}},\mathcal V_{\overline{K}})$ be the special test configuration attaining $M^w(X_{\overline{K}},\Delta_{\overline{K}},V_{\overline{K}})$.
 Since $(\mathcal{X}_{\overline{K}},\Delta_{\mathcal{X}_{\overline{K}}},\mathcal V_{\overline{K}})$ is unique by Proposition \ref{ref:bhllx--4.4}, we can descend it to a special test configuration $(\mathcal{X}_K,\Delta_{\mathcal{X}_K},\mathcal V_{K})$ for $(X_K,\Delta_K,V_K)$.
 By Theorem \ref{thm:bhllx--6.2}, we see that there exists a $\mathbb{G}_m$-equivariant locally stable family $(\mathcal X, \Delta_{\mathcal X},\mathcal V)\to \mathbb{A}^1_R$ such that $(\mathcal X_{\kappa}, \Delta_{\mathcal X_\kappa},\mathcal V_\kappa)$ is a special test configuration of $(X_{\kappa},\Delta_{\kappa},V_\kappa)$ such that $$\mathrm{DF}(\mathcal X_{\kappa}, \Delta_{\mathcal X_\kappa},\mathcal V_\kappa)/\|\mathcal X_{\kappa}, \Delta_{\mathcal X_\kappa},\mathcal V_\kappa\|_{\mathrm{m}}=\delta^{V_{\kappa}}(X_{\kappa},\Delta_{\kappa})-1=\delta^{V_{\overline{\kappa}}}(X_{\overline{\kappa}},\Delta_{\overline{\kappa}})-1.$$
 Using Lemma \ref{lem:BHHLX--Lem2.4} and \cite[Lemma 2.4]{BHLLX}, we see that $M^w(X_K,\Delta_K,V_K)\geq M^w(X_\kappa,\Delta_\kappa,V_\kappa)$ because $\mathrm{DF}(\mathcal X_{\kappa}, \Delta_{\mathcal X_\kappa},\mathcal{V}_{\kappa})/\|\mathcal X_{\kappa}, \Delta_{\mathcal X_\kappa}\|_{2}=\mathrm{DF}(\mathcal X_{K}, \Delta_{\mathcal X_K},\mathcal V_{K})/\|\mathcal X_{K}, \Delta_{\mathcal X_K}\|_{2}$.
\end{proof}

We also need the optimal value to be preserved on the central fiber of the optimal degeneration. This strengthens preservation of the first component and ensures that the degeneration stays in the stratum determined by its full numerical value.

\begin{prop}\label{prop:8.40-(ii)-in-Xu}
 If $(X,\Delta,V)$ is a K-unstable log Fano $\mathbb{Q}$-pair with a weighted  linear system and
$(\mathcal X,\mathcal D,\mathcal V)$ is a special test configuration
of $(X,\Delta,V)$ computing $M^w(X,\Delta,V)$, then
\[
M^w(X,\Delta,V)=M^w(\mathcal X_0,\mathcal D_0,\mathcal{V}_0).
\]   
\end{prop}

\begin{proof}
This follows from the same argument as \cite[Proposition 6.3]{BHLLX} by using Proposition \ref{prop:quasi-convexity-mu}.    
\end{proof}
\subsection{$\Theta$-stratification and properness}\label{subsec:stratification-properness}

We can now assemble the bounded loci. Constructibility and the specialization inequality make the superlevel loci open. Although the full stack is a union of bounded pieces, only finitely many numerical values occur above any fixed value. This is the finiteness needed for the well-ordering in Theorem~\ref{thm:criterion-theta-stratification}.

Set $\mathcal{M}:=\bigcup_{\epsilon>0}\mathcal{M}^{\mathrm{Fano}}_{\delta\ge\epsilon}$ as a stack.
   For any geometric point $\bar{z}\in \mathcal{M}$, we take $(X,\Delta,V)$ as the corresponding log Fano pair with weighted linear system and set $M^w(\bar{z}):=M^{w}(X,\Delta,V)$.
   
Let $\Gamma:=\{M^w(\bar{z})\mid\bar{z}\in\mathcal{M}\}\subset\mathbb{R}^2_{\le\mathbf{0}}$
 and for any $\mathbf{m}\in \Gamma$ we set $\mathcal{M}_{\ge\mathbf{m}}$ as a substack collecting geometric points $\bar{z}\in \mathcal{M}$ such that $M^w(\bar{z})\ge\mathbf{m}$. 
   Using Propositions \ref{ref:bhllx--4.4} and \ref{prop:specialization-Mmu}, we see that $\mathcal{M}_{\ge\mathbf{m}}$ is well-defined as an open substack.
   If the first component of $\mathbf{m}$ is $\epsilon-1$, then $\mathcal{M}_{\ge\mathbf{m}}\subset \mathcal{M}^{\mathrm{Fano}}_{\delta\ge\epsilon}$ is an open substack and hence $\{\mathbf{m}'\ge\mathbf{m}|\mathbf{m'}\in \Gamma\}$ is finite.

\begin{thm}\label{thm:theta-stratification}
 $\mathcal{M}$ admits a well-ordered $\Theta$-stratification. 
\end{thm}

\begin{proof}
 Let $\mu\colon\underline{\mathrm{Map}}(\Theta,\mathcal{M})\to \mathbb{R}^2$ be the numerical invariant such that if you have a special test configuration $(\mathcal{X},\Delta_{\mathcal{X}},\mathcal{V})$ corresponding to $f\in \underline{\mathrm{Map}}(\Theta,\mathcal{M})(\mathbbm{k})$, $\mu(f):=\mu(\mathcal{X},\Delta_{\mathcal{X}},\mathcal{V})$. 
 Using Theorem \ref{thm:criterion-theta-stratification}, by Propositions \ref{ref:bhllx--4.4}, the fact that $\mathcal{M}_{\ge\mathbf{m}}$ is an open substack and Proposition \ref{prop:specialization-Mmu}, Proposition \ref{prop:8.40-(ii)-in-Xu}, it suffices to show the following.
 Let $R$ be a DVR essentially of finite type with fraction field $K$ and residue field
$\kappa$, and let $x_R\in\mathcal M(R)$.
For any
\[
f_K\in\underline{\operatorname{Map}}(\Theta,\mathcal M)(K)
\]
satisfying
\[
\operatorname{ev}_1(f_K)=x_K
\quad\text{and}\quad
\mu(f_K)\leq M^w(x_\kappa),
\]
there exists an extension
\[
f_R\in\underline{\operatorname{Map}}(\Theta,\mathcal M)(R)
\]
of $f_K$.  This claim follows from the same argument as \cite[Proposition 3.17]{AHLH} combined with Theorem \ref{thm:bhllx--6.2}.
We write a detailed proof for the reader's convenience.
Note that $\mu(f_K)\leq M^w(x_\kappa)$ implies $\mu(f_K)=M^w(x_\kappa)=M^w(x_K)$ by Proposition \ref{prop:specialization-Mmu}.
By Theorem \ref{thm:bhllx--6.2}, we see that there exists an extension of DVR of essentially of finite type $R\subset R'$ with the finite extension of the fractional fields $K\subset K'$ and with the residue field $\kappa'$ such that for $x_{R'}$ and $f_{K'}$ which is defined by the base change, there exists an extension
\[
f_{R'}\in\underline{\operatorname{Map}}(\Theta,\mathcal M)(R')
\] of $f_{K'}$.
Since $j\colon \Theta_{R'}\setminus\mathbf{0}\to \Theta_{R'}$ satisfies $j_*\mathcal{O}_{\Theta_{R'}\setminus\mathbf{0}}\cong\mathcal{O}_{\Theta_{R'}}$ and $\mathcal M_{\ge M^w(x_\kappa)}$ has affine diagonal, if we let $p_1,p_2\colon \Theta_{R'}\times_{\Theta_{R}}\Theta_{R'}\to \Theta_{R'}$ be the first and second projections, then $p_1^*f_{R'}$ and $p_2^*f_{R'}$ are canonically isomorphic (see the proof of \cite[Proposition 3.17]{AHLH}).
Using this canonical isomorphism, $f_{R'}$ descends to $f_{R}\in  \underline{\operatorname{Map}}(\Theta,\mathcal M)(R)$.
The proof is now complete. 
\end{proof}

Finally, the stratification provides semistable reduction. We first extend a generic object to the full stack using Lemma~\ref{lem:lx-extend}, and then apply \cite[Theorem~6.5]{AHLH} to obtain a K-semistable extension after base change. Together with the separated good moduli space from Section~\ref{sec:SC-TR}, this proves properness for rational weights.

\begin{cor}\label{cor:properness--linear-system}
Fix the numerical invariants as Theorem \ref{thm:K-moduli-construction} and assume that $\mathbbm{k}$ is an algebraically closed field of characteristic zero not necessarily uncountable.    
Suppose further that $w_1,\ldots,w_a\in \mathbb Q$.
Then, ${M}^{\mathrm{Kps}}_{a,d_j,n,c,r^{(j)}_1,r^{(j)}_2,v,w_j}$ is proper.
\end{cor}

\begin{proof}
    By the descent theory, we may replace the base field freely.
    Thus, we may assume that $\mathbbm{k}$ is uncountable.
    By \cite[Proposition 3.47 and Remark 3.48]{AHLH}, it suffices to show that $\mathcal{M}^{\mathrm{Kss}}_{a,d_j,n,c,r^{(j)}_1,r^{(j)}_2,v,w_j}$ satisfies the existence part of the valuative criterion for DVRs essentially of finite type over $\mathbbm{k}$.
    Let $R$ be an arbitrary DVR essentially of finite type over $\mathbbm{k}$ with the fractional field $K$ such that there exists a morphism $\mathrm{Spec}\,K\to \mathcal{M}^{\mathrm{Kss}}_{a,d_j,n,c,r^{(j)}_1,r^{(j)}_2,v,w_j}$.
    By Lemma \ref{lem:lx-extend}, replacing $R$, we may assume that this can be extended to $\mathrm{Spec}\,R\to\mathcal M$.
    By Theorem \ref{thm:theta-stratification} and \cite[Theorem 6.5]{AHLH}, we see that replacing $R$ with its extension, we may assume that there exists $\mathrm{Spec}\,R\to \mathcal{M}^{\mathrm{Kss}}_{a,d_j,n,c,r^{(j)}_1,r^{(j)}_2,v,w_j}$.
    We complete the proof.
\end{proof}

\section{Positivity of the CM line bundle and projectivity}\label{sec:projectivity}

In this section, we prove projectivity by constructing an ample CM $\mathbb{Q}$-line bundle on the good moduli space. The task is to obtain positivity which detects variation of both the underlying pairs and their linear systems. We first define the CM line bundle using the determinant correction associated with each linear system, and show that it descends to the good moduli space. We then compare polystability with that of torus-invariant basis-type boundary pairs. Lemma~\ref{lem:Kps-criterionforlinearsystems} supplies the reduced uniform stability estimates used in the nefness and twisting arguments over curves. After reducing projectivity to bigness in Subsection~\ref{subsec:projectivity-reduction}, we introduce determinant divisors in Subsection~\ref{subsec:determinant-divisors} to record the linear systems without choosing bases. They enter Theorem~\ref{thm:birational-ampleness}, whose constants are fixed before making birational pullbacks. We establish this uniformity in Subsection~\ref{subsec:birational-ampleness} and apply it to prove projectivity in Subsection~\ref{subsec:projectivity-proof}.
As Section \ref{sec:stratification}, we fix the numerical invariants as Theorem \ref{thm:K-moduli-construction}.
We note that there exists $m_{\epsilon}$ that depends on $\epsilon$ such that if $r_1^{(1)},\ldots,r_1^{(a)},r_2^{(1)},\ldots,r_2^{(a)}$ are divisible by $m_{\epsilon}$, then the stack structure of $\mathcal{M}^{\mathrm{Kss}}_{a,d_j,n,c,r^{(j)}_1,r^{(j)}_2,v,w_j}$ is independent of the choice of $r_1^{(1)},\ldots,r_1^{(a)},r_2^{(1)},\ldots,r_2^{(a)}$.
Fix one of them as $\mathcal{M}^{\mathrm{Fano}}_{\delta\ge\epsilon}$.
Suppose further that $w_1,\ldots,w_a\in \mathbb{Q}_{>0}$. Thus, $\rho:=\sum_{j=1}^aw_jr^{(j)}<1$ is also rational.

\subsection{The CM line bundle and descent}\label{subsec:cm-descent}

The correction by $\det\mathcal{V}_j$ removes the ambiguity in choosing a sheaf representing the relative divisorial class. Indeed, tensoring $\mathscr{L}_j$ by $f^*B$ replaces $\mathcal{V}_j$ by $\mathcal{V}_j\otimes B$, and the two changes cancel in $\mathscr{L}_j^{[d_j]}\otimes f^*(\det\mathcal{V}_j)^{-1}$. Thus the following construction is attached to the moduli object itself. In the intersection formulas, tensor products of divisorial sheaves are interpreted additively as rational divisor classes.

\begin{defn}\label{defn:CM-linear}
Let $f\colon (\mathcal{X},\Delta,(\mathcal{P}_j)_{j=1}^a,(\lambda_j)_{j=1}^a)\to S$ be a family of log Fano $\mathbb{Q}$-pairs with linear systems that belongs to $\mathcal{M}^{\mathrm{Fano}}_{a,d_j,n,c,r^{(j)}_1,r^{(j)}_2,v,w_j,\epsilon}(S)$.
Note that we take $r^{(j)}_1,r^{(j)}_2\in\mathbb{Z}_{>0}$ sufficiently divisible such that $r^{(j)}_1w_j\in \mathbb{Z}_{>0}$, 
$r^{(j)}_2\lambda_j\sim_{S}-r^{(j)}_1(K_{\mathcal{X}/S}+\Delta)$.
By the boundedness of $\mathcal{M}^{\mathrm{Fano}}_{a,d_j,n,c,r^{(j)}_1,r^{(j)}_2,v,w_j,\epsilon}$, we can take a sufficiently large and divisible $l\in\mathbb{Z}_{>0}$ such that $-(1-\rho)l(K_{\mathcal{X}/S}+\Delta)$ is a $f$-very ample line bundle for any such $f$.

First, we consider the case where $\lambda_j$ is represented by a sheaf $\mathscr{L}_j$ and $\mathcal{P}_j$ corresponds to a coherent subsheaf $\mathcal{V}_j\subset f_*\mathscr{L}_j$ such that $f_*\mathscr{L}_j/\mathcal{V}_j$ is locally free.
The class of $\mathscr{L}_j^{[d_j]}\otimes f^*(\det\mathcal{V}_j)^{-1}$ depends only on the relative divisorial class together with the projective linear system data. We further choose $l$ so that $lw_j/d_j$ is integral and $\mathscr{L}_j^{[lw_j]}$ is invertible for every $j$.
Applying the Knudsen--Mumford expansion \cite[Theorem 4]{KnMu} for the $f$-very ample line bundle $L:=\mathcal{O}_{\mathcal{X}}(-l(K_{\mathcal{X}/S}+\Delta))\otimes(\bigotimes_{j=1}^a( \mathscr{L}_j^{[-w_jl]}\otimes f^*\mathrm{det}(\mathcal{V}_j)^{\otimes \frac{w_jl}{d_j}}))$,
\[
\mathrm{det}f_*\mathcal{O}_{\mathcal{X}}(mL)\cong \bigotimes^{n+1}_{i=0}\lambda_i^{\binom{m}{i}}
\] 
for any sufficiently large $m\in\mathbb{Z}_{>0}$.
We set $\lambda_{\mathrm{CM},f,\Delta,\mathcal{V}}:=-\frac{1}{l^{n+1}}\lambda_{n+1}$ as the CM line bundle, which is a $\mathbb{Q}$-line bundle.
It is easy to check that this $\mathbb{Q}$-line bundle is functorial.
By \cite[Proposition 3.7]{CP}, if $S$ is a proper normal variety, then 
\[
\lambda_{\mathrm{CM},f,\Delta,\mathcal{V}}:=-f_*((-(K_{\mathcal{X}/S}+\Delta+\sum_{j=1}^a\frac{w_j}{d_j}(
\mathscr{L}_j^{[d_j]}\otimes f^*\mathrm{det}(\mathcal{V}_j)^{\otimes-1}
)))^{n+1}).
\]
Therefore, in the general case where $\lambda$ is not necessarily represented by a sheaf, we can define the CM line bundle by the \'etale descent.
More precisely, for any $f\colon (\mathcal{X},\Delta,(\mathcal{P}_j)_{j=1}^a,(\lambda_j)_{j=1}^a)\to S$, take an \'etale cover $g\colon T\to S$ such that $f_T$ is a family of log Fano pairs with genuinely weighted linear systems.
Then, we see that there exists a unique $\mathbb{Q}$-line bundle $\lambda_{\mathrm{CM},S}$ up to $\mathbb Q$-linear equivalence such that $g^*\lambda_{\mathrm{CM},S}=\lambda_{\mathrm{CM},f_T,\Delta_T,\mathcal{V}_T}$, where $\mathcal{V}_T$ is the corresponding one.
By this functoriality, we see that $\mathcal{M}^{\mathrm{Kss}}_{a,d_j,n,c,r^{(j)}_1,r^{(j)}_2,v,w_j}$ admits the unique $\mathbb{Q}$-line bundle $\lambda_{\mathrm{CM}}$ such that for any  family $f\colon (\mathcal{X},\Delta,(\mathcal{P}_j)_{j=1}^a,(\lambda_j)_{j=1}^a)\to S$ of log Fano $\mathbb{Q}$-pairs with linear systems that belongs to $\mathcal{M}^{\mathrm{Kss}}_{a,d_j,n,c,r^{(j)}_1,r^{(j)}_2,v,w_j}(S)$, $h^*\lambda_{\mathrm{CM}}=\lambda_{\mathrm{CM},S}$, where $h\colon S\to \mathcal{M}^{\mathrm{Kss}}_{a,d_j,n,c,r^{(j)}_1,r^{(j)}_2,v,w_j}$ is the corresponding morphism.
\end{defn}

Descent requires triviality of the stabilizer action on a sufficiently divisible power of the CM line. For a one-parameter subgroup of a polystable stabilizer, the CM weight is a multiple of the mixed Donaldson--Futaki invariant. 

\begin{lem}\label{lem:descent--CM--line-bundle}
There exists a unique $\mathbb{Q}$-line bundle $\Lambda_{\mathrm{CM}}$ on ${M}^{\mathrm{Kps}}_{a,d_j,n,c,r^{(j)}_1,r^{(j)}_2,v,w_j}$ up to $\mathbb{Q}$-linear equivalence such that if we let $$\pi\colon \mathcal{M}^{\mathrm{Kss}}_{a,d_j,n,c,r^{(j)}_1,r^{(j)}_2,v,w_j}\to {M}^{\mathrm{Kps}}_{a,d_j,n,c,r^{(j)}_1,r^{(j)}_2,v,w_j}$$ be the canonical morphism, then $\pi^*\Lambda_{\mathrm{CM}}\sim_{\mathbb Q}\lambda_{\mathrm{CM}}$.    
\end{lem}

\begin{proof}
As \cite[Theorem 10.3]{alper}, it suffices to show that $\lambda^{\otimes M}_{\mathrm{CM}}$ 
has trivial action by the stabilizer groups
 of closed points of $\mathcal{M}^{\mathrm{Kss}}_{a,d_j,n,c,r^{(j)}_1,r^{(j)}_2,v,w_j}$ for some sufficiently divisible $M\in\mathbb{Z}_{>0}$.
To show this, as the argument of \cite[Lemma 10.2]{CP}, it suffices to show the following.
Let $h\colon \Theta\to \mathcal{M}^{\mathrm{Kss}}_{a,d_j,n,c,r^{(j)}_1,r^{(j)}_2,v,w_j}$ such that $h(1)$ is mapped to a closed point.
Then, the $\mathbb{G}_m$-weight of $\lambda_{\mathrm{CM}}$ at the fiber over $h(0)$ is zero.
Indeed, if you can show this, then let $G$ be the stabilizer group of this closed point.
By Corollary \ref{cor:reductive-aut}, we see that $G$ is reductive.
If $G_0$ is the identity component, by the boundedness of $\mathcal{M}^{\mathrm{Kss}}_{a,d_j,n,c,r^{(j)}_1,r^{(j)}_2,v,w_j}$, for any sufficiently divisible $M\in\mathbb{Z}_{>0}$, the action on the fiber $\lambda_{\mathrm{CM}}^{\otimes M}$ at $h(1)$ by $G_0$ is trivial if and only if the action by $G$ is trivial.
Since the union of the images of all the one-parameter subgroups $\mathbb{G}_m\to G_0$ is dense in $G_0$, we obtain the assertion.

Therefore, it suffices to show that the $\mathbb{G}_m$-weight of $\lambda_{\mathrm{CM}}^{\otimes M}$ at the fiber over $h(0)$ is zero.
In this case, by the proof of Lemma \ref{lem::fundamental-fact}, we see that the weight is some multiple of $\mathrm{DF}^V(X,\Delta;\lambda)$, where $(X,\Delta,V)$ is the corresponding object of $h(1)$ and $\lambda$ is the $\mathbb{G}_m$-action, which is induced by $h$ as the argument of \cite[Theorem 1]{PT08} and \cite[Lemma 2.5]{FR06}.
The K-semistability gives $\mathrm{DF}^V(X,\Delta;\lambda)=0$.
We complete the proof.
\end{proof}

\subsection{Polystability and reduced uniform stability}\label{subsec:cm-polystability}

We use a maximal torus of the automorphism group of the object with linear systems and restrict to invariant basis-type boundaries. 

\begin{lem}\label{lem:Kps-criterionforlinearsystems}
 Let  $\mathbb{T}\subset \mathrm{Aut}(X,\Delta,V)$ be a maximal torus. Then $(X,\Delta,V)$ is K-polystable if and only if $(X,\Delta+D)$ is K-polystable for any $\mathbb{T}$-invariant basis type divisor $D$ of $V$.   
\end{lem}

\begin{proof}
    We know the equivalence for the K-semistability.
First, assume that $(X,\Delta,V)$ is K-semistable but not K-polystable.
By \cite[Lemma 3.24]{AHLH}, we may find a special test configuration $(\mathcal{X},\Delta_{\mathcal{X}},\mathcal{V})$ for $(X,\Delta,V)$ whose central fiber $(\mathcal{X}_0,\Delta_{\mathcal{X}_0},\mathcal{V}_0)$ is K-polystable.
By \cite[Theorem 2.2 and Remark 2.3]{AHLH}, we see that there exists an affine scheme $\widetilde{W}$ admitting some action of a reductive algebraic group $G$  such that  $[\widetilde{W}/G]\to\mathcal M^{\mathrm{Kss}}_{a,d_j,n,c,r^{(j)}_1,r^{(j)}_2,v,w_j}$ is an \'etale neighborhood that contains the point corresponding to $(\mathcal{X}_0,\Delta_{\mathcal{X}_0},\mathcal{V}_0)$ as Remark \ref{rem:tilde-W-construction}. 
Let $x\in \widetilde{W}$ be a point that is mapped to the point corresponding to $(X,\Delta,V)$ and let $x_0\in \widetilde{W}$ be a point that is mapped to the point corresponding to $(\mathcal{X}_0,\Delta_{\mathcal{X}_0},\mathcal{V}_0)$.
Note that $x$ is fixed by $\mathbb{T}\subset G$.
Applying \cite[Corollary 4.5]{kempf1978instability} to this, there exists a one-parameter subgroup $\lambda\colon \mathbb{G}_m\to Z_{G}(\mathbb T)$ such that $\lim_{t\to 0}\lambda(t)\cdot x$ belongs to the orbit of $x_0$ by $G$.
Here, we may replace $(\mathcal{X},\Delta_{\mathcal{X}},\mathcal{V})$ with the test configuration induced by $\lambda$.
In this case, $(\mathcal{X},\Delta_{\mathcal{X}},\mathcal{V})$ is $\mathbb{T}$-equivariant and the natural homomorphism $\mathbb{T}\times\mathbb{G}_m\to \mathrm{Aut}(\mathcal{X}_0,\Delta_{\mathcal{X}_0},\mathcal{V}_0)$ has a finite kernel.
If $(\mathcal{X}_0,\Delta_{\mathcal{X}_0})\cong (X,\Delta)$ and  $\mathcal{V}_0\not \cong V$,
then $\mathbb{T}\times\mathbb{G}_m\to \mathrm{Aut}(X,\Delta)$ has a finite kernel and we can take a $\mathbb{T}\times\mathbb{G}_m$-invariant basis type divisor $\mathcal{D}_0$ of $\mathcal{V}_0$ since $\mathbb{T}$ is a maximal torus.
We can take a $\mathbb{T}$-invariant basis type divisor $D$ of $V$ such that if $\mathcal{D}:=\overline{D\times\mathbb{G}_{m}}$ in $\mathcal{X}$, then $\mathcal{D}|_{\mathcal{X}_0}=\mathcal{D}_0$.
Since $\mathcal{D}_0$ is fixed by $\mathbb{T}\times\mathbb{G}_m$, 
if $(X,\Delta+D)\cong(\mathcal{X}_0,\Delta_{\mathcal{X}_0}+\mathcal{D}_0)$, then we see that the basis defining $D$ consists of $\mathbb T\times\mathbb G_m$-semi-invariant sections.
Thus,
$(X,\Delta+D)\not\cong(\mathcal{X}_0,\Delta_{\mathcal{X}_0}+\mathcal{D}_0)$ and  $(X,\Delta+D)$ is not K-polystable.
Thus, we may assume that $(\mathcal{X}_0,\Delta_{\mathcal{X}_0})\not\cong (X,\Delta)$.
Therefore, if you choose a $\mathbb{T}$-invariant basis type divisor $D$ of $V$ that is compatible with the valuation induced by $\mathcal{X}$, then $(X,\Delta+D)$ is not K-polystable by the definition of the Donaldson-Futaki invariant.

On the other hand, suppose that $(X,\Delta,V)$ is K-semistable but $(X,\Delta+D)$ is not K-polystable for some $\mathbb{T}$-invariant basis type divisor $D$ of $V$.   
By Theorem \ref{thm:G-equiv-kss}, we see that there exists a $\mathbb{T}$-equivariant special test configuration $(\mathcal{X},\Delta_{\mathcal{X}}+\mathcal{D})$ for $(X,\Delta+D)$ with the central fiber $(\mathcal{X}_0,\Delta_{\mathcal{X}_0}+\mathcal{D}_0)$ is K-polystable.
By \cite[Theorem 2.2 and Remark 2.3]{AHLH}, we see that there exists an \'etale neighborhood $[W/G]\to\mathcal{M}^{\mathrm{Kss}}_{c,n,v}$ for some affine scheme admitting an action of a reductive group $G$ for some suitable $c,n,v$ and the point corresponding to $(\mathcal{X}_0,\Delta_{\mathcal{X}_0}+\mathcal{D}_0)$ lies in $[W/G]$. 
Let $x$ be a closed point of $W$ that gives the point in $[W/G]$ corresponding to $(X,\Delta+D)$ and let $x_0$ be a closed point of $W$ that gives the point in $[W/G]$ corresponding to $(\mathcal X_0,\Delta_{\mathcal X_0}+\mathcal D_0)$.
Applying \cite[Corollary 4.5]{kempf1978instability} to this, there exists a one-parameter subgroup $\lambda\colon \mathbb{G}_m\to Z_{G}(\mathbb T)$ such that $\lim_{t\to 0}\lambda(t)\cdot x$ belongs to the orbit of $x_0$ by $G$.
 $\mathbb{T}\times\mathbb{G}_m\to \mathrm{Aut}(\mathcal{X}_0,\Delta_{\mathcal{X}_0}+\mathcal{D}_0)$ has a finite kernel by construction and $(X,\Delta+D)$ is not K-polystable.
We see that $\mathrm{DF}^{V}(\mathcal{X},\Delta_{\mathcal{X}})=0$ and hence $(\mathcal{X}_0,\Delta_{\mathcal{X}_0},\mathcal{V}_0)$ is K-semistable by Theorem \ref{thm:BLZ--2.5.2}, where $\mathcal{V}$ is induced by $V$.
Here, if $(\mathcal{X}_0,\Delta_{\mathcal{X}_0})\cong (X,\Delta)$ and if $(X,\Delta,V)$ is K-polystable, then $\mathbb{T}\times\mathbb{G}_m$ acts on $(X,\Delta,V)\cong(\mathcal{X}_0,\Delta_{\mathcal{X}_0},\mathcal{V}_0)$ with a finite kernel.
It is not hard to check that this contradicts the assumption that $\mathbb{T}\subset \mathrm{Aut}(X,\Delta,V)$ is a maximal torus.
Therefore, $(\mathcal{X}_0,\Delta_{\mathcal{X}_0})\not\cong (X,\Delta)$ and this shows that $(X,\Delta,V)$ is not K-polystable.
\end{proof}

We next consider reduced uniform K-stability in families with a fixed torus action. 

\begin{lem}\label{lem:openness-red-K-st}
    Let $f\colon (X,\Delta)\to S$ be a locally stable family of K-semistable log Fano $\mathbb{Q}$-pairs.
    Suppose that a torus $\mathbb{T}$ acts on $(X,\Delta)$ fiberwisely.
    Then $$U:=\{s\in S|(X_s,\Delta_s)\text{ is reduced uniformly K-stable with respect to }\mathbb{T}\}$$
    is an open subset.
\end{lem}

\begin{proof}
    We use \cite[Lemma 2.22]{HH2}.
    To check the condition (a) of \cite[Lemma 2.22]{HH2}, we may assume that $S$ is irreducible and $U$ contains the generic point $\eta_S$ of $S$.
 Shrinking $S$ and replacing $S$ with its \'etale cover, we may assume that $\mathrm{Aut}_S(X,\Delta)$ is a smooth group scheme over $S$ and there exists a split $\mathbbm{k}$-torus $\mathbb{T}$ such that there exists a homomorphism $\mathbb{T}\times S\to \mathrm{Aut}_S(X,\Delta)$ whose image gives a maximal torus in each geometric fiber.  
    Take the canonical morphism $S\to \mathcal{M}^{\mathrm{Kss}}_{c,n,d}$ for some $c,d,n$, which is induced by the family $f$.
    \'Etale locally around the image of $\eta_S$, $\mathcal{M}^{\mathrm{Kss}}_{c,n,d}$ can be represented as $[\mathrm{Spec}\,A/G]$, where $A$ is a $\mathbbm{k}$-algebra of finite type admitting an action of a reductive linear algebraic group.
It is well known that the closed points of $[\mathrm{Spec}\,A/G]$ form a constructible subset and hence $U$ is constructible.
Thus, $U$ contains a non-empty open subset by \cite[(6.C)]{Mat}.
Therefore, we confirmed the condition (a) of \cite[Lemma 2.22]{HH2}, it suffices to check the condition (b), and we may assume that $S=\mathrm{Spec}\,R$ for some DVR $R$ with the fractional field $K$.
Suppose that $U$ does not contain the generic point of $S$ but contains the closed point.
Note that the kernel of $\mathbb{T}_{K}\to \mathrm{Aut}(X_{K},\Delta_{K})$ is also finite.
By \cite[Theorem 2.2 and Remark 2.3]{AHLH}, we see that the dimension of maximal tori in $\mathrm{Aut}(X_{\overline{\kappa}},\Delta_{\overline{\kappa}})$ is at least that of $\mathrm{Aut}( X_{\overline{K}},\Delta_{X_{\overline{K}}})$.
Thus, the image of $\mathbb T_{\overline{K}}\to \mathrm{Aut}(X_{\overline{K}},\Delta_{X_{\overline{K}}})$ is a maximal torus.
Then, there exists a $\mathbb{T}$-equivariant special test configuration $(\mathcal{X}_K,\Delta_{K})$ for $(X_K,\Delta_K)$ such that $(\mathcal{X}_{K,0},\Delta_{K,0})\not\cong(X_K,\Delta_K)$ by Theorem \ref{thm:G-equiv-kss}.
Replacing $(X_K,\Delta_K)$, we may assume that $(\mathcal{X}_{K,0},\Delta_{K,0})$ is K-polystable.
Note that $\mathbb{T}\times\mathbb{G}_m\to\mathrm{Aut}(\mathcal{X}_{K,0},\Delta_{K,0})$ has a finite kernel.
By the $\Theta$-reductivity of K-semistable log Fano $\mathbb{Q}$-pairs \cite{ABHLX}, we can extend $(\mathcal{X}_K,\Delta_{K})$ to the $\mathbb{G}_{m,R}$-equivariant family $(\mathcal{X},\Delta)$ over $\mathbb{A}^1_R$ whose fibers over $\mathrm{Spec}\,R$ are special test configurations with K-semistable central fibers. 
If $(X_{\kappa},\Delta_{\kappa})$ is K-polystable and the image of $\mathbb{T}_{\kappa}\to \mathrm{Aut}(X_{\kappa},\Delta_{\kappa})$ is a maximal torus, then $(\mathcal{X}_{\kappa,0},\Delta_{\kappa,0})\cong (X,\Delta)$.
This is a contradiction and hence $(X_{\kappa},\Delta_{\kappa})$ is not K-polystable or the image of $\mathbb{T}_{\kappa}\to \mathrm{Aut}(X_{\kappa},\Delta_{\kappa})$ is not a maximal torus.
This is nothing but the condition (b) and hence we see that $U$ is open by \cite[Lemma 2.22]{HH2}.
\end{proof}


\begin{lem}\label{lem:reduced-uniform-slope-estimate--linear-system}
 Let $f\colon (\mathcal{X},\Delta,(\mathcal{P}_j)_{j=1}^a,(\lambda_j)_{j=1}^a)\to S$ be a family of log Fano $\mathbb{Q}$-pairs with linear systems, where $S$ is an irreducible scheme of finite type over $\mathbbm{k}$.   Suppose that a torus $\mathbb{T}$ acts on $f$ fiberwisely and for some closed point $s\in S$, $(\mathcal{X}_s,\Delta_s,(\mathcal{P}_{j,s})_{j=1}^a,(\lambda_{j,s})_{j=1}^a)$ is K-polystable and the image of the natural homomorphism $\mathbb{T}\to \mathrm{Aut}(\mathcal{X}_s,\Delta_s,(\mathcal{P}_{j,s})_{j=1}^a,(\lambda_{j,s})_{j=1}^a)$ is a maximal torus.
Then there exists an open subset $U\subset S$ such that $(\mathcal{X}_u,\Delta_u,(\mathcal{P}_{j,u})_{j=1}^a,(\lambda_{j,u})_{j=1}^a)$ is K-polystable for any closed point $u\in U$.

Furthermore, we can take $U$ such that there exists $\eta>0$ such that for any closed point $s'\in U$, 
 $(\mathcal{X}_{s'},\Delta_{s'}+D)$ is uniformly reduced Ding stable with at least slope $\eta$ for any $\mathbb T$-invariant basis type divisor $D$ of $\mathcal{V}_{s'}$, where $\mathcal{V}_{s'}$ is the corresponding weighted linear system. 
\end{lem}

\begin{proof}
    Replacing $S$ with its \'etale cover, we may assume that $f$ is a family of log Fano $\mathbb Q$-pairs with genuine weighted linear systems $\mathcal{V}=\sum_{j=1}^aw_j\mathcal{V}_j$.
    By Theorem \ref{thm:blumliuxu} and \cite[Theorem 4.12]{AHR}, we may assume that all fibers of $f$ are K-semistable and the induced morphism $S\to \mathcal{M}^{\mathrm{Kss}}_{a,d_j,n,c,r^{(j)}_1,r^{(j)}_2,v,w_j}$ factors through an \'etale neighborhood $[\mathrm{Spec}\,A/G]$ of the point corresponding to $(\mathcal{X}_s,\Delta_s,(\mathcal{P}_{j,s})_{j=1}^a,(\lambda_{j,s})_{j=1}^a)$ in  $\mathcal{M}^{\mathrm{Kss}}_{a,d_j,n,c,r^{(j)}_1,r^{(j)}_2,v,w_j}$.
    Here, $G:=\mathrm{Aut}(\mathcal{X}_s,\Delta_s,(\mathcal{P}_{j,s})_{j=1}^a,(\lambda_{j,s})_{j=1}^a)$ and $A$ is a commutative $\mathbbm{k}$-algebra of finite type admitting an action of $G$.
    Thus, if $\mathbb{T}\to\mathrm{Aut}(\mathcal{X}_u,\Delta_u,(\mathcal{P}_{j,u})_{j=1}^a,(\lambda_{j,u})_{j=1}^a)\subset G$ has a finite kernel for any $u\in S$, then the image of $\mathbb T$ is a maximal torus.
    Shrinking $S$, we may assume that $\mathbb{T}\to\mathrm{Aut}(\mathcal{X}_u,\Delta_u,(\mathcal{P}_{j,u})_{j=1}^a,(\lambda_{j,u})_{j=1}^a)$ has a finite kernel for any $u\in S$.
    Then, we will show that $(\mathcal{X}_u,\Delta_u,(\mathcal{P}_{j,u})_{j=1}^a,(\lambda_{j,u})_{j=1}^a)$ is K-polystable for any $u\in S$.
    Indeed,
    let $\mathbb{T}'\subset\mathrm{Aut}(\mathcal{X}_u,\Delta_u,(\mathcal{P}_{j,u})_{j=1}^a,(\lambda_{j,u})_{j=1}^a)$ be the image of $\mathbb{T}$, which is a maximal torus.
    If $(\mathcal{X}_u,\Delta_u,(\mathcal{P}_{j,u})_{j=1}^a,(\lambda_{j,u})_{j=1}^a)$ is not K-polystable, then by \cite[Corollary 4.5]{kempf1978instability}, there exists a one-parameter subgroup $\lambda\colon \mathbb{G}_m\to Z_G(\mathbb{T}')$ such that $x_0:=\lim_{t\to0}\lambda(t)\cdot x$ is not contained in the $G$-orbit of $x$, where $x\in \mathrm{Spec}\,R$ gives the image of $u$.
    This contradicts the fact that the image of $\mathbb T$ gives a maximal torus of $G$.
Thus, if we shrink $S$, we may assume that all fibers are K-polystable with its automorphism groups having the images of $\mathbb T$ as maximal tori.
    
     Let $\mathcal{B}_j$ be the largest reduced locally closed subscheme $\mathbb{P}_S(\mathcal{V}_j^\vee)^{d_j}$ such that for any universal element $(D_1,\ldots ,D_{d_j})\in\mathbb{P}_S(\mathcal V_j^\vee)^{d_j} $, $(D_{1,s'},\ldots ,D_{d_j,s'})\in \mathcal{B}_{j,s'}$ if and only if $(D_{1,s'},\ldots ,D_{d_j,s'})\in \mathcal{B}_{j,s'}$ is fixed by $\mathbb{T}$ and $\frac{1}{d_j}\sum_{i=1}^{d_j} D_{i,s'}$ is a basis-type divisor of $\mathcal{V}_{j,s'}$ for any closed point $s'\in S$, and then we can set the universal basis-type divisor $\mathcal{D}_j$ on $\mathcal{X}\times_S \mathcal{B}_j$.
     Let $\mathcal{B}:=\mathcal{B}_1\times_S\ldots\times_S\mathcal{B}_a$ and let $\mathcal{D}_j\subset \mathcal{X}\times_S\mathcal{B}$ denote the pullback of $\mathcal{D}_j$.
     Set $\mathcal{D}:=\sum_{j=1}^aw_j\mathcal{D}_j$ as the universal basis type divisor over $\mathcal{B}$ of $\mathcal{V}$.
     As we have shown in the first paragraph, we see that there exists an open subset $U\subset S$ such that  $(\mathcal{X}_u,\Delta_u,\mathcal{V}_u)$ is K-polystable for any closed point $u\in U$ and the image of $\mathbb{T}$ in $\mathrm{Aut}(\mathcal{X}_u,\Delta_u,\mathcal{V}_u)$ gives a maximal torus.
     Thus, $(\mathcal{X}_u,\Delta_u,\mathcal{D}_b)$ is uniformly reduced K-stable with respect to $\mathbb{T}$ for any closed point $b\in \mathcal{B}_u$ by Lemma \ref{lem:Kps-criterionforlinearsystems}.
 Applying \cite[Theorem 7.32]{Xu} to $(\mathcal{X}_{\mathcal B_U},\Delta_{\mathcal B_U}+\mathcal{D}_{\mathcal B_U})\to {\mathcal B_U}$ with the action of $\mathbb{T}$, we obtain $d_*>1$ such that for any geometric point $\bar{b}\in {\mathcal B_U}$, $\delta^{\mathrm{red}}_{\mathbb{T}}(\mathcal{X}_{\bar{b}},\Delta_{\bar{b}}+\mathcal{D}_{\bar{b}})>d_*$.
 By the proof of \cite[Theorem 6.33]{Xu}, we can find $\eta>0$ depending only on $d_*$ and the relative dimension of $f$ such that $(\mathcal{X}_{\bar{b}},\Delta_{\bar{b}}+\mathcal{D}_{\bar{b}})$ is uniformly reduced Ding stable at least slope $\eta$ for any geometric point $\bar{b}\in {\mathcal B_U}$.
\end{proof}

\subsection{Nefness}\label{subsec:cm-curves}

We now work over the nefness. 

\begin{lem}\label{lem:key-to-nefness}
    Let $f\colon(\mathcal X,\Delta,\mathcal{V}=\sum_{j=1}^aw_j\mathcal{V}_j)\to C$ be a locally stable family of log Fano $\mathbb{Q}$-pairs with genuine weighted linear systems over a proper smooth curve admitting an action of a torus $\mathbb{T}$ over $C$. 
    Let $\mathcal{L}_j$ be the $\mathbb{Q}$-Cartier divisorial sheaf flat over $C$ such that $\mathcal{V}_j\subset f_*\mathcal{L}_j$ and $f_*\mathcal{L}_j/\mathcal{V}_j$ is flat over $C$ for any $1\le j\le a$.
    Consider the Harder-Narasimhan filtration $\mathcal{F}_{\mathrm{HN}}$ on $\mathcal{V}_j$ and set the filtration for $t\in C$ as follows \[
  \mathcal F_{\mathrm{HN}}^\lambda \mathcal V_{j,t}
  :=\operatorname{Im}\left(
     (\mathcal F_{\mathrm{HN}}^\lambda\mathcal V_j)\otimes_{\mathcal{O}_C} \kappa(t)
     \longrightarrow \mathcal V_{j,t}\right).
\] 
Let $D_j$ be an arbitrary $\mathbb{T}$-invariant basis type divisor of $\mathcal{V}_{j,t}$ compatible with $\mathcal F_{\mathrm{HN}}$.
Let $g$ be the genus of $C$.
    Then, for any sufficiently divisible $m\in\mathbb{Z}_{>0}$ and $1\le j\le a$, there exists a $\mathbb{T}$-invariant effective divisor $\mathcal{D}_j\in |\mathcal{L}_j^{[d_jm]}\otimes f^*\mathrm{det}(\mathcal{V}_j)^{\otimes-m}\otimes f^*\mathcal{O}_{C}(2gt)|$ on $\mathcal{X}$ such that $\mathcal{D}_{j,t}=md_j D_j$.
In particular, $d_j\mathcal{L}_j-f^*\mathrm{det}(\mathcal{V}_j)$ is pseudoeffective.
\end{lem}

\begin{proof}
Take $m$ sufficiently divisible such that $m\mathcal{L}_j$ is Cartier for every $1\le j\le a$.  
Consider the natural homomorphism $\mathrm{Sym}^{l}\mathcal{V}_j\to f_*\mathcal{L}^{[l]}_j$ for any $l\in\mathbb{Z}_{>0}$.
By \cite[Theorem 3.1.4]{huybrechts2010geometry}, we see that the image of $\bigotimes_{i=1}^{l}\mathcal F_{\mathrm{HN}}^{\lambda_i} \mathcal V_j$ is contained in $\mathcal F_{\mathrm{HN}}^{\sum_{i=1}^{l}\lambda_i} (f_*\mathcal L_j^{[l]})$.
Suppose that $D_j$ is represented by a basis 
$s_1,\ldots,s_{d_j}\in\mathcal{V}_{j,t}$
 and let $\lambda_i:=\sup\{\lambda\in\mathbb{R}|s_i\in \mathcal F_{\mathrm{HN}}^\lambda\mathcal{V}_{j,t}\}$.
Then, $s_i$ is contained in the image of 
$\mathcal F_{\mathrm{HN}}^{\lambda_i}\mathcal{V}_j$.
This means that $\prod_{i=1}^{d_j}s_i^m\in 
H^0(\mathcal{X}_t,\mathcal{L}_{j,t}^{[md_j]})$ is contained in the image of $\bigotimes_{i=1}^{d_j}\mathrm{Sym}^{m}\mathcal{F}_{\mathrm{HN}}^{\lambda_i}$.
Therefore, it is also contained in the image of $\mathcal{F}_{\mathrm{HN}}^{m\sum_{i=1}^{d_j}\lambda_i}f_*\mathcal{L}_j^{[d_jm]}$.
On the other hand, it is easy to observe that $S(\mathcal{F}_{\mathrm{HN}},\mathcal{V}_{j,t})=\frac{1}{d_j}\sum_{i=1}^{d_j}\lambda_i=\frac{1}{d_j}\mathrm{deg}\,\mathcal{V}_j$.
Therefore, $\mu_{\min}(\mathcal{F}_{\mathrm{HN}}^{m\sum_{i=1}^{d_j}\lambda_i}(f_*\mathcal{L}_j^{[d_jm]})\otimes
\mathrm{det}(\mathcal{V}_j)^{\otimes-m})\geq0$.
Thus, \cite[Proposition 5.7]{CP} shows that $(\mathcal{F}_{\mathrm{HN}}^{m\sum_{i=1}^{d_j}\lambda_i}(f_*\mathcal{L}_j^{[d_jm]})\otimes\mathrm{det}(\mathcal{V}_j)^{\otimes-m}\otimes\mathcal{O}_C(2gt))$ is globally generated.
Since $\mathbb{T}$ acts on $(\mathcal{F}_{\mathrm{HN}}^{m\sum_{i=1}^{d_j}\lambda_i}(f_*\mathcal{L}^{[d_jm]})\otimes\mathrm{det}(\mathcal{V}_j)^{\otimes-m}\otimes\mathcal{O}_C(2gt))$ in a canonical way, we can choose $\mathbb{T}$-invariant $\mathcal{D}_j$. We obtain the assertion.
\end{proof}


\begin{prop}\label{prop:nefness-CM-linearsystem}
Let $f\colon(\mathcal X,\Delta,\mathcal{V})\to C$ be a locally stable family of K-semistable log Fano $\mathbb{Q}$-pairs with genuinely weighted linear systems over a proper smooth curve. 
Then, $\lambda_{\mathrm{CM},f,\Delta,\mathcal{V}}$ is nef.
\end{prop}

\begin{proof}
 Note that the degree of $\lambda_{\mathrm{CM},f,\Delta,\mathcal{V}}$ is given as $-(-(K_{\mathcal{X}/C}+\Delta+\sum_{j=1}^aw_j(\mathcal{L}_j- \frac{\mathrm{deg}(\mathcal{V}_j)}{d_j}f^*t)))^{n+1}$.
 By Lemma \ref{lem:key-to-nefness}, for any sufficiently divisible $m\in\mathbb{Z}_{>0}$, take $\mathcal{D}_j\in |\mathcal{L}^{[d_jm]}\otimes f^*\mathrm{det}(\mathcal{V}_j)^{\otimes-m}\otimes f^*\mathcal{O}_{C}(2gt)|$ on $\mathcal{X}$ such that $\frac{1}{md_j}\mathcal{D}_{j,t}$ is a basis type divisor of $\mathcal{V}_{j,t}$, where $g$ is the genus of $C$.
 Note that $(\mathcal{X}_t,\Delta_t+\sum_{j=1}^a\frac{w_j}{md_j}\mathcal{D}_{j,t})$ is K-semistable.
 By Proposition \ref{prop:xz-cm-beta}, we see that 
 \begin{align*}
    0\le-(-(K_{\mathcal{X}/C}+\Delta+\sum_{j=1}^a\frac{w_j}{md_j}\mathcal{D}_{j}))^{n+1} &=-(-(K_{\mathcal{X}/C}+\Delta+\sum_{j=1}^aw_j(\mathcal{L}_j+(2g(md_j)^{-1}- \frac{\mathrm{deg}(\mathcal{V}_j)}{d_j})f^*t)))^{n+1}\\
    &=-(-(K_{\mathcal{X}/C}+\Delta+\sum_{j=1}^aw_j(\mathcal{L}_j- \frac{\mathrm{deg}(\mathcal{V}_j)}{d_j}f^*t)))^{n+1}\\
    &+\sum_{j=1}^a\frac{2(n+1)gw_j}{md_j}(1-\rho)^n(-K_{\mathcal{X}_t}-\Delta_t)^n.
 \end{align*}
 Here, $m$ is an arbitrary sufficiently large number and hence we obtain that $-(-(K_{\mathcal{X}/C}+\Delta+\sum_{j=1}^aw_j(\mathcal{L}_j- \frac{\mathrm{deg}(\mathcal{V}_j)}{d_j}f^*t)))^{n+1}\ge0$.
\end{proof}

For ampleness we need more than the nonnegativity of the CM degree. Reduced uniform K-stability gives a nef divisor on the total space after a suitable torus twist and the addition of a controlled multiple of the CM class. 

\begin{prop}\label{prop:CM-twisted}
Notations as Proposition \ref{prop:nefness-CM-linearsystem}.    
Fix $\eta>0$.
Suppose further that a torus $\mathbb{T}$ acts on $f$ and for some closed point $t$, $(\mathcal{X}_t,\Delta_t+D)$ is reduced uniformly Ding stable at least slope $\eta$ for any $\mathbb T$-invariant basis type divisor $D$ of $\mathcal{V}_t$.
Then there exists $\delta>1$ depending only on $n$, $\alpha_0:=\frac{1}{n+1}$, and $\eta$ such that for any finite morphism $g\colon C'\to C$ from a smooth curve with any sufficiently divisible degree, there exists $\xi\in N$ such that
\[
  -(K_{\mathcal X'_{\xi}/C'}+\Delta'_{\xi}+\sum_{j=1}^aw_j(\mathcal{L}'_{j,\xi}- \frac{\mathrm{deg}(\mathcal{V}'_{j,\xi})}{d_j}f_\xi'^*P))+\frac{\delta}{(n+1)(1-\rho)^n(-K_{\mathcal{X}_t}-\Delta_t)^n(\delta-1)}f_{\xi}'^*g^*\lambda_{\mathrm{CM},f,\Delta,\mathcal{V}}
\]
is nef, where $(\mathcal{X}',\Delta',\mathcal{V}'_j,\mathcal{L}'_j)$ is the base change of $(\mathcal{X},\Delta,\mathcal{V}_j,\mathcal{L}_j)$ under $g$, $(\mathcal{X}'_\xi,\Delta'_\xi,\mathcal{V}'_{j,\xi},\mathcal{L}'_{j,\xi})$ is the twisted family of $(\mathcal{X}',\Delta',\mathcal{V}'_j,\mathcal{L}'_j)$ by $\xi$, and 
$f'_{\xi}\colon \mathcal{X}'_\xi\to C'$ is the canonical morphism.
Here, $A$ is chosen to be $\mathcal{O}_{C'}(P)$ for some point.
\end{prop}

\begin{proof}
Fix a $\mathbb{T}$-invariant basis type divisor $D_j$ of $\mathcal{V}_{j,t}$ compatible with $\mathcal{F}_{\mathrm{HN}}$.
Note that there exists $\eta>0$ such that $(\mathcal{X}_t,\Delta_t,\sum_{j=1}^aw_jD_j)$ is reduced uniformly Ding stable at least slope $\eta$ by Lemma \ref{lem:reduced-uniform-slope-estimate--linear-system}.
By Lemma \ref{lem:key-to-nefness}, for any sufficiently divisible $m\in\mathbb{Z}_{>0}$, take a $\mathbb{T}$-invariant effective divisor $\mathcal{D}_j\in |\mathcal{L}_j^{[d_jm]}\otimes f^*\mathrm{det}(\mathcal{V}_j)^{\otimes-m}\otimes f^*\mathcal{O}_{C}(2gt)|$ on $\mathcal{X}$ such that $\mathcal{D}_{j,t}=md_j D_j$, where $g$ is the genus of $C$.
By Proposition \ref{prop:xz1-section-five-cor} applied to $(\mathcal{X}_t,\Delta_t+\sum_{j=1}^aw_jD_j)$, for any finite morphism $g\colon C'\to C$ from a smooth curve with any sufficiently divisible degree $d'>0$ independent of the choice of $m$, there exists $\xi\in N$ such that \begin{align*}
  &-(K_{\mathcal X'_{\xi}/C'}+\Delta'_{\xi}+\sum_{j=1}^a\frac{w_j}{md_j}\mathcal{D}'_{j,\xi})+\frac{\delta}{(n+1)(1-\rho)^n(-K_{\mathcal{X}_t}-\Delta_t)^n(\delta-1)}f_{\xi}'^*g^*\lambda_{\mathrm{CM},f,\Delta+\sum_{j=1}^a\frac{w_j}{md_j}\mathcal{D}_j}\\
  \equiv&-(K_{\mathcal X'_{\xi}/C'}+\Delta'_{\xi}+\sum_{j=1}^a(w_j(\mathcal{L}'_{j,\xi}- \frac{\mathrm{deg}(\mathcal{V}'_{j,\xi})}{d_j}f_\xi'^*P)))\\
  &+\frac{\delta}{(n+1)(1-\rho)^n(-K_{\mathcal{X}_t}-\Delta_t)^n(\delta-1)}f_{\xi}'^*g^*\lambda_{\mathrm{CM},f,\Delta,\mathcal{V}}+\sum_{j=1}^a\frac{2gw_jd'}{md_j(\delta-1)}f_{\xi}'^*P
\end{align*}
is nef, where $\mathcal{D}'_j$ is the base change of $\mathcal{D}_j$ under $g$ and $\mathcal{D}'_{j,\xi}$ is the twisted family of $\mathcal{D}'_j$ by $\xi$.  
Note that $\xi$ is independent of the choice of $m$.
Here, we can choose $m$ sufficiently large fixing $d'$ and hence
\[
-\left(K_{\mathcal X'_{\xi}/C'}+\Delta'_{\xi}+\sum_{j=1}^aw_j\left(\mathcal{L}'_{j,\xi}- \frac{\mathrm{deg}(\mathcal{V}'_{j,\xi})}{d_j}f_\xi'^*P\right)\right)+\frac{\delta}{(n+1)(1-\rho)^n(-K_{\mathcal{X}_t}-\Delta_t)^n(\delta-1)}f_{\xi}'^*g^*\lambda_{\mathrm{CM},f,\Delta,\mathcal{V}}
\]
is nef.
\end{proof}

We will replace families over curves in order to extend torus actions and apply Proposition~\ref{prop:CM-twisted}. 

\begin{lem}\label{lem:curve-replace}
    Let $f\colon(\mathcal X,\Delta,\mathcal{V})\to C$ be a locally stable family of K-semistable log Fano $\mathbb{Q}$-pairs with genuine weighted linear systems over a proper smooth curve. 
    Let $C^\circ$ be an open dense subset of $C$.
    Let $f'\colon(\mathcal X',\Delta',\mathcal{V}')\to C$ be another locally stable family of K-semistable log Fano $\mathbb{Q}$-pairs with genuine weighted linear systems   isomorphic to $f$ over $C^\circ$.
    Then $\lambda_{\mathrm{CM},f,\Delta,\mathcal{V}}\sim_{\mathbb{Q}}\lambda_{\mathrm{CM},f',\Delta',\mathcal{V}'}$.

    Furthermore, suppose that there exists a torus $\mathbb{T}$ acting on $f^\circ:=f|_{C^\circ}$ over $C$ such that $(\mathcal{X}_s,\Delta_s,D)$ is reduced uniform K-stable for any $s\in C^\circ$ and basis type divisor $D$ of $\mathcal{V}_s$.
    Then, there exist a finite cover $C'\to C$ from a projective smooth curve and $f''\colon(\mathcal X'',\Delta'',\mathcal{V}'')\to C'$ another locally stable family of K-semistable log Fano $\mathbb{Q}$-pairs with genuine weighted linear systems such that $(f|_{C^\circ})_{C^\circ\times_CC'}=f''|_{C^\circ\times_CC'}$ and $f''$ admits a $\mathbb{T}$-action over $C'$, 
which is an extension of the $\mathbb{T}$-action on $(f|_{C^\circ})_{C^\circ\times_CC'}$. 
\end{lem}

\begin{proof}
The first assertion follows from the fact that $f$ and $f'$ induce the same morphism to the good moduli space and the functoriality of the CM line bundle (cf.~Lemma \ref{lem:descent--CM--line-bundle}).
It suffices to deal with the second assertion.
This follows from Lemma \ref{lem:T-action-extend} below.
\end{proof}


\begin{lem}\label{lem:T-action-extend}
Let $\pi\colon \mathcal{M}^{\mathrm{Kss}}_{a,d_j,n,c,r^{(j)}_1,r^{(j)}_2,v,w_j}\to {M}^{\mathrm{Kps}}_{a,d_j,n,c,r^{(j)}_1,r^{(j)}_2,v,w_j}$ be the canonical morphism.
Let $R$ be a DVR with the fractional field $K$ and the residue field $\kappa$ essentially of finite type over $\mathbbm{k}$.
Let $\mathrm{Spec}\,R\to \mathcal{M}^{\mathrm{Kss}}_{a,d_j,n,c,r^{(j)}_1,r^{(j)}_2,v,w_j}$ be a morphism such that the corresponding family is $f\colon (X,D,{V})\to \mathrm{Spec}\,R$ with genuine weighted linear systems such that $(X_{\overline{K}},D_{\overline{K}},V_{\overline{K}})$ and $(X_{\overline{\kappa}},D_{\overline{\kappa}},V_{\overline{\kappa}})$ are K-polystable.
Suppose that a torus $\mathbb{T}$ over $\mathbbm{k}$ gives an action of $\mathbb{T}_K$ on $(X_{K},D_{K},V_{K})$.

Then, there exists another family $f'\colon (X',D',V')\to \mathrm{Spec}\,R$ with genuine weighted linear systems such that $(X_{{K}},D_{{K}},V_{{K}})\cong (X'_K,D'_K,V'_{K})$, $({X}'_{\overline{\kappa}},D'_{\overline{\kappa}},V'_{\overline{\kappa}})$ is K-polystable, and $\mathbb{T}_{R}$ acts on $({X}',D',{V}')$.
\end{lem}

\begin{proof}
We prove this by induction on the dimension of $\mathbb{T}$.
First, suppose that $\mathbb{T}\cong\mathbb{G}_m$.
Then, we can consider the test configuration $(\mathcal{X}_K,\Delta_K,\mathcal{V}_K)$ for $(X_K,D_K,V_K)$ induced by the $\mathbb G_m$-action.
By using such data, we can apply the $\Theta$-reductivity (Theorem \ref{thm:theta-s-complete}) to this family and we can take a locally stable $\mathbb{G}_{m,R}$-equivariant family  $(\mathcal{X}_R,\Delta_R,\mathcal{V}_R)\to \mathbb{A}^1_R$ of log Fano pairs with genuine weighted linear systems that is the unique extension of $(\mathcal{X}^\circ_R,\Delta^\circ_R,\mathcal{V}^\circ_R)\to (\mathbb{A}^1_R)^\circ$, which is the gluing of $(\mathcal{X}_K,\Delta_K,\mathcal{V}_K)$ and $(X_R\times_R\mathbb{G}_{m,R},D_R\times_R\mathbb{G}_{m,R},V_R\times_R\mathbb{G}_{m,R})$.
Since $(\mathcal{X}_{\kappa,0},\Delta_{\kappa,0},\mathcal{V}_{\kappa,0})$ is a K-semistable degeneration of a K-polystable log Fano $\mathbb{Q}$-pair with a weighted linear system via a test configuration, $(\mathcal{X}_{\kappa,0},\Delta_{\kappa,0},\mathcal{V}_{\kappa,0})$ is K-polystable again.
By the definition, we see that $(\mathcal{X}_{R,0},\Delta_{R,0},\mathcal{V}_{R,0})$ is $\mathbb{G}_{m,R}$-equivariant.

Next, suppose that $\mathbb{T}=\mathbb{T}'\times\mathbb{G}_m$ for some torus $\mathbb T'$.
By induction hypothesis, we may assume that $(X,D,V)$ 
admits an action of $\mathbb T'$.
Then, using the second factor $\mathbb{G}_m$, we may take the locally stable $\mathbb{G}_{m,R}$-equivariant family  $(\mathcal{X}_R,\Delta_R,\mathcal{V}_R)\to \mathbb{A}^1_R$ of log Fano pairs with genuine weighted linear systems as above.
By the uniqueness we mentioned, $\mathbb{T}'_R$ naturally acts on $(\mathcal{X}_R,\Delta_R,\mathcal{V}_R)\to \mathbb{A}^1_R$ fiberwisely.
Thus, $\mathbb{T}_R$ acts on $(\mathcal{X}_{R,0},\Delta_{R,0},\mathcal{V}_{R,0})$.
\end{proof}

\subsection{Reduction of projectivity to bigness}\label{subsec:projectivity-reduction}

Theorem~\ref{thm:ampleness-CM-full-generality} is the main result of this section. 

\begin{thm}\label{thm:ampleness-CM-full-generality}
 The CM line bundle $\Lambda_{\mathrm{CM}}$ on the K-moduli space ${M}^{\mathrm{Kps}}_{a,d_j,n,c,r^{(j)}_1,r^{(j)}_2,v,w_j}$ is ample when $w_1,\ldots,w_a\in\mathbb{Q}$.   
\end{thm}

To show this, we will use the Nakai-Moishezon criterion \cite[Theorem 3.11]{kollar-moduli-stable-surface-proj}.
This means that it suffices to show that for any irreducible closed subspace $V\subset {M}^{\mathrm{Kps}}$, 
$(\Lambda_{\mathrm{CM}}|_V)^{\dim V}>0$
 since $\lambda_{\mathrm{CM}}$ is nef by Proposition \ref{prop:nefness-CM-linearsystem}.

Fix the numerical data and weights of our moduli problem, and write
\[
\phi\colon \mathcal M^{\mathrm{Kss}}_{a,d_j,n,c,r^{(j)}_1,r^{(j)}_2,v,w_j}
\longrightarrow M^{\mathrm{Kps}}_{a,d_j,n,c,r^{(j)}_1,r^{(j)}_2,v,w_j}
\]
for its good moduli space.

The following reduction is the analogue of the first part of the proof of \cite[Theorem~7.8]{XZ1}. 

\begin{prop}\label{prop:generic-polystable-torus-family}
Let $V\subset M^{\mathrm{Kps}}_{a,d_j,n,c,r^{(j)}_1,r^{(j)}_2,v,w_j}$ be an irreducible and reduced proper
algebraic subspace.
Then there exist
\begin{enumerate}[wide, labelwidth=!, labelindent=0pt]
    \item a normal projective variety $S$ and a proper,
    dominant, generically finite morphism
    \[
    \pi\colon S\longrightarrow V;
    \]

    \item a big open subset $S^\circ\subseteq S$ and a lifting
    \[
    \xi^\circ\colon S^\circ\longrightarrow\mathcal M^{\mathrm{Kss}}_{a,d_j,n,c,r^{(j)}_1,r^{(j)}_2,v,w_j}
    \]
    of the composite
    \[
    S^\circ\xrightarrow{\pi}V\hookrightarrow M^{\mathrm{Kps}}_{a,d_j,n,c,r^{(j)}_1,r^{(j)}_2,v,w_j};
    \]

    \item a torus $\mathbb T$ over $\mathbbm k$ acting fiberwise on the
    corresponding family
    \[
    f^\circ\colon
    \bigl(\mathcal X^\circ,\Delta^\circ;
          (\lambda_i^\circ)_{i=1}^{a},(P_i^\circ)_{i=1}^{a}\bigr)
    \longrightarrow S^\circ,
    \]
    with genuinely weighted linear systems with an open subset $S'^\circ\subset S^\circ$ and
    such that every geometric fiber $\bigl(\mathcal X^\circ_{\bar s},\Delta^\circ_{\bar s};
((\lambda_i^\circ)_{\bar s})_{i=1}^{a},((P_i^\circ)_{\bar s})_{i=1}^{a}\bigr)$ for any $\bar{s}\in S'^\circ$ of
$f^\circ$ is K-polystable and
\[
\mathbb T_{\bar s}\hookrightarrow
\operatorname{Aut}\bigl(\mathcal X^\circ_{\bar s},\Delta^\circ_{\bar s};
((\lambda_i^\circ)_{\bar s})_{i=1}^{a},((P_i^\circ)_{\bar s})_{i=1}^{a}\bigr)
\]
identifies $\mathbb T_{\bar s}$ with a maximal torus.
\end{enumerate}
Consequently, $f^\circ$ has maximal variation as a family
of log Fano pairs with the prescribed linear systems.
\end{prop}

\begin{proof}
By Chow's lemma for algebraic spaces \cite[Theorem 7.4.1]{Ols} and normalization, choose a normal projective
variety $S_0$ with a proper, dominant, generically finite
morphism $S_0\to V$.
Put $K_0=K(S_0)$ and choose an algebraic closure $\overline K_0$.
The geometric fiber
\[
\mathcal M_{a,d_j,n,c,r^{(j)}_1,r^{(j)}_2,v,w_j}^{\mathrm{Kss}}
\times_{M^{\mathrm{Kps}}_{a,d_j,n,c,r^{(j)}_1,r^{(j)}_2,v,w_j}}\operatorname{Spec}\overline K_0
\]
has a unique closed point.
Choose an object $\bigl(\mathcal X^\circ_{\overline K_0},\Delta^\circ_{\overline K_0};
((\lambda_i^\circ)_{\overline K_0})_{i=1}^{a},((P_i^\circ)_{\overline K_0})_{i=1}^{a}\bigr)$ representing it.
By the definition of K-polystability, this object is
K-polystable.
Since $\mathcal M^{\mathrm{Kss}}_{a,d_j,n,c,r^{(j)}_1,r^{(j)}_2,v,w_j}$ is of finite type,
$\bigl(\mathcal X^\circ_{\overline K_0},\Delta^\circ_{\overline K_0};
((\lambda_i^\circ)_{\overline K_0})_{i=1}^{a},((P_i^\circ)_{\overline K_0})_{i=1}^{a}\bigr)$ descends to an object over a
finite extension $K_0\subset K_1$.
Let $S$ be the normalization of $S_0$ in $K_1$.
Spreading out the generic object to an open subset $S^\circ\subset S$ gives a lifting
\[
\xi^\circ\colon S^\circ\longrightarrow\mathcal M^{\mathrm{Kss}}_{a,d_j,n,c,r^{(j)}_1,r^{(j)}_2,v,w_j}.
\]
We may shrink $S^\circ$ so that every geometric fiber
of $\xi^\circ$ is K-polystable.
Indeed, the locus of geometrically polystable points is
constructible.
This can be checked on the etale-local affine quotient
presentations of the good moduli morphism
\cite[Proposition~2.10]{AHLH} (see the argument of the proof of \cite[Theorem~7.8]{XZ1}).

Let $\mathcal G
:=
\operatorname{Aut}_{S^\circ}
\bigl(\mathcal X^\circ,\Delta^\circ;
          (\lambda_i^\circ)_{i=1}^{a},(P_i^\circ)_{i=1}^{a}\bigr)$.
Since $\mathcal M^{\mathrm{Kss}}_{a,d_j,n,c,r^{(j)}_1,r^{(j)}_2,v,w_j}$ has affine diagonal,  $\mathcal G$ is an affine group scheme of finite type
over $S^\circ$.
Its geometric fibers are reductive, since the objects
parametrized by $S^\circ$ are K-polystable.
After shrinking $S^\circ$, we may assume that $\mathcal G$
is smooth.
After a further finite extension of the function field,
we may assume that there is a family of $\mathcal G^\circ\subset \mathcal{G}$ such that each fiber $\mathcal{G}_s$ of $\mathcal{G}^\circ$ gives the identity component of $\mathcal{G}_s$ for any $s\in S^\circ$.
After further shrinking $S^\circ$,
we may assume that there exists a split connected reductive
$\mathbbm k$-group $H$ such that 
\[
\mathcal G^\circ\cong H\times S^\circ.
\]
Choose a maximal torus $\mathbb T\subseteq H$.
This gives a closed immersion
\[
\mathbb T\times S^\circ\hookrightarrow\mathcal G^\circ
\]
whose geometric fibers are maximal tori.
Here, we note that $S$ is still normal and
projective, and the induced morphism $\pi\colon S\to V$
is proper, dominant, and generically finite.
Replacing $S$ with a generically finite cover, we may assume that $f^\circ\colon
    \bigl(\mathcal X^\circ,\Delta^\circ;
          (\lambda_i^\circ)_{i=1}^{a},(P_i^\circ)_{i=1}^{a}\bigr)
    \longrightarrow S^\circ$ has genuinely weighted linear systems.
Using Lemma \ref{lem:T-action-extend}, for codimension one points of $S\setminus S^\circ$, replacing $S$ with its finite cover, we may assume that $S^\circ$ is big in $S$. 
Finally, since $\pi|_{S^\circ}$ is generically finite, the asserted
maximal variation follows.
\end{proof}

\subsection{Determinant divisors and linear systems}\label{subsec:determinant-divisors}

The ampleness lemma \cite[Theorem~6.6]{XZ1} detects variation through equations for embedded fibers and boundary supports. Here it must also detect variation of the linear systems. We encode each subspace by its determinant divisor on a fiber product. This removes the choice of basis and lets the linear system data enter the same finite dimensional quotient construction.


Let $f\colon (\mathcal{X},\Delta)\to S$ be a projective locally stable family over a reduced scheme of finite type over $\mathbbm{k}$ with all geometric fibers klt.
Let $\mathcal{L}$ be a $\mathbb{Q}$-Cartier divisorial flat sheaf such that for any $s\in S$, $H^1(\mathcal{X}_s,\mathcal{L}_{s})=0$.
Then, we can take $f_*\mathcal{L}$ as a locally free sheaf by the base change and cohomology \cite[III, Theorem 12.11]{Ha} and assume that this is of positive rank of $u$.
Let $\mathcal{V}\subset f_*\mathcal{L}$ be a locally free subsheaf of rank $d$ such that $f_*\mathcal{L}/\mathcal{V}$ is locally free again.
Then, we can use the idea of Berman \cite{Ber18} (see also \cite{Fuj16BG}).

\begin{defn}
Let $f^{(d)}\colon X^{(d)}\to S$ be the canonical morphism of the $d$-th self fiber products. 
We can consider the relative determinant divisor $\mathcal{D}_{\mathcal V}$ as follows.
If $S$ is affine and assume that we can take a locally free basis of $s_1,\ldots,s_d\in H^0(S,\mathcal{V})$, then take an open subset $W\subset X$ such that for any closed point $s\in S$, $W_s$ is smooth and $\mathrm{codim}\,(X_s\setminus W)\ge 2$.
Then, we can set $\mathcal{D}_{\mathcal V}$ as the closure of zero locus of $\mathrm{det}(s_i^{(j)}(x_j))$ in $W^{(d)}$, where $x_j\in W(\mathbbm{k})$ and $s_i^{(j)}$ is the corresponding section of the $j$-th factor.
Note that $\mathcal{D}_{\mathcal V}$ is a well-defined $\mathbb{Q}$-Cartier relative Mumford divisor and it is easy to check that $\mathcal{D}_V$ does not depend on the choice of locally free bases.
Therefore, we can globally define $\mathcal{D}_V$ such that for any open subset $U$ with locally free basis $s_1,\ldots,s_d\in \Gamma(U,\mathcal{V})$, $\mathcal{D}_V|_U$ coincides with what we have defined above.
By a standard calculation, we can check that $\mathcal{D}_V$ defines a section of $\mathcal{L}^{(d)}\otimes f^{(d)*}
(\det\mathcal{V})^{-1}$.
\end{defn}

For this construction to detect variation, the determinant divisor must determine the subspace. On a geometric fiber it is the divisor of the alternating tensor representing the Pl\"ucker point of the subspace. Thus equality of determinant divisors recovers equality of the corresponding Pl\"ucker points.

\begin{lem}\label{lem:isom-determinant}
If $\mathcal V\ne \mathcal V'$, then $\mathcal{D}_{\mathcal V}\ne\mathcal{D}_{\mathcal V'}$.    
\end{lem}

\begin{proof}
Since $S$ is reduced, it suffices to compare the corresponding sections of the relative Grassmannian on geometric fibers. We may therefore assume that $S=\operatorname{Spec}\mathbbm{k}$. Put $H:=H^0(X,\mathcal{L})$. The natural alternating map
\[
\bigwedge^d H\longrightarrow H^{\otimes d}
\cong H^0(X^{(d)},\mathcal{L}^{(d)})
\]
is injective in characteristic zero. It sends $s_1\wedge\cdots\wedge s_d$ to the determinant section defining $\mathcal{D}_{\mathcal V}$. If two such divisors agree, their defining sections differ by a nonzero scalar, since their ratio is a rational function without zeros or poles on the normal projective variety $X^{(d)}$. Injectivity of the alternating map then gives the same point of $\mathbb{P}(\bigwedge^dH)$ for the two subspaces. Since the Pl\"ucker embedding is injective, $\mathcal V=\mathcal V'$.
\end{proof}

\subsection{An ampleness theorem uniform under birational pullback}\label{subsec:birational-ampleness}

We now formulate Theorem~\ref{thm:birational-ampleness}, following \cite[Theorem~6.6]{XZ1}. The hypotheses below put the fibers, the boundary supports, and the reduced determinant divisors into quotient spaces of fixed degrees. The uniformity under birational pullback will be stated explicitly.
We use the quotient convention
\[
\mathbb P_S(\mathcal E)
:=\operatorname{Proj}_S\operatorname{Sym}^{\bullet}\mathcal E.
\]
In particular, if $\pi\colon\mathbb P_S(\mathcal E)\to S$ is the
projection, then
$\pi_*\mathcal O_{\mathbb P_S(\mathcal E)}(a)
=\operatorname{Sym}^a\mathcal E$ for $a\geq 0$.

\begin{defn}\label{def:ampleness-admissible-family}
Let $S$ be a normal quasi-projective variety, and let
\[
f\colon(X,\Delta;\mathcal A)\longrightarrow S
\]
consist of a flat projective morphism with geometrically integral
normal fibers, an effective relative Mumford $\mathbb Q$-divisor $\Delta$, and an $f$-ample line bundle $\mathcal A$.
Give $D:=\operatorname{Supp}(\Delta)$ its reduced scheme structure.
Moreover, let $\mathcal{L}_j$ be a divisorial $\mathbb{Q}$-Cartier sheaf flat over $S$ with $H^1(X_s,\mathcal{L}_{j,s})=0$ for any $s\in S$ and $j\in\{1,\ldots,a\}$.
Suppose that there exists a locally free subsheaf $\mathcal{V}_j\subset f_*\mathcal{L}_j$ of rank $d_j$ such that $f_*\mathcal{L}_j/\mathcal V_j$ is locally free.
Let $\mathcal{D}_{\mathcal{V}_j}$ be the relative determinant divisor.
Let $\mathcal{D}^{\mathrm{red}}_{\mathcal{V}_j}$ be its reduced structure.

For an integer $e>0$, we impose the following conditions, denoted by
$(\star)_e$:
\begin{enumerate}[wide, labelwidth=!, labelindent=0pt]
\item $\mathcal A$ is relatively very ample over $S$.
\item For every geometric point $\bar s\in S$ and all integers $k,a>0$,
\[
H^k(X_{\bar s},\mathcal A_{\bar s}^{\otimes a})
=
H^k(D_{\bar s},\mathcal A_{\bar s}^{\otimes a}|_{D_{\bar s}})=0\text{ and }H^k((\mathcal{D}_{\mathcal{V}_{j}}^{\mathrm{red}})_{\bar s}, (\mathcal A_{\bar s}^{(d_j)})^{\otimes a}|_{(\mathcal{D}^{\mathrm{red}}_{\mathcal{V}_j})_{\bar{s}}})=0.
\]
\item In the embedding determined by $\mathcal A_{\bar{s}}$, the closed
subschemes $X_{\bar s}$ and $D_{\bar{s}}$ are defined by homogeneous equations of
degree at most $e$. Moreover, $(\mathcal{D}^{\mathrm{red}}_{\mathcal{V}_j})_{\bar{s}}$ 
is defined by
 homogeneous equations of degree at most $e$ in the embedding determined by $\mathcal A_{\bar{s}}^{(d_j)}$.
\item The natural homomorphisms
\[
\operatorname{Sym}^e H^0(X_{\bar{s}},\mathcal A_{\bar{s}})
\longrightarrow H^0(X_{\bar{s}},\mathcal A_{\bar{s}}^{\otimes e})
\longrightarrow H^0(D_{\bar{s}},\mathcal A_{\bar{s}}^{\otimes e}|_{D_{\bar{s}}})
\]
are surjective.
Furthermore, 
\[
\operatorname{Sym}^e H^0(X^{(d_j)}_{\bar{s}},\mathcal A^{(d_j)}_{\bar{s}})\to H^0((\mathcal{D}^{\mathrm{red}}_{\mathcal{V}_j})_{\bar{s}}, (\mathcal A^{(d_j)}_{\bar{s}})^{\otimes e}|_{(\mathcal{D}^{\mathrm{red}}_{\mathcal{V}_j})_{\bar{s}}})
\] is again surjective.
\end{enumerate}
The conditions concerning $D$ are omitted when $D=\varnothing$.
\end{defn}

We say that $f\colon (\mathcal{X},\Delta;\mathcal{A},(\mathcal{V}_j)_{j=1}^a,(\mathcal{L}_j)_{j=1}^a)$ has \emph{maximal variation} if its restriction
to any curve through a general point of $S$ is not isotrivial
as a family of pairs. 
Here, we say that $f$ is isotrivial if for any general two points $s_1,s_2$, there is an isomorphism $g\colon (\mathcal{X}_{s_1},\Delta_{s_1})\to (\mathcal{X}_{s_2},\Delta_{s_2})$ such that $g^*\mathcal{L}_{j,s_2}\sim \mathcal{L}_{j,s_1}$ that maps $\mathcal{V}_{j,s_2}$ to $\mathcal{V}_{j,s_1}$.
The quotient construction uses reduced supports. We therefore also need to compare variation of these supports with variation of the original data. The issue is that reduction forgets coefficients and multiplicities. The following argument keeps track of their finitely many assignments to irreducible components, and then uses Lemma~\ref{lem:isom-determinant}.

\begin{lem}\label{lem:maximal-variation-criteria}
Let $f\colon (\mathcal{X},\Delta;\mathcal{A},(\mathcal{V}_j)_{j=1}^a,(\mathcal{L}_j)_{j=1}^a)\to S$ be a family as above.
Let $D$ be the reduced structure of $\Delta$ and $\mathcal{D}_{\mathcal{V}_j}^{\mathrm{red}}\subset \mathcal{X}^{(d_j)}$ the reduced structure of the determinant divisor $\mathcal{D}_{\mathcal{V}_j}$.

Then, $f\colon (\mathcal{X},\Delta;\mathcal{A},(\mathcal{V}_j)_{j=1}^a,(\mathcal{L}_j)_{j=1}^a)\to S$ has maximal variation if and only if the following holds: 
Let $C$ be a curve passing through a general point of $S$.
Then, for any general two points $s_1,s_2\in C$, there is no isomorphism $g\colon \mathcal{X}_{s_1}\to \mathcal{X}_{s_2}$ with $g^*\mathcal{L}_{j,s_2}\sim\mathcal{L}_{j,s_1}$ such that $g_*D_{s_1}=D_{s_2}$ and $g^{(d_j)}_*\mathcal{D}_{\mathcal{V}_{j,s_1}}^{\mathrm{red}}=\mathcal{D}_{\mathcal{V}_{j,s_2}}^{\mathrm{red}}$.
\end{lem}

\begin{proof}
Since $C$ passes through a general point of $S$, there exists an open dense subset $U\subset C$ such that $D_U$ is the reduced structure of $\Delta_U$ and $\mathcal{D}_{\mathcal{V}_{j,U}}^{\mathrm{red}}$ is the reduced structure of $\mathcal{D}_{\mathcal{V}_{j,U}}$ (since we are working over the field of characteristic zero).  
Thus, we may assume that $S=C$.
We also see that the latter condition implies the former condition.
Thus, it suffices to show that the former condition implies the latter condition.
Assume that for any general two points $s_1,s_2\in C$, there is an isomorphism $g\colon \mathcal{X}_{s_1}\to \mathcal{X}_{s_2}$ with $g^*\mathcal{L}_{j,s_2}\sim\mathcal{L}_{j,s_1}$ such that $g_*D_{s_1}=D_{s_2}$ and $g^{(d_j)}_*\mathcal{D}_{\mathcal{V}_{j,s_1}}^{\mathrm{red}}=\mathcal{D}_{\mathcal{V}_{j,s_2}}^{\mathrm{red}}$.
Replacing $C$ with its finite cover, we may assume that any irreducible component of $\mathcal{D}_{\mathcal{V}}$ and $D$ have the geometrically generic irreducible fiber over $C$.
Let $D_i$ for $i=1,\ldots,r$ be irreducible components of $D$ and $\mathcal{D}_j^{(k)}$ for $k=1,\ldots,r'$ irreducible components of $\mathcal{D}_{\mathcal{V}_j}^{\mathrm{red}}$.
Let $Z_{\alpha\beta\mathbf{kl}}$ be the image of  \begin{align*}
I\times_{\mathop{\scalebox{1.8}{$\times$}}\limits_{C\times C}^{1\le j\le a} \mathrm{Isom}_{C\times C}(\mathcal{X}^{(d_j)}\times C,C\times \mathcal{X}^{(d_j)})}J\to C\times C.
\end{align*}
Here, if $D\ne\emptyset$, $I:=\mathrm{Isom}_{C\times C}((\mathcal{X},D_\alpha;(\mathcal{L}_j)_{j=1}^a,D)\times C,C\times (\mathcal{X},D_\beta;(\mathcal{L}_j)_{j=1}^a,D))$ denotes the scheme of isomorphisms that map $D_\alpha\times C$ to $C\times D_\beta$ and preserve $\mathcal{L}_j$ for $1\le j\le a$ and $D$ and otherwise $I=\mathrm{Isom}_{C\times C}((\mathcal{X},(\mathcal{L}_j)_{j=1}^a)\times C,C\times (\mathcal{X},(\mathcal{L}_j)_{j=1}^a))$ denotes the scheme of isomorphisms that preserve $\mathcal{L}_j$ for $1\le j\le a$, and 
$$J=\mathop{\scalebox{1.8}{$\times$}}\limits_{C\times C}^{1\le j\le a}\mathrm{Isom}_{C\times C}((\mathcal{X}^{(d_j)},\mathcal{D}_{k_j};\mathcal{D}_{\mathcal{V}_j}^{\mathrm{red}})\times C,C\times (\mathcal{X}^{(d_j)},\mathcal{D}_{l_j});\mathcal{D}_{\mathcal{V}_j}^{\mathrm{red}})$$ denotes the scheme of isomorphisms that map $\mathcal{D}_{k_j}\times C$ to $C\times\mathcal{D}_{l_j}$ and preserve $\mathcal{D}_{\mathcal{V}_j}^{\mathrm{red}}$ for all $1\le j\le a$ with $\mathbf{k}=(k_1,\ldots,k_a)$ and $\mathbf{l}=(l_1,\ldots,l_a)$.
We note that if $D=0$, then we set $\alpha=\beta=0$.
Since $Z_{\alpha\beta \mathbf{kl}}$ is construcible and $\bigcup Z_{\alpha\beta \mathbf{kl}}$ contains any general points of $C\times C$, some $Z_{\alpha\beta \mathbf{kl}}$ contains the generic point of $C\times C$.
This means that for any general two points $s_1,s_2\in C$, there is an isomorphism $g\colon \mathcal{X}_{s_1}\to \mathcal{X}_{s_2}$ with $g^*\mathcal{L}_{j,s_2}\sim\mathcal{L}_{j,s_1}$ such that $g_*D_{s_1}=D_{s_2}$, $g^{(d_j)}_*\mathcal{D}_{\mathcal{V}_{j,s_1}}^{\mathrm{red}}=\mathcal{D}_{\mathcal{V}_{j,s_2}}^{\mathrm{red}}$, $g_*D_{i,s_1}=D_{j,s_2}$, and $g^{(d_j)}_*\mathcal{D}_{k_j,s_1}=\mathcal{D}_{l_j,s_2}$.
By induction on number of irreducible components, we may assume that above $g$ maps an irreducible component to an irreducible component independent of the choice of $s_1,s_2\in C$.
This shows that $f\colon (\mathcal{X},\Delta;\mathcal{A},(\mathcal{V}_j)_{j=1}^a,(\mathcal{L}_j)_{j=1}^a)\to C$ is isotrivial by Lemma \ref{lem:isom-determinant}.
\end{proof}

There is a big open subset $S_0\subseteq S$ over which $D\to S$ and $\mathcal{D}_{\mathcal{V}_j}^{\mathrm{red}}\to S$ are flat for all $1\le j\le a$. 
Assume $(\star)_e$. Set
\[
\mathcal W:=f_*\mathcal A,\quad
\mathcal Q_0:=f_*\mathcal A^{\otimes e},\quad
\mathcal Q_1:=
\bigl((f|_D)_*(\mathcal A^{\otimes e}|_D)\bigr)^{\vee\vee},
\quad\mathcal Q_{2,j}:=
\left((f^{(d_j)}|_{\mathcal{D}^{\mathrm{red}}_{\mathcal{V}_j}})_*\left((\mathcal{A}^{(d_j)})^{\otimes e}|_{\mathcal{D}^{\mathrm{red}}_{\mathcal{V}_j}}\right)\right)^{\vee\vee}.
\]
Here $\mathcal Q_1=0$ if $D=\varnothing$.
\cite[III, Theorem~12.11]{Ha} shows that $\mathcal W$ and
$\mathcal Q_0$ are locally free on $S$, and that $\mathcal Q_1$ and $\mathcal Q_{2,j}$ are
locally free on $S_0$; their restrictions to these loci commute
with base change. 
Let $d$ be the least common multiple
 of $d_1,\ldots,d_a$ and set $\tilde{d}_j:=\frac{d}{d_j}$ for $1\le j\le a$.
Write
\[
N:=\operatorname{rk}\mathcal W,\quad q:=q_0^d+q_1^d+\sum_{j=1}^a q_{2,j}^{\tilde d_j},
\quad \mathcal{Q}:=\mathcal{Q}_0^{\otimes d}\oplus\mathcal{Q}_1^{\otimes d}\oplus\bigoplus_{j=1}^{a}\mathcal{Q}_{2,j}^{\otimes \tilde d_j},\quad
\det\mathcal Q:=\left(\bigwedge^q\mathcal Q\right)^{\vee\vee},
\]
where $q_i:=\operatorname{rk}\mathcal Q_i$ for $i=0,1$ and $q_{2,j}:=\mathrm{rk}\mathcal{Q}_{2,j}$.
Thus $\det\mathcal Q$ is a rank-one reflexive sheaf, and it is a
line bundle on $S_0$.
On $S_0$ we have the two quotient maps
\[
\alpha_i\colon\operatorname{Sym}^e\mathcal W
\twoheadrightarrow\mathcal Q_i,\qquad i=0,1,
\]
where $\alpha_1$ is the composition of $\alpha_0$ with restriction
to $D$.
Furthermore, we have another input:
$$\alpha_{2,j}\colon\mathrm{Sym}^{e} (\mathcal{W}^{\otimes d_j})\cong 
\mathrm{Sym}^{e}f^{(d_j)}_*\mathcal{A}^{(d_j)}
\twoheadrightarrow \mathcal{Q}_{2,j}.$$

The families used in the final curve argument agree with the original family only over a dense open subset. We allow this in the definition of birational pullback below. In particular, the map of bases may be generically finite; the word ``birational'' refers to the agreement of the families on that open subset.

\begin{defn}\label{def:birational-pullback-family}
Let $\nu\colon S'\dashrightarrow S$ be a dominant rational map
between normal quasi-projective varieties. A polarized family
\[
f'\colon(X',\Delta';\mathcal A',(\mathcal V'_j)_{j=1}^a,(\mathcal L'_j)_{j=1}^a)\longrightarrow S'
\]
is a \emph{birational pullback} of $f$ along $\nu$ if there is a
dense open subset $U\subseteq S'$ on which $\nu$ is defined and
an isomorphism of polarized families
\[
(X',\Delta';\mathcal A',(\mathcal V'_j)_{j=1}^a,(\mathcal L'_j)_{j=1}^a)|_U
\simeq
(X,\Delta;\mathcal A,(\mathcal V_j)_{j=1}^a,(\mathcal L_j)_{j=1}^a)\times_S U.
\]
The map $\nu$ need not be birational. The condition concerns the
agreement of the two families over a dense open subset of $S'$.
\end{defn}

Fix a normal projective compactification $S\subseteq\overline S$
and a Cartier divisor $H$ on $\overline S$.
For a dominant rational map $\nu\colon S'\dashrightarrow S$,
choose a resolution
\[
a\colon\widetilde S'\longrightarrow S',\qquad
b\colon\widetilde S'\longrightarrow\overline S
\]
of the induced rational map to $\overline S$, and put
\[
\nu^{\sharp}H:=a_*b^*H.
\]
This is a Weil divisor on $S'$ independent of the resolution $\widetilde{S'}$.
Equivalently, if $j\colon V\hookrightarrow S'$ is the domain of
$\nu\colon S'\dashrightarrow\overline S$, then $V$ is big and
\[
\mathcal O_{S'}(-\nu^{\sharp}H)
\simeq j_*\nu_V^*\mathcal O_{\overline S}(-H).
\]
We note that this sheaf need not be invertible. 
Then the following holds.

The important quantifier in the next statement is that $m$ is chosen from the original family and the fixed ample divisor $H$. It is then valid for every allowed pullback. The target is taken reflexively because neither the determinant sheaf nor the pullback of $H$ need be a line bundle everywhere.

\begin{thm}[{\cite[Theorem 6.6]{XZ1}}]\label{thm:birational-ampleness}
Suppose that $f\colon(X,\Delta;\mathcal A,(\mathcal V_j)_{j=1}^a,(\mathcal L_j)_{j=1}^a)\to S$ satisfies
$(\star)_e$ and has maximal variation.
Let $S\subset \overline{S}$ be a projective compactification.
Then there is an integer $m>0$, depending only on $f$, $e$,
$S\subset \overline{S}$, and an ample Cartier divisor $H$ on $\overline{S}$, with the following property.

For every birational pullback
$f'\colon(X',\Delta';\mathcal A',(\mathcal V'_j)_{j=1}^a,(\mathcal L'_j)_{j=1}^a)\to S'$ satisfying $(\star)_e$,
there exists a nonzero homomorphism
\[
\operatorname{Sym}^{deqm}
\bigl((\mathcal W')^{\oplus N}\bigr)
\longrightarrow
\left(
(\det\mathcal Q')^{\otimes m}
\otimes\mathcal O_{S'}(-\nu^{\sharp}H)
\right)^{\vee\vee}.
\]
The primed sheaves are defined from $f'$ in the same way as the
unprimed ones. In particular, 
their ranks equal $N,q_0,q_1,q_{2,1},\ldots,q_{2,a}$, respectively.
\end{thm}

\begin{proof}
In this proof, we will use $D^{(k)}$ not as a divisor of $X^{(k)}$ but $D\times_S\ldots\times_SD$ if $D$ is a divisor of $X$.

We first interpret the maximal variation of $f\colon (\mathcal{X},\Delta;\mathcal{A},(\mathcal V_j)_{j=1}^a,(\mathcal L_j)_{j=1}^a)\to S$ as follows.
We can replace $\Delta$ with $D$ by \cite[Lemma~2.4]{XZ1}.
Furthermore, we see that $f\colon (\mathcal{X},\Delta;\mathcal{A},(\mathcal V_j)_{j=1}^a,(\mathcal L_j)_{j=1}^a)\to S$ has maximal variation if and only if for any curve $C$ passing through general points and for any two general points $c_1,c_2\in C$, there is no isomorphism $g\colon (\mathcal{X}_{c_1},\Delta_{c_1})\to (\mathcal{X}_{c_2},\Delta_{c_2})$  with $(g^{(d_j)})^*(\mathcal{D}_{\mathcal{V}_{j,c_2}})=\mathcal{D}_{\mathcal{V}_{j,c_1}}$ by Lemma \ref{lem:isom-determinant}.
 We first work
over the big open subset $S_0$ on which $D\to S$ is flat.
All bundles in the following construction are restricted to $S_0$.

Set
\[
\mathbb P:=
\mathbb P_{S_0}\bigl((\mathcal W^{\vee})^{\oplus N}\bigr),
\qquad \pi\colon\mathbb P\longrightarrow S_0.
\]
The tautological line bundle $\mathcal{O}_{\mathbb{P}}(-1)\hookrightarrow\pi^*(\mathcal W^{\oplus N})$ defines
\[
\zeta\colon \mathcal O_{\mathbb P}^{\oplus N}
\longrightarrow\pi^*\mathcal W\otimes\mathcal O_{\mathbb P}(1).
\]
Let $\mathbb P^{\mathrm{fr}}$ be the open subset on which
$\zeta$ is an isomorphism.
Put $A:=\operatorname{Sym}^e \mathbbm k^N$. Composing
$\operatorname{Sym}^e\zeta$ with each $\alpha_i$ gives a map
\[
A\otimes\mathcal O_{\mathbb P}
\longrightarrow
\pi^*\mathcal Q_i\otimes\mathcal O_{\mathbb P}(e),
\qquad i=0,1,
\]
which is surjective on $\mathbb P^{\mathrm{fr}}$.
We also note that $\alpha_{2,j}$ gives a map $\bigotimes^{d_j}(A\otimes\mathcal{O}_{\mathbb P})\to \pi^*\mathcal{Q}_{2,j}\otimes\mathcal O_{\mathbb P}(d_je)$.
Therefore, we obtain the following homomorphism
\[
\otimes^d(A^{\oplus 2+a}\otimes\mathcal{O}_{\mathbb P})\to \pi^*\mathcal{Q}\otimes\mathcal{O}_{\mathbb P}(de),
\]
which is surjective on $\mathbb{P}^{\mathrm{fr}}$.
By this, we obtain the corresponding morphism
\[
u\colon\mathbb P^{\mathrm{fr}}\longrightarrow
G:=\operatorname{Gr}_{q}(\otimes ^dA^{\oplus 2+a}),
\]
where the Grassmannian variety $\operatorname{Gr}_r(\otimes ^dA^{\oplus2+a})$ parametrizes rank-$r$ quotients
of $\otimes ^dA^{\oplus 2+a}$. 
Taking the top exterior power, we have
\[
\sum\mathcal O_{\mathbb P}
\longrightarrow
\pi^*\det\mathcal Q\otimes\mathcal O_{\mathbb P}(deq),
\]
where $\sum\mathcal O_{\mathbb P}$ is a direct sum of the trivial line bundles.
Normalize the blowup of its base ideal, and denote the resulting
morphism by $g\colon\widetilde{\mathbb P}\to\mathbb P$.
The rational map $u$ extends to
$u\colon\widetilde{\mathbb P}\to G$.
For an effective Cartier divisor $E$ on
$\widetilde{\mathbb P}$ we have
\begin{equation}\label{eq:ampleness-plucker}
g^*\left(
\pi^*\det\mathcal Q\otimes\mathcal O_{\mathbb P}(deq)
\right)
\simeq u^*\mathcal O_{G}(1)\otimes\mathcal O_{\widetilde{\mathbb P}}(E),
\end{equation}
where $\mathcal O_{G}(1)$ is the line bundle that comes from the Pl\"ucker coordinate.

Let $Y$ be the reduced image of
\[
(\pi\circ g,u)\colon\widetilde{\mathbb P}\longrightarrow S_0\times G,
\]
and let $\overline Y$ be its closure in
$\overline S\times G$. Denote the two projections by
$p_1\colon\overline Y\to\overline S$ and
$p_2\colon\overline Y\to G$.
We claim that $p_2$ is generically finite onto its image.
For a general point $y$ of $Y$ contained in $p_1^{-1}(s)$, $p_2(y)$ specifies first the homogeneous polynomials of degree at most $e$ in the ideals of $X_s$ and $D_s$ in the same projective space $\mathbb{P}^{h^0(X_s,\mathcal{A}_s)}$. 
Indeed, $p_2(y)$ has the information of the homogeneous polynomials of degree $e$ in the ideals of $X_s^{(d)}$ and $D_s^{(d)}$ in the same projective space $(\mathbb{P}^{h^0(X_s,\mathcal{A}_s)})^{(d)}$ whose embeddings are determined by $(X_s,D_s)\subset \mathbb{P}^{{h^0(X_s,\mathcal{A}_s)}}$. 
For homogeneous polynomials of degree less than $e$, we can multiply this with another polynomial and hence $p_2(y)$ determines the homogeneous polynomials of degree at most $e$ in the ideals of $X_s^{(d)}$ and $D_s^{(d)}$.
Since the embedding is induced by $(X_s,D_s)\subset \mathbb{P}^{{h^0(X_s,\mathcal{A}_s)}}$, we can also determine the homogeneous polynomials of degree at most $e$ cutting $X_s$ and $D_s$ out.
The condition $(\star)_e$ implies that these ideals
determine the corresponding closed sets and hence the isomorphism class of $X_s$ and $D_s$.
Furthermore, $p_2(y)$ also specifies all homogeneous polynomials of  degree $e$ of the ideal of $(\mathcal{D}^{\mathrm{red}}_{\mathcal{V}_{j,s}})^{(\tilde{d_j})}\subset (\mathbb{P}^{{h^0(X_s,\mathcal{A}_s)}})^{(d)}$, which factors through the closed immersion $X_s^{(d)}\hookrightarrow(\mathbb{P}^{{h^0(X_s,\mathcal{A}_s)}})^{(d)}$.
As the argument above, we see that $p_2(y)$ also determines  $(X_s^{(d_j)},D_s^{(d_j)},\mathcal{D}^{\mathrm{red}}_{\mathcal{V}_{j,s}})$ up to isomorphisms of the form $h^{(d_j)}$, where $h\in \mathrm{Aut}(X_s,D_s)$.
A positive-dimensional general fiber of $p_2$ would therefore
project to a positive-dimensional isotrivial locus in $S$,
contrary to maximal variation by Lemma \ref{lem:maximal-variation-criteria}. This proves the claim.

It follows that $p_2^*\mathcal O_G(1)$ is big on the projective
variety $\overline Y$. Choose an integer $m>0$ and a nonzero
section
\begin{equation}\label{eq:ampleness-fixed-section}
\sigma\in
H^0\left(
\overline Y,
 p_2^*\mathcal O_G(m)
 \otimes p_1^*\mathcal O_{\overline S}(-H)
\right).
\end{equation}
This choice is made using only the original family and the
fixed data. In particular, it is made before choosing $f'$.

Fix a birational pullback $f'$ as in the statement.
Choose a big open subset $S'_0\subseteq S'$ such that
$D'\to S'$ is flat over $S'_0$ and the rational map
$\nu\colon S'\dashrightarrow\overline S$ is defined there.
This is possible since $S'$ is normal and $\overline S$ is proper.
Repeating the above argument over $S'_0$, we obtain
\[
\pi'\colon\mathbb P'=
\mathbb P_{S'_0}\bigl((\mathcal W'^{\vee})^{\oplus N}\bigr)
\longrightarrow S'_0,
\qquad
g'\colon\widetilde{\mathbb P}'\longrightarrow\mathbb P',
\qquad
u'\colon\widetilde{\mathbb P}'\longrightarrow G.
\]
For an effective Cartier divisor $E'$ we have
\begin{equation}\label{eq:ampleness-plucker-pullback}
g'^*\left(
\pi'^*\det\mathcal Q'\otimes\mathcal O_{\mathbb P'}(deq)
\right)
\simeq u'^*\mathcal O_G(1)\otimes
\mathcal O_{\widetilde{\mathbb P}'}(E').
\end{equation}

After shrinking the dense open subset in the definition of
birational pullback, we have
\[
\mathcal W'|_U\simeq\nu_U^*\mathcal W,\qquad
\mathcal Q_i'|_U\simeq\nu_U^*\mathcal Q_i,
\]
compatibly with all the quotient maps, including those defining $\mathcal Q_{2,j}$.
Hence the morphism
\[
(\nu\circ\pi'\circ g',u')\colon
\widetilde{\mathbb P}'\longrightarrow\overline S\times G
\]
has image in $\overline Y$.
Write $\psi\colon\widetilde{\mathbb P}'\to\overline Y$ for the
induced morphism. It is dominant: over $U$, its classifying
data are the base change of those for $f$, and $\nu$ is dominant.
Therefore $\psi^*\sigma\neq 0$.

Since $\nu$ is regular on $S'_0$, this pullback is a section of
\[
u'^*\mathcal O_G(m)\otimes
(\pi'\circ g')^*\mathcal O_{S'_0}(-\nu^{\sharp}H).
\]
Multiplication by the section of
$\mathcal O_{\widetilde{\mathbb P}'}(mE')$ corresponding to $mE'$ itself and
\eqref{eq:ampleness-plucker-pullback} give a nonzero section of
\[
g'^*\left(
\mathcal O_{\mathbb P'}(deqm)\otimes
\pi'^*\left((\det\mathcal Q')^{\otimes m}
\otimes\mathcal O_{S'_0}(-\nu^{\sharp}H)\right)
\right).
\]
The variety $\mathbb P'$ is normal and $g'$ is proper
birational, so $g'_*\mathcal O_{\widetilde{\mathbb P}'}
=\mathcal O_{\mathbb P'}$.
By the projection formula, this section descends to
$\mathbb P'$.
Pushing down along $\pi'$ and dualizing the symmetric power
therefore gives a nonzero homomorphism
\[
\operatorname{Sym}^{deqm}\bigl((\mathcal W')^{\oplus N}\bigr)
\longrightarrow
(\det\mathcal Q')^{\otimes m}
\otimes\mathcal O_{S'_0}(-\nu^{\sharp}H).
\]

Finally, this homomorphism extends uniquely across
$S'\setminus S'_0$.
by the $S_2$-ness.
The integer $m$ is the one fixed in
\eqref{eq:ampleness-fixed-section}, independently of $f'$.
\end{proof}

\subsection{Proof of projectivity}\label{subsec:projectivity-proof}

We next record a pseudoeffectivity estimate for the corrected boundary class. Together with nefness of the twisted polarization, it bounds the boundary and determinant-divisor intersection terms which appear when the ampleness homomorphism is interpreted on fiber products.

\begin{prop}\label{prop:xz1-lem-7.6-new}
Notations as Proposition \ref{prop:CM-twisted}. 
Replace $\mathcal{X}'_{\xi}$ with $\mathcal{X}$ for simplicity of the notation.
Decreasing if necessary, we assume that $\delta\in\mathbb{Q}$.
Then for any $0<\epsilon<\frac{1}{\delta-1}$ such that $-(1-\rho(1+\epsilon))(K_{X_c}+\Delta_c)-\epsilon\Delta_c$ is big for any general point $c\in C$, 
\[
\mathcal{D}:=-(K_{\mathcal X/C}+(1+\epsilon)\Delta+(1+\epsilon)\sum_{j=1}^aw_j(\mathcal{L}_j- 
\frac{\mathrm{deg}(\mathcal{V}_j)}{d_j}
f^{*}t))+\frac{\delta}{(n+1)(1-\rho)^n(-K_{\mathcal{X}_t}-\Delta_t)^n(\delta-1)}f^*\lambda_{\mathrm{CM},f,\Delta,\mathcal{V}}
\]
is pseudoeffective, that is, for every ample $\mathbb{R}$-Cartier divisor $A$, the class of $\mathcal{D}+A$ is big; in particular, it has an effective $\mathbb{R}$-linearly equivalent representative.
\end{prop}

\begin{proof}
 By the proof of Proposition \ref{prop:CM-twisted}, we see that for any $\epsilon'\in\mathbb{Q}_{>0}$, there exists an effective $\mathbb{Q}$-divisor $D_j\sim_{\mathbb{Q}}\mathcal{L}_j+(\epsilon'- \frac{\mathrm{deg}(\mathcal{V}_j)}{d_j})f^*t$ such that $\beta_{\mathcal{X}_t,\Delta_t+\sum_{j=1}^aw_jD_{j,t},\delta}(\mathcal{F}_{\mathrm{HN}})\ge0$ for any general $t\in C$.   
 In such a case, \cite[Lemma 7.6]{XZ1} shows that
 \[
-(K_{\mathcal X/C}+(1+\epsilon)\Delta+(1+\epsilon)\sum_{j=1}^aw_jD_j)+\frac{\delta}{(n+1)(1-\rho)^n(-K_{\mathcal{X}_t}-\Delta_t)^n(\delta-1)}f^*\lambda_{\mathrm{CM},f,\Delta+\sum_jw_jD_j}
\]
 is pseudoeffective.
 By $\epsilon'\to0$, we obtain the assertion.
\end{proof}

We return to Theorem~\ref{thm:ampleness-CM-full-generality}. The remaining goal is bigness of $\pi^*\Lambda_{\mathrm{CM}}$ on $S$. We use the criterion of \cite{BDPP}. 

\begin{stup}\label{setup-to-show-ampleness}
  Fix the family as Proposition \ref{prop:generic-polystable-torus-family}.
  Let $\mathcal{V}^\circ$ be the corresponding family of weighted linear systems.
  Then we can fix the following data.
  \begin{enumerate}[wide, labelwidth=!, labelindent=0pt]
      \item 
For $f^\circ$, we require a fixed $\eta>0$ such that, on the open locus where the reduced stability estimate is used, $(\mathcal X^\circ_s,\Delta^\circ_s+D)$ is reduced uniformly Ding stable with slope at least $\eta$ for every $\mathbb{T}$-invariant basis-type divisor $D$ of $\mathcal{V}^\circ_s$. The uniformity needed when extending to curves is the point recorded above.
      Fix $\delta>1$ as Proposition \ref{prop:CM-twisted}.
      \item Let $e>0$ such that $f^\circ$ satisfies the condition $(*)_e$.
      \item A very ample Cartier divisor $H$ on $S$.
\item 
Fix a sufficiently divisible $l\in\mathbb{Z}_{>0}$ as in Definition~\ref{defn:CM-linear}, so that the following class is Cartier:
\begin{align*}
\mathcal{A}^\circ&:=l\left(-\left(K_{\mathcal{X}^\circ/S^\circ}+\Delta^\circ+
\sum_{j=1}^a w_j\left(\mathcal{L}_j^\circ-\frac{1}{d_j}f^{\circ*}\det\mathcal{V}_j^\circ\right)\right)
+2\gamma f^{\circ*}\lambda_{\mathrm{CM},f^\circ,\Delta^\circ,\mathcal{V}^\circ}\right),
\\
\gamma&:=\frac{\delta}{(n+1)(1-\rho)^n(-K_{\mathcal{X}^\circ_t}-\Delta^\circ_t)^n(\delta-1)}.
\end{align*}
Here the determinant terms are written additively as divisor classes, and $\gamma$ is independent of $t$ by the fixed numerical data.
\item $0<\epsilon<\frac{1}{\delta-1}$ such that $-(1-\rho(1+\epsilon))(K_{\mathcal X_s^\circ}+\Delta_s^\circ)-\epsilon\Delta_s^\circ$ is big for any general point $s\in S^\circ$.
\item For any morphism $C\to S$ from a smooth curve whose image is general, after replacing $C$ with its finite cover or replacing the image with algebraically equivalent one if necessary, we can take a generically finite morphism $p\colon U\to S$ and $q\colon U\to W$ be a smooth projective morphism of smooth quasi-projective schemes such that there exists a one point $u\in W$ such that $p|_{q^{-1}(u)}\colon q^{-1}(u)\to S$ coincides with the given morphism $C\to S$. This can be constructed as the same argument as \cite{XZ1}.

  \end{enumerate}

  Here, by boundedness of $\mathcal M_{a,d_j,n,c,r^{(j)}_1,r^{(j)}_2,v,w_j}^{\mathrm{Kss}}$, we may choose \(l\) sufficiently large and divisible, and then \(e\), uniformly so that condition \((\star)_e\) holds for all the K-semistable extensions and twists considered below, after the necessary shrinkings.
\end{stup}

We now extend the family over the parameter space of curves, preserving the torus action. The extension is first made at the missing codimension-one points. 

\begin{lem}\label{lem:torus-action-extended}
Under Setup \ref{setup-to-show-ampleness}, replacing $U$ and $W$ if necessary, we may assume that there exists a birational pullback $f_U\colon (\mathcal{X}_U,\Delta_U,\mathcal{A}_U,(\mathcal{V}_{j,U})_{j=1}^a,(\mathcal{L}_{j,U})_{j=1}^a)\to U$ such that $f_U\colon (\mathcal{X}_U,\Delta_U,\mathcal{V}_U)\to U$ is a family of K-semistable log Fano pairs with admitting $\mathbb{T}$-action, which is compatible with the action of $f^\circ$ and  

\[
\mathcal{A}_U:=l\left(-\left(K_{\mathcal{X}_U/U}+\Delta_U+
\sum_{j=1}^a w_j\left(\mathcal{L}_{j,U}-\frac{1}{d_j}f_U^*\det\mathcal{V}_{j,U}\right)\right)
+2\gamma f_U^*\lambda_{\mathrm{CM},f_U,\Delta_U,\mathcal{V}_U}\right).
\]
We use the same $l$ and $\gamma$ as in Setup~\ref{setup-to-show-ampleness}.
Furthermore, there exists an open subset $U^\circ\subset U$ such that $f_{U^\circ}\colon (\mathcal{X}_{U^\circ},\Delta_{U^\circ},\mathcal{V}_{U^\circ})\to {U^\circ}$ is a family of K-polystable log Fano pairs with admitting $\mathbb{T}$-action that gives a maximal torus of the automorphism group of each fiber.
\end{lem}

\begin{proof}
This follows from the same argument as \cite[Proof of Theorem 7.8]{XZ1} but we give a proof for the reader's convenience.
Note that we can define the pullback of $f^\circ$ on $p^{-1}(S^\circ)$.   
There are only finitely many prime divisors of $U$ inside of the complement of $p^{-1}(S'^\circ)$.
Let $F$ be one of the irreducible components.
Applying \cite[Theorem A.8 and Remark A.9]{AHLH} to $R:=\mathcal{O}_{U,F}$, after a finite extension of $R$, we can extend the K-polystable family $(\mathcal{X}^\circ,\Delta^\circ,\mathcal{V}^\circ)\times_{S^\circ}p^{-1}(S'^\circ)$ to $\mathrm{Spec}\,R$.
Lemma \ref{lem:T-action-extend} shows that if we replace $U$ with its generically finite cover and shrink $W$, then we may extend $(\mathcal{X}^\circ,\Delta^\circ,\mathcal{V}^\circ)\times_{S^\circ}p^{-1}(S'^\circ)$ to the entire family of K-semistable log Fano pairs with linear systems $f_U\colon (\mathcal{X}_U,\Delta_U,\mathcal{V}_U)\to U$ with admitting the desired $\mathbb{T}$-action.
The rest part follows easily.
\end{proof}


Apply Theorem \ref{thm:birational-ampleness} to the birational pullback $f_U$.
Here, we may replace $U$ and $W$ and twist each fiber over $W$ by some $\xi \in N(\mathbb T)$ at the same time such that for some general closed point $u\in W$, $(\mathcal{A}_U)|_{\mathcal{X}_{U\times_W\{u\}}}$ is nef by Proposition \ref{prop:CM-twisted}.
Note that the nefness of  $(\mathcal{A}_U)|_{\mathcal{X}_{U\times_W\{u'\}}}$ for $u'\in W$ is a very general condition by \cite[Proposition 1.4.14]{Laz}.
Then, we have the following non-zero homomorphism for some $m\in \mathbb{Z}_{>0}$ and any very general closed point $u\in W$ 
\begin{equation}
\mathrm{Sym}^{deqm}(f_{C'*}\mathcal{A}_{C'}^{\oplus N})\longrightarrow(\mathrm{det}\,\mathcal{Q}_{C'}^{\otimes m})\otimes \mathcal{O}_{C'}(-H_{C'}), \label{eq--nonzero-homomorphism}
\end{equation}
where we put $C':=q^{-1}(u)$ and $\mathcal{Q}_{C'}:=\mathcal{Q}_{0,C'}^{\otimes d}\oplus
\mathcal{Q}_{1,C'}^{\otimes d}\oplus\bigoplus_{j=1}^{a}
\mathcal{Q}_{2,j,C'}^{\otimes \tilde d_j}$ with 
\[
\mathcal Q_{0,C'}:=f_{C'*}\mathcal A_{C'}^{\otimes e},\qquad
\mathcal Q_{1,C'}:=
\bigl((f_{C'}|_{D_{C'}})_*(\mathcal A^{\otimes e}|_{D_{C'}})\bigr)^{\vee\vee},
\qquad\mathcal Q_{2,j,C'}:=
f^{(d_j)}_{C'*}((\mathcal{A}_{C'*}^{(d_j)}|_{\mathcal{D}^{\mathrm{red}}_{\mathcal{V}_{j,C'}}})^{\otimes e}).
\]
We claim the following:


\begin{lem}
$f_{C'*}(\mathcal{A}_{C'})$ is a nef vector bundle.
\end{lem}

\begin{proof}
We mimic the proof of \cite[Proposition 6.4]{CP}.
Fix a general closed point $t\in C'$.
By \cite[Lemma 3.4]{Pat14}, it suffices to show that for any $\mu>0$, $\omega_{C'}(2t)\otimes\otimes^{\mu}f_{C'*}(\mathcal{A}_{C'})$ is generically generated.
We note that $$\omega_{C'}(2t)\otimes_{\mathcal{O}_{C'}}\otimes_{\mathcal{O}_{C'}}^{\mu}f_{C'*}(\mathcal{A}_{C'})\cong \omega_{C'}(2t)\otimes_{\mathcal{O}_{C'}} f^{(\mu)}_{C'*}(\mathcal{A}_{C'}^{(\mu)})\cong f^{(\mu)}_{C'*}(\mathcal{A}_{C'}^{(\mu)}+(f^{(\mu)}_{C'})^*K_{C'}+2\mathcal{X}^{(\mu)}_t).$$ 
Here, we note that $C':=q^{-1}(u)$ does not pass through the non flat locus of $D_U\to U$ for any general $u\in W$.
Indeed, we can take an effective $\mathbb{Q}$-divisor $\Gamma_j\in|\frac{w_j}{d_j}(d_j\mathcal{L}_{j,C'}\otimes \mathrm{det}(\mathcal{V}_{j,C'})^{\otimes-1})+\frac{1}{2a\mu}f_{C'}^*\mathcal{O}_{C'}(t)|_{\mathbb{Q}}$ such that $(\mathcal{X}_t,\Delta_t+\sum_{j=1}^a\Gamma_{j,t})$ is klt by Lemma \ref{lem:key-to-nefness}.
Thus, $(\mathcal{X},\Delta+\sum_{j=1}^a\Gamma_{j})\to C$ is a generic log Fano family.
Consider $(\mathcal{X}_{C'}^{(\mu)},\Delta_{C'}^{(\mu)}+\sum_{j=1}^a\Gamma_{j}^{(\mu)})\to C$ and let $\mathcal{J}:=\mathcal{J}(\mathcal{X}_{C'}^{(\mu)},\Delta_{C'}^{(\mu)}+\sum_{j=1}^a\Gamma_{j}^{(\mu)})$ be the multiplier ideal.
We note that \begin{align*}
&\mathcal{A}^{(\mu)}_{C'}+(f^{(\mu)}_{C'})^*K_{C'}+\mathcal{X}^{(\mu)}_t-K_{\mathcal{X}^{(\mu)}_{C'}}-\Delta_{C'}^{(\mu)}-\sum_{j=1}^a\Gamma_{j}^{(\mu)}\\
&\sim_{\mathbb{Q}}-(l+1)(K_{\mathcal{X}^{(\mu)}_{C'}/C'}+\Delta_{C'}^{(\mu)}+\sum_{j=1}^a\frac{w_j}{d_j}((d_j\mathcal{L}_{j,C'}\otimes \mathrm{det}(\mathcal{V}_{j,C'})^{\otimes-1})^{(\mu)})-\mu\gamma (f_{C'}^{(\mu)})^*\lambda_{\mathrm{CM},f_{C'},\Delta_{C'},\mathcal{V}_{C'}})\\
&+(l-1)\mu\gamma (f_{C'}^{(\mu)})^*\lambda_{\mathrm{CM},f_{C'},\Delta_{C'},\mathcal{V}_{C'}}+\frac{1}{2}\mathcal{X}_t^{(\mu)}
\end{align*}
is ample and by the Nadel vanishing theorem, we obtain that $H^1(\mathcal{X}^{(\mu)}_{C'},\mathcal{O}_{\mathcal{X}^{(\mu)}_{C'}}(\mathcal{A}^{(\mu)}_{C'}+(f^{(\mu)}_{C'})^*K_{C'}+\mathcal{X}^{(\mu)}_t)\otimes\mathcal{J})=0$.
Note that $X_t$ is disjoint from the cosupport of $\mathcal{J}$.
Therefore, 
\[
H^0(\mathcal{X}^{(\mu)}_{C'},\mathcal{O}_{\mathcal{X}^{(\mu)}_{C'}}(\mathcal{A}^{(\mu)}_{C'}+(f^{(\mu)}_{C'})^*K_{C'}+2\mathcal{X}^{(\mu)}_t)\otimes\mathcal{J})\to H^0(\mathcal{X}^{(\mu)}_{t},\mathcal{O}_{\mathcal{X}^{(\mu)}_{t}}(\mathcal{A}^{(\mu)}_{t}))
\]
is a surjective morphism.
This means that $H^0(\mathcal{X}^{(\mu)}_{C'},\mathcal{O}_{\mathcal{X}^{(\mu)}_{C'}}(\mathcal{A}^{(\mu)}_{C'}+(f^{(\mu)}_{C'})^*K_{C'}+2\mathcal{X}^{(\mu)}_t))$ generates the fiber over $t$.
Hence, $f_{C'*}\mathcal{A}_{C'}$ is nef.
\end{proof}

On the other hand, since
\[
(Q_{0,C'}^{\otimes d})^{\otimes{q_0^d}}\otimes(\mathcal Q_{1,C'}^{\otimes d})^{\otimes{q_1^d}}\otimes\bigotimes_{j=1}^a\mathcal Q_{2,C'}^{\otimes{\tilde d_jq_{2,j}^{\tilde{d}_j}}}\to \mathrm{det}(\mathcal{Q}_{C'})
\] 
comes from a surjective homomorphism of $\mathrm{GL}$-representations, there exists a section
\[
\mathrm{det}(\mathcal{Q}_{C'})\hookrightarrow (Q_{0,C'}^{\otimes d})^{\otimes{q_0^d}}\otimes(\mathcal Q_{1,C'}^{\otimes d})^{\otimes{q_1^d}}\otimes\bigotimes_{j=1}^a\mathcal Q_{2,C'}^{\otimes\tilde d_j{q_{2,j}^{\tilde{d}_j}}}. 
\]
If we let $Z:=\mathcal{X}_{C'}^{(d{q_0^d})}\times_{C'}D_{C'}^{(d{q_1^d})}\times_{C'}(\mathcal{D}_{\mathcal{V}_{1,C'}}^{\mathrm{red}})^{(\tilde{d}_1q_{2,1}^{\tilde{d}_1})}\times_{C'}\ldots\times_{C'}(\mathcal{D}_{\mathcal{V}_{a,C'}}^{\mathrm{red}})^{(\tilde d_aq_{2,a}^{\tilde{d}_a})}\subset \mathcal{X}^{(q')}_{C'}$ and $h\colon Z\to C'$ be the canonical morphism, where $q':=dq$, then the latter sheaf is isomorphic to $h_*(\mathcal{A}_{C'}^{\otimes e})^{(q')}|_{Z}$.
This means that $H^0(Z,(\mathcal{A}_{C'}^{\otimes e})^{(q')}|_{Z}\otimes h^*\mathrm{det}(\mathcal{Q}_{C'})^{\otimes-1})\ne0$.
Therefore, for some irreducible component $Z'\subset Z$, $((\mathcal{A}_{C'}^{\otimes e})^{(q')}|_{Z}\otimes h^*\mathrm{det}(\mathcal{Q}_{C'})^{\otimes-1})|_{Z'}$ is effective. 
By the flatness of $Z$ over $C'$, we see that $Z'$ also dominates $C'$ the section does not vanish at the generic point of $Z'$.
 $Z'$ can be expressed as $\mathcal{X}_{C'}^{(d{q_0^d})}\times_{C'}\Delta_{1}\times_{C'}\ldots\times_{C'}\Delta_{dq_1^d}\times_{C'} \Delta'_{1,1}\times_{C '}\ldots\times_{C'}\Delta'_{1,d_1q_{2,1}^{\tilde d_1}}\times_{C'}\ldots \times_{C'}\Delta'_{a,1}\times_{C'}\ldots\times_{C'}\Delta'_{a,d_aq_{2,a}^{\tilde d_a}}$, where $\Delta_j$ is an irreducible component of $D_{C'}$ and $\Delta_{j,k}'$ is an irreducible component of $\mathcal D^{\mathrm{red}}_{\mathcal V_{j,C'}}$.
 Since there are only finitely many irreducible components $\Delta^\circ$ and $\mathcal{D}_{\mathcal{V}_{j}^\circ}$ whose generic fibers are geometrically irreducible, there are only finitely many choices of $(\Delta_{j})_{t}\cdot \mathcal{A}^{n-1}$ and $(\Delta'_{j,k})_{t}\cdot (\mathcal{A}^{(d_j)})^{d_jn-1}$ for any $j$ and $k$, which is independent of the choice of $C$.
 Therefore,
 \begin{align*}
     e\mathcal{A}^{(q')}_{C'}|_{Z'}^{\mathrm{dim}\,Z'}\ge (\mathcal{A}^{(q')}_{C'}|_{Z'_t}^{\mathrm{dim}\,Z'-1})\mathrm{deg}(\mathrm{det}\,\mathcal{Q}_{C'}).
 \end{align*}
 As the calculation of \cite[Lemma 7.0.4]{P}, we see that $(\mathcal{A}^{(q')}_{C'}|_{Z'_t}^{\mathrm{dim}\,Z'-1})$ is bounded below by some constant $b>0$, which depends on $(\Delta_{j})_{t}\cdot \mathcal{A}^{n-1}$ and $(\Delta'_{j,k})_{t}\cdot (\mathcal{A}^{(d_j)})^{d_jn-1}$ for any $j$ and $k$.
 By what we discussed above, we see that $b$ is independent of the choice of $C$.
 On the other hand, by a similar calculation as \cite[Lemma 7.0.5]{P}, we see that there exists a positive constant $a'>0$ independent from the choice of $C$ such that $\mathcal{A}_{C'}^{n+1}+\mathcal{A}_{C'}^n\cdot\Delta_{C'}+\mathcal{A}^n_{C'}\cdot \sum_{j=1}^a(d_j\mathcal{L}_{C'}\otimes f_{C'}^*\mathrm{det}(\mathcal{V}_{j,C'})^{\otimes-1})  \ge a'\mathcal{A}^{(q')}_{C'}|_{Z'}^{\mathrm{dim}\,Z'}$.
 Here, $\mathcal{A}_{C'}^{n+1}$ is a positive constant multiple of $\lambda_{\mathrm{CM}}$ independent of the choice of $C$ and by Proposition \ref{prop:xz1-lem-7.6-new}, we see that $\mathcal{A}_{C'}^{n+1}\ge \epsilon (\mathcal{A}_{C'}^n\cdot\Delta_{C'}+\mathcal{A}^n_{C'}\cdot \sum_{j=1}^a\frac{w_j}{d_j}(d_j\mathcal{L}_{C'}\otimes f_{C'}^*\mathrm{det}(\mathcal{V}_{j,C'})^{\otimes-1}))$.
Thus the preceding estimates give a constant $c>0$, independent of the curve, with $\deg_{C'}\lambda_{\mathrm{CM}}\geq c\deg_{C'}H_{C'}$. If $C'\to C$ has degree $d_C$, both degrees are multiplied by $d_C$. Dividing by $d_C$ gives
\[
\deg_C(\pi^*\Lambda_{\mathrm{CM}})\geq c\deg_C H_C.
\]
 By \cite{BDPP}, we see that $\pi^*\Lambda_{\mathrm{CM}}$ is big on $S$.
 We complete the proof of Theorem \ref{thm:ampleness-CM-full-generality}.

\section{Wall crossing and comparison with GIT}\label{sec:wall-crossing}

A change of weights can change which degenerations are K-semistable. We first describe the regions of the weight space on which the moduli problem stays the same, and the morphisms that occur when a weight reaches a wall. We then fix a K-polystable Fano variety and compare the first interval of positive weights with GIT on a Grassmannian.

\subsection{Domains of K-semistability and wall crossing}

We normalize the coefficients so that each linear system contributes a multiple of the same class. Write
\[
\Delta^a=\{\vec w\in\mathbb R^a_{\geq0}\mid \textstyle\vec w=(w_1,\ldots,w_a)\text{ and }\sum_jw_j<1\},\qquad w'_j=w_jr_2^{(j)}/r_1^{(j)}.
\]
Thus $w'_jL_j\sim_{\mathbb Q}w_j(-K_X-\Delta)$ when the weights are rational, with the corresponding real linear equivalence for real weights. A term of weight zero is omitted when testing stability. The face $\sum_jw_j=1$ occurs only when taking closures.

\begin{defn}
Fix positive integers $n,a,d_j,r_1^{(j)},r_2^{(j)}$ for $1\leq j\leq a$, and positive rational numbers $c,v_1$. Let $\mathcal E$ be the set of tuples $(X,\Delta,(V_j)_{j=1}^a)$ satisfying the following conditions.
\begin{enumerate}[wide, labelwidth=!, labelindent=0pt]
\item $(X,\Delta)$ is a log Fano $\mathbb Q$-pair of dimension $n$ with $(-K_X-\Delta)^n=v_1$.
\item There exists an effective Weil divisor $D$ on $X$ such that $cD=\Delta$.
\item Each $V_j$ is a subspace of dimension $d_j$ of $H^0(X,L_j)$ for a $\mathbb Q$-Cartier divisorial sheaf $L_j$ satisfying $r_1^{(j)}(K_X+\Delta)+r_2^{(j)}L_j\sim0$.
\item The tuple $(X,\Delta,\sum_jw'_jV_j)$ is K-semistable for some $\vec w\in\Delta^a$.
\end{enumerate}
\end{defn}

Following \cite{zhou2026shape}, define the \emph{K-semistable domain} by
\[
\mathrm{Kss}(X,\Delta,(V_j)_{j=1}^a)=\overline{\{\vec w\in\Delta^a\mid (X,\Delta,\textstyle\sum_j w'_jV_j)\text{ is K-semistable}\}},
\]
where the closure is taken in the closed simplex. We first consider ordinary boundary divisors with $\Delta$ fixed. We then intersect their domains as the bases of the $V_j$ vary.

\begin{thm}\label{thm:shape--Kss--domain}
For each tuple in $\mathcal E$, its K-semistable domain $\mathrm{Kss}(X,\Delta,(V_j)_{j=1}^a)$ is a rational polytope in $\overline{\Delta^a}$. Furthermore, only finitely many such polytopes occur for the fixed numerical data.
\end{thm}

\begin{proof}

 Consider effective divisors $B_j$ with $I(K_X+\Delta+B_j)\sim0$ and $IB_j$ integral for a fixed positive integer $I$. We begin with such tuples $(X,\Delta,B_1,\ldots,B_a)$ such that $(X,\Delta+w_1B_1+\ldots+w_aB_a)$ are K-semistable at some rational weight $(w_j)_{j=1}^a\in \Delta^a$. When $\Delta=0$, the finiteness and rationality of their domains are precisely \cite[Theorem~1.4]{zhou2026shape}. We explain the changes in the proof for the fixed boundary $\Delta$. If $(X,\Delta+w_1B_1+\ldots+w_aB_a)$ is K-semistable, the following inequality for a prime divisor $E$ over $X$ should be satisfied
\[
 A_{X,\Delta}(E)-\sum_jw_j\operatorname{ord}_E(B_j)
       -(1-\textstyle\sum_jw_j)S_{X,\Delta}(E)\geq0.
\]
It is affine linear on $w_j$. Inside $\Delta^a$ these inequalities also imply that the boundary pair is klt, since $S_{X,\Delta}(E)>0$.

The first point is the boundedness of the above tuples $(X,\Delta,B_1,\ldots,B_a)$, including when the sum of the weights such that $(X,\Delta+w_1B_1+\ldots+w_aB_a)$ are K-semistable approaches one. The coefficients of $\Delta$ lie in the finite set $c\mathbb Z_{\geq0}\cap[0,1)$. \cite[Theorem~2.13]{zhou2026shape} gives an integer $m$, which we may take divisible by $I$ and by the denominator of $c$, such that a general member in $\frac1m|-m(K_X+\Delta)|$ is a $\mathbb Q$-complement of $(X,\Delta)$.  By \cite[Corollary 1.2]{BLX}, we may replace the $B_j$ by general members $B'_j$ in $\frac1m|-m(K_X+\Delta)|$ so that each $(X,\Delta+B'_j)$ is lc and the weighted pair $(X,\Delta+w_1B'_1+\ldots+w_aB'_a)$ remains K-semistable. The argument of \cite[Theorem~4.1, Steps~3 and~4]{zhou2026shape},
with the background boundary $\Delta$ fixed, gives a constant
$\epsilon>0$ depending only on the fixed numerical data such that
$\delta(X,\Delta)\geq\epsilon$.
Since $(-(K_X+\Delta))^n=v_1$ and the coefficients of $\Delta$ belong to a fixed
finite set, \cite[Theorem~2.13]{LXZ} implies that the background
pairs $(X,\Delta)$ are log bounded.
As $B_j\sim_{\mathbb Q}-K_X-\Delta$ and $IB_j$ is integral, the marked tuples
are log bounded as well, as in Step~1 of the same proof.

Next, we deal with $P:=\overline{\{\vec w\in\Delta^a\mid (X,\Delta+\textstyle\sum_j w_jB_j)\text{ is K-semistable}\}}$.
We can show that $$\overline{\{\vec w\in\Delta^a\cap\mathbb{Q}^a\mid (X,\Delta+\textstyle\sum_j w_jB_j)\text{ is K-semistable}\}}$$ is a rational polyhedron by the same argument of the proof of \cite[Theorem 1.4]{zhou2026shape} combining the above boundedness.
It suffices to show that 
\[
P=\overline{\{\vec w\in\Delta^a\cap\mathbb{Q}^a\mid (X,\Delta+\textstyle\sum_j w_jB_j)\text{ is K-semistable}\}}.
\]
We next treat real weights $(w_j)_{j=1}^a\in\Delta_a$.
It suffices to show that such $(w_j)_{j=1}^a$ is contained in the closure of the rational points $(\bar w_j)_{j=1}^a\in\Delta_a\cap\mathbb Q^a$ such that $(X,\Delta+\bar w_1B_1+\ldots+\bar w_aB_a)$ is K-semistable.
Choose an effective
$\mathbb Q$-divisor
$G\sim_{\mathbb Q}-(K_X+\Delta)$
such that $(X,\Delta+G)$ is klt.
By \cite[Proposition 2.13]{ascher2024wall}, which also holds for $\mathbb{R}$-divisors, if
$(X,\Delta+\sum_j \overline w_jB_j)$ is K-semistable, then
\[
\left(X,\Delta+(1-t)\sum_j\overline w_jB_j+tG\right)
\]
is uniformly K-stable for any $t\in(0,1)$.
By the continuity of the $\delta$-invariant
\cite[Proposition~2.10]{LZ},
$(\bar w_j)_{j=1}^a\in Q:=\overline{\{(\vec w,t)\in\Delta^{a+1}\cap\mathbb{Q}^{a+1}\mid (X,\Delta+\textstyle\sum_j w_jB_j+tG)\text{ is K-semistable}\}}$.
Intersecting the resulting rational polytope $Q$ with the
face corresponding to the zero coefficient of $G$,
we obtain that $(\bar w_j)_{j=1}^a\in \overline{\{\vec w\in\Delta^a\cap\mathbb{Q}^a\mid (X,\Delta+\textstyle\sum_j w_jB_j)\text{ is K-semistable}\}}$.

Finally, take $B_j=(r_2^{(j)}/r_1^{(j)})D'_j$, where $D'_j$ runs over the basis type divisors of $V_j$. We can take $I$ divisible by each $d_jr_1^{(j)}$ and by the denominator of $c$. Theorem~\ref{lem:characterization} identifies semistability inside $\Delta^a$ with membership in every ordinary domain obtained this way. These domains contain a common semistable weight. Their intersection is the closure of its part in $\Delta^a$, as one sees by taking segments toward this common weight. It is therefore the desired domain. Although the bases vary, the polytopes being intersected belong to a finite list. Hence only finitely many distinct intersections occur.
\end{proof}

\begin{cor}\label{cor:wall-crossing}
Fix $n,a,d_1,\ldots,d_a,r_1^{(1)},\ldots,r_1^{(a)},
r_2^{(1)},\ldots,r_2^{(a)}\in\mathbb Z_{>0}$, and
$c,v_1\in\mathbb Q_{>0}$.
There exists a finite chamber decomposition
$\bigcup_{i=1}P_i=\overline{\Delta^a}$, where $P_i$'s are rational
polytopes such that $P_i^\circ\cap P_j^\circ=\varnothing$ for $i\ne j$
such that for any $(X,\Delta;(V_j)_{j=1}^a)\in\mathcal E$ and any
face $F$ of any chamber $P_i$, the K-semistability of
\[
\left(X,\Delta,\sum_{j=1}^a
\frac{w_jr_2^{(j)}}{r_1^{(j)}}V_j\right)
\]
does not change as $(w_1,\ldots,w_a)$ varies in $F^\circ(\mathbb Q)$.
\end{cor}

\begin{proof}
It follows from Theorem~\ref{thm:shape--Kss--domain}.
\end{proof}

Along a segment with rational endpoints, this gives the following description of the first weight at which semistability is lost.

\begin{lem}\label{lem:extreme-rational}
Let $\vec w(t)=(1-t)\vec w^{(1)}+t\vec w^{(2)}$ for two rational points of $\Delta^a$, and fix a tuple in $\mathcal E$. If there exists $t_0\in (0,1)$ such that the tuple is K-semistable for any $t\in(0,t_0)$ and K-unstable any $t\in(t_0,1)$, then $t_0$ is rational.
\end{lem}
\begin{proof}
The inverse image of its semistable domain in $[0,1]$ is cut out by rational linear inequalities in $t$. By assumption $t_0$ is the right endpoint of this interval.
\end{proof}

For $\vec w\in\Delta^a$, write $\mathcal M_{\vec w}$ for the K-semistable stack with coefficients $w'_j=w_jr_2^{(j)}/r_1^{(j)}$, and $M_{\vec w}$ for its good moduli space. When $w_j=0$, we forget the $j$th linear system and its divisorial class. Thus at the origin we recover the ordinary K-moduli problem for $(X,\Delta)$. The dimension, the volume $v_1$ and the numerical data of the remaining systems stay fixed.

\begin{thm}\label{thm:wall-crossing}
Fix $n,a,d_1,\ldots,d_a,r_1^{(1)},\ldots,r_1^{(a)},
r_2^{(1)},\ldots,r_2^{(a)}\in\mathbb Z_{>0}$, and
$c,v_1\in\mathbb Q_{>0}$.
There exists a finite chamber decomposition
$\bigcup_{i=1}P_i=\overline{\Delta^a}$, where $P_i$'s are rational
polytopes such that $P_i^\circ\cap P_j^\circ=\varnothing$ for $i\ne j$
such that
\begin{enumerate}[wide, labelwidth=!, labelindent=0pt]
\item
For any face $F$ of any chamber $P_i$,
$\mathcal M^{\mathrm{Kss}}_{a,d_j,n,c,r_1^{(j)},r_2^{(j)},v,w_j'}$
does not depend on the choice of $(w_1,\ldots,w_a)\in F^\circ(\mathbb Q)$,
where we set
\[
w_j':=\frac{w_jr_2^{(j)}}{r_1^{(j)}}.
\]
Here, if $w_j=0$, then we will forget the information of the $j$-th
linear system in
$\mathcal M^{\mathrm{Kss}}_{a,d_j,n,c,r_1^{(j)},r_2^{(j)},v,w_j'}$.

\item
Let $P_i$ and $P_k$ be two different polytopes that share the same face
$F_{ik}$. Suppose that
\[
\vec w^{(1)}:=(w_1^{(1)},\ldots,w_a^{(1)})\in P_i^\circ(\mathbb Q)
\quad\text{and}\quad
\vec w^{(2)}:=(w_1^{(2)},\ldots,w_a^{(2)})\in P_k^\circ(\mathbb Q)
\]
satisfy that the segment whose endpoints are $\vec w^{(1)}$ and
$\vec w^{(2)}$ passes $F_{ik}$ at a point
$\vec w=(w_1,\ldots,w_a)$, then $\vec w$ is rational and we obtain
the following commutative diagram
\[
\resizebox{\linewidth}{!}{%
$\begin{CD}
\mathcal M^{\mathrm{Kss}}_{a,d_j,n,c,r_1^{(j)},r_2^{(j)},v,
  t_1w_j'+(1-t_1)w_j^{\prime(1)}}
@>>>
\mathcal M^{\mathrm{Kss}}_{a,d_j,n,c,r_1^{(j)},r_2^{(j)},v,w_j'}
@<<<
\mathcal M^{\mathrm{Kss}}_{a,d_j,n,c,r_1^{(j)},r_2^{(j)},v,
  t_2w_j'+(1-t_2)w_j^{\prime(2)}}
\\
@VVV @VVV @VVV
\\
M^{\mathrm{Kps}}_{a,d_j,n,c,r_1^{(j)},r_2^{(j)},v,
  t_1w_j'+(1-t_1)w_j^{\prime(1)}}
@>>>
M^{\mathrm{Kps}}_{a,d_j,n,c,r_1^{(j)},r_2^{(j)},v,w_j'}
@<<<
M^{\mathrm{Kps}}_{a,d_j,n,c,r_1^{(j)},r_2^{(j)},v,
  t_2w_j'+(1-t_2)w_j^{\prime(2)}}
\end{CD}$%
}
\]
for any rational numbers $0<t_1,t_2<1$, where
\[
w_j^{\prime(1)}:=\frac{w_j^{(1)}r_2^{(j)}}{r_1^{(j)}}
\quad\text{and}\quad
w_j^{\prime(2)}:=\frac{w_j^{(2)}r_2^{(j)}}{r_1^{(j)}}.
\]
Moreover, the morphisms in the first row are open immersions if
$w_j^{\prime(1)}\ne0$ if and only if $w_j^{\prime(2)}\ne0$,
and the morphisms in the last row are projective morphisms.
\end{enumerate}

Here, $P(\mathbb{Q})$ denotes the rational points contained in $P$.
\end{thm}

\begin{proof}
We first note that
$\mathcal M^{\mathrm{Kss}}_{a,d_j,n,c,r_1^{(j)},r_2^{(j)},v,w_j'}$
satisfies the existence part of the valuative criterion for any
$(w_1,\ldots,w_a)\in F^\circ(\mathbb Q)$ even if we do not replace
$r_1^{(j)},r_2^{(j)}$ with more divisible integers.
Indeed, for any $(w_1,\ldots,w_a)\in F^\circ(\mathbb Q)$,
by Corollary~\ref{cor:properness--linear-system} and
\cite[Theorem~A]{AHLH}, we see that
$\mathcal M^{\mathrm{Kss}}_{a,d_j,n,c,r_1^{\prime(j)},r_2^{\prime(j)},v,w_j'}$
satisfies the existence part of the valuative criterion such that
$r_1^{\prime(j)},r_2^{\prime(j)}$ are sufficiently divisible positive
integers with
\[
\frac{r_1^{\prime(j)}}{r_2^{\prime(j)}}
=\frac{r_1^{(j)}}{r_2^{(j)}}.
\]
Furthermore, it is easy to see that
$\mathcal M^{\mathrm{Kss}}_{a,d_j,n,c,r_1^{(j)},r_2^{(j)},v,w_j'}$
is a locally closed substack of
$\mathcal M^{\mathrm{Kss}}_{a,d_j,n,c,r_1^{\prime(j)},r_2^{\prime(j)},v,w_j'}$
by \cite[Corollary~3.22]{kollar-moduli}.
Therefore, for any DVR $R$ with the fractional field $K$ with a morphism
\[
\operatorname{Spec}K\longrightarrow
\mathcal M^{\mathrm{Kss}}_{a,d_j,n,c,r_1^{(j)},r_2^{(j)},v,w_j'},
\]
after an extension of $R$, we see that the morphism can be extended
to a morphism
\[
\operatorname{Spec}R\longrightarrow
\mathcal M^{\mathrm{Kss}}_{a,d_j,n,c,r_1^{\prime(j)},r_2^{\prime(j)},v,w_j'}.
\]
After replacing $R$ with its finite cover, we may assume that the
corresponding family is
\[
f:\left(\mathcal X,\Delta_{\mathcal X},
\sum_{j=1}^a w_j'\mathcal V_j\right)
\longrightarrow\operatorname{Spec}R
\]
and $\mathcal L_j$ is a $\mathbb Q$-Cartier divisorial sheaf flat over $R$
such that $\mathcal V_j\subset f_*\mathcal L_j$ and
$f_*\mathcal L_j/\mathcal V_j$ is locally free.
We see that
\[
-r_1^{(j)}(K_{\mathcal X_K}+\Delta_K)
\sim r_2^{(j)}\mathcal L_{j,K}
\]
for any $1\le j\le a$.
Therefore, we see that
\[
-r_1^{(j)}(K_{\mathcal X/R}+\Delta)
\sim r_2^{(j)}\mathcal L_j.
\]
This means that
$\mathcal M^{\mathrm{Kss}}_{a,d_j,n,c,r_1^{(j)},r_2^{(j)},v,w_j'}$
satisfies the existence part of the valuative criterion for any
$(w_1,\ldots,w_a)\in F^\circ(\mathbb Q)$.
By \cite[Theorem~A]{AHLH} and
Theorem~\ref{thm:ampleness-CM-full-generality},
$M^{\mathrm{Kps}}_{a,d_j,n,c,r_1^{(j)},r_2^{(j)},v,w_j'}$ is projective.

All the assertions follow from Theorem~\ref{thm:shape--Kss--domain} and
Corollary~\ref{cor:wall-crossing} as
\cite[Theorem~7.1]{zhou2026shape} except the statement on the rationality
of $\vec w$. The rationality follows from Lemma~\ref{lem:extreme-rational}.
\end{proof}

\begin{cor}\label{cor:projectivity-real-weights}
For every $\vec w\in\Delta^a$, $M_{\vec w}$ is projective, including when some weights are irrational.
\end{cor}
\begin{proof}
Let $F$ be the unique face with $\vec w\in F^\circ$. Since $F$ is rational, $F^\circ$ contains a rational point $\vec u$. By Theorem~\ref{thm:wall-crossing}, $M_{\vec w}$ is identified with $M_{\vec u}$, which is projective.
\end{proof}

\subsection{Comparison with GIT}

We now fix the ambient Fano variety and vary a single linear system. The Grassmannian records a basis by its exterior product, whereas the associated divisor is defined by the product of the same sections. Comparing their weights gives the following extension of \cite[Theorem~3.3]{hz}.

\begin{thm}\label{thm:HZ-generalized}
    Let $X$ be a K-polystable Fano variety.
    Let $D$ be a $\mathbb{Q}$-Cartier Weil divisor on $X$ such that $rD\sim_{\mathbb{Q}}-K_X$ for a fixed $r\in\mathbb{Q}_{>0}$. Let $V\subset H^0(X,\mathcal{O}_X(D))$ be an arbitrary subspace of positive dimension $d$.
    Suppose that a reductive group $G$ acts on $X$ and that $\mathcal O_X(D)$ has a $G$-linearization. Then $V$ is GIT (semi)stable for the Pl\"ucker linearization if and only if $dD'$ is GIT (semi)stable in $|dD|$ for every basis type divisor $D'$ of $V$. On $|dD|$ we use the linearization of $\mathcal O(1)$ induced by the action on $H^0(X,\mathcal O_X(dD))$.
\end{thm}

\begin{proof}
We follow the argument of \cite[Theorem~3.3]{hz}. Set $W:=H^0(X,\mathcal O_X(D))$. Fix a one-parameter subgroup $\lambda\colon\mathbb G_m\to G$.

Write $W=\bigoplus_m W_m$ the weight decomposition. Write $\nu_\lambda(V)$ for the least weight occurring in a generator of $\bigwedge^d V\subset\bigwedge^d W$. The weight on the fiber of $\mathcal O(1)$ at the limit is then $-\nu_\lambda(V)$.

For any basis $\mathcal B=(s_1,\ldots,s_d)$ of $V$ we have
\begin{equation}\label{3.1}
\nu_\lambda(V)\geq\sum_{i=1}^d\nu_\lambda(s_i).
\end{equation}
Choose a basis compatible with the filtration $V\cap\bigoplus_{m\ge p}W_m$. Its initial forms are linearly independent in the associated graded space, so
\begin{equation}\label{3.2}
\nu_\lambda(V)=\sum_{i=1}^d\nu_\lambda(s_i)
\end{equation}
for this choice. The divisor $dD_{\mathcal B}$ is defined by $s_1\cdots s_d$. Since $X$ is integral, the product of the initial forms of the sections is nonzero. Hence
\begin{equation}\label{3.3}
\nu_\lambda(s_1\cdots s_d)=\sum_{i=1}^d\nu_\lambda(s_i).
\end{equation}
Combining these equalities gives
\begin{equation}\label{3.4}
\nu_\lambda(V)=\max_{\mathcal B}\nu_\lambda(s_1\cdots s_d).
\end{equation}
By the Hilbert--Mumford criterion, GIT semistability means that the least weight is at most zero for every $\lambda$. Equation~\eqref{3.4} gives the asserted equivalence. The same equation with strict inequality for each nontrivial $\lambda$ proves the assertion for stability.
\end{proof}

For the comparison with K-stability we specify the linearization. Let $L$ be a $\mathbb Q$-Cartier divisorial sheaf and choose positive integers $p,q$ such that $pK_X$ is Cartier and $L^{[q]}\simeq\mathcal O_X(-pK_X)$. Put $r=p/q$, $W=H^0(X,L)$ and $H=\mathrm{Aut}(X,0,[L])$. The projective action of $H$ on $W$ lifts to a linear action of the finite cover $\mathrm{SL}(W)\times_{\mathrm{PGL}(W)}H$. A lift of a projective action, however, can change the linearization by a character. We use the lift for which the chosen isomorphism $L^{[q]}\simeq\mathcal O_X(-pK_X)$ respects the natural anticanonical action.

More precisely, take $G$ to be the group of lifts to $L$ of elements of $H$ that respect this isomorphism. The lifts of any $h\in H$ differ by scalars, and multiplying a lift by $a$ multiplies its action on $L^{[q]}$ by $a^q$. Thus $G\to H$ is a finite central cover with kernel $\mu_q$. This defines a linear action on $W$. On $\mathrm{Gr}=\mathrm{Gr}(d,W)$, let $\mathcal V$ be the tautological subbundle and use the induced linearization of the Pl\"ucker line $\mathcal O_{\mathrm{Gr}}(1)=(\det\mathcal V)^\vee$. Its $q$th power descends to an $H$-linearized line bundle. In particular this specifies a rational linearization for $H$ independently of the choice of isomorphism. Passing to this power or to the finite cover gives the same stability conditions \cite[Corollary~2.11]{GIT}.

\begin{lem}\label{lem:weight--coincidence}
Let $p_2\colon X\times\mathrm{Gr}\to\mathrm{Gr}$ be the projection and write $v=(-K_X)^n$. The CM line bundle $\lambda_{\mathrm{CM},p_2,0}$ is trivial in $\mathrm{Pic}^G(\mathrm{Gr})\otimes\mathbb Q$. For any rational $0<w<1/r$, 
\[
 \lambda_{\mathrm{CM},p_2,0,w\mathcal V}
  \sim_{\mathbb Q}\frac{(n+1)w}{d}(1-rw)^n v\,[\mathcal O_{\mathrm{Gr}}(1)]
 \quad\text{in }\mathrm{Pic}^G(\mathrm{Gr})\otimes\mathbb Q.
\]
In particular its weight for a one-parameter subgroup at a limit point is the indicated positive multiple of the Pl\"ucker weight.
\end{lem}

\begin{proof}
 The Hilbert--Mumford weight of $\lambda_{\mathrm{CM},p_2,0}$ on any one-parameter subgroup is proportional to the Donaldson-Futaki invariant of the induced product test configuration. This invariant vanishes because $X$ is K-polystable. Thus the character is trivial on the identity component, and a sufficiently divisible power is trivial on $G$.

We compute the contribution from $\mathcal V$ using the Knudsen--Mumford expansion \cite{KnMu}. For a $G$-linearized ample line bundle $A$ on $X$ and an integer $b$, the projection formula gives, for $m\gg 0$,
\[
 \det (p_2)_*(A^m\boxtimes \mathcal O_{\mathrm{Gr}}(bm))
 \simeq \det H^0(X,A^m)\otimes
         \mathcal O_{\mathrm{Gr}}\bigl(bm\,h^0(X,A^m)\bigr)
\]
equivariantly. Since $h^0(X,A^m)=(A^n)m^n/n!+O(m^{n-1})$, the second factor contributes $(n+1)b(A^n)[\mathcal O_{\mathrm{Gr}}(1)]$ to the coefficient of $\binom{m}{n+1}$ in additive notation. For $A$ an anticanonical multiple with its natural action, the first factor vanishes in $\mathrm{Pic}^G(\mathrm{Gr})\otimes\mathbb Q$. In particular, for the determinant correction $L^{[dq]}\boxtimes(\det\mathcal V)^{-q}$ the leading class is $(n+1)q(dp)^n v[\mathcal O_{\mathrm{Gr}}(1)]$ by what we have shown in the first paragraph.

For the polarization of Definition~\ref{defn:CM-linear} take $l$ sufficiently divisible. Its two factors are $A=\mathcal O_X(-l(1-rw)K_X)$ and $\mathcal O_{\mathrm{Gr}}(-lw/d)$ with the linearizations just described. Multiplying the leading class by $-1/l^{n+1}$ gives the asserted formula.
\end{proof}

\begin{thm}\label{thm:GIT-K-small-weight}
Let $(X,\Delta)$ be a K-polystable log Fano pair with $\Delta=0$ and a
single linear subspace $V\subset H^0(X,L)$ of dimension $d>0$, where $L$
is a $\mathbb Q$-Cartier divisorial sheaf.
Fix $r_1,r_2\in\mathbb Z_{>0}$ such that
$r_1K_X+r_2L\sim0$ and $r_1K_X$ is Cartier.
Then there exists sufficiently small $\epsilon>0$ such that the
K-(semi/poly)stability of $(X,\Delta,wV)$ for any $w\in(0,\epsilon)$
coincides with the GIT-(semi/poly)stability of the linear system $V$
with respect to $\mathrm{Aut}(X,0,[L])$.
\end{thm}

\begin{proof}
Set $G$ as above.
By the isogeny $G\to\mathrm{Aut}(X,0,[L])$, we see that the GIT stability
of a point of $\mathrm{Gr}$ with respect to $G$ coincides with that of
$\mathrm{Aut}(X,0,[L])$ (cf.\ \cite[Corollary~2.11]{GIT}).
Therefore, it suffices to check the GIT stability with respect to $G$.

We first deal with the coincidence of the K-semistability.
By Theorem~\ref{thm:HZ-generalized}, we see that the GIT semistability
of $V$ coincides with the GIT semistability of $dD'$.
As \cite[Theorem~1.1]{zhou2024log}, we see that there exists
$\epsilon_0>0$ depending only on $X,L$, and $d$ such that $dD'$ is
GIT semistable if and only if $(X,\epsilon D')$ is K-semistable for
any $\epsilon\in(0,\epsilon_0)$.
Indeed, we see that $dD'\in|L^{[d]}|$ is GIT semistable if and only if
$dlD'\in|L^{[dl]}|$ is GIT semistable as the calculation of
\cite[Proposition~3.5]{hz} for any $l\in\mathbb Z_{>0}$.
Then, we can apply \cite[Theorem~1.1]{zhou2024log} to
$dlD'\in|L^{[dl]}|$ for some sufficiently divisible $l$ independent
of the choice of $V$ but of $d$ and $L$.
By the definition of K-stability of linear systems, we see that it
is further equivalent to the K-semistability of $(X,0,\epsilon'V)$
for $\epsilon'\in(0,\epsilon_0)$.

From now on, we deal with the K-(poly)stability and GIT (poly)stability.
If $V$ is not GIT polystable, then we see that there exists a non-trivial
one-parameter subgroup $\lambda$ of $G$ such that $\lambda$ degenerates
$V$ to another GIT semistable linear system $V_0$, which is not
isomorphic to $V$ by the proof of \cite[Theorem~2.1]{GIT}.
By Lemma~\ref{lem:weight--coincidence} and an easy calculation, we see
that the Hilbert--Mumford weight of $\lambda$ and the point corresponding
to $V\subset H^0(X,L)$ in $\mathrm{Gr}$ coincides with the
Donaldson--Futaki invariant up to some positive multiple.
Let $\mathcal V$ be the degeneration family on $X\times\mathbb A^1$
induced by $\lambda$.
Then, we see that for any $\mathbb G_m$-semi-invariant basis
$s_1,\ldots,s_d$ of $V_0$,
\[
\left(X,\epsilon'\sum_i\operatorname{div}(s_i)\right)
\]
is K-semistable for any sufficiently small $\epsilon'>0$.
By Theorem~\ref{thm:zhuang}, we see that $(X,0,\epsilon'V_0)$ is
K-semistable for any sufficiently small $\epsilon'>0$.
Thus, $\lambda$ defines a test configuration degenerating
$(X,0,\epsilon'V)$ to $(X,0,\epsilon'V_0)$ and hence
$(X,0,\epsilon'V)$ is not K-polystable.

Next, assume that $V$ is GIT polystable but $(X,0,\epsilon'V)$ is not
K-polystable for any sufficiently small $\epsilon'>0$.
Since $(X,0,\epsilon'V)$ is not K-polystable, we can find a special
test configuration of $(X,0,\epsilon'V)$ degenerating to another
K-semistable object $(X',0,\epsilon'V')$ for one $\epsilon'$ by
\cite[Lemma~3.24]{AHLH}.
After shrinking $\epsilon_0$, Theorem~\ref{thm:wall-crossing} shows that
the same test configuration has K-semistable central fiber for every
sufficiently small rational $\epsilon'>0$.
Let $F$ be the prime divisor over $X$ inducing this fixed special test
configuration. Its mixed Donaldson--Futaki invariant vanishes for these
weights, and hence
\[
A_X(F)=S_X^{\epsilon'V}(F).
\]
Letting $\epsilon'\to0$, we obtain $A_X(F)=S_X(F)$.
By the K-polystability of $X$, the underlying test configuration is a
product induced by a one-parameter subgroup of
$\mathrm{Aut}(X,0,[L])$.
Under this product identification, $V'$ is the corresponding
Grassmannian limit of $V$.
Therefore, $V'$ is GIT semistable by what we have shown and hence
$V'\cong V$ by the GIT polystability of $V$.
This contradicts $(X,V)\not\cong(X',V')$.
By this argument, we can also deduce the coincidence of GIT stability
and K-stability. We complete the proof.
\end{proof}

\begin{cor}\label{cor:final}
Notations as Theorem \ref{thm:GIT-K-small-weight}.
For any sufficiently small $\epsilon>0$, let $\mathcal{M}^{X,L}_{\epsilon}$ denotes the closure with the reduced stack structure of the substack parameterizing K-semistable log Fano pairs with a weighted linear system of the form  $(X,0,wV)$ with $V\subset H^0(X,L)$ in $\mathcal{M}^{\mathrm{Kss}}_{\epsilon}$, where $\mathcal{M}^{\mathrm{Kss}}_{\epsilon}$ is as in Theorem \ref{thm:intro-wall-crossing}. 
Then, there exists a canonical isomorphism  $\mathcal{M}^{X,L}_{\epsilon}\cong\mathcal{M}^{\mathrm{GIT}}_{X,L}$, where $\mathcal{M}^{\mathrm{GIT}}_{X,L}:= [\mathrm{Gr}^{\mathrm{ss}}/\mathrm{Aut}(X,0,[L])]$ is the GIT moduli stack and $\mathrm{Gr}^{\mathrm{ss}}$ denotes the GIT semistable locus of $\mathrm{Gr}$.
\end{cor}

\begin{proof}
    Using Theorem \ref{thm:GIT-K-small-weight}, we can deduce the corollary as the same argument as \cite[Theorem 4.3]{zhou2024log}.
\end{proof}

\bibliographystyle{alpha}
\bibliography{references_updated}

\end{document}